\documentclass[11pt,reqno]{amsart}

\usepackage{lmodern}
\usepackage{microtype}
\usepackage{needspace}
\ifdefined\relax \AtBeginDocument{{\footnotesize\fontencoding{OT1}\selectfont}}\fi
\usepackage{mathtools,amssymb}
\usepackage{enumerate}
\usepackage{xcolor}
\usepackage{tikz}
\definecolor{slblue}{RGB}{26,65,106}
\newif\ifshowedits
\showeditsfalse
\definecolor{draftchange}{RGB}{166,22,90}
\newcommand{\editcolor}{\ifshowedits\color{draftchange}\hypersetup{linkcolor=draftchange}\fi}
\newcommand{\editdeletion}{\ifshowedits
  \vadjust{\vbox to 0pt{\vss\hbox to 0pt{\hskip\linewidth\hskip5pt%
    {\color{draftchange}\vrule width 1.6pt height .72\baselineskip}\hss}}}\fi}
\usepackage[margin=1in]{geometry}
\usepackage[colorlinks=true,linkcolor=slblue,citecolor=slblue,urlcolor=slblue]{hyperref}

\numberwithin{equation}{section}

\newtheorem{theorem}{Theorem}[section]
\newtheorem{maintheorem}{Theorem}

\newtheorem{proposition}[theorem]{Proposition}
\newtheorem{lemma}[theorem]{Lemma}
\newtheorem{corollary}[theorem]{Corollary}

\theoremstyle{definition}
\newtheorem{definition}[theorem]{Definition}
\newtheorem*{definition*}{Definition}
\newtheorem{remark}[theorem]{Remark}
\newtheorem*{remark*}{Remark}

\newcommand{\T}{\mathbb T}
\newcommand{\R}{\mathbb R}
\newcommand{\Z}{\mathbb Z}
\providecommand{\C}{}
\renewcommand{\C}{\mathbb C}
\newcommand{\N}{\mathbb N}
\newcommand{\SL}{\mathrm{SL}(2,\R)}
\newcommand{\Q}{\mathbb Q}
\newcommand{\diam}{\operatorname{diam}}
\newcommand{\dist}{\operatorname{dist}}
\newcommand{\sgn}{\operatorname{sgn}}
\newcommand{\tr}{\operatorname{tr}}
\newcommand{\mes}{\operatorname{mes}}
\newcommand{\Id}{\operatorname{Id}}
\newcommand{\Var}{\operatorname{Var}}
\newcommand{\diag}{\operatorname{diag}}
\newcommand{\Int}{\operatorname{int}}
\DeclareMathOperator{\Lip}{Lip}
\DeclareMathOperator{\supp}{supp}

\newcommand{\UH}{\mathcal U}

\title[Genericity and prevalence of Cantor spectrum]
  {Genericity and Prevalence of Cantor Spectrum\\
   for All Irrational Frequencies and Nonzero Couplings}
\hypersetup{bookmarksdepth=3,pdftitle={Genericity and Prevalence of Cantor Spectrum for All Irrational Frequencies and Nonzero Couplings}}
\date{}
\author[Yiqian Wang]{Yiqian Wang}
\address{(Yiqian Wang) School of Mathematics, Nanjing University}
\email{yiqianw@nju.edu.cn}

\author[Jiahao Xu]{Jiahao Xu\textsuperscript{*}}
\address{(Jiahao Xu) School of Mathematics, Nanjing University}
\email{xjhao512@outlook.com}
\thanks{\textsuperscript{*}Corresponding author: Jiahao Xu.}

\makeatletter
\renewcommand{\subsection}{\@startsection{subsection}{2}%
  \z@{.55\linespacing\@plus.2\linespacing}{.20\linespacing}%
  {\normalfont\bfseries}}
\makeatother
\begin{document}
\raggedbottom

\begin{abstract}
We show that for every irrational frequency and every Lipschitz potential on the circle
with a Riemann-integrable weak derivative, the Lyapunov exponent of the
one-frequency quasiperiodic Schr\"odinger operator vanishes throughout
{ the interior of the spectrum. In particular, if the Lyapunov exponent
is positive at every spectral energy, the spectrum is a Cantor set.\par}

{
Combining this result with Kotani theory, we obtain a prevalent dense
$G_\delta$ set of potentials $V$ for which the spectrum of the operator
with potential $\lambda V$ is a Cantor set simultaneously for all irrational
frequencies and all nonzero real $\lambda$. This holds in the Lipschitz
class above, in each $C^r$ space with $r=1,2,\ldots,\infty$, and in the
space of real analytic potentials with bounded holomorphic extensions
to a fixed strip.\par}

{
For each irrational frequency, uniform hyperbolicity is open and dense in the $C^r$ topology
($r=1,2,\ldots,\infty$) among $\SL$ cocycles homotopic to the identity. The same holds in the
supremum norm on any fixed strip for such cocycles with bounded holomorphic extensions to that strip. This answers a question of Avila.\par}
\end{abstract}

\maketitle
\setcounter{tocdepth}{1}
\tableofcontents
\setcounter{tocdepth}{2}
\clearpage

\addtolength{\abovedisplayskip}{-2.5pt}
\addtolength{\belowdisplayskip}{-2.5pt}

\linespread{0.945}\selectfont
\section{Introduction}

Let $\T=\R/\Z$ with normalized Lebesgue measure $dx$ and let $T=T_\alpha$
be the rotation $Tx=x+\alpha$ for $\alpha\in\R\setminus\Q$.
{ For $V\in C(\T,\R)$ and phase $x\in\T$ consider the Schr\"odinger}
operator on $\ell^2(\Z)$ given by
\[
 (\mathsf H_{V,x}\psi)(j)=\psi(j+1)+\psi(j-1)+V(x+j\alpha)\psi(j),
 \qquad j\in\Z.
\]
A lattice shift by $j$ replaces $x$ by $T^jx$.
{ Since every orbit is dense}
and $\mathsf H_{V,x}$ depends continuously
on $x$ in norm, the spectrum $\Sigma_{\alpha,V}$ is independent of $x$.
It is compact and perfect
\cite{DamanikFillmanI}, hence Cantor exactly when its interior is empty.

{ For $V(x)=2\lambda\cos(2\pi x)$ with coupling $\lambda\in\R$} we obtain the almost Mathieu operator.
The classical \emph{Ten Martini problem} asks whether its spectrum is
a Cantor set for every irrational $\alpha$ and every real $\lambda\ne0$.
Avila and Jitomirskaya~\cite{AJ} solved the problem in full generality.
{
For more results on the almost Mathieu operator and estimates of the
measure of its spectrum, see~\cite{BS,CEY,HS,AK,Jit99,Puig}
and~\cite{AvMS,Last}, respectively.

Write $\N=\{1,2,\ldots\}$ and $\|t\|_\T=\min_{j\in\Z}|t-j|$.
We call $\alpha$ Diophantine if $\|n\alpha\|_\T\ge c n^{-\tau}$
for some $c>0$, $\tau>1$ and all $n\in\N$.

For general analytic potentials, Goldstein and Schlag~\cite[Theorem~1.1]{GSC}
assumed positivity of the Lyapunov exponent on a product
$I_\alpha\times I_E$ of open frequency and energy intervals.
They proved Cantor structure in $I_E$ for $\alpha\in I_\alpha$ satisfying
$\|n\alpha\|_\T\ge c/(n(\log n)^a)$ for $n\ge2$, with $c>0$ and $a>1$,
outside a set of Hausdorff dimension zero.
Han, Schlag, and Yang~\cite[Theorem~1.1]{HSYang} excluded spectral
intervals in the positive-exponent region for every Diophantine frequency.\par}

{
Write $L_{\alpha,V}(E)$ for the Lyapunov exponent at energy $E$.
For analytic $V$, let $L_\epsilon(E)$ denote the exponent obtained by
replacing $V(x)$ by $V(x+i\epsilon)$ within its strip of analyticity.
{Following Ge, Jitomirskaya, and You~\cite{GJY}, we call the operator
\emph{Type I} if, at every spectral energy $E$, the first nonnegative
breakpoint of $\epsilon\mapsto L_\epsilon(E)$ exists and the right
derivative there is $2\pi$. They proved Cantor spectrum for Type~I
operators at every irrational frequency~\cite[Theorem~1.1]{GJY}.
For every nonconstant real analytic $V$ and irrational $\alpha$, they also proved that}
$\Sigma_{\alpha,V}\cap\{E:L_{\alpha,V}(E)>0\}$ contains no nondegenerate
{interval~\cite[Theorem~7.1]{GJYSupercritical}. Thus, by continuity in
energy~\cite{BourgainJito}, $L_{\alpha,V}$ vanishes throughout the
spectral interior. For sufficiently large $|\lambda|$, positivity of}
$L_{\alpha,\lambda V}$ on the spectrum~\cite{SoretsSpencer,BourgainPos}
therefore gives Cantor spectrum.

At a fixed Diophantine frequency, Puig~\cite[Theorem~4]{PuigGeneric}
proved that Cantor spectrum is generic among sufficiently small analytic
potentials on a fixed strip. Here a property is \emph{generic} if it holds on a
dense $G_\delta$ set, a countable intersection of open sets. Damanik and Li~\cite[Theorem~2.6 and Remark~2.7]{DamanikLi}
proved generic opening of all allowed subcritical gaps in their analytic
setting. An energy is subcritical if $L_\epsilon(E)=0$ for all sufficiently
small $|\epsilon|$.

In frequency dimension $d\ge2$, Goldstein, Schlag, and Voda~\cite[Theorem~A(b),
Proposition~3.4(a) and \S9]{GSV} gave conditions under which a Diophantine
frequency vector and large coupling yield a single spectral interval
with positive Lyapunov exponent throughout. They gave explicit examples
with two frequencies.

{For one-frequency $C^2$ potentials at Diophantine frequencies,
Wang and Zhang~\cite{WZC} proved Cantor spectrum at large coupling
when the potential has exactly two critical points, both nondegenerate.}
{Under the same assumptions Ge, Wang, and Xu~\cite{GWX} proved that all
labeled gaps open. Forman and VandenBoom~\cite{FV} obtained Cantor spectrum
and almost-sure Anderson localization without assuming symmetry.
For earlier multiscale arguments see~\cite{Sinai,FSW}.}
For a fixed Diophantine frequency, Cai and Ge~\cite{CaiGe} proved that Cantor spectrum is generic
among sufficiently small $C^k$ potentials when $k$ is sufficiently large in terms of the Diophantine exponent.

For each fixed irrational $\alpha$, Avila, Bochi, and Damanik proved
$C^0$-genericity of Cantor spectrum~\cite{ABDGeneric} and of the opening
of all gaps allowed by the gap labeling theorem~\cite{ABD,DFLabels}.
Nevertheless, Avila and Damanik~\cite[Theorem~1.1]{AD} showed that
for every such $\alpha$ a $C^0$-dense set of potentials satisfies
\[
 \inf_{E\in\R} L_{\alpha,V}(E)>0,
 \qquad \operatorname{int}\Sigma_{\alpha,V}\ne\varnothing.
\]
{In a companion paper in preparation we construct, for each irrational
frequency, a Lipschitz potential with positive Lyapunov exponent
throughout a nondegenerate spectral interval.}
How much regularity beyond Lipschitz continuity is needed to force
the Lyapunov exponent to vanish in the spectral interior?\par}

\subsection{The Lyapunov exponent in the spectral interior}

{
Note that continuity of the Lyapunov exponent can fail in two distinct
ways. For every irrational $\alpha$ with bounded continued fraction
coefficients, the map $V\mapsto L_{\alpha,V}(0)$ can be discontinuous
in $C^\infty$~\cite[Theorem~2]{WangYou}. For Gevrey examples
see~\cite{GWYZ,LTY}. More directly relevant here, Xu and
Zhang~\cite[Theorem~1.2]{XZEnergy} showed that even for a fixed
Gevrey potential the map $E\mapsto L_{\alpha,V}(E)$ can be
discontinuous. The argument above for analytic potentials uses
continuity in energy. Our first theorem gives a criterion for Cantor
spectrum without assuming this continuity.\par}

We say $V\in C(\T,\R)$ has a \emph{Riemann-integrable weak derivative}
if its distributional derivative admits a bounded representative
$v_{\mathrm{RI}}$ { continuous almost everywhere. Extending both functions periodically to $\R$, we have}
\[
 V(y)-V(x)=\int_x^y v_{\mathrm{RI}}(t)\,dt,\qquad
 |V(y)-V(x)|\le\|v_{\mathrm{RI}}\|_\infty |y-x| .
\]
{
Let $X=\Lip(\T,\R)$ and let $X_{\mathrm{RI}}$ be the subspace of
potentials with a Riemann-integrable weak derivative. It includes
Lipschitz functions with finitely many $C^1$ pieces. On both spaces we use
$\|V\|_X=\|V\|_\infty+\Lip(V)$, where
$\Lip(V)=\sup_{x\ne y}|V(x)-V(y)|/\|x-y\|_\T$.\par}

\begin{maintheorem}\label{thmA}
{ Let $\alpha\in\R\setminus\Q$ and $V\in X_{\mathrm{RI}}$. Then}
\[
 { L_{\alpha,V}(E)=0\qquad\text{for every }E\in\operatorname{int}\Sigma_{\alpha,V}.}
\]
{
Moreover, $\Sigma_{\alpha,V}$ is a Cantor set if and only if the energies
$E$ with $L_{\alpha,V}(E)>0$ are dense in $\R$.}
\end{maintheorem}

{
To explain the equivalence, let $\SL=\{B\in\R^{2\times2}:\det B=1\}$.
For $B\in C(\T,\SL)$ the cocycle $(T,B)$ acts by
$(x,v)\mapsto(Tx,B(x)v)$ on $\T\times\R^2$. The Schr\"odinger transfer
matrices are
\[
 A_{E,V}(x)=\begin{pmatrix}E-V(x)&-1\\1&0\end{pmatrix},\qquad
 M_{n,V}(x,E)=A_{E,V}(T^{n-1}x)\cdots A_{E,V}(x)\quad(n\ge1).
\]
For any solution of $\mathsf H_{V,x}\psi=E\psi$, $M_{n,V}$ maps the column
vector $(\psi(0),\psi(-1))$ to $(\psi(n),\psi(n-1))$. By subadditivity,
\[
 L_{\alpha,V}(E)=\lim_{n\to\infty}\frac1n\int_\T\log\|M_{n,V}(x,E)\|\,dx
 =\inf_{n\ge1}\frac1n\int_\T\log\|M_{n,V}(x,E)\|\,dx .
\]

Johnson's theorem~\cite{Johnson86,ZhangUH} gives
\[
 E\notin\Sigma_{\alpha,V}\iff
 (T_\alpha,A_{E,V})\ \text{is uniformly hyperbolic}.
\]
If the spectrum is Cantor, its complement is dense and the Lyapunov
exponent is positive there. Conversely, if the energies with positive
exponent are dense, the first assertion of Theorem~\ref{thmA} rules out
any open interval in the spectrum. Since the spectrum is compact and
perfect, it is Cantor.
{In particular, Theorem~\ref{thmA} recovers the Cantor spectrum
result of Wang and Zhang~\cite{WZC} from their uniform lower bound
on the Lyapunov exponent~\cite{WZL}.
}
By the same characterization, to prove the first assertion it suffices
to approximate every energy with positive Lyapunov exponent by energies
at which the cocycle is uniformly hyperbolic.\par}

\subsection[Cantor spectrum for all irrational frequencies and nonzero couplings]{Cantor spectrum for all irrational frequencies and nonzero couplings}

{Let $\mathcal T$ be the set of $V\in C(\T,\R)$ for which
$\Sigma_{\alpha,\lambda V}$ is a Cantor set for every irrational $\alpha$
and every nonzero real $\lambda$. How large is $\mathcal T$ in each
regularity class?}

{ For $h>0$, let}
\[
 S_h=\{z\in\C:|\operatorname{Im}z|<h\},\quad
 A_h=\{v\in H^\infty(S_h):v(z+1)=v(z),\ v(\R)\subset\R\},\quad
 \|v\|_h=\sup_{S_h}|v| .
\]
{ A Borel set $\mathcal G$}
in a complete metric
vector space $\mathcal X$ is \emph{prevalent}~\cite{HuntSauerYorke} if some
compactly supported Borel probability $\mu$ on $\mathcal X$ satisfies
{ $\mu(\{V:V+V_0\in\mathcal G\})=1$ for every $V_0\in\mathcal X$.}
For each irrational $\alpha$ and integer $r\ge1$, Avila~\cite[Theorem~3]{AvilaDensity}
proved that $\{E:L_{\alpha,V}(E)>0\}$ is dense in $\R$ for prevalent
$V\in C^r$. By Theorem~\ref{thmA} these potentials have Cantor spectrum
at $\alpha$. The exceptional set may depend on $\alpha$. Our next
theorem treats all irrational frequencies and all nonzero couplings
simultaneously.

\begin{maintheorem}\label{thmB}
Let $\mathcal X$ be $X_{\mathrm{RI}}$, $C^r(\T,\R)$ with
$r\in\N\cup\{\infty\}$, or $A_h$ with $h>0$.
Then $\mathcal T\cap\mathcal X$ contains a prevalent dense $G_\delta$
subset of $\mathcal X$.
\end{maintheorem}

{In the analytic case, Theorem~\ref{thmB} complements the results of
Ge, Jitomirskaya, and You~\cite{GJY,GJYSupercritical} on Type~I operators
and on the part of the spectrum where the Lyapunov exponent is positive.
For each $h>0$, a single prevalent dense $G_\delta$ set of potentials in
$A_h$ gives Cantor spectrum for all irrational frequencies and all nonzero
couplings, without any Type~I or positivity assumption.

One cannot expect every nonconstant real analytic potential to belong
to $\mathcal T$. Argentieri and Avila have announced analytic perturbations
of subcritical almost Mathieu potentials whose spectra contain nondegenerate
intervals (see~\cite[\S1.3]{LWWZ}).\par}

{
{
Let $f\in C^1([0,1])$ with $f'>0$. Its periodic extension from $[0,1)$
is monotone between successive integers and has a jump at each integer.
For these potentials Jitomirskaya and Stoiber~\cite[Theorems~1.1 and~1.2]{JStoiber}
proved Cantor spectrum for every irrational $\alpha$ and a large gap
estimate for periodic approximants. For each open interval $J$ meeting
the spectrum at $\alpha$ and every convergent $p/q$
of $\alpha$ with $q$ sufficiently large, $J$ contains a gap of length at least $c_J/q$ in the union
of the spectra at $p/q$ over all phases, with $c_J>0$ independent of $q$.\par}

{We next give a sufficient condition for $V\in\mathcal T$ in terms of
the points where $V$ or one of its derivatives fails to be differentiable.}
Write $\N_0=\N\cup\{0\}$
and $V^{(0)}=V$. For $k\in\N_0$, let $C^{k,1}(\T,\R)$ consist of
$V\in C^k$ with $\|V\|_{C^{k,1}}=\sum_{j=0}^k\|V^{(j)}\|_\infty+
\Lip(V^{(k)})<\infty$.

\begin{maintheorem}\label{thmC}
Let $k\in\N_0$ and $V\in C^{k,1}(\T,\R)$, with $V\in X_{\mathrm{RI}}$
if $k=0$. If the set where $V^{(k)}$ is not differentiable
is finite and nonempty, then $V\in\mathcal T$.
In particular, $\mathcal T$ contains every nonconstant continuous
periodic polynomial spline with finitely many pieces and every
$C^1$ perturbation of the tent function,
\[
 V(x)=\|x\|_\T+f(x),\qquad f\in C^1(\T,\R).
\]
\end{maintheorem}

{By Theorem~\ref{thmC}, $\mathcal T$ contains all nonconstant continuous
piecewise linear functions on $\T$ with finitely many pieces, so it is
dense in $C^0(\T,\R)$. Adding $f\in C^1(\T,\R)$ to the tent function
preserves its corners at $0$ and $1/2$, hence $\|\cdot\|_\T+f\in\mathcal T$.}
Theorem~\ref{thm:orbit-criterion} gives a more general
criterion in terms of the orbits of the exceptional points.\par}

\subsection[Density of uniform hyperbolicity]{Density of uniform hyperbolicity}\label{sec:families}

{
{\editcolor For a fixed potential, varying the energy gives a one-parameter
family of Schr\"odinger cocycles. We now consider the problem of
approximating cocycles of positive Lyapunov exponent by uniformly hyperbolic
ones when more general perturbations are allowed.\par}

{ A cocycle has degree zero if its matrix map $B:\T\to\SL$ can be
{ continuously deformed to the identity within $\SL$.}
}\par}

Avila~\cite[p.~633]{AvilaDensityQP} asked whether uniform hyperbolicity
is dense among one-frequency $\SL$ cocycles homotopic to the identity.
Avila, Bochi, and Damanik~\cite[Theorem~2 and Remark~4]{ABDGeneric}
proved the $C^0$ case. {
We combine Avila's density theorem for positive Lyapunov exponents
with {a perturbation result based on monotonicity in the parameter}
(Theorem~\ref{thm:monotone-family} in Section~\ref{sec2}).\par}

{
\begin{maintheorem}\label{thmD}
For every irrational $\alpha$, uniform hyperbolicity is open and dense
among degree-zero $\SL$ cocycles over $T_\alpha$ in $C^r$ for each
$r\in\N\cup\{\infty\}$. For every $h>0$ the same holds
in the supremum norm on $S_h$ for cocycles with entries in $A_h$.
\end{maintheorem}}

\subsection{Outline of the proofs}\label{outline5}

\leavevmode{In proving Theorems~\ref{thmB} and~\ref{thmC},
we apply Theorem~\ref{thmA} to $\lambda V\in X_{\mathrm{RI}}$
for each nonzero real $\lambda$.
This rules out open spectral intervals containing an energy
with positive Lyapunov exponent. We use reflectionlessness to
exclude intervals on which the exponent vanishes identically.\par}

{
{{{\underline{\textup{Positive Lyapunov exponents}}.}}
For the family $(T,A(\cdot,E))$ in Theorem~\ref{thm:monotone-family},
we show that $L(E_0)>0$ implies $E_0\in\overline{\UH}$, where $L$ is
the Lyapunov exponent and $\UH$ the set of uniformly hyperbolic parameters.
Write $M_n(x,E)=A(T^{n-1}x,E)\cdots A(x,E)$ and let $R_\theta$ denote
counterclockwise rotation by $\theta$.}

{{Let the return set $K$ be a finite union of half-open arcs (intervals on $\T$).
A return product runs from a point of $K$ to its first return to $K$.} For $\|B\|>1$, let $s(B)$
be its {most contracted direction} and $u(B)=s(B^{-1})$. For consecutive
return products $B,C$ of norm greater than one meeting at $x$, {write
$g(x,E)=g_K(x,E)=s(C)-u(B)\bmod\pi$ for the angle from}
the incoming unstable direction to the outgoing stable direction.
We use local real lifts for derivatives.}

If $\|B\|=\|C\|=\ell$, the singular value decomposition gives, with
$D_\ell=\diag(\ell,\ell^{-1})$,
\[
 \|CB\|=\|D_\ell R_{\pi/2-g}D_\ell\|\ge\ell^2|\sin g|,
 \qquad D_\ell R_{\pi/2}D_\ell=R_{\pi/2}.
\]
At a zero of $g$ the growth of the two factors can therefore cancel
completely. We call these zeros critical points. By varying $E$ and
changing $K$ we eliminate them. Once the directions are sufficiently
separated relative to the norms, an invariant cone gives uniform
hyperbolicity (Corollary~\ref{coro2}).\par}

{
\smallskip\noindent\emph{Main difficulties.}
Following Young~\cite{Young}, Wang and Zhang~\cite{WZL,WZC} and
Ge, Wang, and Xu~\cite{GWX} tracked the relative positions of {$n$-step}
stable and unstable directions. For cosine-type potentials at large
coupling and Diophantine frequencies, they used resonances between two
critical points to open gaps.\par}

{{{\editcolor We first consider $V\in C^1$. We assume only that $\alpha$ is
irrational and $L_{\alpha,V}(E_0)>0$.} The first difficulty is to choose
the initial scale. Positivity gives asymptotic growth, but at a single
scale we need growth of the return products, a uniform bound on the
number of critical points and a positive lower bound on $|\partial_xg|$ at each.}\par}

{The second difficulty is to open a gap. For a potential with several
peaks, {$g_K$} may already have several pairs of zeros at the initial scale.
{Other critical points may survive a resonance. {One return to
the new set may involve many visits to the old one. We must count
the surviving critical points independently of the number of visits.}}\par}

{ \smallskip\noindent\emph{Choosing the initial scale and energy interval.}
{{As in the analytic case, we need a large deviation estimate and a
bound on the number of components of the exceptional set of phases.
{We use monotonicity in the parameter $E$.}}\par}

{{For the Schr\"odinger family with $V\in C^1$} and a unit vector $v$, lift $\theta_n=\arg(M_n(x,E)v)$
continuously in $E$. \enlargethispage{\baselineskip}For $A=A_{E,V}(x)$ and $w\in\R^2$ we have $-\det(Aw,(\partial_E A)w)=w_1^2$. Thus by~\eqref{wr}
each site $0\le j<n$ contributes a nonpositive term to $\partial_E\theta_n$. Its contribution to
$\partial_x\theta_n$ is $-V'(T^jx)$ times that term. On $[a,b]$,}
\[
 |\partial_x\theta_n|\le\|V'\|_\infty |\partial_E\theta_n|,\qquad
 \int_a^b |\partial_E\theta_n(x,E)|\,dE
 =\theta_n(x,a)-\theta_n(x,b)\le Cn .
\]
{Summing the bounds on the phase derivatives of the one-step
logarithmic gains and applying Fubini, we find that the total
variation in phase of $n^{-1}\log(\|M_n\|+\|M_n\|^{-1})$ is $O(n)$
on average over energy.}

{{For sufficiently long products the forward and backward images of the coordinate
axes turn in opposite directions as $E$ varies. At each phase large losses in log norm
are exponentially rare in energy (Lemma~\ref{cut}). Integrating in phase and summing
over cuts and shifts gives~\eqref{eq82}. For almost every energy, the set of phases with excessive loss
thus has exponentially small measure along the convergent denominators. {With the variation bound for shorter blocks,
Denjoy--Koksma gives the large deviation estimate at lengths $n$ and $2n$
(Lemma~\ref{lem27}).}}\par}

{Put $u_n=n^{-1}\log\|M_n\|$. At fixed $E$ the integral of $\#\{x:u_n(x,E)=h\}$ over
$h\ge h_0>0$ is bounded by the above variation divided by $\tanh h_0$. Averaging in
$E$ gives $O_{h_0}(n)$ for $n$ and $2n$ (Lemma~\ref{variation}). At the selected
scales a sublevel set of $\min(u_n,u_{2n})$ has $O(n)$ short components. Short shifts
of each phase in a lower sublevel set visit at least $cn$ of them. Choose a maximal
family of phases in the lower set whose sets of visited components are disjoint.
Maximality gives a cover by translates of a bounded number of short arcs. We choose
$K$ so that visits to the lower set occur only near the ends of a return
(Lemma~\ref{lemInitSections}).}

{Resonances may still cause critical points to cluster or become nearly
degenerate. We average over phase the number of crossings between
the forward and backward images of the coordinate axes. {\editcolor At the
scales $S$ we select, the maximal function bounds this average on
$[E_0-h,E_0+h]$ by $O(Sh)$. Each zero $(x,E)$ of $g$ near energy $E_0$ gives
a crossing at a nearby energy for each $T^kx$, $|k|\le S$. The disjoint
translates $T^kK$ offset the factor $S$. Since the slope varies little on a
short arc, a nearly horizontal branch $E=\lambda(x)$ through $E_0$ would
give too many crossings.} This yields
transversality and separation. The same estimate on disjoint arcs around
the zeros bounds their number (Lemma~\ref{lemInitCharts}).}

{We combine the estimates for variation, level counts and the maximal
function before applying Fatou's lemma. By Fubini, for almost every
$E_0\notin\UH$ with $L(E_0)>0$ all three hold along a common sequence
of scales (Lemma~\ref{lemInitBC}). We thus obtain growth between returns
and a bounded number of transverse critical points on intervals shrinking
to $E_0$ (Proposition~\ref{init}). {\enlargethispage{\baselineskip}For each candidate construction of $K$, we first
fix the growth rate, bounds on the number of zeros and on $|\lambda'|$, and the
loss coefficient $a/S$. We can then take the shortest return time $r$ large enough
relative to $S$ to meet the resulting bound on $a/r$ in Theorem~\ref{last}.}
Within each interval we vary the energy to create a resonance.}\par}
\linespread{0.91}\selectfont\Needspace{7\baselineskip}
\smallskip\noindent\emph{Resonances and elimination of critical points.}
{
Two critical points are in exact resonance if one is an iterate of
the other. For background on resonances see Sinai~\cite{Sinai} and
for gap opening in the cosine-type case see Wang and Zhang~\cite{WZC}.

\emph{(i) How a resonance opens a gap.}
If there are only two critical points, a resonance can eliminate
both on an interval of energies{, thereby opening a gap}.
{Suppose the orbit passes near two critical points and the intervening
product $W$ has norm $\ell>1$.}}
{In the initial phase coordinate $x$, let $g_1$ be the angle from the
incoming unstable direction to $s(W)$ and $g_2$ the angle from $u(W)$
to the outgoing stable direction. {Near $g_1=g_2=0$, $W$ maps
the incoming direction to the outgoing one precisely when the
\emph{matching equation} $\tan g_1\tan g_2=\ell^{-2}$ holds.}}
{If the phase derivatives at a common zero have opposite signs, the
left side is nonpositive for nearby phases at that energy. By continuity it stays
strictly below $\ell^{-2}$ for nearby energies.} For constant $\ell$ compare the models
\[
 \begin{aligned}
 \tan g_1=E-x,\quad \tan g_2=E+x
   &\quad\Longrightarrow\quad x^2=E^2-\ell^{-2},\\
 \tan g_1=\tan g_2=E-x
   &\quad\Longrightarrow\quad x=E\pm\ell^{-1}.
 \end{aligned}
\]
{The first model has no real roots for $|E|<\ell^{-1}$.
The second has two for every $E$.

\emph{(ii) {The two signs occur equally often.}}
{{At a simple zero the sign} is $\sgn\partial_xg$.
For consecutive return products $B,C$ we use consistent lifts to subtract the angle of $u(C)$
from that of the image of $u(B)$ under $C$. Rounding the difference in units of $\pi$ gives a
step function with jump $-\sgn\partial_xg$ at each simple zero. {The endpoint
jumps cancel on each $T$-orbit. Since all jumps on the circle sum to
zero, the two signs occur equally often} (Lemma~\ref{lem40}).
When $K$ changes (Section~\ref{transfers}), both counts stay fixed or
drop by the same amount.} Since
$c'(E)=-\partial_Eg/\partial_xg$ and $\partial_Eg>0$, points
{$c_+$ and $c_-$ move in opposite directions. On the middle half of the interval a
lift of $c_--c_+$ is thus strictly increasing. For a large convergent denominator
$q_0$ the grid estimate in \S\ref{sec:return-choice} gives $c_-(\widehat
E)=T^kc_+(\widehat E)$ there with $q_0\le k<2q_0$.}

\emph{(iii) Reducing the total number of critical points.}
{At an isolated resonance, two zeros of the angles in the finite
product lie close to the translated critical points. We adjust the
energy until the two branches of opposite slopes meet. {Since the orbit
may also pass near other critical points, we count the real roots of
all the matching equations together}} {(see Figure~\ref{fig:matches} in Section~\ref{secfinite})}.}

{For a bounded number of angles the matching equation reduces
to a tridiagonal determinant.} {\editcolor We group the factors into blocks. In the affine model for each
block, the matching equation expresses the energy as an eigenvalue of a
symmetric tridiagonal matrix depending on phase. If both signs occur in a
block, the largest eigenvalue for that block attains a minimum as the phase
varies. For energies just below that minimum, the block's matching
polynomial has a nonreal conjugate pair of phase roots. If each block has
only one sign, we use the roots of the blocks to form new products with
fewer intervening matrices in total.}
With $d$ input branches, Theorem~\ref{finite} gives a common energy
interval on which the perturbed products have at most $d-2$ real
phase roots in total, all uniformly transverse.
{{For isolated resonances the decrease carries over to the new
return set (Proposition~\ref{graphprop}).}

\emph{(iv) {Self-resonance and {repeated returns}.}}
{Let $s<q$ be consecutive convergent denominators of $\alpha$.
Every $s$ iterates the phase shifts by $\pm\epsilon$, where
$\epsilon=\|s\alpha\|_\T<1/q$. Without a Diophantine assumption we must
allow many visits to the same critical neighborhood before time $q$.
We collect nearby critical points modulo $1/s$ into components and
divide each component into groups of one sign. For a group of $m$
points we model the visits by a two-sided sequence of matrices.
The {stable and unstable directions} coincide exactly $m$
times in each half-open phase interval of length $\epsilon$, however
many visits occur (Proposition~\ref{propTower}).}

{On either side of a group, the number of returns grows at most
linearly with the length of the segment, whereas the product norm
grows exponentially. This growth absorbs the polynomial factors in
the derivative estimates. On a suitable interval of length $\epsilon$,
the $C^1$ approximation by finite products preserves the crossing count
for each group. This gives $d$ branches in all (Section~\ref{joinbase}).
{\editcolor If a component contains both signs, we can choose the energy and
the phase interval so that two of these branches in that component meet with
opposite slopes.} The counting argument in step~(iii) then leaves at most $d-2$
critical points on the new return set (Proposition~\ref{towerstep}).}

{If the denominator used to choose $k$ is too large for the current
scale, a preliminary change of $K$ either lowers the count or gives a pair that forces
a decrease at the next change. After finitely many changes no critical
points remain, so the cone criterion gives uniform hyperbolicity.}

{Applying Theorem~\ref{last} to the shrinking
intervals of Proposition~\ref{init} gives $E_0\in\overline{\UH}$ for
almost every $E_0\notin\UH$ with $L(E_0)>0$ (Sections~\ref{sliterate}--\ref{allparameters}).}\par}

\Needspace{7\baselineskip}
{
\smallskip\noindent\emph{From almost-everywhere to pointwise vanishing.}
{On any open interval disjoint from $\UH$, we now have $L=0$ almost
everywhere. Upper semicontinuity still allows exceptional positive
values. Fix $E_0$ in this interval. {Extend the iterate in
Theorem~\ref{thm:monotone-family} to first order in the imaginary
direction. In suitable coordinates one entry controls the product norm
on the real axis and increases in modulus as we move upwards.
The $\bar\partial$ derivative of its logarithm divided by the product
length is uniformly bounded. By Cauchy--Pompeiu the real part of this
normalized logarithm differs from a harmonic function by $O(\delta)$
on the upper half-disk of radius $\delta$ about $E_0$.
At $E_0+i\delta^2$ the semicircle has harmonic measure $O(\delta)$.}

{Averaging in phase and passing to the limit in the product length
bounds $L(E_0)$ by a weighted integral of $L$ on the diameter plus
$O(\delta)$. The integral vanishes by absolute continuity of harmonic
measure. Letting $\delta\to0$ proves Theorem~\ref{thm:monotone-family}
(Section~\ref{allparameters}).}}
{For $C^1$ potentials, Johnson's theorem now gives Theorem~\ref{thmA}.}

\smallskip\noindent\emph{A uniform lower bound on gap length.}
{ To extend Theorem~\ref{thmA} to $X_{\mathrm{RI}}$ we need gaps
of uniformly positive length for the mollified potentials.
Their derivatives need not be equicontinuous.}
Up to boundary terms, however, each slope $\lambda'(x)$ is an average
of these derivatives weighted by squared solution amplitudes. An
estimate on diagonal Green functions controls the weight of sites
where the weak derivative oscillates appreciably. {We can thus choose a length scale on which $\lambda'$ varies little
along each branch, uniformly for all sufficiently fine mollifications.}

{{Suppose $L_{\alpha,V}>0$ on a set of positive measure in an open
interval $I\subset\Sigma_{\alpha,V}$. After shrinking the initial interval given by
Lemma~\ref{lem:RI-init}, we have a common return set, energy interval $J\subset I$ and
loss $a_0$ for all sufficiently fine mollifications $V_\delta$.
By Theorem~\ref{last}(iii) and Johnson's theorem, $J\setminus\Sigma_{\alpha,V_\delta}$
then contains an interval of length at least $c(a_0)>0$. Its midpoint
belongs to $\Sigma_{\alpha,V}$ and stays at least $c(a_0)/2$ from
$\Sigma_{\alpha,V_\delta}$, contradicting norm convergence.} Thus
$L_{\alpha,V}=0$ almost everywhere on $I$. {The weighted integral bound for $L(E_0)$ uses only derivatives
in $E$.
Since the Schr\"odinger matrix is affine in $E$, we can apply this
bound directly to $V$ and obtain
$L_{\alpha,V}(E)=0$ for every $E\in I$ (Section~\ref{secRI}).}}

\Needspace{11\baselineskip}
\smallskip\noindent{{\underline{\textup{Zero Lyapunov exponents and reflectionlessness}}.}}
{ By Theorem~\ref{thmA}, $L_{\alpha,V}$ vanishes
on any open spectral interval $I$ for $V\in X_{\mathrm{RI}}$.} Kotani's identities
\cite[Lemma~5.18]{TeschlJacobi} (see also~\cite[(3.6)--(3.7)]{SimonKotani})
give reflectionlessness on { $I$} for almost every
phase, hence by closedness for every phase
(Proposition~\ref{prop:interior-reflectionless}).

At phase $y$ let $m_{y,\pm}(z)$ denote the diagonal entries at $\pm1$
of the two half-line resolvents, with Dirichlet boundary at $0$ and
the convention $(H-z)^{-1}$. {With the normalization of~\cite[(3.2)]{RemlingAC},
reflectionlessness means that for each $y$,
\[
 m_{y,+}(E+i0)=V(y)-E-\overline{m_{y,-}(E+i0)}
 \qquad\text{for a.e.\ }E\in I .
\]
Among operators reflectionless on this fixed interval, either half-line
determines the whole operator~\cite[Proposition~4.1(c)]{RemlingAC}.}
{The right Weyl function extends holomorphically through $I$ as}
\[
 M_y(z)=\begin{cases}
 m_{y,+}(z),&\operatorname{Im}z>0,\\
 V(y)-z-m_{y,-}(z),&\operatorname{Im}z<0.
 \end{cases}
\]
\par}

\Needspace{3\baselineskip}
{For Theorem~\ref{thmB}, let $M_y$ denote the Weyl function for $\lambda V$,
with $\alpha$ irrational and $\lambda\ne0$. Suppose all phases share
a bounded open reflectionless interval $I$. The directions $f\in C(\T,\R)$ for which
the derivative of $M_y$ under $V\mapsto V+tf$ at $t=0$, computed off the real axis,
extends through $I$ for every $y$ form a subspace of infinite codimension.
{Take trigonometric polynomials with increasingly narrow peaks,
one at each of finitely many distinct rational phases.
If their classes modulo this subspace were dependent along a
subsequence, we could normalize the coefficient of largest modulus
to one and fix its index by passing to a further subsequence.
At the corresponding phase, irrationality ensures that only site zero
contributes in the limit. The derivative would then tend to $0$ above
$I$ and to $\lambda$ below it, which the normal family argument
in Lemma~\ref{lem:lin-codim} rules out.}

\Needspace{10\baselineskip}
{To handle the two parameters $\alpha$ and $\lambda$ simultaneously,
choose three real Fourier modes independent modulo this subspace.}
With all other Fourier coefficients fixed, reflectionlessness determines
the selected triple locally as a Lipschitz function on a subset of the
$(\alpha,\lambda)$-plane. {Otherwise normalized differences would
give a nonzero linear combination of the three modes in the subspace
(Lemma~\ref{lem:slice-lipschitz}). Each such image has zero
three-dimensional measure. Countably many local graphs suffice on
each slice, and there are only countably many choices of the three modes.}
{\enlargethispage{2\baselineskip}For compactness we allow all $\alpha\in\T$, still requiring
continuation at every phase and independence modulo the corresponding
subspace. Fix the three modes,
an interval $I$ with rational endpoints and $N\in\N$. The triples $(V,\alpha,\lambda)$
satisfying these conditions and $1/N\le|\lambda|\le N$ form a countable union of
closed sets. Each of these closed sets projects onto a closed nowhere dense set of
potentials. As the modes, $I$ and $N$ vary, these projections cover the exceptional
potentials.}
We use one random Fourier series with independent coefficients having densities. For each fixed
potential, Fubini shows that adding this series almost surely avoids the countable union of
projections. This proves prevalence (Section~\ref{secDensity}).\par}

\Needspace{3\baselineskip}
{For Theorem~\ref{thmC}, absorb the coupling into $V$ and suppose
there is an open spectral interval. Inspired by the almost Mathieu
case~\cite[Theorems~2.2 and~3.2]{AJ}, we recover differentiability from
the forward orbit. Start in the finite set where $V^{(k)}$ is not
differentiable. Irrationality gives a last visit $x$ to this set.
In the upper half-plane $M_y$ depends only on positive sites. Since
$V^{(k)}$ is differentiable at every $x+n\alpha$, $n\ge1$, the difference
quotients of $\partial_y^kM_y(z)$ at $x$ converge there. Local boundedness
and uniqueness of analytic continuation give convergence at $z=-iY$
{for each fixed $Y\ge1$. The contribution of the left half-line to
these quotients is $O(Y^{-2})$ uniformly in the increment.
Letting $Y\to\infty$ forces $V^{(k)}$ to be differentiable at $x$} (Section~\ref{app:weyl-phase}).\par}

\linespread{1}\selectfont
{\smallskip\noindent{\underline{\textup{Density of uniform hyperbolicity}}.}
{By Avila's density theorem~\cite{AvilaDensity} we need only
approximate cocycles $(T,B)$ with positive Lyapunov exponent. For
$A(x,E)=B(x)R_{-E}$ every line turns clockwise as $E$ increases.
Since $L(0)>0$, Theorem~\ref{thm:monotone-family} gives uniform
hyperbolicity for $E$ arbitrarily close to zero, proving Theorem~\ref{thmD}.}\par}

\bigskip
\begingroup
\normalsize
\noindent{\emph{Organization of the proofs.}}\par\medskip
\noindent{{\underline{\textup{Positive Lyapunov exponents}}.}
Section~\ref{sec2} reduces Theorems~\ref{thmA} ($C^1$) and~\ref{thmD}
to Theorem~\ref{thm:monotone-family}. \mbox{Sections~\ref{averages}--\ref{sec:initproof}}
start the induction. Section~\ref{transfers} uses the finite products
of Section~\ref{secfinite} and crossing counts of Section~\ref{angTower}
to reduce the number of critical points. Section~\ref{sliterate}
eliminates them. Section~\ref{allparameters} proves pointwise vanishing,
completing Theorem~\ref{thm:monotone-family}. The uniform lower bound
on gap length lets us extend Theorem~\ref{thmA} to $X_{\mathrm{RI}}$
in Section~\ref{secRI}.\par}
\smallskip\noindent{{\underline{\textup{Zero Lyapunov exponents and reflectionlessness}}.}
Section~\ref{sec:reflectionless} deduces reflectionlessness from Theorem~\ref{thmA}.
Section~\ref{app:weyl-phase} uses differentiability to prove Theorem~\ref{thmC},
and Section~\ref{secDensity} uses perturbations to prove Theorem~\ref{thmB}.\par}\smallskip
\medskip\renewcommand{\arraystretch}{1.30}
\noindent\begin{tabular*}{\linewidth}{@{\extracolsep{\fill}}llr@{}}
\hline
Result & Main ingredients & Proof\\
\hline
{Proposition~\ref{init}} & {Growth, level counts and transversality} & {\hyperref[pf:init]{\S\ref*{sec:return-choice}}}\\
{Theorem~\ref{last}} & {Propositions~\ref{graphprop} and~\ref{towerstep}} & {\hyperref[pf:last]{\S\ref*{sliterate}}}\\
Theorem~\ref{thm:monotone-family} & Proposition~\ref{init}, Theorem~\ref{last} and Lemma~\ref{ae} & \S\ref{allparameters}\\
Theorem~\ref{thmA} ($C^1$) & Theorem~\ref{thm:monotone-family} and Johnson's theorem & {\S\ref{sec2}}\\
Theorem~\ref{thmA} ($X_{\mathrm{RI}}$) & Lemma~\ref{lem:RI-init}, Theorem~\ref{last}(iii) and Lemma~\ref{ae} & \S\ref{commoninit}\\
\hline
Proposition~\ref{prop:interior-reflectionless} & Theorem~\ref{thmA} and Kotani's identities & \S\ref{sec:reflectionless}\\
Theorem~\ref{thm:orbit-criterion} & Proposition~\ref{prop:interior-reflectionless} and Lemmas~\ref{lem:weyl-normal-family} and~\ref{lem:weyl-phase-regularity} & \S\ref{app:weyl-phase}\\
{Theorem~\ref{thmC}} & {Theorem~\ref{thm:orbit-criterion} and finiteness of the exceptional set} & {\S\ref{app:weyl-phase}}\\
{Theorem~\ref{thmB}} & {Propositions~\ref{prop:interior-reflectionless} and~\ref{prop:exclude-reflectionless}} & \S\ref{secDensity}\\
\hline
{ Theorem~\ref{thmD}} & { Theorem~\ref{thm:monotone-family} and Avila's density theorem} & {\S\ref{sec2}}\\
\hline
\end{tabular*}\par
\clearpage\small\renewcommand{\arraystretch}{1}
\section*{Notation for the induction}
\newcommand{\nb}[2]{\par\smallskip\noindent\textsc{#1}\hfill\textit{#2}\par
  \nobreak\vskip2pt\hrule height.35pt\vskip3pt}
\newcommand{\nelem}[2]{\noindent\begin{minipage}[t]{.225\linewidth}$#1$\end{minipage}\hfill
  \begin{minipage}[t]{.765\linewidth}\raggedright\leavevmode #2\end{minipage}\par\vskip1.5pt}
\nb{Returns and crossings}{\S\ref{firstreturns}, Definition~\ref{def1}}

\nelem{|W|,\ \|W\|}{For an orbit product $W$, $|W|=|W^{-1}|$ counts steps and $\|W\|$ is its operator norm. For an interval $I$, $|I|$ is its length.}
\nelem{r_K^\pm,\ r,\ R_{\max}}{{Forward and backward first return times to $K$, with minimum $r$ and maximum $R_{\max}$ over all points and both directions.}}
\nelem{\mathcal P_K,\ B_K^\pm}{Partition into maximal intervals of constant return times. {$B_K^+$ runs from $x$ to $T^{r_K^+(x)}x$, and $B_K^-$ from $T^{-r_K^-(x)}x$ to $x$.}}
\nelem{g_K,\ g_{K,I}}{$g_K=s(B_K^+)-u(B_K^-)\bmod\pi$ when both norms exceed one. On the closure of an interval $I\in\mathcal P_K$, $g_{K,I}$ uses the return times of $I$.}
\nelem{c_i,\ \lambda,\ \sigma_K}{At a simple zero $x=c_i(E)$ with $\partial_Eg_K>0$, $E=\lambda(x)$ locally. The sign $\sigma_K(c_i)$ of $\partial_xg_K$ is opposite to that of $\lambda'(x)$.}
\nelem{(K,J,\chi,a),\ d,\ D}{{ Return set $K$, parameter interval $J$, growth rate $\chi$ and loss $a$.} {{When applying Theorem~\ref{last}, we assume $d\le D$. Among the $d$ critical points,} $d/2$ have each sign. Thus $\mathfrak s(K)=\sum_{i=1}^d\sigma_K(c_i)=0$.}}
\nb{Growth thresholds and direction crossings}{\S\S\ref{averages}--\ref{sec:initproof}}
\nelem{u_n,\ N_n(E,h)}{$u_n=n^{-1}\log\|M_n\|$. The level count $N_n(E,h)$ is the number of phases $x$ with $u_n(x,E)=h$.}
\nelem{U_n(E,h)}{Phases where $\min(u_n,u_{2n})\le h$. Lemma~\ref{lemInitSections} counts components at one growth threshold to cover the set at a lower threshold.}
\nelem{\mu_m,\ \mathcal M\mu_m}{$\mu_m(I)$ counts crossings in $I$ of forward and backward images of the axes, summed over all four pairs and averaged over phase. $\mathcal M\mu_m$ is its centered maximal function.}
\nelem{X_m(E,h)}{Phases with at least one such crossing in $[E-h,E+h]$. The crossing energy may vary with the phase.}
\nb{Scales and regularity}{\S\S\ref{sec2}, \ref{sec:initproof}, \ref{sec:elimination} and~\ref{secRI}}
\nelem{\|f\|_{1,k},\ |f|_{1,k,+}}{Weighted sum of supremum norms of derivatives through order one in phase and $k$ in energy, including mixed derivatives. The seminorm omits $\|f\|_\infty$.}
\nelem{\omega_f,\ \omega_0}{Modulus of continuity of $f$ and a common modulus used to control the slopes $\lambda'$ in Theorem~\ref{last}.}
\nelem{q_\alpha(X),\ \Delta_\alpha(U)}{{First convergent denominator} of $\alpha$ at least $X$, and minimum of $\|n\alpha\|_\T$ over integers $1\le n\le U$, for $X,U\ge1$.}
\nelem{q_0,\ k_0,\ q_*}{{Initial denominator, resonant shift and denominator used to choose the next construction (\S\ref{sliterate}).}}
\nelem{\ell_S,\ H_S,\ \delta_S}{{Phase length, energy radius and angular tolerance at scale $S$ {for the comparison in \S\ref{sec:initial-transversality} (see also Lemma~\ref{lemInitApprox})}.}}
\nb{ Finite products and changes of the return set}{\S\S\ref{secframes}, \ref{angTower} and~\ref{transfers}}
\nelem{\widehat E,\ E_*}{\editcolor In \S\ref{graph} the graph is formed at $\widehat E$. At $E_*$ the zero branches of $g_i$ and $g_j$ meet with opposite slopes.}
\nelem{P_C,\ F_C,\ \Phi_C,\ Z_C}{On phase interval $I_C$, $P_C$ is the product in singular coordinates, $F_C$ its upper left entry and $Z_C(E)$ the phase zeros of $F_C$ at energy $E$. The angle from the first column to the vertical is $\Phi_C$.}
\nelem{C,\ \mathcal G_i,\ B}{\editcolor In \S\ref{join} each component $C$ is partitioned into groups $\mathcal G_i$ of one sign. In the proof of Proposition~\ref{towerstep}\textup{(i)}, a class $B$ consists of nearby labeled zeros $(i,z)$ at $E_0$ in one component.}
\nelem{\Delta_i,\ \Delta_i^f,\ Z^f_{C,i}}{\editcolor For group $i$, $\Delta_i$ is the angle from the unstable to the stable direction in the two-sided model. Its finite approximation $\Delta_i^f$ has zero set $Z^f_{C,i}(E)=\{y\in I:\Delta_i^f(E,y)\in\pi\Z\}$.}
\nelem{S,\ S_0}{\editcolor In \S\ref{graph}, $S$ controls local estimates and $S_0=P$. In \S\S\ref{join}--\ref{sec:new-return}, $S$ and $S_0$ are the time scales for a group and a component, respectively.}
\nelem{\eta_f,\ \eta_*}{\editcolor Bounds for $\|\Delta_i^f-\Delta_i\|_{C^1}$ in~\eqref{agree} and for the $\|\cdot\|_{1,1}$ error between the new return angle and $\bar g$ on each atom closure in local phase coordinates.}
\endgroup
\clearpage

\setlength{\abovedisplayskip}{1.75pt plus 1.5pt minus 0.8pt}
\setlength{\belowdisplayskip}{1.75pt plus 1.5pt minus 0.8pt}
\setlength{\belowdisplayshortskip}{1.75pt plus 1pt minus 0.8pt}
\setlength{\jot}{2.25pt}
\allowdisplaybreaks[1]

\Needspace{5.6\baselineskip}
\section[Critical points and uniform hyperbolicity]{Critical points and uniform hyperbolicity}\label{sec2}

{\editcolor We apply Theorem~\ref{thm:monotone-family} to $B(x)R_{-E}$ in
the proof of Theorem~\ref{thmD} and to the Schr\"odinger family with energy
$E$ in the $C^1$ case of Theorem~\ref{thmA}.\par}
{A \emph{critical point} is a phase at which the incoming unstable
and outgoing stable directions coincide at a return.}

We write $\mes$ for Lebesgue measure on $\R$ or $\T$ (normalized on $\T$)
and $\mes_d$ for Lebesgue measure on $\R^d$. For the distance
$d_\T(x,y)=\|x-y\|_\T$, we denote open and closed balls by $B_\T(c,\rho)$
and $\overline B_\T(c,\rho)$. {{For an arc on a circle we compute
its length and midpoint in a lift shorter than the circumference.}
We write $|I|$ for the length of an interval
or arc $I$ and $\operatorname{mid}I$ for its midpoint when $I$ is
nonempty and bounded.}

We write $\mathbf1_F$ for the indicator of a set $F$ and $e_j$ for
the $j$th coordinate vector in $\R^2$ or in the sequence space
under consideration. In $\ell^2$ spaces we use
$\langle u,v\rangle=\sum_n\overline{u(n)}v(n)$.
We suppress $V$ when fixed. Unless stated otherwise,
$c,C>0$ may vary but depend only on the fixed data of each statement.

{
\smallskip\noindent{\emph{Monotonicity in the parameter.}}
Let $I_0\subset\R$ be an open interval and
$A\in C(\T\times I_0,\SL)$. Writing $\Id$ for the identity, we define
the $n$-step matrix and Lyapunov exponent of $(T,A(\cdot,E))$ by
\begin{gather*}
 M_0=\Id,\qquad M_n(x,E)=A(T^{n-1}x,E)\cdots A(x,E)\qquad(n\ge1),\\
 L(E)=\lim_{n\to\infty}\frac1n\int_\T\log\|M_n(x,E)\|\,dx .
\end{gather*}

By~\cite[Corollaries~1 and~4]{ZhangUH}, the open set of parameters of
uniform hyperbolicity is
\[
 \UH=\{E\in I_0:\exists\,c,\gamma>0,\quad
 \inf_{x\in\T}\|M_n(x,E)\|\ge ce^{\gamma n}\quad(n\ge1)\}.
\]
The projective action of $A=A(x,E)$ sends $\R v$ to $\R Av$ for $v\ne0$.
We take the angle $\arg v$ modulo $\pi$ for a line and use a local real
lift for differentiation. For $\xi\in\{x,E\}$ and fixed $v\ne0$, wherever
$\partial_\xi A$ exists, put
\[
 Q_\xi(x,E;v)=-\det(Av,(\partial_\xi A)v)=-\|Av\|^2\partial_\xi\arg(Av),
 \qquad Q_\xi(x,E;0)=0 .
\]
{Condition~\eqref{blockpos} says that on each compact parameter interval
some fixed iterate $M_p$ turns every line clockwise at a speed
bounded away from zero as $E$ increases.}

\begin{theorem}\label{thm:monotone-family}
Let $\alpha$ be irrational and suppose that $A(\cdot,E)$ is homotopic
to a constant for every $E\in I_0$. Assume that $\partial_x^i\partial_E^jA$ are continuous
for $0\le i\le1$ and $0\le j\le2$. On each compact interval in $I_0$
suppose there are $p\in\N$ and $\gamma>0$ such that
\begin{equation}\label{blockpos}
 -\det\big(M_p(x,E)v,(\partial_E M_p)(x,E)v\big)
       \ge\gamma\|v\|^2\qquad(x\in\T,\ v\in\R^2).
\end{equation}
Then, with closure relative to $I_0$,
\[
 \{E\in I_0:L(E)>0\}\subset\overline{\UH}^{\,I_0}.
\]
Equivalently, $L$ vanishes on the interior of $I_0\setminus\UH$.
\end{theorem}

\begin{proof}[{ Proof of Theorem~\ref{thmD}}]
By Avila~\cite[Theorem~1]{AvilaDensity}, cocycles with positive Lyapunov
exponent are dense in each class. Indeed, $T$ is aperiodic and the
$\mathfrak{sl}(2,\R)$-valued trigonometric polynomials $P$ are uniformly
dense in $C(\T,\mathfrak{sl}(2,\R))$. For each $B$, the map
$P\mapsto e^P B$ is continuous in the chosen topology, and the path
$s\mapsto e^{sP}B$ for $0\le s\le1$ joins $B$ to $e^P B$.

Now let $(T,B)$ have positive Lyapunov exponent. For $A(x,E)=B(x)R_{-E}$,
$E\in\R$, we have $Q_E(x,E;v)=\|v\|^2$, so \eqref{blockpos} holds with
$p=\gamma=1$. Since $L(0)>0$, Theorem~\ref{thm:monotone-family} gives a sequence
$E_n\in\UH$ tending to zero. Then $BR_{-E_n}\to B$ in the chosen
topology, proving density. Uniform hyperbolicity is $C^0$-open.
\end{proof}

{For the Schr\"odinger matrix $A=A_{E,V}$, $Q_E(x,E;v)=v_1^2$
vanishes precisely on the vertical line, which $A$ maps to the
horizontal line. Adding $Q_E(x,E;v)$ and $Q_E(Tx,E;Av)$ gives
\begin{equation}\label{eq:schr-two}
 \begin{aligned}
 -\det(M_2v,(\partial_E M_2)v)
 &=v_1^2+((E-V(x))v_1-v_2)^2\\
 &\ge \frac{\|v\|^2}{2+(E-V(x))^2}.
 \end{aligned}
\end{equation}
Indeed the matrix $B$ of the two linear forms satisfies
$|\det B|=1$ and $\|B^{-1}\|^2=\|B\|^2\le\tr(B^{\mathsf T}B)=2+(E-V(x))^2$.
The path $t\mapsto A_{E,tV}$ joins a constant matrix to $A_{E,V}$.
For $V\in C^1$ the hypotheses of Theorem~\ref{thm:monotone-family} are now verified.
By Johnson's theorem the complement of $\UH$ is the spectrum, so
Theorem~\ref{thmA} follows in this case.}

To see the role of the iterate in~\eqref{blockpos}, let
$D_\ell=\diag(\ell,\ell^{-1})$ for $\ell>0$.
For $A(x,E)=D_{\ell(x)}R_{\varphi(x,E)}$, the matrix $D_{\ell(x)}$
is independent of $E$ and has determinant one, so
\[
 Q_E(x,E;v)=-\det(R_\varphi v,(\partial_E R_\varphi)v)
 =-(\partial_E\varphi)\|v\|^2 .
\]
For $\ell,V\in C^1(\T,\R)$ with $\ell>0$, take
$\varphi=\pi/2-\arctan(E-V(x))$. Then
$-\partial_E\varphi=(1+(E-V(x))^2)^{-1}$, so \eqref{blockpos}
holds with $p=1$ on each compact energy interval.

Even when $Q_E$ changes sign, \eqref{blockpos} can hold with $p=2$.
Since $\alpha$ is irrational, choose $m\in\N$ with
$|\cos(\pi m\alpha)|<1/8$. Put
$f(x)=1+\tfrac32\cos(2\pi mx)$, $A(x,E)=D_{11/10}R_{-Ef(x)}$.
Here $Q_E=f(x)\|v\|^2$. To handle either sign of $f(Tx)$ we use
$\big|\|Av\|^2-\|v\|^2\big|\le((11/10)^2-1)\|v\|^2$.
Since $|f(Tx)|\le5/2$ and $f(x)+f(Tx)\ge 2-3|\cos(\pi m\alpha)|$,
\[
 \begin{aligned}
 -\det(M_2v,(\partial_E M_2)v)
 &=f(x)\|v\|^2+f(Tx)\|Av\|^2\\
 &\ge\big(2-3|\cos(\pi m\alpha)|-\tfrac52((11/10)^2-1)\big)\|v\|^2
 \ge\|v\|^2 .
 \end{aligned}
\]\par}

\Needspace{5.6\baselineskip}
\subsection[First return times and the criterion for uniform hyperbolicity]{First return times and the criterion for uniform hyperbolicity}\label{firstreturns}

{We test for uniform hyperbolicity at returns to $K$. Large norms of
the return products and sufficient separation of the incoming unstable
and outgoing stable directions give an invariant cone.}

For $x\in\T$, $E$ in a bounded interval $J\subset I_0$ and $n\in\N_0$,
we regard $W=M_n(x,E)$ together with its orbit segment and write
$|W|=|W^{-1}|=n$. We write $M_n(x)$ when $E$ is fixed or $A$ is
independent of $E$. For $0\le j\le k\le n$, the \emph{subproduct}
$U=M_{k-j}(T^jx,E)$ on $[j,k)$ has $|U|=|U^{-1}|=k-j$,
with $U=\Id$ if $j=k$. A cut at $j$ gives
$W=M_{n-j}(T^jx,E)M_j(x,E)$.
We identify lines with angles in $\R/\pi\Z$. For $\theta\in\R$ write
\[
 e(\theta)=e_1\cos\theta+e_2\sin\theta,\qquad
 d_\pi(\theta)=\dist(\theta,\pi\Z).
\]

For $B\in\SL$ with $\ell=\|B\|>1$, let $s(B)$ be its {most contracted direction} and put $u(B)=s(B^{-1})$.
{For $B=M_n(x,E)$ we call $s(B)$ the $n$-step stable direction at $x$
and $u(B)$ the $n$-step unstable direction at $T^nx$.}
Differences of nonorthogonal lines lie in $(-\pi/2,\pi/2)$ unless
lifts are specified. Choose lifts $s=s(B)$, $u=u(B)$ with
$Be(s-\pi/2)=\ell e(u)$. Then
\[
 B=R_uD_\ell R_{\pi/2-s},\qquad
 \|Be(\theta)\|^2=\ell^2\sin^2(\theta-s)+\ell^{-2}\cos^2(\theta-s).
\]
For $\ell>0$ the increasing lift $h_\ell$ of $D_\ell$ fixing $0$ satisfies
$h_\ell(\pi/2)=\pi/2$, $h_\ell(\theta+\pi)=h_\ell(\theta)+\pi$ and
$\tan h_\ell(\theta)=\ell^{-2}\tan\theta$ where defined. For all $\theta$,
\[
 h_\ell'(\theta)=\|D_\ell e(\theta)\|^{-2}
 =(\ell^2\cos^2\theta+\ell^{-2}\sin^2\theta)^{-1}.
\]

A \emph{{return set}} $K\subsetneq\T$ is a finite disjoint union
\[
 K=\bigsqcup_{i=1}^m[a_i,b_i)\quad\text{or}\quad
 K=\bigsqcup_{i=1}^m(a_i,b_i],\qquad
 m\ge1,\quad 0<b_i-a_i\le1/4
\]
in lifted coordinates. Reflection $(x,\alpha)\mapsto(-x,-\alpha)$ interchanges
the two conventions. {We say that the orbit of $x$ visits a set $S$ at time $j$
if $T^jx\in S$, allowing $j=0$.} For $x\in K$ the first return times are
\[
 r_K^\pm(x)=\min\{n\ge1:T^{\pm n}x\in K\},\qquad
 r=\min_{x\in K,\,\pm}r_K^\pm(x),\quad R_{\max}=\max_{x\in K,\,\pm}r_K^\pm(x).
\]
By minimality and compactness, finitely many positive translates of
$\Int K$ cover $\T$, and likewise for negative translates. Thus
$R_{\max}<\infty$, and consecutive visits to $K$ on any orbit are
at most $R_{\max}$ steps apart.

The \emph{return partition} $\mathcal P_K$ consists of the maximal
intervals of constancy of $(r_K^+,r_K^-)$ in $K$. The atoms of this
partition are half-open since $\{r_K^\pm=n\}=(K\cap T^{\mp n}K)\setminus
\bigcup_{1\le j<n}T^{\mp j}K$. Hence
\[
 \bigcup_{I\in\mathcal P_K}\partial I\subset\bigcup_{|j|\le R_{\max}}T^j\partial K .
\]
The sets $T^jK$, $0\le j<r$, are pairwise disjoint by the definition of $r$.
The return products starting and ending at $x$, respectively, are
\[
 B_K^+(x,E)=M_{r_K^+(x)}(x,E),\qquad
 B_K^-(x,E)=M_{r_K^-(x)}(T^{-r_K^-(x)}x,E).
\]
{For $\|B_K^\pm\|>1$, the \emph{critical points} are the zeros
modulo $\pi$ of {the angle difference}}
\[
 g_K(x,E)=s(B_K^+(x,E))-u(B_K^-(x,E))\pmod\pi .
\]

\begin{remark}\label{rem1}
For $I\in\mathcal P_K$ keep $n_\pm=r_K^\pm|_I$ fixed on $\overline I$.
Where both norms exceed one, define
\[
 g_{K,I}(x,E)=s(M_{n_+}(x,E))-u(M_{n_-}(T^{-n_-}x,E))\pmod\pi .
\]
Thus $g_{K,I}|_I=g_K|_I$. At a shared endpoint we estimate both
extensions, since the return times may differ.
\end{remark}

\begin{corollary}\label{coro2}
For $A\in C(\T,\SL)$ and any finite union $K\subset\T$ of intervals
with $\Int K\ne\varnothing$, define $B_K^\pm,g_K$ as above. Suppose
\[
 \inf_K\|B_K^\pm\|\ge\Lambda,\qquad
 \inf_K|\sin g_K|\ge\delta>0,\qquad \Lambda\delta\ge8.
\]
Then $(T,A)$ is uniformly hyperbolic.
\end{corollary}

\begin{proof}
Let $F$ be the first return map on $K$. For $x\in K$ put
$Fx=T^{r_K^+(x)}x$, $B=B_K^+(x)=B_K^-(Fx)$ and
\[
 \mathcal C_x=\{v\ne0:d_\pi(\arg v-u(B_K^-(x)))\le\delta/2\}.
\]
For $v\in\mathcal C_x$ the angle $\theta=\arg v-s(B)$ satisfies
$|\sin\theta|\ge|\sin g_K(x)|-\delta/2\ge\delta/2$. Hence
\[
 \frac{\|Bv\|}{\|v\|}\ge\Lambda\delta/2\ge4,\qquad
 d_\pi(\arg Bv-u(B))=\arctan(\|B\|^{-2}|\cot\theta|)
 \le\frac2{\Lambda^2\delta}\le\frac\delta2.
\]
Thus $B\mathcal C_x\subset\mathcal C_{Fx}$. For $x\in\T$ with visits
$0\le t_0<\cdots<t_m\le n$ to $K$, write
$M_n(x)=U_+B_m\cdots B_1U_-$ with $B_i=B_K^+(T^{t_{i-1}}x)$,
$U_-=M_{t_0}(x)$ and $U_+=M_{n-t_m}(T^{t_m}x)$.
Without visits, $n<R_{\max}$ and we take $m=0$, $U_-=M_n(x)$,
$U_+=\Id$. In both cases $|U_\pm|\le R_{\max}$ and $n\le(m+2)R_{\max}$, so
\[
 4^{n/R_{\max}-2}\le4^m\le\|B_m\cdots B_1\|
 \le\|A^{-1}\|_\infty^{2R_{\max}}\|M_n(x)\|.
\]
This is uniform exponential growth~\cite[Corollary~1]{ZhangUH}.
\end{proof}

\smallskip\noindent{\emph{Signs of critical points.}}

{At fixed $E$ with $\|B_K^\pm(\cdot,E)\|>1$ on $K$, let
$Z=\{z\in K:g_K(z,E)=0\bmod\pi\}$.} For $I\in\mathcal P_K$ and
an isolated $z\in Z\cap\Int I$, take a lift $\widetilde g$ of $g_K(\cdot,E)$
with $\widetilde g(z)=0$. For all sufficiently small $\epsilon>0$ put
\[
 \sigma_K(z)=\tfrac12\bigl(\sgn\widetilde g(z+\epsilon)
                         -\sgn\widetilde g(z-\epsilon)\bigr).
\]
If $Z$ is finite and $Z\cap\bigcup_I\partial I=\varnothing$, we write
$\mathfrak s(K)=\sum_{z\in Z}\sigma_K(z)$, suppressing the dependence on $E$
and taking the empty sum to be zero.

For $z\in Z\cap\Int I$ with $g_K$ of class $C^1$ near $(z,E)$, we call
the zero \emph{simple} if $\partial_xg_K(z,E)\ne0$. In this case
$\sigma_K(z)=\sgn\partial_xg_K(z,E)$. If also $\partial_Eg_K>0$,
locally $g_K=0\bmod\pi\iff E=\lambda(x)$, with
$\lambda'=-\partial_xg_K/\partial_Eg_K$ and $\sigma_K(z)=-\sgn\lambda'(z)$.

\smallskip\noindent\emph{Norms and derivatives.}
Supremum norms such as $\|f\|_\infty$ are taken over the stated domain.
For $f=f(\xi_1,\ldots,\xi_p)$ put
$\|f\|_{C^1}=\|f\|_\infty+\sum_{i=1}^p\|\partial_{\xi_i}f\|_\infty$.

For $k\in\N_0$ and a domain $U$ in $(x,E)$, we write $C_x^1C_E^k(U)$
for the functions whose derivatives $\partial_x^i\partial_E^j f$,
$0\le i\le1$, $0\le j\le k$, are bounded and continuous on $U$.
We require these derivatives to extend continuously to all boundary points
included in $U$.
For $Y$-valued maps write $C_x^1C_E^k(U,Y)$. We use the norm and seminorm
\[
 \|f\|_{1,k}=\sum_{j=0}^k\frac{\|\partial_E^jf\|_\infty+
            2\|\partial_x\partial_E^jf\|_\infty}{j!},\qquad
 |f|_{1,k,+}=\|f\|_{1,k}-\|f\|_\infty.
\]
For an angle, we compute the seminorm from the positive-order derivatives
of local real lifts. These derivatives agree on overlaps.
The first index denotes phase ($x$ or $y$). On phase intervals omit $E$
derivatives. For $1\le b\le k$, continuity of $\partial_x\partial_E^bf$
on compact subrectangles permits differentiation under the integral,
\[
 \partial_x\partial_E^{b-1} f(x,E)-\partial_x\partial_E^{b-1} f(x,E')
 =\int_{E'}^E\partial_x\partial_E^b f(x,t)\,dt,
\]
and $\partial_E(\partial_x\partial_E^{b-1} f)=\partial_x\partial_E^b f$.

Unless stated otherwise, $A\in C_x^1C_E^2$ on the indicated domain.
Subscripts denote partial derivatives, as in $f_x=\partial_xf$,
$f_E=\partial_E f$ and $f_{xE}=\partial_x\partial_E f$.
For $a,b>0$ we write $a\ll b$ or $b\gg a$ if $a/b$ is sufficiently small.

{In Definition~\ref{def1}, (i) bounds the longest return and leaves
room to vary $E$. The return time controls the number of terms in the
product rule, and (ii) bounds their norms relative to the product norm.
In (iii) the zeros are transverse, the two signs occur equally often,
and the directions stay separated away from the zeros.\editdeletion}

\begin{definition}\label{def1}
An \emph{induction stage} $(K,J,\chi,a)$ centered at $E_0$ consists
of a {return set} $K$, an interval $J=(E_0-h,E_0+h)\subset I_0$, a
growth rate $\chi>0$ and a loss $a\ge1$ satisfying the following on
$K\times J$ with the convention of Remark~\ref{rem1}.
\begin{enumerate}[\upshape (i)]
\item $\log(R_{\max}+2)\le a$ and $h\ge e^{-a}$.

\item For each subproduct $U$ of $B_K^\pm$ and each factorization
$U=U_{k+1}\cdots U_1$ by $k$ cuts,
\[
 \log\|U\|\ge\chi|U|-a,\qquad
 \prod_{j=1}^{k+1}\|U_j\|\le e^{(k+1)a}\|U\|.
\]
On each atom $I$, both $U=B_K^+$ and $U=B_K^-$ satisfy
$\|U\|>1$ on $\overline I\times J$ and
\[
 \left\|U/\|U\|\right\|_{1,1}\le e^a,\qquad
 |s(U)|_{1,1,+}+|u(U)|_{1,1,+}\le e^a,\qquad
 |\log\|U\||_{1,1,+}\le |U|e^a.
\]

\item For some $d\in\N_0$ there are atoms $I_i$, pairwise disjoint
compact intervals $W_i$ and subintervals $V_i$, $1\le i\le d$, with
\[
 \overline{V_i}\subset\Int W_i,\qquad W_i\subset\Int I_i,\qquad
 \min\{|V_i|,\dist(V_i,\partial W_i)\}\ge e^{-a}.
\]
For each $i$ there exists $(F_i,G_i)\in C_x^1C_E^1(W_i\times J,\R^2)$ with
\begin{gather*}
 g_K=\arg(G_i+\mathrm i F_i)\pmod\pi,\qquad
 \|(F_i,G_i)\|_{1,1}\le e^a,\qquad
 (F_i^2+G_i^2)^{1/2}\ge e^{-a},\\
 |\partial_xF_i(x,E)|\ge e^{-a}
 \qquad ((x,E)\in W_i\times J).
\end{gather*}
For each $E\in J$ there are points $c_i(E)$ such that
\begin{gather*}
 \{x\in W_i:g_K(x,E)=0\bmod\pi\}=\{c_i(E)\},\quad c_i(E)\in V_i,\\
 |\sin g_K(x,E)|\ge e^{-a}\quad(x\in K\setminus\bigcup_i\Int V_i),
 \qquad\mathfrak s(K)=0 .
\end{gather*}
\end{enumerate}
When $d=0$, \textup{(iii)} reduces to
$\inf_{K\times J}|\sin g_K|\ge e^{-a}$.
\end{definition}

For $(x,E)\in W_i\times J$, take $x$ and $c_i(E)$ in the same lift of $W_i$.
Since $F_i(c_i(E),E)=0$, Definition~\ref{def1}\textup{(iii)} and the
mean value theorem give
\[
 |\sin g_K(x,E)|=\frac{|F_i(x,E)|}{(F_i(x,E)^2+G_i(x,E)^2)^{1/2}}
 \ge e^{-a}|F_i(x,E)|\ge e^{-2a}|x-c_i(E)|.
\]
At $x=c_i(E)$ we have $e^{-a}\le|G_i|\le e^a$. Differentiating
$\arctan(F_i/G_i)$ there gives $\partial_\xi g_K=\partial_\xi F_i/G_i$
for $\xi=x,E$. Since $|\partial_xF_i|\ge e^{-a}$, the zero is simple.
As $Z=\{c_i(E):1\le i\le d\}$ and $\mathfrak s(K)=0$,
$\#\{i:\sigma_K(c_i(E))=\pm1\}=d/2$ for either sign.
By the implicit function theorem and uniqueness in $W_i$,
\[
 c_i\in C^1(J),\qquad c_i'=-\frac{\partial_Eg_K}{\partial_xg_K}.
\]
If $\partial_Eg_K\ne0$ along $c_i$, then $c_i'\ne0$ on $J$ and
$\lambda=c_i^{-1}\colon c_i(J)\to J$ satisfies
$\lambda'(c_i(E))=1/c_i'(E)$. For $\partial_Eg_K>0$ we have
$\sgn c_i'=-\sigma_K(c_i(E))$. If $d=0$ and $\chi r-2a\ge\log8$,
then $J\subset\UH$ by Corollary~\ref{coro2} with
$(\Lambda,\delta)=(e^{\chi r-a},e^{-a})$.

\Needspace{5.6\baselineskip}
\subsection[The initial step and the induction step]{The initial step and the induction step}

{Proposition~\ref{init} starts the induction and Theorem~\ref{last}
eliminates the critical points. Their proofs are in
\hyperref[pf:init]{Section~\ref*{sec:return-choice} (p.~\pageref*{pf:init})} and
\hyperref[pf:last]{Section~\ref*{sliterate} (p.~\pageref*{pf:last})}, respectively.}

Fix compact intervals $J_E\subset\Int J_E^+$, $J_E^+\subset I_0$.
Assume that for some $p\in\N$, $\gamma>0$ and all $x\in\T$, $v\in\R^2$,
\begin{equation}\label{positive}
 Q_E(x,E;v)\ge0,\qquad
 \sum_{j=0}^{p-1}Q_E(T^jx,E;M_j(x,E)v)\ge\gamma\|v\|^2
 \qquad(E\in J_E^+).
\end{equation}
For fixed $v$, the identity $\det A=1$ and the product rule imply
\[
 -\det(M_{j+1}v,(\partial_E M_{j+1})v)
 =Q_E(T^jx,E;M_jv)-\det(M_jv,(\partial_E M_j)v).
\]
Thus the sum in~\eqref{positive} equals $-\det(M_pv,(\partial_E M_p)v)$.
For $A_{E,V}$ we have $Q_E=v_1^2$, so \eqref{eq:schr-two} gives
\eqref{positive} with $p=2$.
In general~\eqref{blockpos} implies~\eqref{positive} with block
length one for $(T^p,M_p)$.

For $f$ on a metric space $(X_0,d_0)$ with values in a normed space,
define the moduli of continuity for $s\ge0$ by
\[
 \omega_f(s)=\sup_{d_0(x,y)\le s}\|f(x)-f(y)\|,\qquad
 \omega(s)=\sup_{E\in J_E^+}\omega_{\partial_x A(\cdot,E)}(s).
\]

\begin{proposition}\label{init}
Assume the smoothness and homotopy hypotheses of Theorem~\ref{thm:monotone-family}
and~\eqref{positive}. There are constants $c_0>0$ and $M,C_0\ge1$
with the following property. Given $\eta:2\N\times(0,\infty)^2\to(0,\infty)$,
for almost every $E_0\in J_E\setminus\UH$ with $L(E_0)>0$ one can fix
$D\in2\N$ and $\chi,k>0$ and choose a sequence of induction stages
$(K,J,\chi,a)$ centered at $E_0$ such that
\[
 |J|\to0,\qquad d\le D,\qquad r\to\infty,\qquad
 a/r\le\eta(D,\chi,k).
\]
At each stage of this sequence,
\[
 \partial_Eg_K(c_i(E),E)\ge c_0
 \qquad(E\in J,\ 1\le i\le d).
\]
Thus each $c_i$ has a $C^1$ inverse $\lambda_i\colon c_i(J)\to J$,
with $c_i(J)\subset\Int I_i$. For $\lambda=\lambda_i$,
\begin{equation}\label{mod}
 k\le|\lambda'|\le M,\qquad
 \omega_{\lambda'}(s)\le C_0\omega(s)+e^as+o(1).
\end{equation}
Here $o(1)$ as $r\to\infty$ is uniform in the branch and $s\ge0$.
\end{proposition}

{Theorem~\ref{last} specifies how small $a/r$ must be to eliminate
all critical points.}

\begin{theorem}\label{last}
Fix an irrational rotation $T$, a bounded parameter interval and an upper
bound on $\|A\|_{1,2}$ for $A\in C_x^1C_E^2$ with values in $\SL$.
Given a modulus of continuity $\omega_0$ with $\omega_0(0+)=0$,
$D\in2\N_0$, $\chi_0,k,c_0,\eta>0$ and $M,B_0\ge1$, there are
$r_*,\eta_0,\zeta_*>0$ depending only on these data.
Suppose an induction stage $(K,J,\chi,a)$ satisfies
\[
 d\le D,\quad \chi\ge\chi_0,\quad r\ge r_*,\quad a/r\le\eta_0,
 \qquad\partial_Eg_K\ge c_0\quad\text{at critical points},
\]
and on each inverse branch $E=\lambda(x)$, for all $t\ge0$,
\[
 k\le|\lambda'|\le M,\qquad
 \omega_{\lambda'}(t)\le\omega_0(t)+e^{B_0a}t+\zeta_* .
\]
Put $(K_0,J_0,\widehat\chi_0,a_0,r_0,d_0)=(K,J,\chi,a,r,d)$.
Then there exist $m\in\{0,\ldots,d\}$ and induction
stages $(K_j,J_j,\widehat\chi_j,a_j)$ with shortest returns $r_j$ and
$d_j$ critical points $(1\le j\le m)$ satisfying the following conditions.
\begin{enumerate}[\upshape (i)]
\item For each $1\le j\le m$,
\[
 \overline{J_j}\subset J_{j-1},\qquad r_j\ge2r_{j-1},\qquad
 \widehat\chi_j\ge\widehat\chi_{j-1}/8,\qquad a_j/r_j\le\eta .
\]
\item The counts satisfy $d_{j-1}-d_j\in2\N_0$ $(1\le j\le m)$ and
$d_{j+1}\le d_{j-1}-2$ $(1\le j<m)$.
\item At the last stage $d_m=0$ and $J_m\subset\UH$.
For each $a_{\max}\ge1$ there is a $c(a_{\max})>0$, depending only on
$a_{\max}$ and the fixed data above, such that $|J_m|\ge c(a_{\max})$
for every initial stage with $a\le a_{\max}$.
\end{enumerate}
\end{theorem}

{Take $\eta=1$ in Theorem~\ref{last} and use the resulting
$\eta_0(D,\chi,k)$ as the function $\eta$ in Proposition~\ref{init}
(see Section~\ref{allparameters}). For almost every $E_0\in J_E\setminus\UH$
with $L(E_0)>0$, the intervals shrink to $E_0$ with $(D,\chi,k)$ fixed
and eventually meet $\UH$ by Theorem~\ref{last}.

Thus under~\eqref{positive}, $L=0$ almost everywhere on every open
interval in $J_E$ disjoint from $\UH$. Under~\eqref{blockpos} we argue
locally with $(T^p,M_p)$, which multiplies $L$ by $p$ and preserves
$\UH$. Lemma~\ref{ae} gives pointwise vanishing, proving Theorem~\ref{thm:monotone-family}.

Here $J_m\ne\varnothing$ suffices. In Section~\ref{secRI} we need the bound
on $|J_m|$ in Theorem~\ref{last}\textup{(iii)} uniformly over smooth approximations of $V$.}

\Needspace{5.6\baselineskip}
\subsection[Norm growth and most contracted directions of matrix products]{Norm growth and {most contracted directions of matrix products}}\label{sec1a}

{{Suppose the factors have large norms and the unstable direction of
each factor stays away from the stable direction of the next.
Then the stable direction} of the
product is close to that of the first factor and the unstable direction
to that of the last. {The estimates are uniform in the number of factors.}}

For $f,g\in C_x^1C_E^k(U)$ put $f_b=\partial_E^bf/b!$, $g_b=\partial_E^bg/b!$
$(0\le b\le k)$. Since $(fg)_b=\sum_{i+j=b}f_i g_j$ by Leibniz's rule,
\[
 \|fg\|_{1,k}\le\sum_{i+j\le k}
 (\|f_i\|_\infty+2\|\partial_xf_i\|_\infty)
 (\|g_j\|_\infty+2\|\partial_xg_j\|_\infty)
 \le\|f\|_{1,k}\|g\|_{1,k}.
\]
For real $f\in C_x^1C_E^1(U)$ with $\inf|f|\ge\delta>0$, the identity
$(f^{-1})_{xE}=2f_xf_E/f^3-f_{xE}/f^2$ gives
\begin{equation}\label{eq5}
 \begin{aligned}
 \|f^{-1}\|_{1,1}
 &\le\delta^{-1}+\delta^{-2}|f|_{1,1,+}
       +4\delta^{-3}\|f_x\|_\infty\|f_E\|_\infty\\
 &\le\delta^{-1}(1+\delta^{-1}|f|_{1,1,+})^2 .
 \end{aligned}
\end{equation}

For any real symmetric $2\times2$ matrix $Q$ with $Q_{11}>Q_{22}$,
the principal eigenline has angle $\vartheta\in(-\pi/4,\pi/4)$
and eigenvalue $\lambda_{\max}$, where
\begin{equation}\label{eq20}
 \vartheta(Q)=\frac12\arctan\frac{2Q_{12}}{Q_{11}-Q_{22}},\qquad
 \lambda_{\max}(Q)=\frac{\tr Q+\sqrt{(\tr Q)^2-4\det Q}}2.
\end{equation}
Put $P_0=\diag(1,0)$. For symmetric $Q$ with $\|Q-P_0\|\le1/8$ we have
$Q_{11}-Q_{22}\ge3/4$, so the first two derivatives of $\vartheta$
are bounded there. Since $\vartheta(P_0)=0$, the chain rule gives
\[
 \|\vartheta(P_0+F)\|_{1,1}
  \le C\|F\|_{1,1}
\]
for every symmetric $F\in C_x^1C_E^1(U,\R^{2\times2})$
with $\|F\|_{1,1}\le1/8$.

The constants below are absolute.

\begin{proposition}\label{prop1}
Let $N\in\N$, $0<\delta\le1$ and $P=B_N\cdots B_1$, $B_i\in\SL$. Suppose
\[
 \ell_i=\|B_i\|\ge\Lambda_i\ge\Lambda>1\quad(1\le i\le N),\qquad
 |\sin(s(B_{i+1})-u(B_i))|\ge\delta\quad(1\le i<N).
\]
\begin{enumerate}[\upshape (i)]
\item Let $k_E\in\{1,2\}$ and suppose $B_i\in C_x^1C_E^{k_E}(U,\SL)$.
Assume that for some $M\ge1$,
\[
 |\log\|B_i\||_{1,k_E,+}+|s(B_i)|_{1,k_E,+}+|u(B_i)|_{1,k_E,+}\le M
 \qquad(1\le i\le N).
\]
Let $H=C(1+M)^{12}\delta^{-8}$, where the absolute constant $C$
is sufficiently large for both values of $k_E$.
If $4H^5\Lambda^{-2}\le10^{-3}$, then
\begin{gather}
 \|P\|\ge\Bigl(\prod_{i=1}^N\ell_i\Bigr)(\delta/2)^{N-1},\label{eq15}\\
 \|s(P)-s(B_1)\|_{1,k_E}\le C H^3\Lambda_1^{-2},\qquad
 \|u(P)-u(B_N)\|_{1,k_E}\le C H^3\Lambda_N^{-2}.\label{eq16}
\end{gather}
\item For fixed matrices, $\Lambda^{-2}\delta^{-10}\ll1$ suffices for~\eqref{eq15} and
\[
 d_\pi(s(P)-s(B_1))+d_\pi(u(P)-u(B_N))
 \le C\Lambda^{-2}\delta^{-6}.
\]
\end{enumerate}
\end{proposition}

For blocks of equal length, growth of adjacent products replaces angle separation.
Appendix~\ref{app1} proves Proposition~\ref{prop1} and the following lemma.

\begin{lemma}\label{lem18}
Fix $E_0$ in a continuous family $(T,A(\cdot,E))$, $\gamma_0>0$,
$0<\varepsilon\le\gamma_0/64$ and
$K_0\ge\max\{1,\sup_{x\in\T}\log\|A(x,E_0)^{\pm1}\|\}$.
For $n\in\N$, $q\in\N_0$, $h\ge0$, factor a product at $E_0$ as
$M=E_+B_q\cdots B_1E_-$ with $|M|=r$, $|B_i|=n$ and
$|E_-|+|E_+|\le h$. On each phase domain, including one-sided limits, assume
\begin{gather*}
 e^{(\gamma_0-4\varepsilon)n}\le\|B_i(x,E_0)\|\le e^{(\gamma_0+\varepsilon)n}
 \qquad(1\le i\le q),\\
 \|B_{i+1}(x,E_0)B_i(x,E_0)\|\ge e^{2(\gamma_0-4\varepsilon)n}
 \qquad(1\le i<q).
\end{gather*}
There are $C,n_*$ depending only on $(\gamma_0,\varepsilon,K_0)$
such that for $n\ge n_*$ every subproduct $W=W_{k+1}\cdots W_1$
of $M$ with $k$ cuts satisfies
\begin{equation}\label{eq66}
\begin{gathered}
 \log\|W\|\ge(\gamma_0-20\varepsilon)|W|-C(h+n),\\
 \prod_{a=1}^{k+1}\|W_a\|\le e^{C(h+n)+Ckn}\|W\|.
\end{gathered}
\end{equation}
In particular, if $2C(h+n)\le(\gamma_0-20\varepsilon)r$, then
$\log\|M\|\ge\tfrac12(\gamma_0-20\varepsilon)r$.
For $0<\ell\le\gamma_0\le K_0$ and $0<\varepsilon\le\ell/64$ we can take
$C,n_*$ uniform in $\gamma_0$. In this range
$2C(h+n)\le(\ell-20\varepsilon)r$ suffices for the same lower bound.
\end{lemma}

\smallskip\noindent\emph{Derivative estimates for subproducts.}
For $k_E\in\{1,2\}$, $\beta=(p,b)$ with $0\le p\le1$, $0\le b\le k_E$,
write $|\beta|=p+b$ and $\partial^\beta=\partial_x^p\partial_E^b$.
On an atom of the return partition at an induction stage, write a nonempty
subproduct as $W=A_m\cdots A_1$ in one-step factors and put
$C_A=k_E!\,\|A\|_{1,k_E}$.
In the Leibniz expansion
\[
 \partial^\beta W=\sum_{\beta_1+\cdots+\beta_m=\beta}
 \binom{\beta}{\beta_1,\dots,\beta_m}
 (\partial^{\beta_m}A_m)\cdots(\partial^{\beta_1}A_1)
\]
isolate the factors in $D=\{j:\beta_j\ne0\}$ by at most
$2\#D\le2|\beta|$ cuts. For the intervening undifferentiated subproducts
$U_l$, Definition~\ref{def1}\textup{(ii)} implies
\[
 \prod_l\|U_l\|\prod_{j\in D}\|A_j\|\le e^{(2\#D+1)a}\|W\|,\qquad
 \|\partial^{\beta_j}A_j\|\le C_A\|A_j\| .
\]
Since $m\le R_{\max}\le e^a$,
\[
 \frac{\|\partial^\beta W\|}{\|W\|}
 \le e^{(2|\beta|+1)a}\sum_{\sum\beta_j=\beta}
 \binom{\beta}{\beta_1,\ldots,\beta_m}C_A^{\#D}
 \le e^{(2|\beta|+1)a}(C_A m)^{|\beta|}\le e^{Ca}.
\]
The multinomial coefficients sum to $m^pm^b$. The same
$C=C(C_A,k_E)$ works for $W^{-1}=R_{\pi/2}W^{\mathsf T}R_{-\pi/2}$.

\smallskip\noindent{\emph{Derivatives of {the most contracted directions}.}}
Let $U\in C_x^1C_E^{k_E}$ take values in $\SL$. Without assuming
Definition~\ref{def1}, suppose at $z=(x,E)$ that
\[
 \|U(z)\|\ge2,\quad H\ge2,\qquad
 \|\partial^\beta U(z)\|\le H\|U(z)\|
 \quad(0\le p\le1,\ 0\le b\le k_E).
\]

Fix $z$ and put $\widehat U(z')=U(z')/\|U(z)\|$.
For $Q_1=\widehat U^{\mathsf T}\widehat U$, $Q_2=\widehat U\widehat U^{\mathsf T}$,
$\|\partial^\beta Q_i(z)\|\le2^{|\beta|}H^2\le8H^2$.
Use fixed oriented orthonormal bases with
$Q_i(z)=\diag(1,\|U(z)\|^{-4})$. The gap is $\ge15/16$.
Since $s(U)$ is perpendicular to the principal eigenline of $Q_1$,
\eqref{eq20} yields in local lifts
\begin{gather*}
 s(U(z'))-s(U(z))=\vartheta(Q_1(z')),\qquad
 u(U(z'))-u(U(z))=\vartheta(Q_2(z')),\\
 \frac{U}{\|U\|}=\frac{\widehat U}{\sqrt{\lambda_{\max}(Q_1)}},\qquad
 \log\|U\|=\log\|U(z)\|+\tfrac12\log\lambda_{\max}(Q_1).
\end{gather*}
For $\Psi\in\{\vartheta,\lambda_{\max}^{-1/2},\log\lambda_{\max}\}$
and $Q=Q_1,Q_2$, we have $\max_{j\le3}\|D^j\Psi(Q(z))\|\le C$ by compactness.
Here subscripts on the Gram matrix $Q$ denote partial derivatives.
For $k_E=2$ the highest mixed derivative is
\[
 \begin{aligned}
 \partial_x\partial_E^2(\Psi\circ Q)
 &=D^3\Psi(Q)[Q_x,Q_E,Q_E]+D^2\Psi(Q)[Q_x,Q_{EE}]\\
 &\quad +2D^2\Psi(Q)[Q_{xE},Q_E]+D\Psi(Q)[Q_{xEE}] .
 \end{aligned}
\]
Thus every term has at most three derivatives of $Q$ as factors, and
\[
 |\partial^\beta\Psi(Q)(z)|\le CH^6,\qquad
 \|\partial^\beta(\Psi(Q)\widehat U)(z)\|\le CH^7 .
\]

Wherever the hypotheses hold uniformly,
\[
 \left\|U/\|U\|\right\|_{1,k_E}
 +|s(U)|_{1,k_E,+}+|u(U)|_{1,k_E,+}
 +|\log\|U\||_{1,k_E,+}\le H^C
\]
also at one-sided limits. For $U=W^{\pm1}$ with $\|W\|\ge2$ take
$H=e^{Ca}$. Thus for some $C_{\rm der}\ge3$ depending only on $C_A,k_E$,
$\chi r-a\ge\log2$ implies on each atom
\begin{gather*}
 4|g_K|_{1,k_E,+}\le
 4|s(B_K^+)|_{1,k_E,+}+4|u(B_K^-)|_{1,k_E,+}\le e^{C_{\rm der}a},\\
 \|(\sin g_K,\cos g_K)\|_{1,k_E}
 \le C(1+|g_K|_{1,k_E,+})^3\le e^{Ca}.
\end{gather*}
The constants are independent of the return times and the choice of lifts.

\Needspace{5.6\baselineskip}
\section[Growth of transfer matrices and averages over the parameter]{Growth of transfer matrices and averages over the parameter}\label{averages}

{For $d>0$ and a convergent denominator $n$ of $\alpha$, we bound
$\mes\{x:n^{-1}\log\|M_n(x,E)\|<L(E)-d\}$ by splitting $M_n$
into shorter products. Integration in
$E$ controls both their phase variation and {the loss in log norm {when we concatenate them}}.
{To count components of the exceptional set, we also count the phases
at which the growth reaches a prescribed level.}}

For $J_E\subset\Int J_E^+$ as in Proposition~\ref{init} assume
\eqref{positive} and the homotopy hypothesis of Theorem~\ref{thm:monotone-family}.
For $0\le j\le2$ we require only
\[
 \partial_E^j A\in C(\T\times J_E^+),\qquad
 \sup_{E\in J_E^+}\Lip_x(\partial_E^j A)<\infty .
\]
We take phase derivatives a.e.\ and fix
$K_0\ge\max\{1,\sup_{\T\times J_E^+}\log\|A^{\pm1}\|\}$.
For bounded $V$ we may choose $K_0$ uniformly for all $A_{E,W}$ with
$\|W\|_\infty\le\|V\|_\infty+1$. Since $|E-W(x)|$ is uniformly bounded
for $E\in J_E^+$, \eqref{eq:schr-two} allows us to take $p=2$ and a
common $\gamma>0$ in~\eqref{positive}.

\Needspace{5.6\baselineskip}
\subsection[A large deviation estimate at convergent denominators]{{A large deviation estimate at convergent denominators}}

{{At each phase, monotonicity in $E$ makes large losses in log norm exponentially rare in energy.
For a convergent denominator $Q$, we take the shorter block length and the loss threshold both
of order $Q$. Integrating in phase and summing over cuts and shifts gives an exponential bound
with a quadratic prefactor in~\eqref{eq82}. By Markov's inequality and Borel--Cantelli, for
almost every energy the measure of phases with excessive loss decays exponentially in $Q$. Under
the variation bound for the shorter blocks, Denjoy--Koksma gives the lower deviation estimate at
lengths $Q$ and $2Q$.
These two lengths control growth on one block and across the junction
of two consecutive {blocks.}}}

Since $\deg A(\cdot,E)=0$ and $J_E^+\times\R$ is contractible,
the orientation-preserving projective action lifts continuously to
$\Phi_E(x,\theta)$ on $\T\times J_E^+\times\R$ in units of $\pi$,
\[
 \R e(\pi\Phi_E(x,\theta))=\R A(x,E)e(\pi\theta),\qquad
 \Phi_E(x,\theta+1)=\Phi_E(x,\theta)+1.
\]
Define $\Phi_{E,0}(x,\theta)=\theta$ and
$\Phi_{E,j+1}(x,\theta)=\Phi_E(T^jx,\Phi_{E,j}(x,\theta))$.
By periodicity and compactness, the displacements of $\Phi_E(x,\cdot)$
and its inverse are uniformly bounded. Iterating, we obtain
$|\Phi_{E,j}(x,\cdot)^{\pm1}(\theta)-\theta|\le Cj$ for all $\theta$.

A solution over $x$ satisfies $z_{j+1}=A(T^jx,E)z_j$. For a nonzero
solution take $\theta_j=\arg z_j\bmod\pi$ in radians. Apply
$\det(z,\partial_\xi z)=\|z\|^2\partial_\xi\arg z$
for $\xi=x,E$ wherever defined. Since $T^j$ is a translation and $\det A=1$,
\begin{equation}\label{wr}
 \|z_{j+1}\|^2\partial_\xi\theta_{j+1}
 =\|z_j\|^2\partial_\xi\theta_j-Q_\xi(T^jx,E;z_j).
\end{equation}
For $\gamma_1=\gamma/(2pe^{4pK_0})$ and integers $n\ge p$,
\begin{equation}\label{coer}
 \sum_{j=0}^{n-1} Q_E(T^jx,E;z_j)\ge \gamma_1\sum_{j=0}^{n-1}\|z_j\|^2,
 \qquad |Q_x(T^jx,E;z_j)|\le C\|z_j\|^2 .
\end{equation}
Indeed $|Q_x|\le\|A\|\|\partial_x A\|\|z_j\|^2$. Split $[0,n)$ into
$p$-blocks and add the remainder to the last. On each $[a,a+l)$,
$p\le l<2p$, use $\|z_j\|\le e^{2pK_0}\|z_a\|$ and~\eqref{positive},
\[
 \sum_{j=a}^{a+l-1}Q_E(T^jx,E;z_j)
 \ge\sum_{j=a}^{a+p-1}Q_E(T^jx,E;z_j)
 \ge\gamma\|z_a\|^2
 \ge\gamma_1\sum_{j=a}^{a+l-1}\|z_j\|^2 .
\]

{We bound the number of components of a sublevel set by counting
points in the corresponding level set.}
Write $\Var_\T$ for total variation and $\operatorname{osc}_I f=\sup_I f-\inf_I f$,
using continuous lifts for angles.

For Lipschitz $f:\T\to\R$ and open $O\subseteq\T$, sum over half-open
dyadic arcs $I\subseteq O$ of length $2^{-j}$. If $I$ meets $f^{-1}(h)$,
so does at least one of its halves. Thus the count cannot decrease.
Since $O$ is open, refinement eventually puts any finite subset of
$O\cap f^{-1}(h)$ in distinct such arcs. Hence
\[
 \sum_I\mathbf1_{f(I)}(h)\uparrow\#(O\cap f^{-1}(h)).
\]
Since $|f(I)|=\operatorname{osc}_I f\le\int_I|f'|$, monotone convergence gives
\[
 \int_\R\#(O\cap f^{-1}(h))\,dh
 =\lim_{j\to\infty}\sum_I\operatorname{osc}_I f
 \le\int_O|f'|\,dx .
\]
\begin{lemma}\label{variation}
For $n\in\N$ and $h>0$ define
\[
 u_n=\frac{\log\|M_n\|}{n},\quad
 \widetilde u_n=\frac{\log(\|M_n\|+\|M_n\|^{-1})}{n},\quad
 N_n(E,h)=\#\{x:u_n(x,E)=h\}.
\]
We count every infinite fiber as $+\infty$. The maps $E\mapsto\Var_\T\widetilde u_n(\cdot,E)$ and
$(E,h)\mapsto N_n(E,h)$ are Borel on $J_E^+$ and
$J_E^+\times(0,\infty)$, respectively. For $h_0>0$,
\[
 \int_{J_E^+}\Var_\T\widetilde u_n(\cdot,E)\,dE\le Cn,\qquad
 \int_{J_E^+}\int_{h_0}^{+\infty}(N_n+N_{2n})(E,h)\,dh\,dE\le C_{h_0}n .
\]
\end{lemma}
\begin{proof}
Rational partitions suffice for the variation. For $f=u_n(\cdot,E)$,
each set $\{(E,h):h\in f(I)\}$ is a continuous image of $J_E^+\times I$,
hence $\sigma$-compact. Taking $O=\T$ shows that $N_n$ is Borel.

To estimate the variation of $\widetilde u_n$, it suffices to control the
variation of $\log\|M_nv\|$ for the two coordinate vectors $v$.
Fix $v=e(\theta_0)$ and put $z_j=M_jv$,
$\theta_j=\pi\Phi_{E,j}(x,\theta_0/\pi)$.
The difference quotient criterion makes $Z=\{(x,E):\partial_xA(x,E)
\text{ does not exist}\}$ measurable. By Rademacher's theorem and Fubini,
$\mes_2 Z=\mes_2\bigcup_{i\ge0}(T^{-i}\times\Id)Z=0$, where
$\mes_2$ also denotes product Lebesgue measure on $\T\times J_E^+$.
Off this union, sum~\eqref{wr} and apply~\eqref{coer} for $j\ge p$,
\begin{gather*}
 -\|z_j\|^2\partial_\xi\theta_j=\sum_{i=0}^{j-1}Q_\xi(T^ix,E;z_i),
 \qquad
 -\partial_E\theta_j\ge\gamma_1\frac{\sum_{i=0}^{j-1}\|z_i\|^2}{\|z_j\|^2}>0,\\
 |\partial_x\theta_j|\le C|\partial_E\theta_j|.
\end{gather*}
For $\xi=E$ the identity holds for every $x$. Thus on $J_E^+=[a,b]$,
\[
 \int_a^b|\partial_x\theta_j|\,dE
 \le C\int_a^b|\partial_E\theta_j|\,dE
 = C(\theta_j(x,a)-\theta_j(x,b))\le C'j
\]
for a.e.\ $x$. For $j<p$ both derivatives are bounded.

For $v_j=A(T^jx,E)e(\theta_j)$,
$|\partial_x\log\|v_j\||\le e^{K_0}\|\partial_xv_j\|
\le C(1+|\partial_x\theta_j|)$.
Since $\log\|M_nv\|=\sum_{j=0}^{n-1}\log\|v_j\|$,
\[
 \int_a^b|\partial_x\log\|M_nv\||\,dE
 \le\sum_{j=0}^{n-1}\int_a^b|\partial_x\log\|v_j\||\,dE
 \le C\sum_{j=0}^{n-1}(1+j)\le Cn^2 .
\]

Since $\det M_n=1$,
$e^{2n\widetilde u_n}=2+\|M_n\|^2+\|M_n\|^{-2}
=2+\sum_i\|M_ne_i\|^2$. Differentiating,
\[
 n\partial_x\widetilde u_n=\sum_{i=1}^2
 \frac{\|M_ne_i\|^2}{2+\sum_l\|M_ne_l\|^2}\partial_x\log\|M_ne_i\| .
\]
Both weights are $\le1$. Since $\partial_x\widetilde u_n=\tanh(nu_n)\partial_xu_n$ a.e.,
Tonelli's theorem and the dyadic estimate on $O=\{u_n>h_0\}$ give
\[
 \int_a^b\Var_\T\widetilde u_n\,dE
 =\int_\T\int_a^b|\partial_x\widetilde u_n|\,dE\,dx\le 2Cn,\qquad
 \int_{h_0}^{+\infty}N_n(E,h)\,dh\le\int_O|\partial_xu_n|\,dx
 \le\frac{\Var_\T\widetilde u_n}{\tanh h_0}.
\]
Integrating in $E$ for $n,2n$ proves the claim.
\end{proof}

\smallskip\noindent\emph{Cancellation of norm growth in matrix products.}

For $y\in\T$, $a,b\in\N$ and $E\in J_E^+$ let $P=M_a(T^{-a}y,E)$
{and $U=M_b(y,E)$. The loss in log norm {when we concatenate $P$ and $U$} is
$D_{a,b}(y,E)=\log(\|U\|\|P\|/\|UP\|)$.}

For $i,j\in\{1,2\}$ and $(\tau_1,\tau_2)=(0,1/2)$ define
\[
 \begin{aligned}
 \Delta_{ij}(y,E)
 &=\pi\big(\Phi_{E,b}(y,\cdot)^{-1}(\tau_j)
             -\Phi_{E,a}(T^{-a}y,\tau_i)\big)\\
 &\equiv\arg(U^{-1}e_j)-\arg(Pe_i)\pmod\pi .
 \end{aligned}
\]
This lift is jointly continuous in $(y,E)$. Indeed, along any convergent
sequence of parameters $(y,E)$ the preimages of $\tau_j$ stay bounded
by the displacement estimate. By continuity of the forward lift, every
limit point is the unique preimage at the limiting parameters.

{If the loss is large, at least one of the four angles
$\Delta_{ij}$ is small} modulo $\pi$. For $a,b\ge p$ we also bound, for each
pair, the number of energies at which its two lines coincide.

\begin{lemma}\label{cut}
Fix $y\in\T$ and $a,b\in\N$.
\begin{enumerate}[\upshape (i)]
\item For all $t\ge0$,
$\mes\{E\in J_E^+:D_{a,b}(y,E)>t\}\le C(a+b)e^{-t}$.
\item If $a,b\ge p$, then for every $i,j$,
\[
 \partial_E\Delta_{ij}\ge\gamma_1,\qquad
 \#\{E\in J_E^+:\Delta_{ij}(y,E)\in\pi\Z\}\le C(a+b).
\]
\item Suppose $a,b\ge p$ and at $E$ we have
$\min(\|P\|,\|U\|)\ge\Lambda\ge2$ and $d_\pi(s(U)-u(P))\le\delta$.
Let $\rho=C(\delta+\Lambda^{-2})$ with $C$ large. If $[E-\rho,E+\rho]\subset J_E^+$,
then $\Delta_{ij}(y,E')\in\pi\Z$ for some $i,j$ and $E'\in[E-\rho,E+\rho]$.
\end{enumerate}
\end{lemma}

\begin{proof}
For \textup{(ii)} take $a,b\ge p$ and solutions over $y$ on
$[-a,0]$, $[0,b]$ with $z_0^-=Pe_i/\|Pe_i\|$,
$z_0^+=U^{-1}e_j/\|U^{-1}e_j\|$. Since
$z^-_{-a}\parallel e_i$ and $z^+_b\parallel e_j$, the endpoint angles
are fixed. Summing~\eqref{wr} toward $0$ from each end makes the two
sums add in $\partial_E\Delta_{ij}$. By~\eqref{coer},
\[
 \partial_E\Delta_{ij}
 =\sum_{l=-a}^{-1}Q_E(T^ly,E;z_l^-)
  +\sum_{l=0}^{b-1}Q_E(T^ly,E;z_l^+)
 \ge\gamma_1\|z_0^+\|^2=\gamma_1 .
\]
{By monotonicity in the parameter and the displacement estimate},
$\#\{E:\Delta_{ij}\in\pi\Z\}
\le1+\pi^{-1}\operatorname{osc}_{J_E^+}\Delta_{ij}\le C(a+b)$.

For \textup{(i)} we may assume $t>2pK_0$, enlarging $C$ otherwise.
Since $\|UP\|\ge\max(\|P\|/\|U\|,\|U\|/\|P\|)$,
$D_{a,b}\le2K_0\min(a,b)$ and only $a,b\ge p$ matter.
Choose $i,j$ at $E$ with $\|Pe_i\|\ge\|P\|/\sqrt2$,
$\|U^{-1}e_j\|\ge\|U\|/\sqrt2$. As $\det U=1$,
\[
 |\sin\Delta_{ij}|=\frac{|\det(UPe_i,e_j)|}{\|Pe_i\|\,\|U^{-1}e_j\|}
 \le2e^{-D_{a,b}} .
\]
By $d_\pi(u)\le(\pi/2)|\sin u|$, the set where
$|\sin\Delta_{ij}|\le2e^{-t}$ is covered by the preimages of
$l\pi+[-\pi e^{-t},\pi e^{-t}]$, $l\in\Z$. For fixed $i,j$ at most
$C(a+b)$ of these intervals meet the range of $\Delta_{ij}$, and each
preimage has length at most $2\pi e^{-t}/\gamma_1$. Since the pair
may depend on $E$, we take the union over all four pairs,
\[
 \mes\{D_{a,b}>t\}\le\sum_{i,j}\mes\{|\sin\Delta_{ij}|\le2e^{-t}\}
 \le C(a+b)e^{-t}.
\]

For \textup{(iii)}, use the same pair at $E$. For
$(B,v)=(P,e_i),(U^{-1},e_j)$ we have
$|\sin(\arg(Bv)-u(B))|\le\|B\|^{-1}/\|Bv\|\le\sqrt2\Lambda^{-2}$.
Since $d_\pi(t)\le(\pi/2)|\sin t|$,
\[
 d_\pi(\Delta_{ij}(y,E))\le\delta+\sqrt2\pi\Lambda^{-2}\le\gamma_1\rho .
\]
With this pair fixed, $\Delta_{ij}(y,[E-\rho,E+\rho])\supset
\Delta_{ij}(y,E)+[-\gamma_1\rho,\gamma_1\rho]$ by \textup{(ii)},
so the image meets $\pi\Z$.
\end{proof}

\smallskip\noindent{\emph{Counting crossings on energy intervals.}
{At each phase we count the energies at which a forward image
of a coordinate axis coincides with a backward image of a coordinate
axis. The maximal function bounds the phase average of this count
on every interval centered at the chosen energy.}}

Fix $a=b=m\ge p$ and suppress $m$ in $\Delta_{ij}$ and the count
$N_{ij}(y,F)=\#\{E\in F\cap J_E^+:\Delta_{ij}(y,E)\in\pi\Z\}$
for Borel $F\subset\R$. The range of $\Delta_{ij}$ on the compact set
$\T\times J_E^+$ meets $\pi\Z$ in finitely many points. For each such
$k\pi$, projection onto $y$ is injective on $\{\Delta_{ij}=k\pi\}$
by Lemma~\ref{cut}\textup{(ii)}. By compactness it is a homeomorphism
onto a closed subset of $\T$. Thus the phases for which this level is
attained at an energy in $F$ form a Borel set. Summing the indicators
of these sets over the finitely many levels shows that $N_{ij}(\cdot,F)$
is Borel.

For $E\in\R$, $h>0$ define the crossing measure, its centered maximal
function and the set of phases with a crossing by
\begin{gather*}
 \mu_m(F)=\int_\T\sum_{i,j=1}^2N_{ij}(y,F)\,dy,\qquad
 \mathcal M\mu_m(E)=\sup_{h>0}\frac{\mu_m([E-h,E+h])}{2h},\\
 X_m(E,h)=\{y\in\T:\max_{i,j}N_{ij}(y,[E-h,E+h])\ge1\}.
\end{gather*}
Monotone convergence ensures countable additivity.
The functions $E\mapsto\mu_m([E-h,E+h])$ are Borel by integration,
and the supremum reduces to rational radii by $h_j\downarrow h$.
By Lemma~\ref{cut}\textup{(ii)} and
$\mathbf1_{X_m(E,h)}\le\sum_{i,j}N_{ij}(\cdot,[E-h,E+h])$
the first two estimates below hold. For $T_0>0$,
\begin{equation}\label{max}
 \mu_m(\R)\le Cm,\qquad \mes X_m(E,h)\le2h\mathcal M\mu_m(E),
 \qquad \mes\{\mathcal M\mu_m>T_0\}\le Cm/T_0 .
\end{equation}

For the last bound cover compact $F\subset\{\mathcal M\mu_m>T_0\}$
by finitely many $\Int I$ with $\mu_m(I)>T_0|I|$. Select a longest
remaining closed interval $I_j$ and discard all meeting it at each step.
The $I_j$ are disjoint and $F\subset\bigcup_j3I_j$ (concentric triples).
Hence $\mes F\le3\sum_j|I_j|\le3\mu_m(\R)/T_0$. Apply inner regularity.

A convergent denominator $Q$ of $\alpha$ need not be one for $m\alpha$.
Averaging the starts $T^{jm+k}x$ over $0\le k<m$ restores rotation
by $\alpha$ and permits Denjoy--Koksma at $Q$.

\begin{lemma}\label{lem27}
There is a full-measure Borel set $\mathcal G\subset J_E$ such that
for every $E\in\mathcal G$, $d\in\Q_{>0}$ and dyadic rational
$c\in(0,1/4)$ with $3K_0c\le d/100$, all sufficiently large convergent
denominators $Q$ of $\alpha$ satisfy, with $m=\lfloor cQ\rfloor$,
\[
 \Var_\T\widetilde u_m(\cdot,E)\le Qd/100
 \ \Longrightarrow\
 \mes\{x\in\T:u_{rQ}(x,E)<L(E)-d\}\le e^{-dc\,rQ/300}
 \quad(r=1,2).
\]
\end{lemma}

\begin{proof}
For $N,m\in\N$, $N\ge2m$, write $N=qm+s$, $0\le s<m$, and set
\begin{gather*}
 \mathcal P=\{(jm,m):1\le j<q\}\cup\{(qm,s):s>0\},\\
 \mathcal B_{N,m,d}(E)=
 \bigcup_{\substack{0\le k<m\\(a,b)\in\mathcal P}}
 \{x:D_{a,b}(T^{a+k}x,E)>dm/16\}.
\end{gather*}
For $N=rQ$, $m=\lfloor cQ\rfloor\ge1$ we have $m\#\mathcal P\le N$,
$a+b\le N$. By Tonelli and Lemma~\ref{cut}\textup{(i)},
\begin{equation}\label{eq82}
 \begin{aligned}
 \int_{J_E}\mes\mathcal B_{N,m,d}(E)\,dE
 &\le \sum_{\substack{0\le k<m\\ (a,b)\in\mathcal P}}
       \int_\T\mes\{E\in J_E:D_{a,b}(T^{a+k}x,E)>dm/16\}\,dx\\
 &\le C m\#\mathcal P\cdot N e^{-dm/16}
 \le CN^2 e^{-dm/16}
 \end{aligned}
\end{equation}
for large $Q$. For $x\notin\mathcal B_{N,m,d}(E)$ put $y=T^kx$,
$0\le k<m$. The terms $\log\|M_{jm}(y,E)\|$ telescope.
Since $\log\|M_s\|\ge0$ and $m\#\mathcal P\le N$,
\[
 \begin{aligned}
 Nu_N(y,E)&=m\sum_{j=0}^{q-1}u_m(T^{jm}y,E)+\log\|M_s(T^{qm}y,E)\|
             -\sum_{(a,b)\in\mathcal P}D_{a,b}(T^ay,E)\\
 &\ge m\sum_{j=0}^{q-1}u_m(T^{jm+k}x,E)-Nd/16 .
 \end{aligned}
\]

Since $M_N(T^kx)=M_k(T^Nx)M_N(x)M_k(x)^{-1}$,
$N|u_N(T^kx)-u_N(x)|\le2K_0k$. Averaging over $k$ counts each start in $[0,qm)$ once, so
\[
 \begin{aligned}
 Nu_N(x)&\ge\sum_{k=0}^{m-1}\sum_{j=0}^{q-1}u_m(T^{jm+k}x)-Nd/16
                   -m^{-1}\sum_{k=0}^{m-1}2K_0k\\
 &\ge\sum_{l=0}^{N-1}u_m(T^lx)-K_0s-Nd/16-K_0(m-1).
 \end{aligned}
\]
Since $s<m$ and $0\le\widetilde u_m-u_m\le(\log2)/m$,
\begin{equation}\label{eq83}
 u_N(x,E)\ge\frac1N\sum_{k=0}^{N-1}\widetilde u_m(x+k\alpha,E)
 -\frac{d}{16}-\frac{3K_0m}{N}-\frac{\log2}{m}.
\end{equation}

Fix $(d,c,r)$. By~\eqref{eq82} and Markov's inequality,
\[
 \mes\{E\in J_E:\mes\mathcal B_{rQ,m,d}(E)>e^{-dcrQ/300}\}
 \le C(rQ)^2 e^{-dm/16+dcrQ/300}.
\]
For large $Q$, $m\ge cQ/2$ and $r\le2$, so the exponent is at most
$-dcQ(1/32-2/300)$. The bound is summable over the convergent denominators.
By Borel--Cantelli and countability of the triples, on a common full-measure
Borel set $\mathcal G\subset J_E$ we have
$\mes\mathcal B_{rQ,m,d}(E)\le e^{-dcrQ/300}$ eventually for each triple.

Denjoy--Koksma bounds
$\big|\sum_{l=0}^{Q-1}\widetilde u_m(T^{l+aQ}x,E)
-Q\int_\T\widetilde u_m\big|\le\Var_\T\widetilde u_m$
for $0\le a<r$. Since $\int_\T\widetilde u_m\ge\int_\T u_m\ge L(E)$
by subadditivity, under the variation hypothesis
\[
 \frac1{rQ}\sum_{l=0}^{rQ-1}\widetilde u_m(T^lx,E)
 \ge\int_\T\widetilde u_m(y,E)\,dy-\frac1Q\Var_\T\widetilde u_m
 \ge L(E)-d/100 .
\]
For large $Q$, $3K_0m/(rQ)\le d/100$ and $2d/100+d/16+(\log2)/m<d$.
Hence by~\eqref{eq83},
$\mes\{u_{rQ}<L(E)-d\}\le\mes\mathcal B_{rQ,m,d}(E)
\le e^{-dcrQ/300}$.
\end{proof}

\Needspace{5.6\baselineskip}
\subsection[The signed count of critical points]{The signed count of critical points}

{In the induction all critical points are simple, so a zero signed
count gives a pair of opposite signs whenever any critical points
remain. We use such a pair to create a resonance by varying the energy.}
{To show that the signs sum to zero, we express each sign as the
negative of a jump of an integer-valued function on the circle.
The other jumps occur at endpoints of the return partition.
{We show that the endpoint jumps cancel on each orbit.}}

Fix $E\in J_E^+$ and a {return set} $K$ with $\inf_K\|B_K^\pm\|>1$.
On each maximal interval of constant $r_K^-$ in $K$ lift $u(B_K^-)/\pi$
continuously to $\upsilon_K$. Write $[f]_z=f(z+)-f(z-)$ and put
\[
 \iota_K(x)=
 \begin{cases}
 \left\lfloor\Phi_{E,r_K^+(x)}(x,\upsilon_K(x))
 -\upsilon_K(T^{r_K^+(x)}x)+\tfrac12\right\rfloor,& x\in K,\\
 0,&x\notin K.
 \end{cases}
\]

\begin{lemma}\label{lem20}
\begin{enumerate}[\upshape (a)]
\item\label{lem20a} For $I\in\mathcal P_K$, suppose $z\in\Int I$ is the only
critical point in some neighborhood of $z$. Then $[\iota_K]_z=-\sigma_K(z)$.
\item\label{lem20b} For $N\in\N$, $B_j\in\SL$, $\|B_j\|>1$, $1\le j\le N$,
let $\Psi_j$ lift the projective action of $B_j$ in units of $\pi$.
Given $\upsilon_1\in\R$ and representatives
$\upsilon_{j+1}\equiv u(B_j)/\pi\pmod1$, put
$i_j=\lfloor\Psi_j(\upsilon_j)-\upsilon_{j+1}+\tfrac12\rfloor$.
If $\Lambda,\delta>0$, $\Lambda\delta\ge8$,
$\|B_j\|\ge\Lambda$ and $|\sin(s(B_j)-\pi\upsilon_j)|\ge\delta$
for all $j$, then
\[
 \left\lfloor(\Psi_N\circ\cdots\circ\Psi_1)(\upsilon_1)-\upsilon_{N+1}+\tfrac12\right\rfloor
 =\sum_{j=1}^N i_j .
\]
\end{enumerate}
\end{lemma}

\begin{proof}
In \textup{(\ref{lem20a})} take $x\in I$, $n=r_K^+(x)$, $Fx=T^nx$,
$\ell=\|B_K^+(x)\|$ and lift $g_K$ to $g$ with $g(z)=0$.
Since $r_K^-|_{F(I)}=n$, $\upsilon_K\circ F$ is continuous on $I$.
In singular coordinates for $B_K^+(x)=B_K^-(Fx)$ the input is
$(\sin g,\cos g)$, so near $z$
\[
 \begin{aligned}
 \pi\big(\Phi_{E,n}(x,\upsilon_K(x))-\upsilon_K(Fx)\big)
 &\equiv\arg(\sin g+i\ell^{-2}\cos g)\\
 &\equiv\pi/2-\arctan(\ell^2\tan g)\pmod\pi .
 \end{aligned}
\]
By continuity, $\iota_K=\lfloor m+1-\pi^{-1}\arctan(\ell^2\tan g)\rfloor
=m+\mathbf1_{\{g\le0\}}$ for a fixed $m\in\Z$. Thus
$[\iota_K]_z=-\sigma_K(z)$ even without a sign change.

In \textup{(\ref{lem20b})} put $I=[-\delta/(2\pi),\delta/(2\pi)]$.
For $t\in\upsilon_j+I$ we have
$|\sin(s(B_j)-\pi t)|\ge\delta-\pi|t-\upsilon_j|\ge\delta/2$.
In singular coordinates,
\[
 \dist(\Psi_j(t)-\upsilon_{j+1},\Z)
 \le\frac{|\cot(s(B_j)-\pi t)|}{\pi\|B_j\|^2}
 \le\frac{2}{\pi\Lambda^2\delta}\le\frac{\delta}{2\pi}<\frac12 .
\]
By continuity the unique nearest integer is $i_j$ throughout the interval.
Since $\Psi_j(t+k)=\Psi_j(t)+k$ for $k\in\Z$,
\begin{gather*}
 \Psi_j(\upsilon_j+I)\subset\upsilon_{j+1}+i_j+I,\\
 (\Psi_N\circ\cdots\circ\Psi_1)(\upsilon_1)
 \in\upsilon_{N+1}+\sum_{j=1}^N i_j+I .
\end{gather*}
The assertion follows since $\delta/(2\pi)<1/2$.
\end{proof}

\begin{lemma}\label{lem40}
Suppose $g_K(\cdot,E)$ has finitely many zeros modulo $\pi$ in $\Int I$
for each $I\in\mathcal P_K$. Assume, including one-sided limits, that
\[
 \inf_K\|B_K^\pm\|\ge\Lambda>1,\quad
 |\sin g_{K,I}(x)|\ge\delta>0\quad(I\in\mathcal P_K,\ x\in\partial I),
 \qquad\Lambda\delta\ge8 .
\]
Then $\mathfrak s(K)=0$.
\end{lemma}

\begin{proof}
On $\Int I$ away from critical points the argument of the floor avoids
$\Z$, so $\iota_K$ is locally constant. Each orbit through an atom endpoint
meets $\partial K$ by Section~\ref{sec2}. For one $b\in\partial K$ on each such orbit put
\[
 \{a_j:j\in\Z\}=\{n\in\Z:T^nb\in\Int K\},\quad a_j<a_{j+1},\qquad
 H_j=\{n\in(a_j,a_{j+1}):T^nb\in\partial K\}.
\]
Irrationality implies $\sum_j\#H_j\le\#\partial K$.
Here $T^n(b\pm)\in K$ means $T^n(b\pm\epsilon)\in K$ for all small $\epsilon>0$.
Thus $H_j=H_j^+\sqcup H_j^-$, where
$H_j^\pm=\{n\in H_j:T^n(b\pm)\in K\}$, and
\begin{gather*}
 r_K^+((T^{a_j}b)\pm)=\min(H_j^\pm\cup\{a_{j+1}\})-a_j,\\
 r_K^-((T^{a_{j+1}}b)\pm)=a_{j+1}-\max(H_j^\pm\cup\{a_j\}).
\end{gather*}
Since $H_j^+\cap H_j^-=\varnothing$, both extrema have distinct
one-sided values precisely when $H_j\ne\varnothing$. Thus for
$\mathcal D=\bigcup_I\partial I$,
\[
 \{n:T^nb\in\mathcal D\}
 =\bigcup_{j:H_j\ne\varnothing}(\{a_j,a_{j+1}\}\cup H_j).
\]

For each maximal string $l\le j\le h$ with $H_j\ne\varnothing$ take
$a_-=a_l$, $a_+=a_{h+2}$. The extra visit avoids the jump of $r_K^-$
at $T^{a_{h+1}}b$. Since $H_{l-1}=H_{h+1}=\varnothing$,
$r_K^-$ and $\upsilon_K$ are continuous at $T^{a_\pm}b$.
Put $\upsilon_\pm=\upsilon_K(T^{a_\pm}b)$. On either side of $b$
list the locally fixed visit times to $K$ as $a_-=t_0<\cdots<t_N=a_+$
and put $\upsilon_{i+1}=\upsilon_K((T^{t_i}b)\pm)$, $0\le i\le N$.
The list and $N$ may depend on the side, while $a_\pm$ and
$\upsilon_\pm$ are common to both sides.

For $0\le i<N$ we have $T^{t_i}b\in\mathcal D$, so
$B_{i+1}=M_{t_{i+1}-t_i}(T^{t_i}b,E)$ satisfies
$\|B_{i+1}\|\ge\Lambda$ and
$|\sin(s(B_{i+1})-\pi\upsilon_{i+1})|\ge\delta$.
Thus $d_\pi(\arg(B_{i+1}e(\pi\upsilon_{i+1}))-u(B_{i+1}))
\le\arctan(\Lambda^{-2}/\delta)<\pi/2$, so rounding commutes with the limit.
Apply Lemma~\ref{lem20}\textup{(\ref{lem20b})} with
$\Psi_{i+1}=\Phi_{E,t_{i+1}-t_i}(T^{t_i}b,\cdot)$.
By the recursion for $\Phi_{E,j}$, both lists give the same lift of the
product over $[a_-,a_+)$.
Since $\iota_K=0$ off $K$,
\[
 \sum_{j=a_-}^{a_+-1}\iota_K((T^jb)\pm)
 =\left\lfloor\Phi_{E,a_+-a_-}(T^{a_-}b,\upsilon_-)-\upsilon_++\tfrac12\right\rfloor.
\]

Since successive strings
satisfy $l'\ge h+2$, the intervals $[a_l,a_{h+2})$ are disjoint.
They cover $\{j:T^jb\in\mathcal D\}$, and at the remaining times in
them $T^jb\notin\overline K$. Subtracting,
\[
 \sum_{j:T^jb\in\mathcal D}[\iota_K]_{T^jb}
 =\sum_{[l,h]}\sum_{j=a_l}^{a_{h+2}-1}[\iota_K]_{T^jb}=0.
\]
The jumps around $\T$ telescope, so by Lemma~\ref{lem20}\textup{(\ref{lem20a})},
\[
 0=\sum_{x\in\T}[\iota_K]_x=-\sum_{g_K(z)=0}\sigma_K(z)=-\mathfrak s(K).\qedhere
\]
\end{proof}

\Needspace{5.6\baselineskip}
\section[The initial step of the induction]{The initial step of the induction}\label{sec:initproof}

{To prove Proposition~\ref{init}, we need a single scale at which the
return products grow, the number of critical points is bounded and the
crossings are transverse. {Under the hypotheses of Section~\ref{averages} we first
estimate the energy derivative of the return angle. For $A\in C_x^1C_E^2$, the product
and endpoint estimates below also give a bound on the modulus of continuity of
$\lambda'$ along branches $E=\lambda(x)$ of the zero set.
We then use the crossing measure $\mu_m$ to separate and count the
zeros of {$g_K$}. Finally we construct a return set for
which the growth and crossing estimates hold simultaneously.} {For smooth approximations we use the crossing measure of the original cocycle.}}

\Needspace{5.6\baselineskip}
\subsection[Derivatives of the angle between the stable and unstable directions]{Derivatives of the angle between {the stable and unstable directions}}

{{Differentiating the two return products} gives a positive main term in the
{energy derivative {of the angle $g$}}. In the Schr\"odinger case the slope
of {an inverse branch} $E=\lambda(x)$ is a weighted average of $V'$ along
the orbit, up to errors from the two endpoints.}

For $(x,E)\in\T\times J_E^+$ and integers $n_\pm\ge p$ put
$P_+=M_{n_+}(x,E)$, $P_-=M_{n_-}(T^{-n_-}x,E)$.
Where $L_\pm=\|P_\pm\|>1$ write $g=s(P_+)-u(P_-)$, so $g=g_{K,I}$
for $n_\pm=r_K^\pm|_I$. Take solutions $z^\pm$ with
$z_0^+=e(s(P_+))$, $z_0^-=e(u(P_-))$ in local lifts. By singular
decomposition, with locally constant signs,
\[
 z_{n_+}^+=\pm L_+^{-1}e(u(P_+)+\pi/2),\qquad
 z_{-n_-}^-=\pm L_-^{-1}e(s(P_-)-\pi/2).
\]
The lines at $0$ may differ. Write $z_j=z_j^-$ for $j<0$,
$z_j=z_j^+$ for $j\ge0$, and $\sum_j=\sum_{j=-n_-}^{n_+-1}$.
For $\xi=x,E$ wherever defined put
\[
 H_\xi=\sum_j Q_\xi(T^jx,E;z_j),\qquad
 e_\xi=L_+^{-2}\partial_\xi u(P_+)-L_-^{-2}\partial_\xi s(P_-).
\]
Set $c_0=\gamma_1/2$. The constants $M,C_0\ge1$ depend only on
the family bounds and~\eqref{positive}. For Lipschitz $V$ put $M_V=2(1+\Lip(V))$.

\begin{lemma}\label{lem13}
\begin{enumerate}[\upshape (a)]
\item\label{lem13a}
For $A\in C_x^1C_E^2$ we have
\begin{equation}\label{moving}
 \partial_\xi g=H_\xi+e_\xi,\qquad
 H_E\ge\gamma_1\sum_{j=-n_-}^{n_+-1}\|z_j\|^2\ge\gamma_1,\qquad
 |H_x|\le C H_E .
\end{equation}
If $|e_x|+|e_E|\le\epsilon_1\le\min(1/4,\gamma_1/2)$, then
$\partial_Eg\ge c_0$ and through each interior zero there is a local $C^1$ branch
\[
 g(x,E)=0\bmod\pi\ \Longleftrightarrow\ E=\lambda(x),\qquad
 \lambda'=-H_x/H_E+O(\epsilon_1),\quad |\lambda'|\le M .
\]
\item\label{lem13b}
For Schr\"odinger matrices with $V\in C^1$ and $w_j=(z_j)_1^2$ we have
\begin{gather*}
 H_E=\sum_jw_j\ge1-|\sin g|,\qquad H_x=-\sum_j V'(T^jx)w_j,\\
 \max\{|e_E|,|e_x|,|\sin g|\}\le1/4
 \quad\Longrightarrow\quad
 \partial_Eg\ge1/2,\qquad |\partial_xg|\le M_V\partial_Eg .
\end{gather*}
\item\label{lem13c}
Under the Lipschitz hypotheses, $\partial_Eg=H_E+e_E$ and
$H_E\ge\gamma_1\sum_j\|z_j\|^2\ge\gamma_1$ at every phase.
Thus $|e_E|\le\gamma_1/2$ implies $\partial_Eg\ge c_0$.
At a zero we may take $z_0^+=z_0^-$.
\end{enumerate}
\end{lemma}

\begin{proof}
Sum~\eqref{wr} from each end to $0$, using
$\|z_{\pm n_\pm}^\pm\|=L_\pm^{-1}$ and $\|z_0^\pm\|=1$. Then
\begin{gather*}
 \partial_\xi s(P_+)=L_+^{-2}\partial_\xi u(P_+)
                   +\sum_{j=0}^{n_+-1}Q_\xi(T^jx,E;z_j),\\
 \partial_\xi u(P_-)=L_-^{-2}\partial_\xi s(P_-)
                   -\sum_{j=-n_-}^{-1}Q_\xi(T^jx,E;z_j).
\end{gather*}
Subtracting gives $\partial_\xi g=H_\xi+e_\xi$. Apply~\eqref{coer}
separately on $[-n_-,0)$ and $[0,n_+)$. Since $\|z_0^+\|=1$ and
$|H_x|\le C\sum_j\|z_j\|^2$, this proves~\eqref{moving}
without matching the lines at $0$.
For Lipschitz families the $E$ estimates hold at every $x$.
At $g=0\bmod\pi$ choose $z_0^+=z_0^-$. In \textup{(\ref{lem13a})},
$\partial_Eg\ge H_E/2\ge c_0$. Implicit differentiation yields
\[
 \left|\lambda'+\frac{H_x}{H_E}\right|
 =\left|-\frac{H_x+e_x}{H_E+e_E}+\frac{H_x}{H_E}\right|
 \le\frac{2(C|e_E|+|e_x|)}{H_E}\le C'\epsilon_1 .
\]
Thus $M$ is independent of $n_\pm$. For $A_{E,V}$,
$Q_E(v)=v_1^2$, $Q_x(v)=-V'v_1^2$ and $(z_{-1}^-)_1=(z_0^-)_2$, so
\[
 H_E\ge w_0+w_{-1}=\cos^2s(P_+)+\sin^2u(P_-)
 =1-\sin g\sin(s(P_+)+u(P_-))\ge1-|\sin g|.
\]
Under the bound in \textup{(\ref{lem13b})}, $H_E\ge3/4$ and
$|\partial_xg|/\partial_Eg\le(\|V'\|_\infty H_E+1/4)/(H_E-1/4)\le M_V$.
\end{proof}

To rule out small slopes using the crossing bound~\eqref{max}, we estimate how much $\lambda'$
can change on a short arc.

\begin{lemma}\label{c1weights}
Assume $A\in C_x^1C_E^2(\T\times J_E^+,\SL)$ and $n_\pm\le R_{\max}$.
Let $I\times J\subset\T\times J_E^+$ be a rectangle on which
$L_\pm\ge2$ and $|e_x|+|e_E|\le\epsilon_1\le\min(1/4,\gamma_1/2)$.
Suppose there is a $K_1\ge1$ such that throughout this rectangle
all subproducts $W$ of $P_\pm$ and all cuts $P_\pm=W_2W_1$ satisfy
\[
 \max_{\xi=x,E}\frac{\|\partial_\xi W\|}{\|W\|}\le K_1,\qquad
 \|W_2\|\|W_1\|\le K_1\|P_\pm\|.
\]
For each branch $E=\lambda(x)$ of $g(x,E)=0\bmod\pi$ whose graph lies
in $I\times J$, with the phase lifted to a real interval, we have
\begin{equation}\label{slopemod}
 \omega_{\lambda'}(s)\le C_0\omega(s)+CR_{\max}K_1^3s+C\epsilon_1 .
\end{equation}
For Schr\"odinger matrices the weights $p_j(x)=w_j/H_E$ on this branch
satisfy $p_j\ge0$, $\sum_jp_j=1$ and
\begin{equation}\label{c1eq1}
 \begin{aligned}
 |\lambda'(x)-\lambda'(y)|
 &\le\sum_{j=-n_-}^{n_+-1}p_j(x)|V'(T^jx)-V'(T^jy)|\\
 &\quad+CR_{\max}K_1^3M_V^2|x-y|+2M_V\epsilon_1 .
 \end{aligned}
\end{equation}
\end{lemma}

\begin{proof}
Evaluate $z_j,H_\xi,e_\xi$ at $(x,\lambda(x))$ in continuous lifts.
For $\partial=\partial_x+\lambda'\partial_E$, Lemma~\ref{lem13} implies
$\|\partial W^{-1}\|=\|\partial W\|\le2MK_1\|W\|$.
Normalize $P_\pm$ as in Section~\ref{sec1a}. At the point of differentiation
either Gram matrix in a fixed oriented eigenbasis satisfies
$Q=\diag(1,L_\pm^{-4})$, $\|\partial Q\|\le4MK_1$. By~\eqref{eq20},
\[
 \partial\vartheta(Q)=\frac{\partial Q_{12}}{1-L_\pm^{-4}},
 \qquad \partial\log L_\pm=\tfrac12\partial Q_{11}.
\]
Since $1-L_\pm^{-4}\ge15/16$,
$L_\pm\|\partial z_{\pm n_\pm}^\pm\|
\le|\partial\log L_\pm|+|\partial u(P_\pm)|+|\partial s(P_\pm)|\le CMK_1$.
Propagate from the outer endpoints, where the factor $L_\pm^{-1}$
offsets growth up to the cut $P_\pm=W_2W_1$. Indeed,
\begin{gather*}
 z_j^+=W_2^{-1}z_{n_+}^+,\qquad
 \|W_2\|/L_+\le K_1/\|W_1\|\quad (|W_1|=j\text{ in }P_+),\\
 z_{-j}^-=W_1z_{-n_-}^-,\qquad
 \|W_1\|/L_-\le K_1/\|W_2\|\quad (|W_2|=j\text{ in }P_-).
\end{gather*}
Thus $\|z_j\|\le K_1$. Since $\|W_1\|,\|W_2\|\ge1$, the endpoint
derivative bounds and the product rule give $\|z_j'\|\le CMK_1^2$
on both sides of the cut.

For $|x-y|\le s$, write $Q_{\xi,j}(x)=Q_\xi(T^jx,\lambda(x);\cdot)$.
Since $|\lambda(x)-\lambda(y)|\le Ms$, the norm of the change in $A_x$
between $(T^jx,\lambda(x))$ and $(T^jy,\lambda(y))$ is at most
$\omega(s)+\|A_{xE}\|_\infty Ms$. The changes in $A,A_E$ are $O(s)$.
By bilinearity,
\[
 \sup_{\|v\|=1}|Q_{\xi,j}(x)[v]-Q_{\xi,j}(y)[v]|
 \le C(s+\omega(s)).
\]
Vary $Q_{\xi,j}$ at fixed $z_j(x)$, then vary $z_j$.
Using $\sum_j\|z_j(x)\|^2\le H_E(x)/\gamma_1$ in the first term
and $n_-+n_+\le2R_{\max}$ in the second, we obtain
\[
 \begin{aligned}
 |H_\xi(x)-H_\xi(y)|
 &\le C(\omega(s)+s)\sum_j\|z_j(x)\|^2
     +C K_1\sum_j\|z_j(x)-z_j(y)\|\\
 &\le C(\omega(s)+s)H_E(x)+CR_{\max}K_1^3s.
 \end{aligned}
\]
For the quotient, use
\[
 \frac{H_x(x)}{H_E(x)}-\frac{H_x(y)}{H_E(y)}
 =\frac{H_x(x)-H_x(y)}{H_E(x)}
 +\frac{H_x(y)}{H_E(y)}\,\frac{H_E(y)-H_E(x)}{H_E(x)} .
\]
By Lemma~\ref{lem13}\textup{(\ref{lem13a})} and $|H_x(y)|\le CH_E(y)$,
\[
 |\lambda'(x)-\lambda'(y)|
 \le C\frac{\sum_{\xi=x,E}|H_\xi(x)-H_\xi(y)|}{H_E(x)}+C\epsilon_1.
\]
Division cancels $H_E(x)$ in the coefficient of $\omega(s)$.
Since $H_E(x)\ge\gamma_1$, this proves~\eqref{slopemod}.

For $A_{E,V}$ at a zero, $H_E=\sum_jw_j\ge1$, $|\lambda'|\le M_V$
by Lemma~\ref{lem13}\textup{(\ref{lem13b})}. Hence
$|w_j'|\le2\|z_j\|\|z_j'\|\le CM_VK_1^3$. Using
$H_Ep_j'=w_j'-p_j\sum_l w_l'$ and $\sum_jp_j=1$,
\begin{gather*}
 \sum_j|p_j'|\le\frac2{H_E}\sum_j|w_j'|\le CR_{\max}K_1^3 M_V,\\
 \left|\lambda'-\sum_j p_jV'(T^jx)\right|
 =\left|\frac{e_x+e_E\sum_jp_jV'(T^jx)}{H_E+e_E}\right|
 \le M_V\epsilon_1 .
\end{gather*}
In subtracting the averages insert $\sum_jp_j(x)V'(T^jy)$. Then
\[
 \left|\sum_j(p_j(x)-p_j(y))V'(T^jy)\right|
 \le\|V'\|_\infty |x-y|\sup_t\sum_j|p_j'(t)|
 \le CR_{\max}K_1^3 M_V^2|x-y|.
\]
The two endpoint errors total at most $2M_V\epsilon_1$, proving~\eqref{c1eq1}.
\end{proof}

\Needspace{5.6\baselineskip}
\subsection[Transversality at the initial scale]{Transversality at the initial scale}\label{sec:initial-transversality}

{We compare {the stable and unstable directions of the return products
with those at a fixed shorter time.} {If a branch $E=\lambda(x)$ through $E_0$ were nearly horizontal,
its translates would give too many crossings in a short energy
interval. The maximal function estimate thus gives transversality.
We then apply it to disjoint arcs around the zeros to bound their number.}}

Fix $0<\ell\le K_0$, $\varepsilon\in\Q\cap(0,\ell/128]$ and set
$\chi=\ell-20\varepsilon$.
For $E_0\in J_E$ with $L(E_0)\ge\ell$, $n\in\N$, $S\ge n$, consider
{return sets} $K$ with interval endpoints $\pm b+\theta$. The parameters
$b$ vary independently, each in an interval $\Omega\subset\T$ of
length $|\Omega|\ge e^{-CS}$ and with at most $Ce^{CS}$ fixed shifts
$\theta$. Assume that $R_{\max}\le e^{CS}$ uniformly over these {return sets}
and that there is a common $\Gamma\ge1$ such that the following bounds
hold at $E_0$ for every subproduct $W$ of $B_K^\pm$ and every factorization
$W=W_{j_*+1}\cdots W_1$ obtained by $j_*$ cuts of its orbit segment.
\begin{equation}\label{eq116}
 \log\|W\|\ge\chi|W|-C\Gamma S,\qquad
 \prod_{j=1}^{j_*+1}\|W_j\|\le e^{C\Gamma S+Cj_* n}\|W\|.
\end{equation}

Lemma~\ref{lemInitSections}\textup{(b)} in the next subsection constructs
such families at selected scales.

Fix $M$ as in Lemma~\ref{lem13} ($M=M_V$ also for approximants)
and a common $C\ge1$ for the preceding bounds. Take $C$ large enough
also to bound $\|\partial_E A\|_\infty$ uniformly over the family and
its approximants.
Take $\bar C\ge(\Gamma+3)C$ depending
only on $C,\Gamma,\ell,\varepsilon$ and the family bounds to cover the
exponents below. Choose $B$, then $A_*$, and define the scales by
\begin{gather*}
 B>5\bar C,\qquad  A_*\ge p,\qquad \chi A_*>4B+\bar C+1,\\
 h_S=e^{-BS},\qquad  \ell_S=e^{-4BS},\qquad H_S=(M+1)\ell_S,\\
 m=\lceil A_* S\rceil,\qquad
 \delta_S=e^{-\chi m+\bar C S}\le e^{-S}\ell_S .
\end{gather*}
Thus $\ell_S/h_S=e^{-3BS}$ and
$e^{\bar C S}h_S=e^{-(B-\bar C)S}=o(1)$.

\begin{lemma}\label{lemInitCharts}
For $\Theta\ge1$ let $\kappa=(100\Theta)^{-1}$ and assume
\begin{equation}\label{c1eq4}
 \mathcal M\mu_m(E_0)\le\Theta S .
\end{equation}
Suppose $r/S>A_*+3$ uniformly in $b$ and $S$ is sufficiently large
in terms of $\Theta$ and the fixed bounds. For $I\in\mathcal P_K$ set
\[
 n_\pm=r_K^\pm|_I,\qquad
 \mathcal R_I(h)=\overline I\times[E_0-h,E_0+h].
\]
On $\mathcal R_I(h)$, we write $B_K^\pm$ for the extensions from $I$ with $n_\pm$ held fixed.
\begin{enumerate}[\upshape (i)]
\item\label{lemInitUniform} For every such $K$, \eqref{eq116} holds with enlarged
constants on $\mathcal R_I(h_S)$. For $(x,E)\in\mathcal R_I(h_S)$,
$y=T^kx$, $k\in\Z$, $|k|\le S$,
\begin{gather*}
 c_0\le\partial_Eg_{K,I}\le e^{\bar C S},\qquad
 \min_{\pm}\|B_K^\pm(x,E)\|\ge e^{\chi r-\bar C S},\\
 \min\{\|M_m(y,E)\|,\|M_m(T^{-m}y,E)\|\}\ge e^{\chi m-\bar C S}.
\end{gather*}
At a zero of $g_{K,I}$, any solution with $\|z_0\|=1$ and
$\R z_0=u(B_K^-)=s(B_K^+)$ satisfies
\begin{equation}\label{decayinit}
 \|z_{\pm j}\|\le e^{\bar C S-\chi j}\qquad(0\le j\le n_\pm).
\end{equation}
Assume in addition that $A\in C_x^1C_E^2$ for the remainder of
\textup{(\ref{lemInitUniform})}. On $\mathcal R_I(h_S)$
Lemma~\ref{c1weights} applies with $K_1,\epsilon_1$ satisfying the
following bounds for $P=B_K^\pm$ in local lifts.
\begin{gather*}
 \big\|P/\|P\|\big\|_{1,2}+|(\log\|P\|,s(P),u(P))|_{1,2,+}
 +\|(\sin g_{K,I},\cos g_{K,I})\|_{1,2}\le e^{\bar C S},\\
 C R_{\max}K_1^3(1+M)^2\le e^{\bar C S},\qquad
 \epsilon_1\le e^{-2\chi r+\bar C S}.
\end{gather*}
\item\label{lemInitCharts-i}
We can choose the endpoint parameters $b$ so that for every $I\in\mathcal P_K$,
\[
 \inf_{\substack{x\in\partial I\\|E-E_0|\le H_S}}d_\pi(g_{K,I}(x,E))\ge ch_S .
\]
For parts \textup{(\ref{lemInitCharts-ii})}--\textup{(\ref{lemInitCharts-iii})}
use these endpoints and assume $A\in C_x^1C_E^2$ and $S$ large in terms of $\omega$.
\item\label{lemInitCharts-ii}
At each zero of $g_K$ with $|E-E_0|\le\kappa\ell_S$, the local branch
$E=\lambda(x)$ satisfies $2\kappa\le|\lambda'|\le M$.
At $E_0$ there are $d\le8\Theta M$ critical points $c_i(E_0)$.
They are $\ell_S$-separated within each $I$ and extend to local branches $x=c_i(E)$.
\item\label{lemInitCharts-iii}
Let $\rho=\kappa\ell_S/(16(M+1))$.
For the atom $I_i$ containing $c_i(E_0)$, put
\[
 V_i=c_i(E_0)+[-\rho/2,\rho/2],\qquad
 W_i=c_i(E_0)+[-\rho,\rho]\subset\Int I_i .
\]
The $W_i$ are disjoint and for $|E-E_0|<\kappa\rho/16$,
\begin{gather*}
 \{x\in W_i:g_K=0\bmod\pi\}=\{c_i(E)\}\subset V_i,\qquad
 |\partial_x\sin g_K|\ge c\kappa\quad\text{on }W_i,\\
 |\sin g_K|\ge c\kappa\rho\quad
     (x\in K\setminus\textstyle\bigcup_i\Int V_i),\qquad
 \mathfrak s(K)=0 .
\end{gather*}
\end{enumerate}
\end{lemma}

For Lipschitz $V$ we fix $K$ before smoothing. For a $C^1$ approximant
$\widetilde V$ we impose a modulus bound on the slopes of its branches
$E=\widetilde\lambda(x)$ without requiring a common modulus for $\widetilde V'$.

\begin{lemma}\label{lemInitApprox}
Assume the hypotheses of parts~\textup{(\ref{lemInitUniform})}
and~\textup{(\ref{lemInitCharts-i})} of Lemma~\ref{lemInitCharts}
for $A_{E,V}$ with $V$ Lipschitz, without the additional phase
regularity in the second half of~\textup{(\ref{lemInitUniform})}.
Choose $K$ as in~\textup{(\ref{lemInitCharts-i})}. Suppose $\widetilde V\in C^1$,
$\|\widetilde V'\|_\infty\le\Lip(V)$ and $\|\widetilde V\|_\infty\le\|V\|_\infty+1$.
For $(x,E)\in\mathcal R_I(H_S)$, $I\in\mathcal P_K$, $y=T^kx$, $k\in\Z$, $|k|\le S$,
let $W$ range over subproducts of $B_K^\pm$ and take
\[
 \theta\in\{s(B_K^+(x,E)),u(B_K^-(x,E)),s(M_m(y,E)),u(M_m(T^{-m}y,E))\}.
\]
With subscripts indicating the potential, assume up to one-sided limits that
\[
 \big|\log\|W_{\widetilde V}\|-\log\|W_V\|\big|\le\tfrac12,\qquad
 d_\pi(\theta_{\widetilde V}-\theta_V)\le\delta_S .
\]
\begin{enumerate}[\upshape (i)]
\item On $\mathcal R_I(H_S)$ both potentials satisfy~\eqref{eq116}
with enlarged constants, $\min_\pm\|B_K^\pm\|\ge e^{\chi r-\bar C S}$,
\eqref{decayinit} at zeros, and
\[
 c_0\le\partial_Eg_{K,I}\le e^{\bar C S},\qquad
 \inf_{x\in\partial I}d_\pi(g_{K,I}(x,E))\ge ch_S/2 .
\]
For $\widetilde V$, Lemma~\ref{c1weights} applies on $\mathcal R_I(H_S)$
with the bounds of Lemma~\ref{lemInitCharts}\textup{(\ref{lemInitUniform})}.

\item If $\omega_{\widetilde\lambda'}(10\ell_S)<\kappa$ on every continuous branch
$E=\widetilde\lambda(x)$ of $g_K=0\bmod\pi$ for $\widetilde V$ in $|E-E_0|\le H_S$,
then parts \textup{(\ref{lemInitCharts-ii})--(\ref{lemInitCharts-iii})} of
Lemma~\ref{lemInitCharts} hold for $\widetilde V$.
\end{enumerate}
\end{lemma}

\begin{proof}[Proof of Lemmas~\ref{lemInitCharts} and~\ref{lemInitApprox}]
To estimate how a subproduct varies with $E$, write
$W=A_{|W|}\cdots A_1$ and $\Delta W=W(E)-W(E_0)$ on
$\mathcal R_I(h_S)$. In the expansion let $W_D$ use $\Delta A_l$
at $l\in D$ and $A_l(E_0)$ elsewhere. For $j=\#D\ge1$ at most $2j$
cuts isolate the increments. By~\eqref{eq116} and $\|\partial_E A\|_\infty\le C$,
\[
 \frac{\|W_D\|}{\|W(E_0)\|}
 \le e^{C\Gamma S+2Cjn}\prod_{l\in D}\frac{\|\Delta A_l\|}{\|A_l(E_0)\|}
 \le e^{C\Gamma S+2Cjn}(C|E-E_0|)^j .
\]
Summing over $D$,
\[
 \begin{aligned}
 \frac{\|\Delta W\|}{\|W(E_0)\|}
 &\le e^{C\Gamma S}\sum_{j=1}^{|W|}
       \binom{|W|}{j}(Ce^{2Cn}|E-E_0|)^j\\
 &\le e^{C\Gamma S}(e^t-1),\qquad t=CR_{\max}e^{2Cn}h_S.
 \end{aligned}
\]
Since $n\le S$ and $R_{\max}\le e^{CS}$,
$e^{C\Gamma S}t\le Ce^{((\Gamma+3)C-B)S}\le Ce^{(\bar C-B)S}=o(1)$.
Thus $e^t-1\le2t$ and
$|\log\|W(E)\|-\log\|W(E_0)\||\le2\|\Delta W\|/\|W(E_0)\|=o(1)$.
For Lemma~\ref{lemInitApprox} we also use
$|\log\|W_{\widetilde V}\|-\log\|W_V\||\le1/2$ on
$\mathcal R_I(H_S)\subset\mathcal R_I(h_S)$. Hence
\[
 \log\|W\|\ge\chi|W|-C\Gamma S-1,\qquad
 \frac{\prod_{l=1}^{j_*+1}\|W_l\|}{\|W\|}
 \le e^{C\Gamma S+Cj_*n+j_*+2}.
\]
This is~\eqref{eq116} with enlarged constants, as $n,\Gamma S\ge1$.
Hereafter $C$ may vary.

Take $0\le j\le2$ and $i=0$, allowing $i=1$ for $C_x^1C_E^2$ families
(including $A_{E,\widetilde V}$). For $h=i+j\ge1$, at most $2h$ cuts
isolate the differentiated factors. By the product rule,
\[
 \frac{\|\partial_x^i\partial_E^j W\|}{\|W\|}
 \le C(1+R_{\max})^h e^{C\Gamma S+2Chn}.
\]
Since $L_\pm\ge e^{\chi r-CS}\ge e^{\chi r-\bar C S}\ge2$, the estimates
in Section~\ref{sec1a} bound the corresponding derivatives of
$(\log L_\pm,s(P_\pm),u(P_\pm))$ by a fixed power of the right-hand side.
As $R_{\max}\le e^{CS}$ and $n\le S$, we can choose $1\le K_1\le e^{C'S}$
independently of $B,A_*$ to bound the relative derivatives
of $W$, the derivatives of this triple and the ratio for a single cut,
\[
 \frac{\|W_2\|\|W_1\|}{\|W_2W_1\|}\le e^{C\Gamma S+Cn}\le K_1 .
\]
For $C_x^1C_E^2$ families we use this $K_1$ in Lemma~\ref{c1weights}.
Before choosing $B$ and $A_*$, we fix $\bar C$ to cover the powers
in Section~\ref{sec1a} and satisfy
\[
 CR_{\max}K_1^3(1+M)^2+4K_1e^{2CS}\le e^{\bar C S},
\]
where $C$ in the second term is from $L_\pm\ge e^{\chi r-CS}$.

For $C_x^1C_E^2$ families we estimate $|e_x|+|e_E|$.
Otherwise we estimate $|e_E|$ alone.
Since $\chi r>(4B+\bar C+1)S$, in either case the quantity is bounded by
\[
  2K_1(L_+^{-2}+L_-^{-2})
 \le e^{-2\chi r+\bar C S}\le e^{-\chi r}
 \le\min\{1/4,\gamma_1/2\}.
\]
The direction estimates and Lemma~\ref{lem13}\textup{(\ref{lem13a})}
in the first case or~\textup{(\ref{lem13c})} in the second imply
$c_0\le\partial_Eg_{K,I}\le e^{\bar C S}$.

\smallskip\noindent{\emph{Comparison with the $m$-step stable and unstable directions.}}
For $y=T^kx$, $k\in\Z$, $|k|\le S$, let $U=M_m(y,E)$ and $P=M_m(T^{-m}y,E)$.
Relative to time $0$ at $x$, the products $P,U$ correspond to $[k-m,k)$ and
$[k,k+m)$. Since $|k|\le S\le m$ and $m+S<r$, their overlaps with
$P_-,P_+$ have lengths $m-\max(k,0)$ and $m+\min(k,0)$, respectively.
The omitted $|k|$ steps cost at most $K_0|k|$ in log norm.
Applying~\eqref{eq116} to the overlaps and to cuts $P_\pm=W_2W_1$ gives
\begin{gather*}
 \min(\log\|U\|,\log\|P\|)\ge\chi(m-|k|)-CS-K_0|k|\ge\chi m-C'S,\\
 |W_1|=j\ (P_+)\ \Longrightarrow\
 \|z_j^+\|=\|W_2^{-1}z_{n_+}^+\|\le\|W_2\|/L_+\le e^{CS}/\|W_1\|\le e^{C'S-\chi j},\\
 |W_2|=j\ (P_-)\ \Longrightarrow\
 \|z_{-j}^-\|=\|W_1z_{-n_-}^-\|\le\|W_1\|/L_-\le e^{CS}/\|W_2\|\le e^{C'S-\chi j}.
\end{gather*}

Consider a zero of $g_{K,I}$ with $|E-E_0|\le h_S$ for the original
family or $|E-E_0|\le H_S$ for the approximant.
Choose signs so that $z_0^-=z_0^+$, proving~\eqref{decayinit}.
For $F=U,P^{-1}$ we compare $s(F)$ with the same line $\R z_k$, using
$Uz_k=z_{k+m}$ and $P^{-1}z_k=z_{k-m}$.
As $m-|k|\le|k\pm m|\le m+|k|<r$ and $\|z_k\|\ge e^{-K_0|k|}$,
\[
 |\sin(\arg z_k-s(F))|\le\frac{\|Fz_k\|}{\|F\|\|z_k\|}
 \le\frac{e^{C'S+K_0|k|-\chi(m-|k|)}}{e^{\chi m-C'S}}
 \le e^{\bar C S-2\chi m}.
\]
The constants $C'$ and $\bar C$ in these estimates can be chosen
independently of $B$ and $A_*$. At a zero for $\widetilde V$
the lines $s(U),u(P)$ change by $\le\delta_S$ each on reverting to $V$.
In both cases the original products satisfy
\[
 d_\pi(s(U)-u(P))\le\pi e^{\bar C S-2\chi m}+2\delta_S\le C\delta_S,
 \qquad \min(\|U\|,\|P\|)\ge\delta_S^{-1}.
\]

We now apply Lemma~\ref{cut}\textup{(iii)}
to these products and compute $X_m$ for the original cocycle $A$
($A_{E,V}$ in Lemma~\ref{lemInitApprox}). Both products have length
$m\ge p$, and the energy radius in the lemma is at most
$C(\delta_S+\delta_S^2)\le C'\delta_S$. Since $|E-E_0|\le h_S$ and
$h_S+C'\delta_S<\dist(J_E,\partial J_E^+)$ for large $S$, the entire
interval lies in $J_E^+$. Thus for each $|k|\le S$ there are $i,j$ and
$E'$ with $|E'-E|\le C'\delta_S$ and $\Delta_{ij}(T^kx,E')\in\pi\Z$.
Since $|E'-E_0|\le|E-E_0|+C'\delta_S$, we obtain
\begin{equation}\label{translate}
 T^kx\in X_m(E_0,|E-E_0|+C\delta_S)\qquad (|k|\le S).
\end{equation}

\smallskip\noindent\emph{Choice of the endpoints of $K$.}
At $(x,E_0)$ with $x\in\partial I$, take $k=0$ and project $z_0^+$
and $z_0^-$ separately, since the lines may differ. As above,
\[
 d_\pi(s(P_+)-s(U))+d_\pi(u(P_-)-u(P))
 \le\frac\pi2\left(\frac{\|z_m^+\|}{\|U\|}
                      +\frac{\|z_{-m}^-\|}{\|P\|}\right)\le C\delta_S.
\]
By the triangle inequality and Lemma~\ref{cut}\textup{(iii)},
\[
 \begin{aligned}
 d_\pi(g_{K,I}(x,E_0))<2ch_S
 &\ \Longrightarrow\ d_\pi(s(U)-u(P))\le 2ch_S+C\delta_S\\
 &\ \Longrightarrow\ x\in X_m(E_0,2C'ch_S+C'\delta_S)\subset X_m(E_0,h_S)
 \end{aligned}
\]
for $2C'c<1$ and large $S$. The last set is independent of $K$.

Since $\bigcup_I\partial I\subset\bigcup_{|j|\le R_{\max}}T^j\partial K$,
for each parameter $b$ it suffices to exclude the set
\[
  F_\Omega=\bigcup_{\theta,\,\pm}\ \bigcup_{|j|\le e^{C S}}
  \{b\in\Omega:T^j(\pm b+\theta)\in X_m(E_0,h_S)\},
\]
where $\theta$ ranges over the shifts for $b$ and $C$ is the original
constant in~\eqref{eq116}. Each map $b\mapsto T^j(\pm b+\theta)$
preserves measure. By~\eqref{max} and~\eqref{c1eq4},
\[
 \begin{aligned}
 \mes F_\Omega
 &\le 2Ce^{CS}(2e^{CS}+1)\mes X_m(E_0,h_S)\\
  &\le 2C'e^{\bar C S}\Theta S h_S<e^{-CS}\le|\Omega| .
 \end{aligned}
\]

Choose each $b$ independently in $\Omega\setminus F_\Omega$.
For the original family, the bound on $\partial_Eg_{K,I}$ yields
\[
 \inf_{\substack{x\in\partial I\\|E-E_0|\le H_S}} d_\pi(g_{K,I}(x,E))
 \ge 2ch_S-e^{\bar C S}H_S\ge ch_S .
\]
For any $K$ with the endpoint bound $ch_S$ on this band, the hypotheses
on $\widetilde V$ allow a change of at most $\delta_S$ in each of the
two directions. Hence the corresponding infimum for $\widetilde V$
is at least $ch_S-2\delta_S\ge ch_S/2$.
For $C^1$ families we have $|\partial_xg_{K,I}|\le e^{\bar C S}$.
Thus, if $|E-E_0|\le H_S$ and $g_{K,I}(x,E)=0\bmod\pi$, then
\[
 \dist(x,\partial I)\ge(c/2)h_Se^{-\bar C S}>\ell_S .
\]

We use the same measure estimate on a single arc to bound $|\lambda'|$
from below and on disjoint arcs to count the critical points at $E_0$.
Here $g_K,\lambda$ refer to either the original $C^1$ family or
$A_{E,\widetilde V}$. For $0<h\le H_S$ take a finite union of intervals
\[
 F\subset\{x\in K:\exists\,E\in[E_0-h,E_0+h],\ g_K(x,E)=0\bmod\pi\}.
\]
By~\eqref{translate}, $\bigsqcup_{|k|\le S}T^k F\subset X_m(E_0,h+C\delta_S)$
even when $E$ depends on $x$. The translates are disjoint since $2S<r$,
and their number is $2\lfloor S\rfloor+1\ge S$. By~\eqref{max} and~\eqref{c1eq4},
\[
 \mes F\le S^{-1}\mes X_m(E_0,h+C\delta_S)\le2\Theta(h+C\delta_S).
\]
For the original $C_x^1C_E^2$ family,~\eqref{slopemod} implies
\[
 \omega_{\lambda'}(10\ell_S)\le
 C_0\omega(10\ell_S)+10e^{\bar C S}\ell_S+
 Ce^{-2\chi r+\bar C S}<\kappa.
\]
For $\widetilde V$, the bound $\omega_{\lambda'}(10\ell_S)<\kappa$
is the hypothesis of Lemma~\ref{lemInitApprox}\textup{(ii)}.
At a zero $(x_1,E_1)$ with $|E_1-E_0|\le\kappa\ell_S$,
$\dist(x_1,\partial I)>\ell_S$.
For $|x-x_1|\le\ell_S$ on the branch,
\[
 |\lambda(x)-E_0|\le|E_1-E_0|+M|x-x_1|\le(\kappa+M)\ell_S<H_S .
\]
At an earlier endpoint the bound $|\lambda'|\le M$ would ensure a limit,
and $\partial_Eg_K\ge c_0$ would extend the branch past it.

If $|\lambda'(x_1)|\le2\kappa$, then $|\lambda'|<3\kappa$ on the arc
$F=x_1+[-\ell_S,\ell_S]$. Thus $|\lambda(x)-E_0|\le4\kappa\ell_S$ on $F$.
The measure bound with $h=4\kappa\ell_S$ would force
\[
  2\ell_S\le2\Theta(4\kappa\ell_S+C\delta_S)\le(8/100+o(1))\ell_S,
\]
a contradiction since $\delta_S/\ell_S\le e^{-S}$.

For $E_1=E_0$, the same modulus bound gives $|\lambda'|>\kappa$
on $[x_1-\ell_S,x_1+\ell_S]$, so $\lambda$ is strictly monotone there.
For each $x$ on this arc, the lift increases in $E$ with oscillation
$\le2e^{\bar C S}H_S<\pi$ on $[E_0-H_S,E_0+H_S]$. Hence
\[
 g_K(x,E_0)=0\bmod\pi
 \ \Longrightarrow\ g_{K,I}(x,E_0)=g_{K,I}(x,\lambda(x))
 \ \Longrightarrow\ \lambda(x)=E_0
 \ \Longrightarrow\ x=x_1 .
\]
This proves separation and finiteness. For the $d$ zeros take
$F=\bigsqcup_i(c_i(E_0)+[-\ell_S/4,\ell_S/4])$. There
$|\lambda(x)-E_0|\le M\ell_S/4$, so with $h=M\ell_S$,
\[
 d\ell_S/2\le2\Theta(M\ell_S+C\delta_S),\qquad
 d\le4\Theta(M+Ce^{-S})\le8\Theta M.
\]

\smallskip\noindent\emph{Bounds for {$g_K$} near and away from its zeros.}
Since $\dist(c_i(E_0),\partial I_i)>\ell_S>2\rho$,
$W_i\subset\Int I_i$. The $\ell_S$-separation within each atom makes the $W_i$ disjoint.
On $W_i$ the branch through $c_i(E_0)$ satisfies
$|\lambda(x)-E_0|\le M\rho<\kappa\ell_S$. Applying the estimate at
$(x_1,E_1)=(x,\lambda(x))$ gives $|\lambda'(x)|\ge2\kappa$.
Hence for $|E-E_0|<\kappa\rho/16$,
\begin{gather*}
 |\partial_xg_K(x,\lambda(x))|=|\lambda'(x)|\partial_Eg_K(x,\lambda(x))
 \ge2c_0\kappa,\\
 \sum_{j=0}^1|\partial_x^jg_K(x,E)-\partial_x^jg_K(x,\lambda(x))|
 \le Ce^{\bar C S}(M+1)\rho=o(\kappa).
\end{gather*}
Thus $|\cos g_K(x,E)|\ge1/2$ and $|\partial_x\sin g_K(x,E)|\ge c_0\kappa/2$.
As $\lambda(W_i)\supset E_0+[-2\kappa\rho,2\kappa\rho]$, the unique
zero $c_i(E)=(\lambda|_{W_i})^{-1}(E)$ satisfies
$|c_i(E)-c_i(E_0)|\le|E-E_0|/(2\kappa)<\rho/32$.

Conversely, take $x$ in any atom $I$ and $|E-E_0|<\kappa\rho/16$.
For $0<c<c_0/(4\pi)$,
\[
 |\sin g_K(x,E)|<c\kappa\rho\quad\Longrightarrow\quad
 d_\pi(g_K(x,E))\le(\pi/2)|\sin g_K(x,E)|<c_0\kappa\rho/8 .
\]
Since $\partial_Eg_{K,I}\ge c_0$, there is an $E'$ with
\[
 g_K(x,E')=0\bmod\pi,\quad |E'-E|\le\kappa\rho/8,\quad
 |E'-E_0|<\kappa\rho/4 .
\]
Along the continuation toward $E_0$ we have
\[
 |\partial_xg_K|\ge2c_0\kappa,\qquad |dx/dE|\le1/(2\kappa),
 \qquad \dist(x,\partial I)\ge\ell_S.
\]
Every limiting zero is simple and interior, so continuation reaches
$E_0$. Thus $|x-c_i(E_0)|\le|E'-E_0|/(2\kappa)<\rho/8$ for some $i$.
This forces $x\in\Int V_i$ and rules out such small angles if $d=0$.
On $\partial I$,
\[
 |\sin g_{K,I}|\ge ch_S/\pi,\qquad
 e^{\chi r-\bar C S}\frac{ch_S}{\pi}
 \ge\frac c\pi e^{(\chi A_*-\bar C-B)S}>8 .
\]
By Lemma~\ref{lem40}, $\mathfrak s(K)=0$ throughout the interval.
\end{proof}

\Needspace{5.6\baselineskip}
\subsection[Choice of the initial return set and estimates on return times]{Choice of the initial return set and estimates on return times}\label{sec:return-choice}

{We choose $K$ so that on each return the exceptional phases
are confined to the ends of the orbit segment. This is possible
because a large growth deficit persists under short shifts.
Counting components at one growth threshold lets us cover the phases
below a lower threshold by translates of a bounded number of arcs.
We then choose a scale at which this construction and the
transversality estimate of Lemma~\ref{lemInitCharts} apply together.}

For the convergent denominators $(q_j)$ of $\alpha$ let
\[
 \beta(\alpha)=\limsup_{j\to\infty}\frac{\log q_{j+1}}{q_j},
 \qquad \Delta_\alpha(U)=\min_{1\le n\le\lfloor U\rfloor}\|n\alpha\|_\T
 \quad(U\ge1).
\]
Write $q_\alpha(X)=\min\{q_j:q_j\ge X\}$ for $X\ge1$.
For a convergent $p/q$ and $x\in\T$, the points $x+jp/q$,
$0\le j<q$, form a grid of mesh $1/q$ since $p,q$ are coprime. Thus
\[
 \sup_{y\in\T}\min_{0\le j<q}d_\T(T^jx,y)
 \le\frac1{2q}+\max_{0\le j<q}j|\alpha-p/q|<\frac3{2q}.
\]
A \emph{self-resonance} up to time $P\ge1$ at tolerance $\rho>0$ means
$\min_{1\le k\le\lfloor P\rfloor}d_\T(T^kx,x)=\Delta_\alpha(P)\le\rho$ for any $x\in\T$.

Under reflection, $(\alpha,A(x,E),K)$ becomes $(-\alpha,A(-x,E),-K)$.
Since $-(y-j\alpha)=-y+j\alpha$, the reflected $n$-step product
at $y$ is $M_n(-y,E)$ in the original notation. At $y\in-K$
the two return times are $r_K^\pm(-y)$. Where both return products
have norm greater than one, {the reflected angle is} $g_K(-y,E)\bmod\pi$.
Reflection interchanges one-sided limits. An isolated zero $z$ of
$g_K(\cdot,E)$ in the interior of a return atom thus gives a zero at $-z$
with sign $-\sigma_K(z)$.
For every $y\in\T$, the reflected crossing count at $y$ is $N_{ij}(-y,F)$.
The change of variables $y\mapsto-y$ leaves $\mu_m$ and hence
$\mathcal M\mu_m$ unchanged.

For consecutive convergents $p_s/s,p_q/q$ with $s<q$, reflect if
necessary so that $s\alpha=p_s+\epsilon$, $q\alpha=p_q-\delta$,
$0<\delta<\epsilon$. Since $sp_q-qp_s=q\epsilon+s\delta=1$,
write any $(t,p)\in\Z^2$ as $a(s,p_s)+c(q,p_q)$ with $a,c\in\Z$.
For $0<t<q+s$ with $t\ne q$, we have $ac\le0$, $a\ne0$, so
$|t\alpha-p|=|a\epsilon-c\delta|=|a|\epsilon+|c|\delta\ge\epsilon$.
Equality at $(s,p_s)$ implies in either orientation
\[
 (q+s)^{-1}<\Delta_\alpha(U)=\|s\alpha\|_\T=\epsilon<q^{-1}
 \qquad(s\le U<q).
\]

\begin{lemma}\label{lemInitTower}
Use $s,q,\epsilon,\delta$ and the orientation fixed above.
Let $I=[b,b+\epsilon)$, $b\in\T$, with return time $r_I=r_I^+$, and let
$\pi_s:\T\to\R/(s^{-1}\Z)$ be the quotient map. We use circular
distance on the quotient. For $0\le y<\epsilon$,
\[
 \begin{gathered}
 \pi_s(T^t(b+y))=b+y+t\epsilon/s\bmod 1/s\qquad(t\in\Z),\\
 (r_I(b+y),T^{r_I(b+y)}(b+y)-b)
 =\begin{cases}
   (q,y-\delta),&\delta\le y<\epsilon,\\
   (q+s,y+\epsilon-\delta),&0\le y<\delta .
  \end{cases}
 \end{gathered}
\]
The return map is $y\mapsto y-\delta\bmod\epsilon$.
The levels $I,TI,\ldots,T^{q-1}I$ are pairwise disjoint. For $x\in I$,
$\{j\in\Z:-q<j<r_I(x),\ T^jx\in I\}=\{0\}$.
For a closed arc $A_i$ on the quotient circle with lift $[b+u,b+v]$,
$3\epsilon<u\le v<1/s-3\epsilon$, put
$J_{A_i}=[s(\lfloor u/\epsilon\rfloor-2),s(\lceil v/\epsilon\rceil+2))$.
For any two such arcs $A_i,A_j$,
\begin{gather*}
 \{0\le t<r_I(b+y):\pi_s(T^t(b+y))\in A_i\}\subset J_{A_i},\\
 |J_{A_i}|\le s((v-u)/\epsilon+6),\qquad
 \dist(J_{A_i},J_{A_j})\ge s(\dist(A_i,A_j)/\epsilon-6).
\end{gather*}
\end{lemma}

\begin{proof}
Projection eliminates $tp_s/s$ from $t\alpha$. For $0<t<q+s$, $t\ne q$,
$\|t\alpha\|_\T\ge\epsilon$ implies $I\cap T^tI=\varnothing$, including
equality since $I$ is half-open. The two remaining tests are
\[
 T^q(b+y)=b+y-\delta\in I\iff y\ge\delta,\qquad
 T^{q+s}(b+y)=b+y+\epsilon-\delta\in I\iff y<\delta .
\]
For $0\le t<q+s$, $0\le y+t\epsilon/s<1/s+2\epsilon-\delta$.
If $y+t\epsilon/s\ge1/s$, then $y+t\epsilon/s-1/s<2\epsilon<u$.
Thus a visit to $A_i$ requires
\[
 u\le y+t\epsilon/s\le v,\qquad s(u/\epsilon-1)<t\le sv/\epsilon .
\]
Both $su/\epsilon-\inf J_{A_i}$ and $\sup J_{A_i}-sv/\epsilon$
belong to $[2s,3s)$. The bounds follow since distances between lifts
dominate circular distances.
\end{proof}

For $t\in\N$ fix a dyadic rational $c_t$ with
$0<c_t\le\varepsilon 2^{-4t}/(300K_0)$.
For $n\in\N$, $E\in J_E$ and $h\in\R$ put
\[
 w_n=e^{-\varepsilon c_t n/600},\qquad
 \theta_0=\varepsilon/K_0,\qquad
 U_n(E,h)=\bigcup_{d\in\{n,2n\}}\{x:u_d(x,E)\le h\}.
\]
If $\beta(\alpha)=0$, let $\mathcal J_\alpha=\N$. Otherwise fix an
infinite $\mathcal J_\alpha\subset\N$ along which $q_{j+1}/q_j\to\infty$.
Such a subsequence exists by the definition of $\beta(\alpha)$.
We take $n=q_j$ with $j\in\mathcal J_\alpha$.

For $E\in J_E$ we shall use coverings of $U_n(E,L(E)-4\varepsilon)$
by translates $T^k\overline B_\T(\xi_i,w_n)$ with $|k|\le\theta_0n$
and distinct centers $\xi_1,\ldots,\xi_J\in\T$. The centers locate possible
losses of growth. They need not be critical points of the {return set} $K$
we construct, for which the critical point equation is $g_K=0\bmod\pi$.

For each $J\in\N$ with $J\le2^{4t+2}/\theta_0$ choose $R\gg1$ and
$1\ll\mathcal C_0<\cdots<\mathcal C_{J^2+1}$ independently of $n,E,h$
and the centers, with each $\mathcal C_{i+1}$ large in terms of
$\mathcal C_i,J$ and the fixed data.
If $\beta(\alpha)>0$, take $(s,q)=(q_j,q_{j+1})$.
If $\beta(\alpha)=0$, set $\rho_l=(8J)^{J-l}w_n$
for $0\le l\le J$ and put
\[
 Q_n=q_\alpha(1/w_n),\quad
 S_n=\lceil n+\log Q_n\rceil,\quad
 U=\lceil2J\mathcal C_{J^2+1}S_n\rceil .
\]
There are two cases.
\begin{enumerate}[\upshape (i)]
\item \emph{Self-resonance.} If $\beta(\alpha)>0$, or if
$\beta(\alpha)=0$ and $\Delta_\alpha(U)\le2\rho_0$, we apply
Lemma~\ref{lemInitTower}. In the latter case $s=q_k\le U<q_{k+1}=q$.
\item \emph{Possible resonances between distinct centers.}
Suppose $\beta(\alpha)=0$ and $\Delta_\alpha(U)>2\rho_0$.
For distinct $a,b\in\{1,\ldots,J\}$, draw a directed edge with label $k$
\[
 \xi_a\xrightarrow{k}\xi_b\quad\Longleftrightarrow\quad
 k\in\Z,\quad |k|\le\mathcal C_{J^2+1}S_n,\quad d_\T(T^k\xi_a,\xi_b)\le\rho_0 .
\]
This includes $k=0$, and the reverse edge has label $-k$.
\end{enumerate}

Let $\mathcal N_t$ consist of the integer triples $\nu=(J,1,l)$,
$0\le l<J$, and $\nu=(J,2,i)$, $0\le i\le J^2$, for all
$1\le J\le2^{4t+2}/\theta_0$.
With $\epsilon=\|s\alpha\|_\T$ in case \textup{(i)}, put
\[
 S_{n,\nu}=\begin{cases}
  \lceil R^ls(1+w_n/\epsilon)\rceil,&\nu=(J,1,l)\text{ in case (i)},\\
  S_n,&\nu=(J,2,i)\text{ in case (ii)},\\
  n,&\text{otherwise}.
 \end{cases}
\]
Thus all $S_{n,\nu}\ge n$ are fixed before choosing $E,h$ or the centers.

\begin{lemma}\label{lemInitSections}
Fix $t\in\N$, $E_0\in J_E\setminus\UH$ with $L_0=L(E_0)\ge\ell$
and $a_*\in(L_0-2\varepsilon,L_0-\varepsilon)$.
Take $n=q_j$, $j\in\mathcal J_\alpha$, sufficiently large in terms of
$E_0,t$ and the constants already fixed for all allowed $J$, namely
$R,\mathcal C_0,\ldots,\mathcal C_{J^2+1}$.
Assume
\[
 N_n(E_0,a_*)+N_{2n}(E_0,a_*)<2^{4t-2}n,\qquad
 \mes U_n(E_0,a_*)\le w_n .
\]
\begin{enumerate}[\upshape (a)]
\item There exist $1\le J\le2^{4t+2}/\theta_0$ and distinct $\xi_1,\dots,\xi_J\in\T$ such that
\begin{equation}\label{eq113}
 U_n(E_0,L_0-4\varepsilon)
 \subset\bigcup_{i=1}^J\ \bigcup_{|k|\le\theta_0n}
    T^k\overline B_\T(\xi_i,w_n).
\end{equation}
\item For some $\nu=(J,1,l)$ in case (i) or $\nu=(J,2,i)$ in case (ii),
there are {return sets} $K$ at $S=S_{n,\nu}$ whose endpoints vary as
specified before~\eqref{eq116}. At $E_0$, uniformly in those parameters,
\eqref{eq116} holds, $\|B_K^\pm\|\ge e^{\chi r_K^\pm/2}$ and
\begin{gather*}
 r\ge RS,\quad \log(R_{\max}+2)\le CS,\quad
 \Gamma=4J+5\qquad\text{in case (i)},\\
 r>\mathcal C_{i+1}S,\quad R_{\max}\le e^S,\quad
 \Gamma=4+2J(\mathcal C_i+1)\qquad\text{in case (ii)}.
\end{gather*}
The loss and endpoint constants are uniform in $E_0$ and $a_*$.
They are independent of $R$ in case (i) and of all
$\mathcal C_j$ with $j>i$ in case (ii).
\item Fix $B,A_*$ as specified before~\eqref{c1eq4}, with
$\mathcal C_{i+1}>A_*+3$ in case (ii). Then
$\Delta_\alpha(2\lceil A_*S\rceil)>\ell_S$ for all sufficiently large
$n$, where the lower bound on $n$ may also depend on $B$ and $A_*$.
\end{enumerate}
\end{lemma}

\begin{proof}
Write $\mathcal B_n=U_n(E_0,L_0-4\varepsilon)$ and abbreviate
$U_n(E_0,a_*)$ and $N_d(E_0,a_*)$ to $U_n$ and $N_d$.
Choose $m_0$ by subadditivity so that
$\int_\T u_{m_0}(x,E_0)\,dx<L_0+\varepsilon/2$. For $0\le k<m_0$ write
$n=k+b_km_0+s_k$, $0\le s_k<m_0$. For $n\ge2m_0$,
\[
 nu_n(x,E_0)\le (k+s_k)K_0+m_0\sum_{j=0}^{b_k-1}u_{m_0}(T^{k+jm_0}x,E_0).
\]
Averaging over $k$ counts each start in $[0,n-m_0]$ once. As $u_{m_0}\ge0$,
\[
 \sup_x u_n(x,E_0)
 \le\frac{2m_0K_0}n+\sup_x\frac1n\sum_{j=0}^{n-1}u_{m_0}(T^jx,E_0)
 <L_0+\varepsilon
\]
for large $n$ by unique ergodicity. If $\mathcal B_n=\varnothing$,
keep $n$ fixed and write $N=bn+r_0$ with $0\le r_0<n$.
Taking $W=M=M_N$, $h=r_0$ and $\gamma_0=L_0$ in~\eqref{eq66} gives
\[
 \inf_x\|M_N(x,E_0)\|\ge e^{-2Cn}e^{\chi N}\qquad(N\ge1),
\]
contrary to $E_0\notin\UH$~\cite[Corollary~1]{ZhangUH}.

Since $U_n$ is closed and $\mes U_n\le w_n<1$, we can cut the circle
at a point outside $U_n$. Each component, even a singleton, has a left
endpoint in $\partial U_n$. These endpoints are distinct and
$\partial U_n\subset\{u_n(\cdot,E_0)=a_*\}\cup\{u_{2n}(\cdot,E_0)=a_*\}$.
Thus $U_n$ has at most $N_n+N_{2n}$ components, each of length at most $w_n$.
For $x\in\mathcal B_n$ take $d$ with $u_d(x,E_0)\le L_0-4\varepsilon$.
By $M_d(T^kx)=M_k(T^dx)M_d(x)M_k(x)^{-1}$ for $k\ge0$ and
the same identity starting at $T^kx$ for $k<0$,
\[
 d|u_d(T^kx,E_0)-u_d(x,E_0)|\le2K_0|k|\le\varepsilon n
 \qquad(|k|\le\theta_0n/2).
\]
Thus $u_d(T^kx,E_0)\le L_0-3\varepsilon<a_*$. For $h\in\Z$ with $0<|h|<n$,
the bound for $q=n$ gives $\|h\alpha\|_\T>1/(2n)>w_n$.
Hence $T^kx$, $|k|\le\theta_0n/2$, lie in distinct components of $U_n$.
Let $\mathcal I(x)$ consist of these components and choose
$\{\xi_1,\ldots,\xi_J\}\subset\mathcal B_n$ maximal with pairwise
disjoint $\mathcal I(\xi_i)$. Then
\[
 J\theta_0n/2\le J(2\lfloor\theta_0n/2\rfloor+1)
 \le N_n+N_{2n}<2^{4t-2}n .
\]
For $x\in\mathcal B_n$, maximality gives $\mathcal I(x)\cap\mathcal I(\xi_i)\ne\varnothing$
for some $i$. Thus for some $|p_1|,|p_2|\le\theta_0n/2$,
$d_\T(x,T^{p_2-p_1}\xi_i)=d_\T(T^{p_1}x,T^{p_2}\xi_i)\le w_n$,
proving~\eqref{eq113} since $|p_2-p_1|\le\theta_0n$.

\smallskip\noindent\emph{Case (i). Self-resonance.}
We enclose the possible visits to $\mathcal B_n$ in time intervals and
form $K$ from the levels at their left endpoints.
Work in the orientation of Lemma~\ref{lemInitTower}. We first
verify $n\le s$, $sw_n=o(1)$ and $q/s\to\infty$. For
$\beta(\alpha)>0$ these follow from $s=n$, $nw_n\to0$ and the choice of $\mathcal J_\alpha$.
Otherwise write $Q_n=q_{h+1}$. Since $q_h<1/w_n\le q_{h+1}$ and $h\to\infty$,
\[
 w_n\log Q_n\le\frac{\log q_{h+1}}{q_h}=o(1),\qquad
 Uw_n=O_{J,\mathcal C}(nw_n+w_n\log Q_n)=o(1).
\]
As $n$ is a convergent denominator below $U$, we have $n\le s\le U$.
Thus $sw_n=o(1)$ and $s\rho_0=O_J(Uw_n)=o(1)$. Now
$(q+s)^{-1}<\epsilon=\Delta_\alpha(U)\le2\rho_0$ forces
$q/s>1/(2s\rho_0)-1\to\infty$.

For the shifts in~\eqref{eq113},
\[
 |k|\le\theta_0 n\quad\Longrightarrow\quad
 \dist(k\alpha,s^{-1}\Z)\le |k|\epsilon/s\le\theta_0\epsilon .
\]

For $0\le l\le J$ join projected centers at distance $\le d_l=4R^l(w_n+\epsilon)$.
The partitions $\mathcal P_l$ into connected components coarsen as $l$
increases, with at most $J-1$ strict coarsenings.
Thus $\mathcal P_l=\mathcal P_{l+1}$ for some $l<J$.
Index the components of $\mathcal P_l$ by $1\le i\le v$.
In component $i$ the shorter arcs of a spanning tree and its vertices
form an arc $C_i$ (possibly a point), since
\[
 |C_i|\le(J-1)d_l\le4(J-1)R^l(w_n+1/q)=o(1/s).
\]
An intersection would place a center on another component's edge or
vertex, within $d_l$ of a center there. Thus the $C_i$ are disjoint.
Their endpoints are centers, so $\dist(C_i,C_j)>d_{l+1}$ for $i\ne j$.
Set $A_i=C_i+[-w_n-\theta_0\epsilon,w_n+\theta_0\epsilon]$.
Then $\pi_s(\mathcal B_n)\subset\bigcup_{i=1}^v A_i$, $v\le J$, and
\begin{gather*}
 |A_i|\le(4(J-1)R^l+2)(w_n+\epsilon)=o(1/s),\\
 \dist(A_i,A_j)\ge(4R^{l+1}-2)(w_n+\epsilon)\qquad(i\ne j).
\end{gather*}

Let $g$ be the length of the longest gap between the $A_i$ on the quotient circle.
For $S=\lceil R^ls(1+w_n/\epsilon)\rceil$ we have
\begin{gather*}
 g\ge\frac{1/s-\sum_i|A_i|}{v}\ge\frac1{2Js},\qquad
 1-s\epsilon<q\epsilon=1-s\delta<1,\\
 \frac S q\le \frac1q+R^l\left(\frac sq+\frac{sw_n}{q\epsilon}\right)=o(1).
\end{gather*}
Choose $b$ so that $I=[b,b+\epsilon)$ projects into the middle third
of this gap. Order the lifts $A_i$ in $[b,b+1/s]$ and put
$[a_i,b_i)=J_{A_i}$. Since $\dist(A_i,\{b,b+1/s\})\ge g/3>3\epsilon$
and $\pi_s(\mathcal B_n)\subset\bigcup_iA_i$, Lemma~\ref{lemInitTower}
implies for $x\in I$
\[
 \begin{gathered}
 \{0\le j<r_I(x):T^jx\in\mathcal B_n\}\subset\bigcup_{i=1}^v[a_i,b_i),\\
 0<a_i<b_i<q,\qquad b_i-a_i\le s(|A_i|/\epsilon+6)\le(4J+4)S,\\
 \begin{aligned}
 a_{i+1}-b_i&\ge s(\dist(A_i,A_{i+1})/\epsilon-6)\\
             &\ge(4R-8)R^ls(1+w_n/\epsilon)\ge RS\qquad(i<v),
 \end{aligned}\\
 \begin{aligned}
 q+a_1-b_v&\ge sg/\epsilon-s\delta/\epsilon-6s\\
           &\ge1/(2J\epsilon)-7s\ge q/(4J)>RS.
 \end{aligned}
 \end{gathered}
\]
Indeed $sg/(3\epsilon)>4s$ implies
$b_v\le q+s\delta/\epsilon-sg/(3\epsilon)+3s<q$.
The bound for $i<v$ uses $R\ge4$ and $S\le2R^ls(1+w_n/\epsilon)$.
For $q+a_1-b_v$ we use $(\inf A_1-b)+(b+1/s-\sup A_v)=g$, even for $v=1$,
together with $q\epsilon<1$ and $s/q,S/q\to0$.

Since $\epsilon=o(g)$, vary $b$ over length $\epsilon$ in the middle third.
Each floor or ceiling in $a_i,b_i$ has argument $(c-b)/\epsilon$ for a
fixed arc endpoint $c$, hence at most one jump. At most $2v$ jumps
leave an open interval $\Omega$ of length at least $\epsilon/(2v+1)$
on which the times are fixed. For $b\in\Omega$ put
\[
 K=\bigcup_{i=1}^v T^{a_i}I
=\bigsqcup_{i=1}^v[b+a_i\alpha,b+a_i\alpha+\epsilon).
\]

The levels of $K$ are disjoint since $0<a_1<\cdots<a_v<q$.
For $0\le y<\epsilon$ we have
\[
 r_K^+(T^{a_i}(b+y))=
 \begin{cases}
 a_{i+1}-a_i,&i<v,\\
 q+a_1-a_v+s\mathbf1_{[0,\delta)}(y),&i=v .
 \end{cases}
\]
Indeed, for $x=b+y$, $0\le t<r_I(x)+a_1$ and $T^tx\in T^{a_i}I$
imply $-q<t-a_i<r_I(x)$, hence $t=a_i$ by Lemma~\ref{lemInitTower}.
After the visit at $a_v$, the next visit to $K$ occurs at time $r_I(x)+a_1$.
Since $r_I\ge q>a_1$ on $I$ and every $[a_i,b_i)$ starts at or after
$a_1$, the orbit of $b+(y-\delta\bmod\epsilon)\in I$ avoids $\mathcal B_n$
for $0\le j<a_1$. The forward and backward first return maps on $K$
are inverse to each other, {since there is no intervening return to $K$}. Thus
$r_K^-(T^{r_K^+(x)}x)=r_K^+(x)$ for $x\in K$, and the two return times
have the same range. In particular,
\[
 R_{\max}\le q+s,\qquad
 \{0\le j<r_K^+(x):T^jx\in\mathcal B_n\}\subset[0,(4J+4)S)\quad(x\in K).
\]
Since $q\epsilon<1$, $s<q$ and $\log t\le t$ for $t>0$, we have
\begin{equation}\label{eq115}
 S\ge s(1+w_nq),\qquad
 \log(q+s+2)\le\log4+\log(1/w_n)+w_nq\le CS.
\end{equation}
Here $\log(1/w_n)=O(n)$, $n\le S$ and $w_nq\le S$.
Also $|\Omega|\ge\epsilon/(2v+1)>1/((2v+1)(q+s))\ge e^{-C'S}$.
The constants in both estimates are independent of $R$ and are
included in $C$ before fixing $\bar C$.

\smallskip\noindent\emph{Case (ii). Grouping centers by resonance.}
Two labels $k_1,k_2$ on an ordered pair must coincide since
\[
 |k_1-k_2|\le U,\qquad
 \|(k_1-k_2)\alpha\|_\T\le2\rho_0<\Delta_\alpha(U).
\]
Reversal negates $k$, so $\#\{|k|:\xi_a\xrightarrow{k}\xi_b,\ a\ne b\}
\le\binom J2<J^2+1$. Fix $0\le i\le J^2$ with no $|k|$ in
$(P,Q]=(\mathcal C_i S_n,\mathcal C_{i+1} S_n]$.
For $0\le l\le J$ let $\mathcal P_l$ consist of the connected components
for edges with $|k|\le P$, $d_\T(T^k\xi_a,\xi_b)\le\rho_l$.
These partitions refine as $l$ increases, with at most $J-1$ strict
refinements. Thus $\mathcal P_l=\mathcal P_{l+1}$ for some $l<J$.

In each component $D$ at $\rho_{l+1}$ take a spanning tree rooted at
$\xi_D$. For the path $\xi_D=\xi_{a_0}\xrightarrow{k_1}\cdots
\xrightarrow{k_h}\xi_{a_h}=\xi_a$ put $t_a=\sum_{j=1}^h k_j$.
Since $T$ is an isometry,
\[
 |t_a|\le hP\le(J-1)P,\qquad
 d_\T(T^{-t_a}\xi_a,\xi_D)\le\sum_{j=1}^h
 d_\T(T^{k_j}\xi_{a_{j-1}},\xi_{a_j})\le(J-1)\rho_{l+1}.
\]
Let $a_D,b_D$ vary independently in $\Omega=[\rho_l/4,3\rho_l/8]$.
Then $|\Omega|=\rho_l/8=J\rho_{l+1}\ge w_n\ge Q_n^{-1}\ge e^{-S_n}$. We take
$I_D=[\xi_D-a_D,\xi_D+b_D)$ and $K=\bigcup_D I_D$.
For $|k|\le Q$ we have
\[
 T^k I_D\cap I_{D'}\ne\varnothing
  \ \Longrightarrow\ d_\T(T^k\xi_D,\xi_{D'})\le3\rho_l/4<\rho_l
  \ \Longrightarrow\ D=D',\quad k=0 .
\]
If $D\ne D'$, the resulting edge has $|k|\le P$ by the choice of $(P,Q]$,
contradicting $\mathcal P_l=\mathcal P_{l+1}$. For $D=D'$ use
$\Delta_\alpha(U)>2\rho_0>\rho_l$. Thus $r>Q$.
Since $3/(2Q_n)\le3w_n/2<\rho_l/4$ and $|I_D|\ge\rho_l/2$, the grid estimate
at $Tx$ and $T^{-Q_n}x$ shows that $T^jx\in I_D$ for some $j\in[1,Q_n]$
and some $j\in[-Q_n,-1]$. Hence $R_{\max}\le Q_n\le e^{S_n}$. Finally
$(J-1)\rho_{l+1}+w_n\le\rho_l/8<\rho_l/4$ implies
$\overline B_\T(\xi_a,w_n)\subset T^{t_a}I_D$, so by~\eqref{eq113},
$\mathcal B_n\subset\bigcup_{|j|\le\theta_0n+(J-1)P}T^jK$.

\smallskip\noindent\emph{Growth of return products.}
As $B_K^-(T^{r_K^+(x)}x)=B_K^+(x)$, consider a forward return.
In case (ii) put $d_*=\theta_0n+(J-1)P$. For $x\in K$, $0\le j<r_K^+(x)$,
\[
 T^jx\in\mathcal B_n\ \Longrightarrow\
 T^{j-k}x\in K\ \text{for some }|k|\le d_*
 \ \Longrightarrow\ \min(j,r_K^+(x)-j)\le d_* .
\]

Remove $\lfloor d_*\rfloor+1$ steps at each end in case (ii) or
the first $(4J+4)S$ steps in case (i). Split the rest into
$n$-blocks $B_1,\ldots,B_b$ in time order. Write $E_-,E_+$ for the
products at the two ends, including the remainder in $E_+$. Since
$2(\lfloor d_*\rfloor+1)+n\le(4+2J(\mathcal C_i+1))S_n$ in case (ii)
and $n\le S$ in both cases,
\[
 B_K^\pm=E_+B_b\cdots B_1E_-,\qquad |B_j|=n,\quad |E_-|+|E_+|\le\Gamma S,
\]
provided $r>\Gamma S+n$, as verified below. Each block starts outside
$\mathcal B_n=U_n(E_0,L_0-4\varepsilon)$, which tests both $n$ and $2n$.
Together with $\sup_x u_n(x,E_0)<L_0+\varepsilon$, this implies
\[
 e^{(L_0-4\varepsilon)n}\le\|B_j\|\le e^{(L_0+\varepsilon)n},
 \qquad \|B_{j+1}B_j\|\ge e^{2(L_0-4\varepsilon)n}.
\]

Use Lemma~\ref{lem18} with $\gamma_0=L_0\in[\ell,K_0]$ and $h=\Gamma S$.
Since $h+n\le2\Gamma S$ and $L_0-20\varepsilon\ge\chi$, take the common
$C$ in~\eqref{eq116} large enough to cover twice the uniform loss
constant in~\eqref{eq66}, the endpoint and return time estimates above,
and $\|\partial_E A\|_\infty$ uniformly over the family and its approximants.
This choice is independent of $R$ in case (i) and of all $\mathcal C_j$
with $j>i$ in case (ii). Require
\begin{gather*}
 R>\max\{\Gamma+1,2C\Gamma/\chi\}\qquad\text{in case (i)},\\
 \mathcal C_{i+1}>\max\{\Gamma+1,2C\Gamma/\chi\}\qquad\text{in case (ii)}.
\end{gather*}
Then $r>(\Gamma+1)S\ge\Gamma S+n$, so the decomposition is valid
and~\eqref{eq66} gives~\eqref{eq116} for every subproduct.
For the full returns,
\[
 \log\|B_K^\pm\|\ge\chi r_K^\pm-C\Gamma S\ge\tfrac12\chi r_K^\pm .
\]
All bounds extend to the one-sided limits with times fixed.

For $m=\lceil A_*S\rceil$ we have, by cases,
\begin{gather*}
 \text{(i)}\qquad 2m\le2(A_*+1)S=o(q),\qquad
 \Delta_\alpha(2m)\ge\epsilon>(q+s)^{-1}>\ell_S,\\
 \text{(ii)}\qquad 2m\le 2(A_*+1)S_n<2\mathcal C_{i+1}S_n\le U,\qquad
 \Delta_\alpha(2m)\ge\Delta_\alpha(U)>2\rho_0>\ell_S .
\end{gather*}
Here we used~\eqref{eq115}, $B>5\bar C$ and $\mathcal C_{i+1}>A_*+3$.
\end{proof}

\smallskip\noindent\emph{Initial scales for almost every parameter.}
{The return set in Lemma~\ref{lemInitSections} depends on the
index $\nu$ selected by the construction. We must therefore control
the maximal function at every candidate length before choosing $\nu$.}
{For fixed $t$ we suppress $t$ in $\nu$.} At $S=S_{n,\nu}$ take
$(\bar C,B,A_*)=(\bar C_\nu,B_\nu,A_\nu)$ as before Lemma~\ref{lemInitCharts},
so $B_\nu>5\bar C_\nu$, $A_\nu\ge p$,
$\chi A_\nu>4B_\nu+\bar C_\nu+1$. For $\Theta_\nu\ge1$ put
\begin{gather*}
 \kappa_\nu=(100\Theta_\nu)^{-1},\quad
 m_{n,\nu}=\lceil A_\nu S_{n,\nu}\rceil,\quad
 D_\nu\in2\N,\quad D_\nu>8\Theta_\nu M,\\
 B_{n,t}=\bigcup_{\nu\in\mathcal N_t}\{E:\mathcal M\mu_{m_{n,\nu}}(E)>\Theta_\nu S_{n,\nu}\}.
\end{gather*}
With $t,n,\nu$ fixed, we suppress the dependence of
$h_S,\ell_S,H_S,\delta_S$ on $\nu$.

\begin{lemma}\label{lemInitBC}
Given $\eta$ as in Proposition~\ref{init}, the constants
$R,\mathcal C_i,\bar C_\nu,B_\nu,A_\nu,\Theta_\nu,D_\nu,C_\nu$,
$C_\nu\ge1$, can be chosen for every $t\in\N$ independently of
$E_0,a_*$ and of the subsequence below.

Fix an infinite $\mathcal J'\subseteq\mathcal J_\alpha$.
For a.e.\ $E_0\in J_E\setminus\UH$ with $L(E_0)\ge\ell$ the
following hold, with the exceptional null set allowed to depend on $\mathcal J'$.
\begin{enumerate}[\upshape (i)]
\item There exist $a_*\in(L(E_0)-2\varepsilon,L(E_0)-\varepsilon)$
and $t\in\N$ such that for infinitely many $j\in\mathcal J'$, with $n=q_j$,
we have $E_0\notin B_{n,t}$ and the two inequalities in the hypotheses of
Lemma~\ref{lemInitSections} hold for these $t,n,E_0,a_*$.
\item For large such $n$ there are an index $\nu$ and {return sets} as in
Lemma~\ref{lemInitSections} satisfying~\eqref{eq116}.
With $S=S_{n,\nu}$ and $a=C_\nu S$ we have
$r/S>A_\nu+3$, $\Delta_\alpha(2m_{n,\nu})>\ell_S$ and
\[
 a\le\eta(D_\nu,\chi,\kappa_\nu)r,\quad
 \chi r\ge\bar C_\nu S,\quad e^a\ge\max\{e^{\bar C_\nu S},2M/(10\ell_S)\}.
\]
\item Since $E_0\notin B_{n,t}$, \eqref{c1eq4} holds with $\Theta=\Theta_\nu$.
Choose $K$ for the original family by
Lemma~\ref{lemInitCharts}\textup{(\ref{lemInitCharts-i})} and put
\[
 \rho=\frac{\kappa_\nu\ell_S}{16(M+1)},\qquad
 J_\nu=E_0+(-\kappa_\nu\rho/16,\kappa_\nu\rho/16).
\]
For $A\in C_x^1C_E^2$, $(K,J_\nu,\chi,a)$ is an induction stage.
For Lipschitz $V$ it is a common stage for all $\widetilde V$ satisfying
the approximation and slope hypotheses of Lemma~\ref{lemInitApprox}.
The points $c_i(E_0)$ and their neighborhoods may vary with $\widetilde V$.
\end{enumerate}
\end{lemma}

\begin{proof}
Fix $t$. {{\editcolor For each $\nu\in\mathcal N_t$ we first fix the bound
$D_\nu$ on the number of zeros, the slope bound $\kappa_\nu$ and the
coefficient $C_\nu$ in $a=C_\nu S$.} These choices leave us free to take
$R$ in case~(i) or $\mathcal C_{i+1}$ in case~(ii) large enough to
ensure $r/S>C_\nu/\eta(D_\nu,\chi,\kappa_\nu)$.}

For $\nu=(J,2,i)$ proceed in increasing order of $i$ at fixed $J$.
For $\beta(\alpha)=0$, Lemma~\ref{lemInitSections}\textup{(b)} gives
in case~\textup{(ii)}
\[
 \Gamma=4+2J(\mathcal C_i+1),\qquad
 \log(R_{\max}+2)\le S_n+\log 3,\qquad |\Omega|\ge e^{-CS_n},
\]
with $C$ independent of $\mathcal C_{i+1}$. Once $\mathcal C_i$ is fixed,
we can therefore choose $\bar C_\nu$ before $\mathcal C_{i+1}$.
For $\beta(\alpha)>0$ these indices are unused, so take $\bar C_\nu\ge1$.
For either type of index $\nu$, once $B_\nu$ and $A_\nu$ are fixed, choose $\Theta_\nu$ with
$C(A_\nu+1)/\Theta_\nu\le2^{-4t}/\#\mathcal N_t$ for $C$ in~\eqref{max},
then $\kappa_\nu,D_\nu$ as above.

To select $C_\nu$, use the conclusions of Lemma~\ref{lemInitCharts}
or~\ref{lemInitApprox} under their respective hypotheses. For $n\le S$
we have $\log(R_{\max}+2)\le C'S$ and by~\eqref{eq116},
\[
 \log\|W\|\ge\chi|W|-C'S,\qquad
 \log\left(\prod_{j=1}^{j_*+1}\|W_j\|/\|W\|\right)\le C'(j_*+1)S .
\]
At this index $C'$ is independent of $R$ in case~(i) and of
$\mathcal C_{i+1}$ in case~(ii). Choose
$C_\nu>\max\{C',4B_\nu\}$. For large $S$,
$a=C_\nu S$ and $\rho=\kappa_\nu e^{-4B_\nu S}/(16(M+1))$ satisfy
\[
 \begin{gathered}
 e^{-a}\le\kappa_\nu\rho\min\{1/16,c\},
  \qquad e^a\ge2M/(10\ell_S).
 \end{gathered}
\]
In local lifts take $(F_i,G_i)=(\sin g_K,\cos g_K)$. Since
$\kappa_\nu,\rho\le1$, the first inequality controls the margins,
the half-width of $J_\nu$, and the lower bounds for $|\sin g_K|$ off
$\bigcup_i\Int V_i$ and $|\partial_xF_i|$ on $W_i$.
The seminorms of $\log\|B_K^\pm\|$, $s(B_K^\pm)$ and $u(B_K^\pm)$
are each bounded by $e^{\bar C_\nu S}=o(e^a)$ since $C_\nu>4B_\nu>\bar C_\nu$.
The same exponential bound for the normalized products and $(F_i,G_i)$,
together with $\mathfrak s(K)=0$ and the preceding estimates,
verifies Definition~\ref{def1}.

With $\Gamma$ from Lemma~\ref{lemInitSections}\textup{(b)}, set
\[
 H_\nu=\max\left\{\Gamma+1,A_\nu+3,
             \frac{C_\nu}{\eta(D_\nu,\chi,\kappa_\nu)}\right\}.
\]
For each index used in the construction, the common $C$ in~\eqref{eq116}
satisfies $\bar C_\nu\ge(\Gamma+3)C$. Hence
\[
 \chi A_\nu>4B_\nu+\bar C_\nu+1>2\bar C_\nu>2C\Gamma,
\]
so $H_\nu$ also covers the threshold for the full returns.
In case~\textup{(i)}, $\Gamma=4J+5$ and
the endpoint and loss constants are independent of $R$, so we can fix
all $H_{(J,1,l)}$ before $R$. For Lemma~\ref{lemInitCharts} and
part~\textup{(ii)} we ensure $r/S>H_\nu$ by requiring
\[
 R>\max_{l<J}H_{(J,1,l)}\quad\text{in (i)},\qquad
 \mathcal C_{i+1}>\max\{\mathcal C_i,H_{(J,2,i)}\}\quad\text{in (ii)}.
\]
In (ii), $\Gamma=4+2J(\mathcal C_{i+1}+1)$ enters only at the next
index ($i<J^2$). Here
\[
 \frac ar=\frac{C_\nu}{r/S}<\frac{C_\nu}{H_\nu}
 \le\eta(D_\nu,\chi,\kappa_\nu).
\]
The arguments of $\eta$ are fixed, so no monotonicity is needed.
This fixes $U$ for $\beta(\alpha)=0$ and all $S_{n,\nu}$
before $\mathcal J'$ and $E_0$.

\smallskip\noindent\emph{Measure estimates for exceptional parameters.}
Since $m_{n,\nu}\ge p$, summing~\eqref{max} over $\nu\in\mathcal N_t$ yields
\[
 \mes B_{n,t}\le\sum_\nu\frac{C m_{n,\nu}}{\Theta_\nu S_{n,\nu}}
 \le\sum_\nu\frac{C(A_\nu+1)}{\Theta_\nu}\le2^{-4t}.
\]

Fix $\mathcal J'$ as in the statement. For each $t$ take a tail of
$\mathcal J'$ on which the preceding bound holds for $n=q_j$ and
$m'=\lfloor c_t n\rfloor\ge1$.

{{{For each denominator $n$ we test the variation of a shorter product,
the level counts at $n$ and $2n$, and the maximal function for every
candidate comparison length. All tests must succeed for the same $n$.} We therefore add their
normalized contributions before taking the lower limit in $j$.
A small sum for infinitely many $j$ gives all the estimates along
one subsequence with $t$ and $h$ fixed.}}

For $(E,h)\in J_E\times[\ell/2,K_0]$ put
\[
 F_{j,t}(E,h)=
 \frac{100\Var_\T\widetilde u_{m'}(\cdot,E)}{\varepsilon n}
 +\frac{N_n(E,h)+N_{2n}(E,h)}{2^{4t-2}n}+\mathbf1_{B_{n,t}}(E).
\]
By Lemma~\ref{variation} and measurability of $\mathcal M\mu_m$,
$F_{j,t}$ is nonnegative and Borel. Put
$F_t=\liminf_{j\in\mathcal J',\,j\to\infty}F_{j,t}$.
Using $m'\le c_t n$ and the bound on $\mes B_{n,t}$, we obtain
by Fatou's lemma
\[
 \iint F_t\,dh\,dE
 \le\liminf_{\substack{j\to\infty\\j\in\mathcal J'}}
      \iint F_{j,t}\,dh\,dE
 \le C(c_t/\varepsilon+2^{-4t})\le C'2^{-4t}
\]
with constants independent of $t$. Thus $\sum_t F_t(E,h)<\infty$
almost everywhere by Tonelli's theorem.
Since $L(E)=\inf_n\int_\T u_n(x,E)\,dx$ is Borel and $\UH$ open,
Fubini yields $F_t(E_0,h)\to0$ for a.e.\
$E_0\in J_E\setminus\UH$ with $L(E_0)\ge\ell$ and a.e.\
$h\in(L(E_0)-2\varepsilon,L(E_0)-\varepsilon)\subset[\ell/2,K_0]$.

Fix such an $E_0$ in the set $\mathcal G$ of Lemma~\ref{lem27}.
Choose $a_*\in(L(E_0)-2\varepsilon,L(E_0)-\varepsilon)$ with
$F_t(E_0,a_*)<1$ for all sufficiently large $t$. Fix one such $t$.
By the definition of the lower limit, $F_{j,t}(E_0,a_*)<1$ for
infinitely many $j\in\mathcal J'$. For each such $j$ we have
\[
 E_0\notin B_{n,t},\quad N_n(E_0,a_*)+N_{2n}(E_0,a_*)<2^{4t-2}n,\quad
 \Var_\T\widetilde u_{m'}(\cdot,E_0)<\varepsilon n/100.
\]
Since $3K_0c_t\le\varepsilon/100$ and $a_*<L(E_0)-\varepsilon$,
Lemma~\ref{lem27} with $(Q,d,c)=(n,\varepsilon,c_t)$ yields for large such $n$
\[
 \mes U_n(E_0,a_*)\le
 \sum_{r=1}^2\mes\{x:u_{rn}(x,E_0)<L(E_0)-\varepsilon\}
 \le 2e^{-\varepsilon c_tn/300}=2w_n^2\le w_n .
\]
For the index $\nu$ given by Lemma~\ref{lemInitSections}\textup{(b)},
the preceding choices give $r/S>H_\nu$.
Together with part~\textup{(c)} of that lemma, this proves \textup{(ii)}.
Since $E_0\notin B_{n,t}$, \eqref{c1eq4} holds, so choose $K$ by
Lemma~\ref{lemInitCharts}\textup{(\ref{lemInitCharts-i})} before smoothing.
The bounds used to choose $C_\nu$ now prove \textup{(iii)}.
\end{proof}

\begin{proof}[Proof of Proposition~\ref{init}]\leavevmode\phantomsection\label{pf:init}
Take $\mathcal J'=\mathcal J_\alpha$ in Lemma~\ref{lemInitBC}.
For a.e.\ $E_0\in J_E\setminus\UH$ with $L(E_0)\ge\ell$,
one $t$ works infinitely often. Since $\nu$ ranges over the finite set $\mathcal N_t$,
we may pass to a subsequence on which $\nu$ is fixed. Put $D=D_\nu$, $k=\kappa_\nu$.
For each $n$ in this subsequence take $\rho$ and $J=J_\nu$ as in
Lemma~\ref{lemInitBC}\textup{(iii)}.
By Lemmas~\ref{lemInitBC} and~\ref{lemInitCharts},
\[
 S=S_{n,\nu}\ge n,\quad r\to\infty,\quad a=C_\nu S\le\eta(D,\chi,k)r,
 \quad |J|=k\rho/8\to0,\quad d\le D .
\]
Since $k\rho/16<k\ell_S$, the slope bounds hold throughout $J$.
In~\eqref{slopemod}, $CR_{\max}K_1^3\le e^{\bar C_\nu S}\le e^a$ and
$\epsilon_1\le e^{-2\chi r+\bar C_\nu S}\le e^{-\chi r}$. Thus uniformly
at the critical points and on the inverse branches,
\[
 \partial_Eg_K\ge c_0,\quad k\le|\lambda'|\le M,\quad
 \omega_{\lambda'}(s)\le C_0\omega(s)+e^as+O(e^{-\chi r}).
\]
This proves~\eqref{mod} uniformly in the branch and in $s\ge0$.
Since $M,C_0,c_0$ are independent of $\ell,\varepsilon$, take
$\varepsilon=\ell/128$ for each rational $0<\ell\le1$.
Outside the union of the corresponding null sets, the result follows
for every $E_0\in J_E\setminus\UH$ with $L(E_0)>0$ by choosing $\ell\le L(E_0)$.
\end{proof}

\Needspace{5.6\baselineskip}
\section[Resonances and cancellation of norm growth in finite products]{Resonances and cancellation of norm growth in finite products}\label{secfinite}

{If the unstable direction of one block coincides with the stable
direction of the next, their norm growth can cancel. {When several such alignments
interact, we need to count the critical points of the full product.
Theorem~\ref{finite} gives the bound we need in Section~\ref{transfers}.
If two of the $d$ input branches meet with opposite slopes in one
product, we find a common energy interval on which the perturbed
products have at most $d-2$ critical points in total.}}

Fix $n\ge1$ and times $t_0<t_1<\cdots<t_n<t_{n+1}$ on the orbit
of $x\in\T$. {Write $\mathcal B_i$ for the successive blocks and $W$ for the product from $t_1$ to $t_n$. Thus}
\[
 \mathcal B_i=M_{t_{i+1}-t_i}(T^{t_i}x,E)\quad(0\le i\le n),\qquad
 W=\mathcal B_{n-1}\cdots\mathcal B_1=M_{t_n-t_1}(T^{t_1}x,E).
\]
For $n=1$ take $W=\Id$. Suppose $\|\mathcal B_0\|,\|\mathcal B_n\|>1$.
At fixed $E$, the critical points {of the product} are the phases $x$
{for which the incoming unstable direction is mapped to the outgoing
stable direction. This gives the \emph{matching equation}}
\[
 \arg\bigl(W e(u(\mathcal B_0))\bigr)=s(\mathcal B_n)\pmod\pi .
\]

\Needspace{5.6\baselineskip}
\subsection[Resonances with two and four angles]{{Resonances with two and four angles}}

{For $n=2$, suppose the phase derivatives of the two angles have opposite signs at a
common interior zero $(x_0,E_0)$. Then the matching equation has no solution near
$x_0$ for $E$ near $E_0$.} {{With four angles}, even when
{each of the pairs $(1,2)$ and $(3,4)$ gives two critical points},
the full product can have none.}

Suppose $L_i=\|\mathcal B_i\|>1$ for $1\le i<n$. At time $t_i$ the angle difference is
\[
 g_i(x,E)=s(\mathcal B_i)-u(\mathcal B_{i-1})\pmod\pi\qquad(1\le i\le n).
\]
{For a single angle the matching equation is $g_i=0\bmod\pi$. For this fixed
decomposition, the two critical points corresponding to $g_i$ and $g_j$, $i\ne j$, are
in \emph{exact resonance} if $g_i(x,E)=g_j(x,E)=0\bmod\pi$ for the same initial phase
$x$ and energy $E$.} Measuring angles at $t_i$
from $u(\mathcal B_{i-1})$, we have the singular value decomposition
\[
 R_{-u(\mathcal B_i)}\mathcal B_i R_{u(\mathcal B_{i-1})}
 =\pm D_{L_i}R_{\pi/2-g_i}\qquad(1\le i<n).
\]
For $n=2$, the rotation $R_{\pi/2-g_2}$ sends the target line to the
vertical. With $\ell=L_1$, the matching equation becomes
\[
 \big(R_{\pi/2-g_2}D_{\ell}R_{\pi/2-g_1}\big)_{11}
 = \ell\sin g_1\sin g_2-\ell^{-1}\cos g_1\cos g_2=0 .
\]
{Near a common zero $(x_0,E_0)$ in the interior this reads}
$\tan g_1\tan g_2=\ell^{-2}$. If
$(\partial_x g_1\partial_x g_2)(x_0,E_0)<0$, the tangents change sign
in opposite directions, so $\tan g_1\tan g_2\le0<\ell^{-2}$ at $E_0$
on a small closed interval about $x_0$. {By compactness and continuity of $g_i,\ell$,
$\tan g_1\tan g_2<\ell^{-2}$ persists there for nearby $E$.}

\begin{figure}[htbp]
\centering
\begin{tikzpicture}[x=2.96cm,y=2.22cm,>=stealth,font=\small]
\foreach \panel in {0,1}{
\begin{scope}[xshift=\panel*75mm]
\begin{scope}
\clip (-1.04,-1.08) rectangle (1.04,1.08);
\ifnum\panel=0
 \fill[slblue!8] (-1.04,-.25) rectangle (1.04,.25);
 \draw[black!48,densely dashed] (-1,-1)--(1,1) (-1,1)--(1,-1);
 \foreach \sg in {-1,1}{
 \draw[slblue,line width=.9pt] plot[domain=-1:1,samples=91]
       (\x,{\sg*sqrt(\x*\x+.0625)});
 }
\else
 \fill[slblue!8] (-1.04,-.05) rectangle (1.04,.05);
 \foreach \sg in {-1,1}{
 \foreach \side in {-1,1}{
 \draw[black!48,densely dashed] plot[domain=-1:1,samples=2]
       (\x,{\sg*(\x+\side*.55)});
 \draw[slblue,line width=.9pt] plot[domain=-1:1,samples=151]
       (\x,{\sg*sqrt(\x*\x+.3225+\side*sqrt(1.21*\x*\x+.0125))});
 }}
\fi
\end{scope}
\draw[->,thin] (-1.08,0)--(1.12,0) node[right] {$x$};
\draw[->,thin] (0,-1.1)--(0,1.17) node[above] {$E$};
\ifnum\panel=0
 \node[anchor=north] at (0,-1.17) {{Two angles}, $\ell^{-1}=1/4$};
\else
 \foreach \pos/\name in {-.55/{-b},.55/b}{
  \draw (\pos,-.025)--(\pos,.025);
  \node at (\pos,-.36) {$\name$};}
 \node[anchor=north] at (0,-1.17) {{Four angles}, $b=0.55$, $h=0.2$};
\fi
\end{scope}}
\end{tikzpicture}
\caption{Solid curves show where the full $(1,1)$ entry vanishes.
They avoid $|E|<\ell^{-1}$ (shaded, left) and $|E|<h/4$ (shaded, right).
{On the left, the dashed lines are the zeros of the individual angles
($u=0$, $v=0$). On the right, they solve the matching equations for
the two pairs of angles ($u=\pm b$, $v=\pm b$).}}\label{fig:matches}
\end{figure}
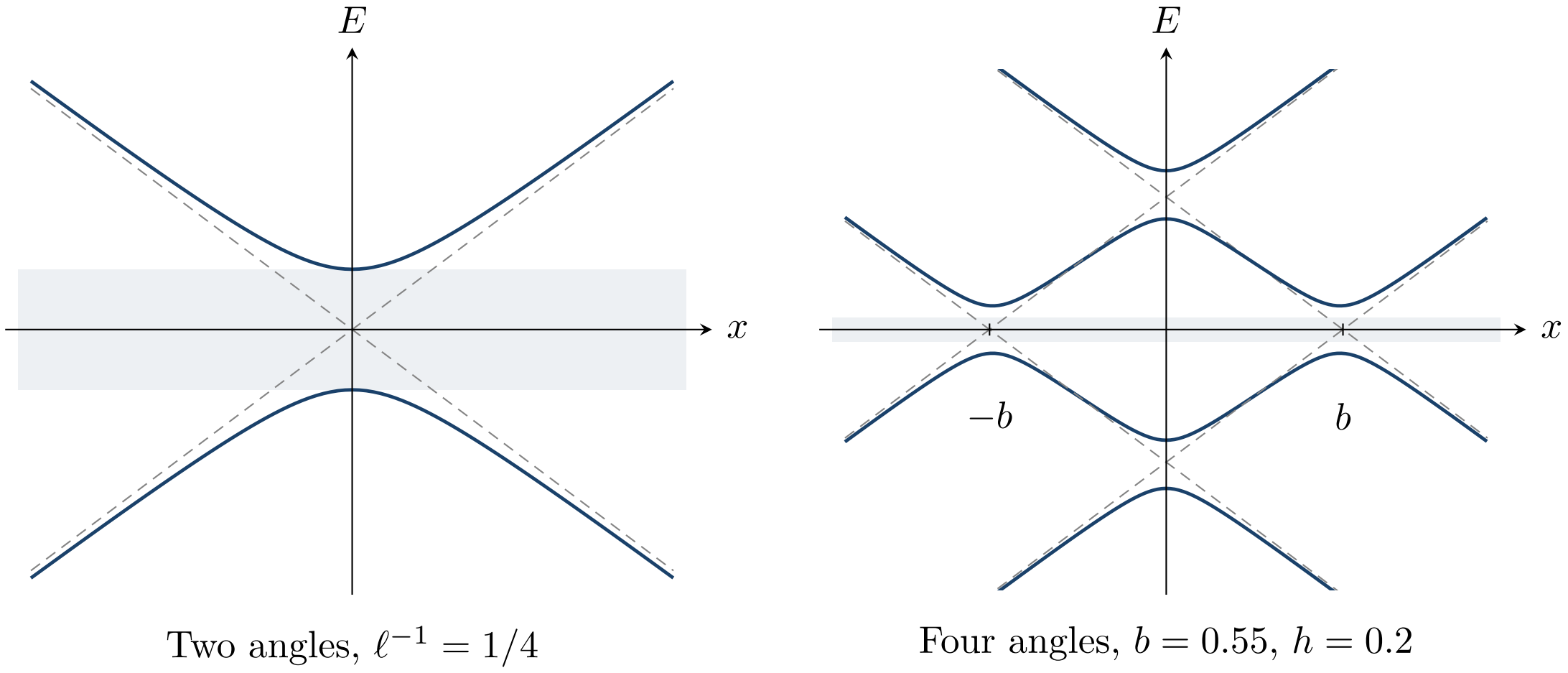

In Figure~\ref{fig:matches}, $x,E\in\R$. {For $n=2$, as in Section~\ref{outline5}, we take $\ell$ constant and}
$\tan g_1=u=E-x$, $\tan g_2=v=E+x$. {For $n=4$} take
$(\tan g_i)_{i=1}^4=(u,u,v,v)$ and $(L_i)_{i=1}^3=(1/b,1/w,1/b)$
with $0<b,w<1$. Put
\[
 X(t)=R_{\pi/2-\arctan t}
 =\frac1{\sqrt{1+t^2}}\begin{pmatrix}t&-1\\1&t\end{pmatrix},
 \qquad Y(t)=X(t)D_{1/b}X(t).
\]
{For the pairs $(g_1,g_2)$ and $(g_3,g_4)$} the matching equations are $Y(t)_{11}=0$
with $t=u,v$, respectively. Since
\[
 b(1+t^2)Y(t)=
 \begin{pmatrix}
 t^2-b^2&-(1+b^2)t\\
 (1+b^2)t&b^2t^2-1
 \end{pmatrix},
\]
their roots are $E\pm b$ and $-E\pm b$. At $E=0$ the pairs
share both roots $x=\pm b$ although $uv=-b^2\ne0$ there.
{For the full product} put $P=Y(v)D_{1/w}Y(u)$ and $h=w(1+b^2)$. Then
\[
 \begin{aligned}
 b^2w(1+u^2)(1+v^2)P_{11}
  &=(u^2-b^2)(v^2-b^2)-h^2uv\\
  &=\big(x^2-b^2-E^2+h^2/2\big)^2
       +b^2h^2-4b^2E^2-h^4/4 .
 \end{aligned}
\]
For $0<h\le b$ and $E\in J=[-h/4,h/4]$ we have
$b^2h^2-4b^2E^2-h^4/4\ge b^2h^2/2>0$. Thus $P_{11}>0$ while each
pair still has two roots spaced $2b$ apart. Here $|J|/(2b)=h/(4b)\to0$ as $w/b\to0$.

\subsection[The matching equation for a finite product]{{The matching equation for a finite product}}

{To count all the roots at once, we write the matching equation
as $\det\mathsf J=0$ for a symmetric tridiagonal matrix $\mathsf J$.
Its diagonal entries record individual crossings, with corrections
from neighboring angles. This form lets us study the loss of real
roots through the largest eigenvalue in the affine case.}

To separate the scales $L_i^{-1}$, introduce the matrices
($f,h,b\in\R$, $b\ne0$)
\[
 H_f=\begin{pmatrix}1&f\\0&1\end{pmatrix},\qquad
 K_b=\begin{pmatrix}0&-b\\1/b&0\end{pmatrix},\qquad
 U_h=\begin{pmatrix}1&0\\h&1\end{pmatrix}.
\]
For $n\ge2$ we rotate the target line to the vertical. Using
$R_{\pi/2}D_\ell=K_{1/\ell}$ and $R_{\pi/2}e_1=e_2$, we obtain
\[
 R_{-g_n}K_{1/L_{n-1}}R_{-g_{n-1}}\cdots K_{1/L_1}R_{-g_1}e_2\parallel e_2 .
\]
For $|g_i|<\pi/4$ put $c_i=\cos g_i>0$, $s_i=\sin g_i$ $(i\le n)$ and
$b_i=c_i/L_i$ $(i<n)$. Moving the lower shears past $K_b$ by
$U_hK_b=K_bH_{-b^2h}$ yields
\begin{gather*}
 R_{-g_i}=\diag(c_i^{-1},c_i)H_{s_ic_i}U_{-\tan g_i},\\
 U_{-\tan g_{i+1}} K_{1/L_i}\diag(c_i^{-1},c_i)
 = K_{b_i}H_{b_i^2\tan g_{i+1}},\qquad U_h e_2=e_2 .
\end{gather*}
For $f_n=s_nc_n$ and $f_i=s_ic_i+b_i^2\tan g_{i+1}$ $(i<n)$, write
\begin{equation}\label{acprod}
 P=H_{f_n}(K_{b_{n-1}}H_{f_{n-1}})\cdots (K_{b_1}H_{f_1}),\qquad
 B=e_1^{\mathsf T}Pe_2 .
\end{equation}
The remaining diagonal factor preserves the vertical. Thus $B=0$
is the matching equation, also for $n=1$ with $P=H_{f_1}$. For $n=2$,
$b_1B=f_1f_2-b_1^2=c_1^2c_2^2(\tan g_1\tan g_2-L_1^{-2})$.

A common zero $f_i=f_j=0$ with $(f_i)_x(f_j)_x<0$ in \emph{one}
product suffices to reduce the total count on a common interval for
\emph{all} products under the hypotheses below. For $n>2$ the terms
{$b_i^2\tan g_{i+1}$ can move the common zero of $f_i,f_j$ away
from that of $g_i,g_j$.}

Fix $E_0\in\R$, $h_0>0$, an integer $D\ge2$ and a finite family
of compact intervals $I_C\subset\R$ indexed by $C$.
For each $C$ take a product $P_C$ as in~\eqref{acprod} with $d_C\ge1$
factors $H_f$. Put
\[
 R_C=(E_0-h_0,E_0+h_0)\times I_C,\qquad
 B_C=(P_C)_{12},\qquad d=\sum_C d_C\le D .
\]
Suppress $C$ and write $n=d_C$. In coordinates $(E,x)$ allow
$f_i\in C^1(R_C)$ $(1\le i\le n)$ and $b_i\in C^1(R_C)$ $(1\le i<n)$. Take
$\dist(x,\varnothing)=+\infty$, $\max\varnothing=0$ for nonnegative
quantities, $|(E,x)|_1=|E|+|x|$ and the maximum norm for
$\nabla=(\partial_E,\partial_x)$. For $s\ge0$ put
\[
 \omega_{\nabla f}(s)=
 \max_{C,i}\sup_{\substack{u,v\in R_C\\|u-v|_1\le s}}
 \|\nabla f_i(u)-\nabla f_i(v)\|_\infty,\qquad
 \|\nabla b\|_\infty=\max_{C,i}\|\nabla b_i\|_{L^\infty(R_C)} .
\]

\begin{theorem}\label{acmain}
Let $0<\kappa\le1\le M$ and $\rho,\mu>0$. Suppose that on each $R_C$,
$|f_i|\le M$ and $\mu\le|b_i|\le M$ for the respective index ranges.
For every $i\le d_C$ assume there are $\sigma_i\in\{-1,1\}$ and $z_i\in I_C$ with
\[
 (f_i)_E,\ \sigma_i(f_i)_x\in[\kappa,M],\qquad
 f_i(E_0,z_i)=0,\qquad \dist(z_i,\partial I_C)\ge\rho.
\]
Suppose $z_i=z_j$ and $\sigma_i=-\sigma_j$ for some $i,j$ in one product. Put
\[
 Q=2+D+M+\kappa^{-1},\quad
 \tau=\max_{\substack{C,\,1\le i<d_C\\1\le j\le d_C}}|b_i(E_0,z_j)|,\quad
 Z_C(E)=\{x\in I_C:B_C(E,x)=0\}.
\]
There exists $A=A(D)\ge1$ such that if
\begin{equation}\label{acsmall}
 Q^A\tau<\min(1,h_0,\rho),\qquad
 \omega_{\nabla f}(Q^A\tau)+\|\nabla b\|_\infty<Q^{-A},
\end{equation}
then there is a common open interval $J$ with
$\overline J\subset(E_0-Q^A\tau,E_0+Q^A\tau)$ and $|J|\ge\delta:=(\mu/Q)^A$
on which the following hold.
\begin{enumerate}[\upshape (i)]
\item For each $C$ there are $r_C\in\N_0$ branches $x_j\in C^1(J)$ such that
\[
 Z_C(E)=\{x_j(E):1\le j\le r_C\}\quad(E\in J),\qquad
 \sum_C r_C\le d-2 .
\]
\item In each product, for $E\in J$,
\[
 Q^{-A}\le |x_j'|\le Q^A,\qquad
 \dist(x_j,\partial I_C)\ge\delta,\qquad |x_j-x_k|\ge\delta\quad(j\ne k).
\]
\item For each $E\in J$ and $x\in I_C$,
\[
 |\partial_x B_C(E,x_j)|\ge\delta,\qquad
 |B_C(E,x)|\ge\delta\min\{1,\dist(x,Z_C(E))\}.
\]
\end{enumerate}
\end{theorem}

The common interval need not contain $E_0$. On $(-1,1)\times[-1,1]$
let $f_1=E-x$, $f_2=f_3=E+x$ and $(b_1,b_2)=(w,b)$ for sufficiently
small $b>0$ and $0<w<b$.
At $E=E_0=0$ all three $f_i$ vanish at $x=0$, yet
\[
 wbB(0,x)=-x(x^2-b^2)-w^2x=x(b^2-w^2-x^2)
\]
has three distinct real zeros. Here~\eqref{acsmall} holds with
$D=3$, $M=2$, $\kappa=\rho=h_0=1$, $\mu=w$ and $\tau=b$.

Since $\|K_{b_i}\|\to\infty$ as $b_i\to0$ in~\eqref{acprod}, we count
zeros using the symmetric tridiagonal $n\times n$ matrix
$\mathsf J=\mathsf J(f,b)$ with diagonal $f_i$ and off-diagonal $-b_i$.
In computing $Pe_2$ let $q_i$ be the second coordinate before $H_{f_i}$.
With $q_1=1$,
$b_0q_0:=0$, $b_nq_{n+1}:=B$ we have
\[
 \binom{-b_{i-1}q_{i-1}}{q_i}
 \xrightarrow{H_{f_i}}\binom{b_iq_{i+1}}{q_i}
 \xrightarrow{K_{b_i}}\binom{-b_iq_i}{q_{i+1}},
\]
omitting the last arrow for $i=n$. Thus, with $q=(q_i)_{i=1}^n$
and the last coordinate vector $\mathbf e_n$ of $\R^n$,
\[
 \mathsf J q=B\mathbf e_n,\qquad
 v=Pe_2=(B,q_n)^{\mathsf T},\qquad
 \det\mathsf J=\Big(\prod_{i<n} b_i\Big)B .
\]
Since $q_1=1$, replacing the first column of $\mathsf J$ by
$\mathsf Jq=B\mathbf e_n$ preserves the determinant. Deleting row
$n$ and column $1$ leaves a lower triangular matrix with diagonal
entries $-b_i$, $i<n$. Expansion along the first column gives
$B(-1)^{n+1}\prod_{i<n}(-b_i)=B\prod_{i<n}b_i$,
with empty product $1$ for $n=1$.
The row with $|q_i|=\max_k|q_k|$ implies
\begin{equation}\label{acmax}
 \left(\min_i |f_i|-2\max_i|b_i|\right)\max_i |q_i|\le |B|.
\end{equation}
Differentiate $\mathsf Jq=B\mathbf e_n$ in either variable $\xi$.
Since $q^{\mathsf T}\mathsf J=B\mathbf e_n^{\mathsf T}$,
\begin{equation}\label{acang}
 \begin{aligned}
 -\|v\|^2\partial_\xi\arg v
 &=-\det(v,\partial_\xi v)=q_n\partial_\xi B-B\partial_\xi q_n\\
 &=q^{\mathsf T}(\partial_\xi\mathsf J)q
 =\sum_i(f_i)_\xi q_i^2-2\sum_{i<n}(b_i)_\xi q_iq_{i+1}.
 \end{aligned}
\end{equation}

For an eigenvector $u$ of $\mathsf J$ with eigenvalue $\lambda$, the recurrence
\[
 (f_i-\lambda)u_i=b_{i-1}u_{i-1}+b_iu_{i+1},\qquad
 b_0u_0=b_nu_{n+1}=0,
\]
determines $u$ from $u_1$ since $b_i\ne0$ for $1\le i<n$.
Thus $\dim\ker(\mathsf J-\lambda\Id)=1$ and, by symmetry,
$\partial_\lambda\det(\mathsf J-\lambda\Id)\ne0$.
By the implicit function theorem and the recurrence,
$\lambda,u\in C^1$ for $u_1=1$.

At $B=0$ the unique vanishing eigenvalue has $u=q$.
Multiplying $\partial_\xi(\mathsf Ju)=\partial_\xi(\lambda u)$ by
$q^{\mathsf T}$ and using $q^{\mathsf T}\mathsf J=0$ yields
\[
 \|q\|^2\partial_\xi\lambda=q^{\mathsf T}(\partial_\xi\mathsf J)q
 =q_n\partial_\xi B=-\|v\|^2\partial_\xi\arg v .
\]
Write $n_+$ for the positive eigenvalue count. On $I=[\xi_-,\xi_+]$
with $\mathsf J$ invertible at both ends and all zeros of $B$ simple,
\begin{equation}\label{acindex}
 \sum_{\xi\in I:B(\xi)=0}\sgn\big(-\partial_\xi\arg v\big)
 =n_+(\mathsf J(\xi_+))-n_+(\mathsf J(\xi_-)).
\end{equation}
Indeed, at a simple zero $v=(0,q_n)^{\mathsf T}\ne0$ and the eigenvalue
crosses with sign $\sgn\partial_\xi\lambda=\sgn(q_n\partial_\xi B)=\sgn(-\partial_\xi\arg v)$.
At either endpoint,
\[
 \min_i|f_i|>2\max_i|b_i|\quad\Longrightarrow\quad
 n_+(\mathsf J(f,b))=n_+(\mathsf J(f,0))=\#\{i:f_i>0\},
\]
since strict diagonal dominance keeps $\mathsf J(f,tb)$ invertible
for $0\le t\le1$.

We also need to separate the zeros of $B$ from one another and from the
endpoints, and to estimate how small $|B|$ can be away from its zeros.

For a lift $\theta=\arg v$ on $I$, suppose $R\ge1$, $0<\eta\le1$,
$|B|>\eta$ at both endpoints, $R^{-1}\le\|v\|\le R$ on $I$ and
$R^{-1}\le|\theta'|\le R$ wherever $|B|\le\eta$.
For $Z=\{\xi\in I:B(\xi)=0\}$ we have
\begin{equation}\label{acdist}
 \begin{gathered}
 \dist(z,\partial I\cup(Z\setminus\{z\}))\ge\eta/(2R^2)\qquad(z\in Z),\\
 |B(\xi)|\ge\frac{\eta}{2R^2}\min\{1,\dist(\xi,Z)\}\qquad(\xi\in I).
 \end{gathered}
\end{equation}
Put $\gamma=\eta/R\le1<\pi/2$ and $d=d_\pi(\theta-\pi/2)$.
On $\{d\le\gamma\}$ we have $|B|=\|v\|\sin d\le R\gamma=\eta$.
Each component $(a,b)$ of $\{d<\gamma\}$ has $[a,b]\subset\Int I$.
There $\theta$ is strictly monotone and stays within $\gamma$ of a
single $t\in\pi/2+\pi\Z$. Hence
$\{\theta(a),\theta(b)\}=\{t-\gamma,t+\gamma\}$ and $\theta(z)=t$
at a unique $z\in(a,b)$. In particular
\[
 \min(z-a,b-z)\ge\gamma/R,\qquad
 d(\xi)\ge|\xi-z|/R\quad(a<\xi<b).
\]
Thus $|B(\xi)|\ge2|\xi-z|/(\pi R^2)$ on each such component.
Outside their union $d\ge\gamma$, so $|B|\ge2\gamma/(\pi R)=2\eta/(\pi R^2)$.
Since $\eta\le1$ and $2/\pi>1/2$, this proves the asserted lower bound on $|B|$.

Throughout this section $C_D$ may increase but depends only on $D$.
We write $U=O_{C^1}(t)$ if $\|U\|_{C^1}\le C_Dt$.
If $\|f_i\|_{C^1},\|b_i\|_{C^1},\|b_i^{-1}\|_\infty\le L^{C_D}$
for $L\ge2$, then $\|U^{\pm1}\|_{C^1}\le L^{C_D}$ for $U=P$ or any
partial product. Apply the product rule to at most $2D$ factors using
$\partial_\xi(1/b_i)=-(b_i)_\xi/b_i^2$. In particular
$L^{-C_D}\le\|Pe_2\|\le L^{C_D}$ and $\|q_i\|_{C^1}\le L^{C_D}$.

\Needspace{5.6\baselineskip}
\subsection[Loss of real roots in the affine case]{{Loss of real roots in the affine case}}

{{For affine diagonal entries, we express the energy $e$ as an eigenvalue
of a symmetric tridiagonal matrix depending on the phase variable $z$.
If the phase coefficients have both signs, the largest eigenvalue
tends to $+\infty$ as $z\to\pm\infty$.} {Just below its minimum, the unperturbed
affine matching polynomial has a nonreal conjugate pair of phase roots.}}

Fix $L\ge(10D)^4$. Each block $P_a$ has the form~\eqref{acprod} with
$n=n_a\ge1$ and $\sum_a n_a=d\le D$. In each block take real constants
$p_i,a_i,c_i$ $(1\le i\le n)$ and $b_i$ $(1\le i<n)$.
For $(e,z)\in\R^2$ define
\begin{equation}\label{acaff}
 f_i=p_i e+a_i z+c_i,\qquad
 p_i,\ |a_i|\in[L^{-1/4},L^{1/4}],\quad |c_i|\le L^2,\quad
 1/(2L)\le b_i\le2 .
\end{equation}
On the rectangle $[-L^4,L^4]\times[-L^8,L^8]$ in $(e,z)$ we use
$\nabla=(\partial_e,\partial_z)$. Replacing $f_i,b_i$ by $C^1$ functions
$\widetilde f_i,\widetilde b_i$ with $\widetilde b_i$ nowhere zero defines $\widetilde P_a$.
Partition the blocks into nonempty ordered lists. In
$\mathcal L=(a(1),\ldots,a(\ell))$, insert $K_{w_j}$ after block
$a(j)$ for $j<\ell$, with $w_j(e,z)\ne0$ of class $C^1$. Thus
\[
 P_{\mathcal L}=\widetilde P_{a(\ell)}K_{w_{\ell-1}}\widetilde P_{a(\ell-1)}\cdots K_{w_1}\widetilde P_{a(1)},
 \qquad B_{\mathcal L}=(P_{\mathcal L})_{12}.
\]
For $\ell=1$, $P_{\mathcal L}=\widetilde P_{a(1)}$.
Within a list we omit the subscript $\mathcal L$.

{To preserve the bound of $d-2$ real roots under $C^1$ perturbations,
we avoid tangencies and close approaches of branches of opposite
slopes. At each remaining energy we deform the perturbed blocks to
affine blocks with small energy shifts chosen to separate their real
roots within each list. We then let the couplings between blocks tend
to zero in the tridiagonal determinant. Nearby branches have slopes
of the same sign, so the leading terms in the derivative estimate
cannot cancel. The real zeros of each determinant remain simple and
interior throughout the deformation, so their number is unchanged.}

\begin{lemma}\label{acmixed}
Suppose $\min_i a_i<0<\max_i a_i$ in one block. There exist
$A_1=A_1(D)>0$ and an open interval $J_0$ with
$\overline{J_0}\subset(-L^4,L^4)$ and $|J_0|\ge\eta:=L^{-A_1}$
with the following property. Assume the following bounds on
$|e|\le L^4$, $|z|\le L^8$, the first two in each block and the last
for each coupling between blocks.
\[
 \|\widetilde f_i-f_i\|_{C^1}<\eta\ (1\le i\le n),\quad
 \|\widetilde b_i-b_i\|_{C^1}<\eta\ (1\le i<n),\quad
 \|w\|_{C^1}<\eta.
\]
\begin{enumerate}[\upshape (i)]
\item For each $e\in J_0$,
\[
 \sum_{\mathcal L}\#\{z\in[-L^8,L^8]:B_{\mathcal L}(e,z)=0\}\le d-2 .
\]
At every such zero, $\partial_z B_{\mathcal L}\ne0$ and $\eta\le |dz/de|\le\eta^{-1}$.
\item Suppose $0<m\le1$ and $|w|\ge m$ for every intervening $K_w$. Put
$\delta=(m/L)^{2A_1}\le\eta$. For each list and each $e\in J_0$, let
$Z=\{z\in[-L^8,L^8]:B(e,z)=0\}$. Then
\begin{gather*}
 \dist(z_0,\{\pm L^8\}\cup(Z\setminus\{z_0\}))\ge\delta\quad(z_0\in Z),\\
 |B(e,z)|\ge\delta\min\{1,\dist(z,Z)\}\quad(|z|\le L^8).
\end{gather*}
\end{enumerate}
\end{lemma}

\begin{proof}
\emph{Loss of at least two real roots.}
To count roots in $z$, first solve for $e$. In each unperturbed block,
$\mathsf J_a=\mathsf J(f,b)$ has $\partial_e\mathsf J_a=\mathsf D_a=\diag(p_i)>0$.
Write
\[
 \mathsf H_a(z)=-\mathsf D_a^{-1/2}\mathsf J_a(0,z)\mathsf D_a^{-1/2},
 \qquad
 \mathsf J_a(e,z)=\mathsf D_a^{1/2}(e\Id-\mathsf H_a(z))\mathsf D_a^{1/2}.
\]
Write $n=n_a$ and suppress $a$ on the eigenvalues. Since $b_i/\sqrt{p_ip_{i+1}}\ne0$,
$\mathsf H_a$ has simple eigenvalues $h_1(z)<\cdots<h_n(z)$,
smooth by the implicit function theorem. We have
\[
 F_a(e,z)=\det\mathsf J_a(e,z)
 =\Big(\prod_i p_i\Big)\prod_{k=1}^n(e-h_k(z)),\qquad
 h_n(z)\ge\max_i\frac{-a_i z-c_i}{p_i}
\]
by testing the Rayleigh quotient on coordinate vectors.

For fixed $e$, the real roots in $z$ are therefore the abscissae of
the intersections of these eigenvalue curves with the horizontal line
at height $e$. The leading
coefficient of $F_a$ in $z$ is $\prod_i a_i$. At $e=h_k(z)$,
\eqref{acmax} implies $\min_i|p_i e+a_i z+c_i|\le4$. In particular,
\begin{gather*}
 |h_k(z)|\le L^{1/4}(L^{1/4}|z|+L^2+4)<L^{10}\quad (|z|\le L^8),\\
 |h_k(z)|\le L^4+1\ \Longrightarrow\
 |z|\le L^{1/4}\big(L^{1/4}(L^4+1)+L^2+4\big)<L^8/2.
\end{gather*}
For $|e|\le L^{10}$, $|z|\le L^8$, each factor $U$ of $P_a$ satisfies
$\|U^{\pm1}\|_{C^1}\le L^{C_D}$. Since $q_1=1$ and $p_i>0$,
\eqref{acang} gives
\[
 0<-\partial_e\arg(P_a e_2)=\frac{\sum_i p_i q_i^2}{\|P_a e_2\|^2}
 \le L^{C_D}.
\]

For fixed $z$ with $|z|\le L^8$, let $\theta(e)$ be a continuous
lift of $\arg(P_a(e,z)e_2)$.
The vector $P_a(e,z)e_2$ is vertical exactly at $e=h_k(z)$, $1\le k\le n$.
Since $\theta$ decreases strictly, for $1\le k<n$ we have
\[
 \pi=\theta(h_k)-\theta(h_{k+1})
 =\int_{h_k}^{h_{k+1}}|\theta'(e)|\,de\le L^{C_D}(h_{k+1}-h_k).
\]
In particular, $h_{k+1}-h_k\ge L^{-C_D}$.
Along $e=h_k(z)$ the entry $(P_a)_{12}$ vanishes identically.
With $q$ evaluated on this branch,
$y_k=\mathsf D_a^{1/2}q/\|\mathsf D_a^{1/2}q\|$ is a unit eigenvector
of $\mathsf H_a$ for $h_k$. Applying~\eqref{acang} to
$\partial_z+h_k'\partial_e$ gives
\[
 h_k'=-\frac{\sum_i a_iq_i^2}{\sum_i p_iq_i^2}
     =y_k^{\mathsf T}\mathsf H_a' y_k,\qquad
 |h_k'|\le\max_i|a_i/p_i|\le L^{1/2}.
\]
Differentiating with $\dot q=(\partial_z+h_k'\partial_e)q$, we find
\[
 h_k''=-2\frac{\sum_i(a_i+h_k'p_i)q_i\dot q_i}{\sum_i p_iq_i^2},
 \qquad \|\dot q\|\le L^{C_D},\qquad \sum_i p_i q_i^2\ge p_1 .
\]
Hence $|h_k''|\le L^{C_D}$ on $|z|\le L^8$.

In a block with both signs, test on a coordinate with $a_i z\le0$ to obtain
\[
 h_n(z)\ge L^{-1/2}|z|-L^{9/4},\qquad
 |h_n(0)|\le L^{1/4}(L^2+4).
\]
Thus $h_n$ attains its minimum $e_*=h_n(z_*)$, with
\[
 -L^{9/4}\le e_*\le L^{1/4}(L^2+4)<L^4/2,\qquad
 |z_*|\le L^{1/2}(e_*+L^{9/4})<L^8/2 .
\]
Choose $r=L^{-C_D}\le1$ with
$(1+L^{1/2})r<h_n(z_*)-h_{n-1}(z_*)$. By the slope bound,
\[
 |z-z_*|\le r,\quad e_*-r<e<e_*
 \quad\Longrightarrow\quad h_{n-1}(z)<e_*-r<e<h_n(z).
\]
Fix $e_*-r<e<e_*$. If all $n$ roots $u_j$ of $F_a(e,\cdot)$,
counted with multiplicity, were real, then $|u_j-z_*|>r$ for every $j$.
Factoring in $z$ and then in $e$ at $z=z_*$ gives
\[
 \begin{aligned}
 L^{-n/4}r^n
 &\le\Big|\prod_i a_i\Big|\prod_j|z_*-u_j|
   =|F_a(e,z_*)|\\
 &=|e-e_*|\Big(\prod_i p_i\Big)\prod_{k<n}|e-h_k(z_*)|
   \le L^{C_D}|e-e_*|,
 \end{aligned}
\]
since $h_n(z_*)=e_*$, $|e|<L^4$ and $|h_k(z_*)|<L^{10}$.
Put $s=L^{-C_D-n/4}r^n<r$, where $C_D$ is the exponent
in the preceding bound for $|F_a(e,z_*)|$.
For $e_*-s<e<e_*$ the inequality is impossible, so
$F_a(e,\cdot)$ has a nonreal conjugate pair.
All blocks together have at most $d-2$ real roots with multiplicity,
regardless of the curvature at $z_*$.

\emph{Separating roots with derivatives of opposite signs.}
Other blocks or lower eigenvalues may have tangencies.
Put $\zeta=s/L^{10}$. With $s$ and $\zeta$ fixed, choose
$0<\ell=L^{-C_D}\le1$, increasing the exponent if necessary, so that
$\ell\sup_{|z|\le L^8}|h_k''(z)|\le\zeta$ for every branch in every block.
Partition $[-L^8,L^8]$ into closed intervals $V$ with $\ell/2\le|V|\le\ell$.
For each branch and interval with $\inf_V|h_k'|\le2\zeta$, remove
$h_k(V)+[-\zeta\ell,\zeta\ell]$ from $(e_*-s,e_*)$.
Since $\sup_V|h_k'|\le3\zeta$, the length removed is at most
\[
 \sum_{k,V}\big(\diam h_k(V)+2\zeta\ell\big)
 \le(4DL^8/\ell)\,5\zeta\ell=20DL^8\zeta=20Ds/L^2<s/2,
\]
where the sum runs over the discarded pairs in all blocks.
Some remaining component $I$ satisfies
\[
 |I|\ge\frac{s/2}{1+4DL^8/\ell}\ge L^{-C_D},\qquad
 e\in I,\quad |e-h_k(z)|<\zeta\ell
 \ \Longrightarrow\ |h_k'(z)|>2\zeta .
\]
In block $a$, let $z_j(e)$ locally solve $h_k(z_j)=e\in I$. Then
$\partial_zF_a=-h_k'(z_j)\partial_eF_a\ne0$ and
$L^{-1/2}\le|z_j'|=1/|h_k'(z_j)|\le(2\zeta)^{-1}$.
The bound on $|z_j'|$ ensures a limit at any endpoint of continuation
in $I$. There $|z_j|<L^8/2$ and $\partial_zF_a\ne0$, so each branch
extends throughout $I$ by the implicit function theorem.

Each branch has derivative of constant sign on $I$. Counting at any
one $e\in I$ gives at most $d-2$ branches, counted separately by block.
Choose $\gamma=L^{-C_D}<\zeta\ell$ so that $2\gamma<h_{k+1}-h_k$
for every adjacent pair in each block on $|z|\le L^8$ and
$D^2\gamma L^{1/2}/\zeta<|I|/2$.
For each pair with $z_i'z_j'<0$, even across blocks, $z_i-z_j$ is
strictly monotone with $|(z_i-z_j)'|\ge2L^{-1/2}$. The set in $I$
where $|z_i-z_j|\le\gamma/\zeta$ is empty or an interval of length
at most $\gamma L^{1/2}/\zeta$. Removing these sets leaves at most
$D^2+1$ components of total length greater than $|I|/2$.
The longest contains the closure of an open interval $J_0$ with
$|J_0|\ge |I|/[2(D^2+1)]\ge L^{-C_D}$.
For $e\in J_0$, each component $(a,b)$ of $\{|e-h_k|<\gamma\}$ satisfies
\[
 [a,b]\subset(-L^8/2,L^8/2),\qquad
 \min_{[a,b]}|h_k'|>2\zeta,\qquad \{h_k(a),h_k(b)\}=\{e-\gamma,e+\gamma\}.
\]
Thus $h_k(z_j)=e$ at a unique $z_j\in(a,b)$, and for all $z\in(a,b)$,
\[
 |z-z_j|\le |h_k(z)-e|/(2\zeta)<\gamma/(2\zeta),\qquad
 \sgn h_k'(z)=\sgn h_k'(z_j)=\sgn z_j'(e).
\]

At fixed $(e,z)$ the gap allows at most one such $k$ per block.
Across blocks the corresponding roots differ by less than $\gamma/\zeta$,
so the choice of $J_0$ ensures that all these signs agree.

\emph{Joining the blocks.}
This sign agreement prevents cancellation among the leading terms
in~\eqref{acang} for $\xi=z$, even at coincident roots.
Each $w_j$ occurs in $\mathsf J$ only in the two symmetric entries $-w_j$.
The bounds on $|dz/de|$ in \textup{(i)} are uniform as the nonzero
couplings tend to zero.

Fix $e\in J_0$ and $|z|\le L^8$. For $A_1$ large,
$\eta\le1/(4L)$ and $\widetilde b_i\ge b_i-\eta\ge1/(4L)$ within blocks.
For a list $\mathcal L$ with $n$ factors $H$, take $\mathsf J,q$
for $P=P_{\mathcal L}$ and put
$\mathsf J^0=\bigoplus_{a\in\mathcal L}\mathsf J_a$.
Then $\|\mathsf J^0-\mathsf J\|_{C^1}\le C_D\eta$.
For $|B|\le\eta$ and $r=q/\|q\|$,
$\|\mathsf J^0r\|\le C_D\eta+|B|/\|q\|\le C_D\eta$
by $\mathsf Jq=B\mathbf e_n$ and $\|q\|\ge1$.

Let $r_a$ be the restriction of $r$ to block $a$. In an orthonormal
eigenbasis $y_{a,k}$ of $\mathsf H_a(z)$ with eigenvalues $h_{a,k}$, write
$\mathsf D_a^{1/2}r_a=\sum_k c_{a,k}y_{a,k}$.
Since $\mathsf D_a^{-1/2}\mathsf J_a r_a=(e\Id-\mathsf H_a)\mathsf D_a^{1/2}r_a$,
\[
 L^{-1/4}\le\sum_{a,k} c_{a,k}^2\le L^{1/4},\qquad
 \sum_{a,k}(e-h_{a,k})^2c_{a,k}^2\le C_D L^{1/4}\eta^2 .
\]
For $\mathcal A=\{(a,k):|e-h_{a,k}(z)|<\gamma\}$ it follows that
\[
 \sum_{(a,k)\notin\mathcal A}c_{a,k}^2
 \le C_D L^{1/4}\eta^2/\gamma^2,\qquad
 \sum_{(a,k)\in\mathcal A}c_{a,k}^2\ge L^{-1/4}/2
\]
for $C_D L^{1/4}\eta^2/\gamma^2\le L^{-1/4}/2$.
Thus $\mathcal A\ne\varnothing$ and $|z|<L^8/2$. Write
$\epsilon=\sgn h_{a,k}'(z)$ on $\mathcal A$.

By~\eqref{acang} the quantities
$S_\xi=-\det(Pe_2,\partial_\xi Pe_2)/\|q\|^2
=r^{\mathsf T}(\partial_\xi\mathsf J)r$ for $\xi=e,z$ satisfy
\[
 \left|S_e-\sum_{\mathcal A}c_{a,k}^2\right|
 +\left|S_z+\sum_{\mathcal A}h_{a,k}'(z)c_{a,k}^2\right|
 \le L^{C_D}\eta .
\]
Indeed, replacing $\partial_\xi\mathsf J$ by $\partial_\xi\mathsf J^0$
changes $S_\xi$ by at most $C_D\eta$. In the coordinates $c=(c_{a,k})$
the latter form has matrix $T=\Id$ for $\xi=e$ and
$T=\bigoplus_a(-\mathsf H_a')$ for $\xi=z$, in the eigenbases at $z$.
Let $c_{\mathcal A}$ be $c$ with entries outside $\mathcal A$ set to zero. Then
\[
 |c^{\mathsf T}Tc-c_{\mathcal A}^{\mathsf T}Tc_{\mathcal A}|
 \le2\|T\|\|c\|\|c-c_{\mathcal A}\|
 \le2L^{1/2}L^{1/8}(C_D L^{1/4}\eta^2/\gamma^2)^{1/2}.
\]
At most one coordinate per block survives. For $\xi=z$ the form
$c_{\mathcal A}^{\mathsf T}Tc_{\mathcal A}$ is diagonal in these coordinates with coefficients
$-y_{a,k}^{\mathsf T}\mathsf H_a'y_{a,k}=-h_{a,k}'$
of sign $-\epsilon$, since $\epsilon h_{a,k}'>2\zeta$ on $\mathcal A$.

Since $\zeta,\gamma\ge L^{-C_D}$, we can choose $A_1=A_1(D)$
so that $L^{C_D}\eta<\zeta L^{-1/4}/2$. On $|B|\le\eta$,
\[
 \min\{S_e,-\epsilon S_z\}\ge\zeta L^{-1/4}/2,\qquad
 |S_e|+|S_z|\le C_D L^{1/4}.
\]
The upper bound uses $\|r\|=1$ and~\eqref{acaff}.
At $B=0$, $q_n\partial_\xi B=\|q\|^2S_\xi$, so
$\partial_z B\ne0$ and $z'=-S_e/S_z$. Hence
$\max\{|z'|,1/|z'|\}\le2C_D L^{1/2}/\zeta$.
For (i) take $L^{A_1}\ge\max\{2C_D L^{1/2}/\zeta,1/|J_0|\}$.
These conditions hold for every sufficiently large $A_1$.
We also impose the lower bound on $A_1$ derived below for \textup{(ii)}.

We count the zeros by deforming each perturbed list back to uncoupled blocks with
shifted energies. Fix $e\in J_0$ and write
$Z_a(v)=\{z\in\R:F_a(v,z)=0\}$.
To avoid multiple roots at zero coupling, choose shifts $t_a$
successively with $e+t_a\in J_0$,
$|t_a|\max_{1\le i\le n_a}p_i<\eta$ and the $Z_a(e+t_a)$ pairwise
disjoint within each list. Each earlier root excludes at most
one shift per strictly monotone branch.

Interpolate linearly from the perturbed block coefficients to
$f_i+p_it_a,b_i$ in block $a$, keeping the couplings $w_j$ fixed.
Then replace each $w$ by $tw$, $0<t\le1$. Both paths preserve the
perturbation bounds. For nonzero couplings, the determinant identity
for $\mathsf J(f,b)$ expresses $\det\mathsf J$ as $B$ times a nonvanishing
$C^1$ function of $z$. Thus the bounds on $S_z$ and $|z|$ for $|B|\le\eta$
ensure that all zeros of the determinant are simple and interior.

The determinant extends to $t=0$
since the entries between blocks are $-tw$. As $t\downarrow0$,
\[
 \mathsf J\longrightarrow\bigoplus_a\mathsf J_a(e+t_a,\cdot),\qquad
 \det\mathsf J\longrightarrow\prod_a F_a(e+t_a,\cdot)
 \quad\text{in } C^1([-L^8,L^8]).
\]
The limit has simple interior zeros by disjointness. At any point on
either path, write $G=\det\mathsf J$ and enclose its zeros in disjoint
intervals $(a,b)$ with
\[
 G(a)G(b)<0,\qquad \min_{[a,b]}|G'|>0,\qquad
 \min_{[-L^8,L^8]\setminus\bigcup(a,b)}|G|>0.
\]
All three bounds persist under small $C^1$ changes. The count is
therefore locally constant even at $t=0$. Since each block count is constant on $I$,
\[
 \sum_{\mathcal L}\#\{z\in[-L^8,L^8]:B_{\mathcal L}(e,z)=0\}
 =\sum_a\# Z_a(e+t_a)=\sum_a\# Z_a(e)\le d-2 .
\]

For \textup{(ii)}, assume that every intervening coupling satisfies $|w|\ge m$.
Since $\eta\le1/(4L)$, the off-diagonal entries have modulus at least
$\min\{m,1/(4L)\}$. By the partial product estimates,
$\|P^{\pm1}\|_{C^1},|\partial_z\arg(Pe_2)|\le(L/m)^{C_D}$.
On $|B|\le\eta$ we have $\|Pe_2\|^2=B^2+q_n^2\le2\|q\|^2$, so
\[
 |\partial_z\arg(Pe_2)|=|S_z|\|q\|^2/\|Pe_2\|^2\ge\zeta L^{-1/4}/4 .
\]
The sublevel set lies in $(-L^8/2,L^8/2)$. Thus~\eqref{acdist}
applies with $R=(L/m)^{C_D}$. Since $\zeta$ was chosen before $A_1$,
we can fix this exponent uniformly for all sufficiently large $A_1$.
Requiring also $A_1\ge2C_D+1$ for this choice of $C_D$, we have
\[
 2R^2(m/L)^{2A_1}\le2L^{-2A_1+2C_D}\le L^{-A_1}=\eta .
\]
This proves \textup{(ii)}.
\end{proof}

\Needspace{5.6\baselineskip}
\subsection{Induction on the number of intervening matrices}
\begin{proof}[Proof of Theorem~\ref{acmain}]
{For $N$ products we induct on the number $\nu=d-N$ of intervening matrices $K_b$.
{The common zero implies} $1\le\nu<D$. We group the factors into blocks.
If a block contains both signs, Lemma~\ref{acmixed} applies. Otherwise,
{as in {the example with four angles}, two blocks of opposite signs have a common root at some energy.}
Regrouping the block roots yields $N'$ products with the same total number
$d$ of factors $H$ {(Figure~\ref{fig:regroup})}. We show below that}
\[
 N<N'\le d-1,\qquad 1\le d-N'<\nu.
\]
This case is impossible for $\nu=1$.

Since $0<\mu\le\tau<1$ under~\eqref{acsmall}, increasing $A$ strengthens
the hypotheses and weakens the conclusions. At step $\nu$ we choose
\[
 A'=\max\big(\{1\}\cup\{A(D,j):1\le j<\nu\}\big),\qquad
 K=K(D,A'),\qquad A=A(D,\nu).
\]
The constants $C_D$ below are independent of $A',K,A$.

\smallskip\noindent\emph{A common scale for grouping roots.}
Each $b_i$ has constant sign since $|b_i|\ge\mu>0$.
By $K_{b_i}=(\sgn b_i)K_{|b_i|}$ we may take $b_i>0$, up
to a constant sign in $P$. For $K\ge10$ put $L_j=Q^{10K^j}$
for $0\le j\le2D^2$. Since $Q\ge D+4\ge6$, we have $L_0\ge(10D)^4$.
For now assume $Q^A>L_{2D^2}^4$. The ratios below number at most
$\sum_C(d_C^2+d_C(d_C-1))\le2D^2-d<2D^2$, so some interval
$(L_j,L_{j+1})$, $0\le j<2D^2$, contains none of them. With $L=L_j$,
\[
 \frac{|z_i-z_h|}{\tau},\quad\frac{\tau}{b_l(E_0,z_h)}\notin(L,L^K)
 \qquad(1\le i,h\le d_C,\quad 1\le l<d_C,\quad \text{all }C).
\]
Since $L^K=L_{j+1}\le L_{2D^2}$, we have $Q^A>L^{4K}$.

In each product sort the labeled roots $z_i$, retaining ties, and
split at gaps $>L\tau$, hence $\ge L^K\tau$. For each group $I$
choose $x_0\in\{z_i:i\in I\}$ and
set $V_I=x_0+\tau[-L^8,L^8]$. Within one product,
\begin{gather*}
 \max_{i\in I}|z_i-x_0|\le DL\tau,\qquad
 |z_i-x_0|\ge L^K\tau\quad(i\notin I),\\
 \dist(V_I,V_{I'})\ge(L^K-2L^8)\tau>\tau\quad(I'\ne I),\qquad
 \dist(V_I,\partial I_C)\ge\rho-L^8\tau>\tau.
\end{gather*}
Write $E=E_0+\tau e$, $|e|\le L^4$. For
$x\in I_C\setminus\bigcup V_I$ choose a nearest $z_j$ at $E_0$ and
put $d_x=|x-z_j|\ge(L^8-DL)\tau$. Then
\begin{gather*}
 |f_i(E,x)|\ge|f_i(E_0,x)-f_i(E_0,z_i)|-ML^4\tau
 \ge\kappa d_x-ML^4\tau,\\
 b_i(E,x)\le b_i(E_0,z_j)+Q^{-A}(d_x+L^4\tau)
 \le\tau+Q^{-A}(d_x+L^4\tau),\\
 |B(E,x)|\ge(\kappa-2Q^{-A})d_x-[(M+2Q^{-A})L^4+2]\tau
 \ge\tau
\end{gather*}
by \eqref{acmax} and $Q\le L^{1/10}$.

On $V_I$ write $x=x_0+\tau z$, $|z|\le L^8$, and put
\[
 F_i(e,z)=f_i(E,x)/\tau,\qquad \beta_i(e,z)=b_i(E,x)/\tau,\qquad
 S=D_{\tau^{-1/2}} .
\]
Then $SH_{f_i}S^{-1}=H_{F_i}$, $SK_{b_i}S^{-1}=K_{\beta_i}$ and
$(SPS^{-1})_{12}=B/\tau$. Put
\[
 F_i^0=F_i(0,0)+\nabla F_i(0,0)\cdot(e,z)\quad(i\in I),\qquad
 \beta_i^0=\beta_i(0,0).
\]
Since $\nabla F_i(e,z)=\nabla f_i(E,x)$,
$\nabla\beta_i(e,z)=\nabla b_i(E,x)$ and $|e|+|z|<Q^A$,
the gradient errors are at most $Q^{-A}$ by~\eqref{acsmall}.
Integrating from $(0,0)$ and using $x_0=z_j$ for some $j\in I$, we obtain
\begin{gather*}
 |F_i(0,0)|\le MDL\le L^2\quad(i\in I),\qquad
 \beta_i^0\in(0,L^{-K}]\cup[L^{-1},1],\\
 \max_{i\in I}\|F_i-F_i^0\|_{C^1}
 +\max_i\|\beta_i-\beta_i^0\|_{C^1}
 \le 2(2+L^8+L^4)Q^{-A}\le L^{-2K}.
\end{gather*}
For $i\notin I$, $|x-z_i|\ge(L^K-L^8)\tau$. Hence
\begin{gather*}
 |F_i|\ge\kappa(L^K-L^8)-ML^4\ge\kappa L^K/2,\qquad t_i=1/F_i,\\
 \|t_i\|_{C^1}\le\frac2{\kappa L^K}+\frac{8M}{\kappa^2 L^{2K}}
 \le L^{-K+C_D}.
\end{gather*}
Within $I$ return to the original order of multiplication.
The blocks are the maximal strings
$H_{F_j}K_{\beta_{j-1}}\cdots K_{\beta_i}H_{F_i}$
with $\{i,\ldots,j\}\subset I$ and $\beta_l^0\ge1/L$ for $i\le l<j$,
allowing $i=j$.

To replace the product $G$ between two blocks by a single $K_w$
and two small shears, first normalize $G$ and both end products
to keep their entries bounded. Put
\[
 V_\beta=\beta K_\beta=\begin{pmatrix}0&-\beta^2\\1&0\end{pmatrix},
 \qquad T_t=tH_{1/t}=\begin{pmatrix}t&1\\0&t\end{pmatrix},
 \qquad \lambda=\prod_{K_{\beta_i}\text{ in }G}\beta_i\prod_{H_{F_i}\text{ in }G}t_i .
\]
Extend $T_t$ to $t=0$ by $T_0=e_1e_2^{\mathsf T}$ and set $\Pi=e_2e_1^{\mathsf T}$. Then
\[
 T_t=T_0+t\Id,\qquad V_\beta=\Pi-\beta^2 T_0,\qquad
 V_\beta T_0 V_{\beta'}=\Pi .
\]
Between blocks, if $G=K_\beta$ then $\beta^0\le L^{-K}$ and
$\lambda G-\Pi=-\beta^2T_0$. Otherwise $G$ contains $H_{F_i}$ with
$i\notin I$. Setting all $t_i=0$ in $\lambda G$ leaves $\Pi$ by the
last identity. Each remaining term contains some $t_i$ and at most
$2D$ other factors bounded in $C^1$. The preceding $C^1$ estimates on
$\beta_i-\beta_i^0$ and $t_i$ thus give in both cases
\[
 \|\lambda G-\Pi\|_{C^1}\le L^{-K+C_D}.
\]
For $K$ large in terms of $D$, write
$\lambda G=\left(\begin{smallmatrix}a&b\\c&d'\end{smallmatrix}\right)$.
Then $|c|\ge1/2$ and $ad'-bc=\lambda^2$, so direct multiplication
using $b=(ad'-\lambda^2)/c$ yields
\begin{equation}\label{aclink}
 G=H_{a/c}K_{\lambda/c}H_{d'/c}.
\end{equation}

Let $G_-,G_+$ be the products before the first and after the last block,
with respective normalizing factors $\lambda_-,\lambda_+$. Use
$V_\beta T_0 e_2=e_2$ and $e_1^{\mathsf T}T_0V_\beta=e_1^{\mathsf T}$
in the expansion to obtain
\[
 \begin{gathered}
 \lambda_- G_-e_2=(u_-,v_-)^{\mathsf T}=v_-H_{u_-/v_-}e_2,\\
 \lambda_+ e_1^{\mathsf T}G_+=(v_+,u_+)=v_+e_1^{\mathsf T}H_{u_+/v_+},
 \end{gathered}
 \qquad u_\pm,\ v_\pm-1=O_{C^1}(L^{-K+C_D}).
\]
For an empty product $(\lambda_\pm,u_\pm,v_\pm)=(1,0,1)$.
Absorb $H_{d'/c}$ in~\eqref{aclink} into the preceding block,
$H_{a/c}$ into the next and $H_{u_\pm/v_\pm}$ at the ends.
By the quotient rule and the preceding bounds, each of the shear coefficients $d'/c$, $a/c$ and
$u_\pm/v_\pm$ has $C^1$ norm at most $L^{-K+C_D}$.
Since $H_fH_g=H_{f+g}$, at most two corrections enter each $F_i$, so
$\|\widehat F_i-F_i\|_{C^1}\le L^{-K+C_D}$ for $i\in I$.

Each intervening $G$ contains fewer than $2D$ factors. The
unscaled bounds $|f_i|\le M$ and $b_i\ge\mu$ imply
\[
 |t_i|\ge\tau/M\ge\mu/Q,\qquad
 \beta_i\ge\mu/\tau\ge\mu/Q,\qquad |\lambda|\ge(\mu/Q)^{2D}.
\]
Between blocks, $\lambda$ contains either a $t_i$ or a $\beta_i$
with $\beta_i^0\le L^{-K}$. This factor has $C^1$ norm at most
$L^{-K+C_D}$ and the remaining factors have $C^1$ norm at most $2$.
The product rule gives $\|\lambda\|_{C^1}\le L^{-K+C_D}$.
Since $\|c-1\|_{C^1}\le L^{-K+C_D}$, $w=\lambda/c$ satisfies
\begin{equation}\label{acweak}
 |w|\ge(\mu/Q)^{C_D},\qquad \|w\|_{C^1}\le L^{-K+C_D}.
\end{equation}

Write $\widehat B$ for the new $(1,2)$ entry. As $|v_\pm|\ge1/2$
and $|\lambda_\pm|\le 2^{2D}$, we have
\[
 B/\tau=\frac{v_-v_+}{\lambda_-\lambda_+}\widehat B,\qquad
 \left|\frac{v_-v_+}{\lambda_-\lambda_+}\right|\ge L^{-C_D}.
\]
Each group $I$ yields one list $\mathcal L$ with $\# I$ factors $H$,
so $\sum_C\sum_{I\text{ in }C}\# I=\sum_C d_C=d$. Within blocks,
\[
 (F_i^0)_e,|(F_i^0)_z|\in[\kappa,M]\subset[L^{-1/4},L^{1/4}],
 \qquad L^{-1}\le\beta_i^0\le1.
\]
Thus~\eqref{acaff} holds, and for $K\ge C_D+A_1+1$,
\[
 \max\{\|\widehat F_i-F_i^0\|_{C^1},
       \|\beta_i-\beta_i^0\|_{C^1},\|w\|_{C^1}\}
 \le L^{-K+C_D}<L^{-A_1}
\]
over the respective indices. If any block has both signs,
Lemma~\ref{acmixed} applies to all lists at once.

\smallskip\noindent\emph{Root count in blocks of one sign.}
Suppose instead that in each block $a$ the signs agree, $\sigma_i=\sigma_a$.
Number the $n_a$ factors $H$ locally in the corrected block
\[
 P_a=\begin{pmatrix}A_a&B_a\\ C_a&D_a\end{pmatrix},\quad
 \theta_a=\arg(P_a e_2),\quad Z_a(e)=\{z\in[-L^8,L^8]:B_a(e,z)=0\}.
\]
Form $\mathsf J_a,q$ from $\widehat F_i,\beta_i$. For
$\partial_\xi=\partial_e$ or $\sigma_a\partial_z$, the correction
bounds and $2\sum_{i<n_a}|q_iq_{i+1}|\le2\sum_iq_i^2$ imply
\[
 \kappa/2\le\kappa-L^{-K+C_D}-2L^{-2K}
 \le \frac{q^{\mathsf T}(\partial_\xi\mathsf J_a)q}{\|q\|^2}
 \le M+L^{-K+C_D}+2L^{-2K}\le2M .
\]
Thus $\sgn\partial_z\theta_a=-\sigma_a$ everywhere by~\eqref{acang}.
For $|e|\le L^4$ the endpoints satisfy
\[
 \pm\sigma_a\widehat F_i(e,\pm L^8)
 \ge\kappa(L^8-DL)-ML^4-1>1+2\max_i|\beta_i|.
\]
By diagonal dominance, $\pm\sigma_a\mathsf J_a(e,\pm L^8)>0$.
At each zero, $q_{n_a}\partial_z B_a=q^{\mathsf T}(\partial_z\mathsf J_a)q\ne0$
by~\eqref{acang}. All crossings have sign $\sigma_a$, so~\eqref{acindex}
gives $\sigma_a\#Z_a(e)=\sigma_a n_a$, even for $n_a=1$.

Inside the block $\beta_i\ge1/(2L)$ and
$\|\widehat F_i\|_{C^1},\|\beta_i\|_{C^1}\le L^{C_D}$. Consequently
\[
 \|P_a^{\pm1}\|_{C^1}+\|q\|\le L^{C_D},\qquad
 |\partial_z\theta_a|=
 \frac{|q^{\mathsf T}(\partial_z\mathsf J_a)q|}{\|P_ae_2\|^2}
 \in[L^{-C_D},L^{C_D}].
\]
By~\eqref{acmax}, $|B_a|>1$ at the endpoints. With $\eta=1$ and
$R=L^{C_D}$, \eqref{acdist} yields
\[
 \begin{gathered}
 \dist(z_0,\{\pm L^8\}\cup(Z_a(e)\setminus\{z_0\}))\ge L^{-C_D}\quad(z_0\in Z_a(e)),\\
 |B_a(e,z)|\ge L^{-C_D}\min\{1,\dist(z,Z_a(e))\}\quad (|z|\le L^8).
 \end{gathered}
\]

Order the simple roots to obtain $C^1$ branches on $[-L^4,L^4]$.
Along each branch $\theta_a(e,z(e))=\pi/2\bmod\pi$. In the ratio of
derivatives the factor $\|P_ae_2\|^2$ in~\eqref{acang} cancels, so
\[
 \frac{\kappa}{4M}\le-\sigma_a z'
 =\sigma_a\frac{\partial_e\theta_a}{\partial_z\theta_a}
 \le\frac{4M}{\kappa}.
\]
At $e=0$, \eqref{acmax} gives
$|\widehat F_\ell(0,z(0))|\le2\max_{1\le r<n_a}|\beta_r(0,z(0))|$
for some local index $\ell$. If $h$ is the original index of this factor, then
$\kappa|z(0)-(z_h-x_0)/\tau|\le|F_h(0,z(0))|\le6$.

Return to a pair $i,j$ as in Theorem~\ref{acmain} with $z_i=z_j$ and
$\sigma_i=-\sigma_j$. The two factors lie in one list and in distinct blocks $a_\pm$
with $\sigma_{a_\pm}=\pm1$.
Choose any branch $z_\pm$ from each. Since $|z_\pm(0)|\le DL+6/\kappa$,
their difference $\Delta=z_+-z_-$ satisfies
\[
 \Delta'\le-\kappa/(2M),\qquad
 |\Delta(0)|\le2DL+12/\kappa<\kappa L^4/(4M).
\]
Hence $\Delta(-L^4/2)>0>\Delta(L^4/2)$, with a unique zero $e_0$ between them.

\smallskip\noindent\emph{Reduction near each group of roots.}
In each list we group the block roots at $e_0$, {keeping the two coincident roots together} and separating roots of the same block.
Choose a single $R=L^{C_D}\ge1$ for all blocks in all lists so that
$\|P_a^{\pm1}\|_{C^1}\le R$ and, for $|e|\le L^4$, the roots in each
$Z_a(e)$ are at least $R^{-1}$ apart and at least $R^{-1}$ from $\{\pm L^8\}$.
With $R$ fixed, choose $s=L^{-C_D}$ so that $8DsR^2<\kappa$ and put
$h=s\kappa/(80M)$. These choices are possible with
$s^{-1},h^{-1}\le L^{C_D}$ since $M,\kappa^{-1}\le L^{1/10}$.

In each list order the pairs $(a,z)$ with $z\in Z_a(e_0)$ by $z$,
retaining ties, and split at gaps $>s$. For each group $G$ put
$\mathcal Y=\operatorname{conv}\{z:(a,z)\in G\}+[-s/4,s/4]$.
Each root stays inside its $\mathcal Y$ for $|e-e_0|\le h$, since
\[
 \dist(z(e_0),\partial \mathcal Y)\ge s/4,\qquad
 \sup_{|e-e_0|\le h}|z(e)-z(e_0)|\le4Mh/\kappa=s/20.
\]
Thus $s/4-4Mh/\kappa=s/5$ and $R^{-1}>4Ds$ imply, within each list,
\begin{gather*}
 |\mathcal Y|\le Ds,\quad \dist(\mathcal Y,\mathcal Y')>s/2\quad(\mathcal Y\ne \mathcal Y'),\\
 \#(Z_a(e)\cap \mathcal Y)\le1,\quad \dist(\partial \mathcal Y,Z_a(e))\ge s/5 .
\end{gather*}
A block $a$ contributes to $\mathcal Y$ if $Z_a(e)\cap \mathcal Y\ne\varnothing$,
independently of $e$ in this range. Figure~\ref{fig:regroup} illustrates
the grouping for a single list.

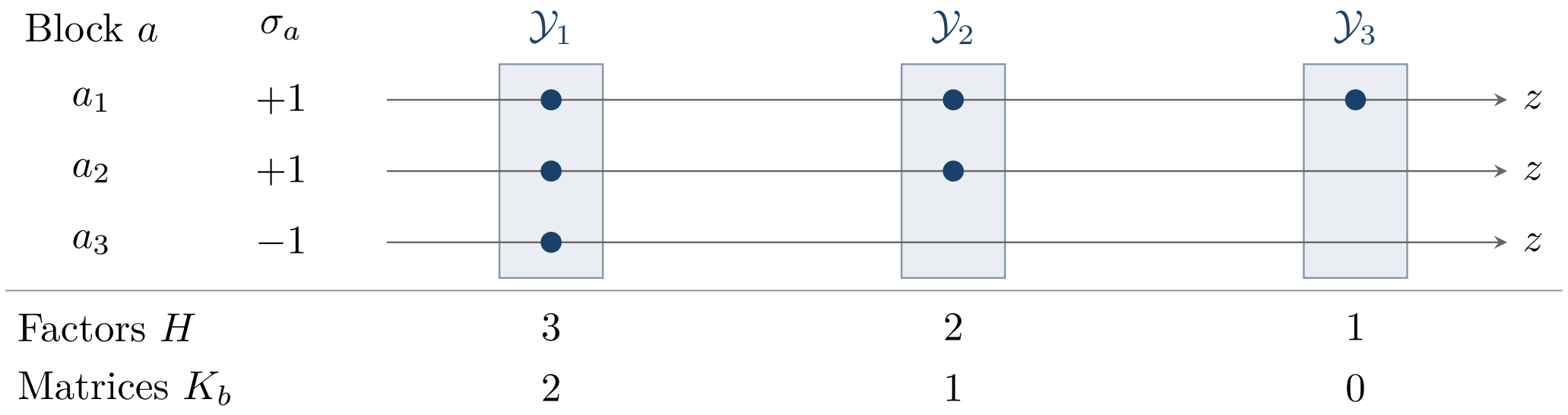
\begin{figure}[htbp]
\centering
\begin{tikzpicture}[x=1cm,y=1cm,font=\small,>=stealth]
\node at (0,1.87) {Block $a$};
\node at (1.65,1.87) {$\sigma_a$};
\foreach \x/\j in {4/1,7.5/2,11/3}{
  \filldraw[fill=slblue!9,draw=slblue!55,line width=.45pt]
    (\x-.45,-.31) rectangle (\x+.45,1.55);
  \node[slblue] at (\x,1.87) {$\mathcal Y_{\j}$};
}
\foreach \y/\i/\sign in {1.24/1/+1,.62/2/+1,0/3/-1}{
  \node at (0,\y) {$a_{\i}$};
  \node at (1.65,\y) {$\sign$};
  \draw[->,black!60,line width=.45pt] (2.57,\y)--(12.32,\y)
      node[right,black] {$z$};
}
\foreach \x/\y in {4/1.24,7.5/1.24,11/1.24,4/.62,7.5/.62,4/0}
  \fill[slblue] (\x,\y) circle (2.6pt);
\draw[black!45,line width=.35pt] (-.75,-.42)--(12.8,-.42);
\node[anchor=west] at (-.78,-.74) {Factors $H$};
\node[anchor=west] at (-.78,-1.27) {Matrices $K_b$};
\foreach \x/\nH/\nK in {4/3/2,7.5/2/1,11/1/0}{
  \node at (\x,-.74) {$\nH$};
  \node at (\x,-1.27) {$\nK$};
}
\end{tikzpicture}
\caption{Block roots at $e_0$ for a product forming a single list (schematic).
Each column gives one new product with one factor $H$ per marked root.
Block $a_1$ contributes to all three products, and its root in
$\mathcal Y_1$ coincides with that of $a_3$. Thus $d=6$ is unchanged
while $d-N$ drops from $5$ to $3$.}\label{fig:regroup}
\end{figure}

For $|e-e_0|\le h$ and $|z|\le L^8$, suppose $z$ lies outside every interval to which $a$
contributes. The boundary separation above and the lower bound for $|B_a|$ give
\[
  \dist(z,Z_a(e))\ge s/5,\qquad |B_a(e,z)|\ge L^{-C_D}.
\]
Expand each $wK_w=\Pi-w^2T_0$ in $\big(\prod w\big)\widehat B$.
Since $\Pi P_a\Pi=B_a\Pi$, taking $\Pi$ from each $wK_w$ leaves
$\prod_a B_a$ in position $(1,2)$. All other terms contain a factor $w^2$,
so by~\eqref{acweak} and the bounds on $P_a$ their sum has modulus at most
$L^{-2K+C_D}$. Thus for $z\notin\bigcup\mathcal Y$, using $|w|\le1$,
\[
 |\widehat B|\ge\Big|\Big(\prod w\Big)\widehat B\Big|
 \ge\prod_a |B_a|-L^{-2K+C_D}\ge L^{-C_D}.
\]

Fix $\mathcal Y$ in one list. For each contributing block $a$ let
$z_a(e)\in Z_a(e)\cap \mathcal Y$. At $z_a$ we have $B_a=0$ and $A_aD_a=1$.
For $z\in \mathcal Y$,
\[
 \begin{aligned}
 |B_a(e,z)|&\le R|z-z_a(e)|\le RDs,\\
 |D_a(e,z)|&\ge |A_a(e,z_a(e))|^{-1}-R|z-z_a(e)|
 \ge R^{-1}-RDs\ge(2R)^{-1}.
 \end{aligned}
\]
Put $D_a^*=\diag(D_a^{-1},D_a)$ and $U_a^*=U_{C_a/D_a}$
for each contributing block. Since $A_aD_a=1+B_aC_a$, we have
\[
 P_a=D_a^*H_{B_aD_a}U_a^* .
\]
The shear coefficient $B_aD_a$ vanishes in $\mathcal Y$ only at $z_a(e)$.
To check its derivative signs, take $\partial_\xi=\partial_e$ or
$\sigma_a\partial_z$. By~\eqref{acang},
$-\det(P_a e_2,\partial_\xi P_a e_2)=q^{\mathsf T}(\partial_\xi\mathsf J_a)q\ge\kappa/2$.
The bound on $|B_a|$ yields, throughout $\mathcal Y$,
\[
 \partial_\xi(B_aD_a)
 =-\det(P_a e_2,\partial_\xi P_a e_2)+2B_a\partial_\xi D_a
 \ge\kappa/2-2R^2Ds\ge\kappa/4 .
\]

Number all blocks in order of application, with $K_{w_a}$
between $a$ and $a+1$.
For successive contributing blocks $i<j$, let $G$ be the product
between $H_{B_iD_i}$ and $H_{B_jD_j}$ and
$\lambda=\prod_{i\le a<j}w_a$. Since $U_j^*\Pi=\Pi$,
$\Pi P_a\Pi=B_a\Pi$ and $\Pi D_i^*=\Pi/D_i$, we have, with larger
indices on the left,
\[
 \begin{aligned}
 \lambda G
 &=U_j^*\left(\prod_{a=i+1}^{j-1}\big[(w_aK_{w_a})P_a\big]\right)
       (w_iK_{w_i})D_i^*\\
 &=\frac{\prod_{i<a<j} B_a}{D_i}\Pi+O_{C^1}(L^{-2K+C_D}).
 \end{aligned}
\]
For $j$ the first contributing block and $i$ the last,
\begin{gather*}
 r_-=U_j^*\left(\prod_{a<j}[(w_aK_{w_a})P_a]\right)e_2
 =\left(\prod_{a<j} B_a\right)e_2+O_{C^1}(L^{-2K+C_D}),\\
 r_+=e_1^{\mathsf T}\left(\prod_{a>i}[P_a(w_{a-1}K_{w_{a-1}})]\right)D_i^*
 =\frac{\prod_{a>i} B_a}{D_i}e_1^{\mathsf T}+O_{C^1}(L^{-2K+C_D}),\\
 \gamma_-=\frac{(r_-)_2}{\prod_{a<j}w_a},\qquad
 \gamma_+=\frac{(r_+)_1}{\prod_{a>i}w_{a-1}}.
\end{gather*}
Each error contains some $w_a^2T_0$ with
$\|w_a^2T_0\|_{C^1}\le C_D\|w_a\|_{C^1}^2$.
In the leading coefficients $g$ of $\lambda G,r_-,r_+$, the factors
$B_a$ come, respectively, from blocks strictly between successive
contributing blocks, before the first one, or after the last one.
Thus $|B_a|\ge L^{-C_D}$ for each such factor. The first and third
coefficients also contain $1/D_i$, where $(2R)^{-1}\le|D_i|\le R$.
It follows that $\|g^{\pm1}\|_{C^1}\le L^{C_D}$.

For successive contributing blocks $i<j$, take $g$ to be the coefficient
of $\Pi$ in the expansion of $\lambda G$ and write
$\lambda G=\left(\begin{smallmatrix}a&b\\c&d'\end{smallmatrix}\right)$.
For $K$ large, $|c-g|\le|g|/2$ and
\[
 \|c^{\pm1}\|_{C^1}\le L^{C_D},\qquad
 \|a/c\|_{C^1}+\|d'/c\|_{C^1}\le L^{-2K+C_D}.
\]
Since $1\le j-i\le D$, \eqref{acweak} implies $|\lambda|\ge(\mu/Q)^{C_D}$ and
$\|\lambda\|_{C^1}\le L^{-K+C_D}$. At the ends, both $(r_-)_1/(r_-)_2$
and $(r_+)_2/(r_+)_1$ are $O_{C^1}(L^{-2K+C_D})$.

The shears in~\eqref{aclink} add $d'/c$ to $B_iD_i$ and $a/c$ to
$B_jD_j$. We absorb the end corrections in
the first and last contributing factors. Since $\lambda/c$ is continuous
and nonzero on
$[e_0-h,e_0+h]\times \mathcal Y$, its constant sign passes into the overall scalar.
For the current $\mathcal Y$, keep the contributing blocks in their original order.
Write $f_a^{(1)}$ for the new coefficient of block $a$ and $b_i^{(1)}$
for the coupling from block $i$ to the next contributing block $j$. Then
\begin{gather*}
 f_a^{(1)}=B_aD_a+O_{C^1}(L^{-2K+C_D}),\qquad b_i^{(1)}=|\lambda/c|,\\
 \|b_i^{(1)}\|_{C^1}\le L^{-K+C_D},\qquad
 b_i^{(1)}\ge(\mu/Q)^{C_D}L^{-C_D}.
\end{gather*}

Let $B_*$ be the $(1,2)$ entry of the new product on $\mathcal Y$. Factoring out the
leading coordinates of $r_-$ and $r_+$ gives $\widehat B=\pm\gamma_-\gamma_+B_*$.
For either scalar end factor $\gamma=\gamma_\pm$,
\[
 (\prod w)\gamma=g+O_{C^1}(L^{-2K+C_D}),\qquad
 |\gamma|\ge |g|/(2|\prod w|)\ge L^{-C_D},
\]
the product ranging over that end.
Since $\sigma_a\partial_z(B_aD_a)\ge\kappa/4$ and
$\dist(z_a(e),\partial \mathcal Y)\ge s/5$, we have
$\sigma_a(B_aD_a)(e,\min \mathcal Y)\le-\kappa s/20$ and
$\sigma_a(B_aD_a)(e,\max \mathcal Y)\ge\kappa s/20$.
For large $K$, $\|f_a^{(1)}-B_aD_a\|_{C^1}<\kappa s/40$ preserves
the endpoint signs and ensures
$\partial_e f_a^{(1)},\sigma_a\partial_z f_a^{(1)}\in[\kappa/8,L^{C_D}]$.
The unique root $\widehat z_a(e)$ in $\mathcal Y$ satisfies
\begin{gather*}
 |\widehat z_a-z_a|\le(8/\kappa)|f_a^{(1)}(e,z_a)|
 \le L^{-2K+C_D}<s/16,\qquad \dist(\widehat z_a,\partial \mathcal Y)>s/8,\\
 -\sigma_a\widehat z_a'=\frac{\partial_e f_a^{(1)}}
              {\sigma_a\partial_z f_a^{(1)}}(e,\widehat z_a)\ge L^{-C_D}.
\end{gather*}
The roots $z_+(e_0)=z_-(e_0)$ lie in the same $\mathcal Y$. The corrections
may separate them at $e_0$, but their difference
$\widehat\Delta=\widehat z_{a_+}-\widehat z_{a_-}$ satisfies
\[
 |\widehat\Delta(e_0)|\le2L^{-2K+C_D},\qquad
 \widehat\Delta'\le-2L^{-C_D}\qquad(|e-e_0|\le h).
\]
Since $h^{-1}$ is bounded by a power of $L$ depending only on $D$, for large
$K$ we have $|\widehat\Delta(e_0)|<hL^{-C_D}$ with the exponent from
the derivative bound. Thus $\widehat\Delta$ has a unique zero
$\widehat e$ with $|\widehat e-e_0|<h/2$.

\smallskip\noindent\emph{Counting the remaining factors $K_b$.}
Each pair $(\mathcal L,\mathcal Y)$ defines a product. Each block $a$
contributes one $H$ to each of $n_a$ distinct intervals $\mathcal Y$. Hence
\begin{gather*}
 \sum_{\mathcal L}\sum_{a\in\mathcal L}
 \#\{\mathcal Y:Z_a(e_0)\cap \mathcal Y\ne\varnothing\}=\sum_a n_a=d,\\
 N'=\sum_{\mathcal L}\#\{\mathcal Y\text{ in }\mathcal L\}
 \ge\sum_{\mathcal L}\max_{a\in\mathcal L}n_a
 \ge\#\{\mathcal L\}\ge N .
\end{gather*}
Any split at the first grouping forces $\#\{\mathcal L\}>N$.
Otherwise each product forms one list. Choose $i,j$ attaining
$b_i(E_0,z_j)=\tau$. Since $|z_j-x_0|\le DL\tau$ in that product,
\[
 \beta_i^0=\frac{b_i(E_0,x_0)}{\tau}
 \ge1-Q^{-A}\frac{|z_j-x_0|}{\tau}\ge1-DLQ^{-A}>1/L .
\]
Thus $K_{\beta_i}$ joins two consecutive $H$ factors in a block $a$
with $n_a\ge2$. The preceding count gives $N'\ge N-1+n_a>N$.
The product for $(\mathcal L,\mathcal Y)$ with $a_\pm\in\mathcal L$ and
$z_+(e_0)=z_-(e_0)\in\mathcal Y$ has at least two $H$ factors.
Every other product has at least one. Thus
\[
 N<N'\le d-1,\qquad 1\le d-N'<d-N=\nu .
\]
For $\nu=1$ this is impossible, so Lemma~\ref{acmixed} settles the base case.

We check the induction hypotheses for all $N'$ products at once.
Over all rectangles $|e-\widehat e|<h/2$, $z\in \mathcal Y$, set
\[
 \kappa_1=\kappa/8,\qquad
 M_1=L^{C_D}\ge\max\{1,\max_{\mathcal Y,a}\|f_a^{(1)}\|_{C^1},\max_{\mathcal Y,i}\|b_i^{(1)}\|_{C^1}\},
 \qquad Q_1=2+D+M_1+\kappa_1^{-1}.
\]
Set $\tau_1=\max_{\mathcal L,\mathcal Y,i,a} b_i^{(1)}
(\widehat e,\widehat z_a(\widehat e))$, with $i,a$ in the same new product.
For the gradient modulus we need second derivatives only of the
affine model. Let $P_a^0$ have coefficients $F_i^0,\beta_i^0$ and put
$g_a^0=(P_a^0)_{12}(P_a^0)_{22}$. Within the block,
$\beta_i^0\ge1/L$, $\beta_i\ge1/(2L)$, whence
$\|1/\beta_i-1/\beta_i^0\|_{C^1}\le C_DL^2\|\beta_i-\beta_i^0\|_{C^1}$.
Using $\|\widehat F_i-F_i^0\|_{C^1}\le L^{-K+C_D}$ and replacing
one factor at a time, we obtain
\begin{gather*}
 \|P_a-P_a^0\|_{C^1}\le L^{-K+C_D},\qquad
 \|P_a^0\|_{C^2}+\|g_a^0\|_{C^2}\le L^{C_D},\\
 \|f_a^{(1)}-g_a^0\|_{C^1}
 \le\|f_a^{(1)}-B_aD_a\|_{C^1}+\|B_aD_a-g_a^0\|_{C^1}
 \le L^{-K+C_D}.
\end{gather*}
Hence $\omega_{\nabla f_a^{(1)}}(t)
\le2\|f_a^{(1)}-g_a^0\|_{C^1}+L^{C_D}t$.

The expansion $wK_w=\Pi-w^2T_0$ avoids division by $w$ in the
bounds for $f^{(1)},b^{(1)}$. For the end factors $\gamma$, which may
involve $1/w$, only $|\gamma|\ge L^{-C_D}$ is needed. Thus for some
$C_*=C_*(D)\ge1$ independent of $A',K,A$,
\begin{gather*}
 Q_1,\ 2/h\le L^{C_*},\qquad
 0<\tau_1+\|\nabla b^{(1)}\|_\infty\le L^{-K+C_*},\\
 \omega_{\nabla f^{(1)}}(t)\le L^{C_*}(t+L^{-K+C_*})\qquad(0<t\le1).
\end{gather*}

First take $K$ above the preceding thresholds depending only
on $D$, including the one involving $A_1$ in Lemma~\ref{acmixed}.
Impose also $K\ge(2A'+4)C_*$. Then
\[
 \begin{gathered}
 t=Q_1^{A'}\tau_1
 \le L^{-K+(A'+1)C_*}
 \le L^{-(A'+3)C_*}<h/2<s/8<1,\\
 \begin{aligned}
 \omega_{\nabla f^{(1)}}(t)+\|\nabla b^{(1)}\|_\infty
 &\le L^{C_*}t+L^{-K+2C_*}+L^{-K+C_*}\\
 &\le3L^{-(A'+2)C_*}<Q_1^{-A'} .
 \end{aligned}
 \end{gathered}
\]
These are the bounds in~\eqref{acsmall} with $h_0$ and $\rho$ replaced by
$h/2$ and $s/8$, respectively. For the lower bound on the couplings take
\[
 \mu_1=(\mu/Q)^{C_D}L^{-C_D}\le \min_{\mathcal L,\mathcal Y,i}\inf b_i^{(1)}.
\]
Here $|e-e_0|<h$ and
$\dist(\widehat z_a(\widehat e),\partial \mathcal Y)\ge s/8$.
In the interval containing $z_+(e_0)=z_-(e_0)$ we have
$\widehat z_{a_+}(\widehat e)=\widehat z_{a_-}(\widehat e)$ and
$\sigma_{a_+}=-\sigma_{a_-}$. As
$A'\ge A(D,d-N')$, induction applies to all $N'$ products at once.

\smallskip\noindent\emph{Root estimates in the original coordinates.}
With $m=(\mu/Q)^{C_D}$ from~\eqref{acweak} put
\[
 \delta_*=
 \begin{cases}
 (m/L)^{2A_1},&\text{Lemma~\ref{acmixed}},\\
 (\mu_1/Q_1)^{A'},&\text{induction}.
 \end{cases}
\]
In the first case Lemma~\ref{acmixed} ensures simple interior roots.
Ordering them in each list defines $C^1$ branches on $J_*=J_0$
with $L^{-A_1}\le |dz/de|\le L^{A_1}$.
In the second, induction supplies $J_*$ with
$\overline{J_*}\subset(\widehat e-h/2,\widehat e+h/2)$
and $C^1$ branches with $Q_1^{-A'}\le |dz/de|\le Q_1^{A'}$.
Index the final products by $\mathcal P$, one for each $\mathcal L$
in the first case and each $(\mathcal L,\mathcal Y)$ in the second.
All these products share $J_*$ and $\delta_*$.
For their zero sets $Z_{\mathcal P}(e)$ we have
\[
 \overline{J_*}\subset(-L^4,L^4),\qquad
 \sum_{\mathcal P}\#Z_{\mathcal P}(e)\le d-2,\quad
 |z-z'|\ge\delta_*\quad (z\ne z'\text{ in } Z_{\mathcal P}(e))
\]
for every $e\in J_*$. In both cases $|J_*|\ge\delta_*$.

Write $B_{\mathcal P}$ for the $(1,2)$ entry of the final product.
In the first case this is $\widehat B$ on $J_*\times[-L^8,L^8]$
and in the second it is $B_*$ on $J_*\times\mathcal Y$. Then
\[
 \begin{gathered}
 B_C(E,x)=\tau\,\Gamma(e,z) B_{\mathcal P}(e,z),\qquad
 |\Gamma|=\left|\frac{v_-v_+}{\lambda_-\lambda_+}\right|
 \begin{cases}
 1,&\text{in the case of Lemma~\ref{acmixed}},\\
 |\gamma_-\gamma_+|,&\text{induction step}
 \end{cases}
 \ \ge L^{-C_D},
 \end{gathered}
\]
where $\Gamma$ includes all constant signs and $\gamma_\pm$ are the
end factors in the second reduction. We have $|B_C|\ge\tau L^{-C_D}$
for $x\notin\bigcup_I V_I$ and, in the second case, also for $x\in V_I$
with $z\notin\bigcup \mathcal Y$ in the corresponding list.

Thus for $E=E_0+\tau e$,
\[
 Z_C(E)=\bigsqcup_{\mathcal P}(x_0+\tau Z_{\mathcal P}(e)),\qquad
 x=x_0+\tau z(e)\ \Longrightarrow\ \frac{dx}{dE}=\frac{dz}{de}.
\]
The union runs over the final products of $C$, with $x_0$ taken
from the corresponding list $\mathcal L$.
For $x=x_0+\tau z$ in the corresponding interval, $\tau<1$ implies
\[
 \min\{1,\dist(x,Z_C(E))\}
 \le\min\{1,\tau\dist(z,Z_{\mathcal P}(e))\}
 \le\min\{1,\dist(z,Z_{\mathcal P}(e))\}.
\]

For $Z_{\mathcal P}(e)=\varnothing$ both right sides equal $1$ even if
$Z_C(E)\ne\varnothing$. Within a product, distinct intervals satisfy
\[
 \dist(V_I,V_{I'})\ge\tau,\qquad
 \dist(V_I,\partial I_C)\ge\tau,\qquad
 \dist(x_0+\tau \mathcal Y,x_0+\tau \mathcal Y')\ge s\tau/2.
\]
The last bound applies in the induction step to two distinct intervals of the same list.
With the preceding choices fixed, take a common exponent $C_D$ for the lower bounds on
$|\Gamma|$ and $|B_C|$, large enough that $L^{-C_D}\le s/2$ in
the induction step. We have $\tau\ge\mu$ and $\log_Q L$ bounded in terms
of $D,K$, with $Q_1\le L^{C_*}$ in the induction case. Thus the bounds on
$\delta_*$ and $|dz/de|$ give a common $p=p(D,K,A')$ such that
\[
 \tau L^{-C_D}\delta_*\ge(\mu/Q)^p,\qquad
 Q^{-p}\le |dx/dE|\le Q^p .
\]

Label the branches $x_j(E)$ in each original product. For distinct branches arising from the
same final product $\mathcal P$, we have $|x_j-x_k|\ge\tau\delta_*$. On $J=E_0+\tau J_*$,
\begin{gather*}
 |J|\ge\tau\delta_*,\qquad
 |B_C(E,x)|\ge\tau L^{-C_D}\delta_*\min\{1,\dist(x,Z_C(E))\},\\
 \dist\big(x_j,\partial I_C\cup(Z_C(E)\setminus\{x_j\})\big)
 \ge\tau L^{-C_D}\delta_*\ge(\mu/Q)^p.
\end{gather*}
At fixed $E$ and $0<|x-x_j|$ sufficiently small,
$\min\{1,\dist(x,Z_C(E))\}=|x-x_j|$. Hence
\[
 |\partial_x B_C(E,x_j)|=\lim_{x\to x_j}\frac{|B_C(E,x)|}{|x-x_j|}
 \ge\tau L^{-C_D}\delta_*\ge(\mu/Q)^p.
\]

The only restriction on $A$ used in choosing $p$ was $Q^A>L_{2D^2}^4$.
Since $\log_Q L_{2D^2}=10K^{2D^2}$, we can now choose
$A=A(D,\nu)\ge p$ with $A>40K^{2D^2}$.
Then $\overline J\subset(E_0-Q^A\tau,E_0+Q^A\tau)$.
Taking $A=\max_{1\le\nu<D}A(D,\nu)$ completes the induction.
\end{proof}

\Needspace{5.6\baselineskip}
\subsection[Critical points in the singular vector bases]{Critical points in the singular vector bases}\label{secframes}

{Theorem~\ref{acmain} requires a common zero of two corrected diagonal
entries. In Theorem~\ref{finite}, as in Section~\ref{transfers}, we know
only that two unperturbed entries vanish together. The opposite slopes
of their zero branches allow us to recover a common zero after correction
at a nearby energy. Theorem~\ref{acmain} then bounds the total count by
$d-2$ on a common interval. Formula~\eqref{acindex} and diagonal dominance
at the endpoints preserve the signed count in each product.}

Fix $E_0\in\R$, $h>0$ and finitely many compact intervals $I_C$.
On $\mathcal R_C=[E_0-h,E_0+h]\times I_C$ with coordinates $(E,x)$
take $n=n_C\ge1$ matrix functions
$X_i=\left(\begin{smallmatrix}A_i&B_i\\ C_i&\ast\end{smallmatrix}\right)\in\SL$
$(1\le i\le n)$ and functions $b_i>0$ $(1\le i<n)$.
In singular coordinates put
\begin{equation}\label{eq:singular-product}
 P_C=X_nD_{1/b_{n-1}}X_{n-1}\cdots D_{1/b_1}X_1,\qquad
 F_C=(P_C)_{11},\qquad \Phi_C=\pi/2-\arg(P_C e_1).
\end{equation}
For $n=1$ put $P_C=X_1$. The set of critical points at $E$ is
\[
 Z_C(E)=\{x\in I_C:F_C(E,x)=0\}=\{x\in I_C:\Phi_C(E,x)\in\pi\Z\}.
\]

\begin{theorem}\label{finite}
Fix $D\in\N$, $D\ge2$ and $0<k\le1\le M$. There is a constant
$C_{\rm f}\ge\max\{3,1/k\}$ depending only on $D,k,M$
with the following property. Let $d=\sum_C n_C\le D$, $H\ge2$,
$h\ge H^{-1}$ and $0<\mu\le\tau$. Assume the following.
\begin{enumerate}[\upshape (a)]
\item On each $\mathcal R_C$, $b_i\ge\mu$ and $\|b_i\|_{C^1}\le\tau$ for $1\le i<n_C$.
\item\label{finite-matrix} For each $C$ and $1\le i\le n_C$ there are $\lambda_i\in C^1(I_C)$ and
$z_i\in I_C$ such that on $\mathcal R_C$,
\[
 k\le|\lambda_i'|\le M,\quad |E-\lambda_i(x)|\le1,\quad
 \lambda_i(z_i)=E_0,\quad \dist(z_i,\partial I_C)\ge H^{-1}.
\]
The matrix $X_i$ extends in $C_x^1C_E^2$ to the union of the segments
from $(E,x)\in\mathcal R_C$ to $(\lambda_i(x),x)$. On this union, after choosing the sign of $X_i$,
\[
 A_i(\lambda_i(x),x)=0,\qquad \|X_i\|_{1,2}\le H,\qquad
 C_i\ge H^{-1},\qquad \partial_E A_i\ge H^{-1}.
\]
\item In one product, two distinct indices satisfy $z_i=z_j$ and
$\lambda_i'(z_i)\lambda_j'(z_j)<0$.
\item Fix the signs as in \textup{(\ref{finite-matrix})}. For each $(C,i)$, let $\widehat X_i\in C^1(\mathcal R_C,\SL)$
satisfy $\|\widehat X_i-X_i\|_{C^1(\mathcal R_C)}\le\tau^2$.
\end{enumerate}
In this theorem and its proof, replace the reference matrices $X_i$ by $\widehat X_i$
in~\eqref{eq:singular-product} to define $P_C,F_C,\Phi_C,Z_C$. If
\begin{equation}\label{tiny}
 H^{C_{\rm f}}\tau\le C_{\rm f}^{-1},\qquad
 \max_{C,i}\omega_{\lambda_i'}(H^{C_{\rm f}}\tau)\le C_{\rm f}^{-1},
\end{equation}
then with $\delta=(\mu/H)^{C_{\rm f}}$ there is a common open interval $J$,
\[
 \overline J\subset\{|E-E_0|<\min(h,H^{C_{\rm f}}\tau)\},\qquad |J|\ge\delta,
\]
on which the following conclusions hold.
\begin{enumerate}[\upshape (i)]
\item For each $C$ there are $r_C\in\N_0$ branches $x_j\in C^1(J)$ such that
\[
 Z_C(E)=\{x_j(E):1\le j\le r_C\}\quad(E\in J),\qquad
 \sum_C r_C\le d-2 .
\]
\item For each product and every $E\in J$,
\begin{gather*}
 \dist(x_j,\partial I_C)\ge\delta,\qquad |x_j-x_l|\ge\delta\quad(j\ne l),\\
 |(F_C)_x(E,x_j)|,\ |(F_C)_E(E,x_j)|\ge\delta,\qquad
 |F_C(E,x)|\ge\delta\min\{1,\dist(x,Z_C(E))\}\quad (x\in I_C).
\end{gather*}
\item At every critical point $(\Phi_C)_E>0$. For each product,
\[
 \sum_{x\in Z_C(E)}\sgn(\partial_x\Phi_C(E,x))
 =-\sum_{i=1}^{n_C}\sgn\lambda_i'\qquad(E\in J).
\]
\item Each branch has a $C^1$ inverse $E=\lambda(x)$ on $x_j(J)$ satisfying,
for every $t\ge0$,
\begin{equation}\label{slopes}
 C_{\rm f}^{-1}\le|\lambda'|\le\max_i\|\lambda_i'\|_\infty+H^{C_{\rm f}}\tau,\qquad
 \omega_{\lambda'}(t)
 \le\max_i\omega_{\lambda_i'}(t)+(H/\mu)^{C_{\rm f}}t+H^{C_{\rm f}}\tau .
\end{equation}
\end{enumerate}
\end{theorem}

\begin{proof}
{To locate the common zero after perturbation and compare slopes, we reduce}~\eqref{eq:singular-product}
to~\eqref{acprod} with $\|f_i-(E-\lambda_i)\|_{C^1}\le H^N\tau^2$.
The exponent $N$ depends only on $D,k,M$. Assume $\tau\le H^{-1}$ for now.
We choose $C_{\rm f}$ last so that~\eqref{tiny} enforces all smallness conditions.

Use hats for entries of $\widehat X_i$. With $t_i=E-\lambda_i(x)$
and $\xi_s=\lambda_i(x)+st_i$, \textup{(\ref{finite-matrix})} implies
\[
 a_i=\int_0^1(\partial_E A_i)(\xi_s,x)\,ds,\qquad
 A_i=t_i a_i,\qquad H^{-1}\le a_i\le H,\qquad
 \widehat C_i\ge H^{-1}-\tau^2\ge(2H)^{-1}.
\]
For $0<s<1$ the Jacobian determinant of $(E,x)\mapsto(\xi_s,x)$ is
$s>0$, so $\Int\mathcal R_C$ maps into the interior of the union of
segments. Evaluating derivatives of $A_i$ at $(\xi_s,x)$, we have
\[
 \partial_E[(\partial_E A_i)(\xi_s,x)]=s\,\partial_E^2 A_i,\qquad
 \partial_x[(\partial_E A_i)(\xi_s,x)]
 =\partial_x\partial_E A_i+(1-s)\lambda_i'\partial_E^2 A_i .
\]
Both derivatives are bounded by $C(M)H$ uniformly in $s,E,x$.
Dominated convergence justifies differentiation under the integral
and continuity up to the boundary. Thus $\|a_i\|_{C^1}\le C(M)H$. Put
\[
 \alpha_i=\sqrt{a_i/\widehat C_i},\quad
 \beta_i=\sqrt{a_i\widehat C_i},\quad d_i=a_i(\widehat X_i)_{22},\quad
 \widehat t_i=\widehat A_i/a_i .
\]
Since $\alpha_i\beta_i=a_i$ and $\beta_i/\alpha_i=\widehat C_i$,
\[
 D_{\alpha_i}H_{\widehat t_i}R_{\pi/2}H_{d_i}D_{\beta_i}
 =\begin{pmatrix}
 a_i\widehat t_i & (\widehat t_i d_i-1)/\widehat C_i\\
 \widehat C_i & d_i/a_i
 \end{pmatrix}
 =\widehat X_i .
\]
The last identity uses $\widehat t_i d_i-1=\widehat B_i\widehat C_i$.
Since $(2H)^{-1}\le a_i,\widehat C_i\le2H$ and
$\|a_i\|_{C^1}+\|\widehat X_i\|_{C^1}\le C(M)H$, the product and
chain rules give, for some $N\ge0$,
\[
 \|\alpha_i^{\pm1}\|_{C^1}+\|\beta_i^{\pm1}\|_{C^1}
    +\|d_i\|_{C^1}+\|1/a_i\|_{C^1}\le H^N.
\]

To combine the diagonal factors on either side of $D_{1/b_i}$,
put $\gamma_i=b_i/(\alpha_i\beta_{i+1})$ for $i<n$.
Then
\[
 \begin{aligned}
 D_{\beta_{i+1}}D_{1/b_i}D_{\alpha_i}&=D_{1/\gamma_i},\\
 R_{\pi/2}H_{d_{i+1}}D_{1/\gamma_i}H_{\widehat t_i}
 &=K_{\gamma_i}H_{\gamma_i^2d_{i+1}}H_{\widehat t_i}
 =K_{\gamma_i}H_{f_i},\qquad f_i=\widehat t_i+\gamma_i^2d_{i+1}.
 \end{aligned}
\]
Since $H_{d_1}e_1=e_1$, for $f_n=\widehat t_n$ we have
\begin{equation}\label{coord}
 \begin{gathered}
 v=H_{f_n}(K_{\gamma_{n-1}}H_{f_{n-1}})\cdots(K_{\gamma_1}H_{f_1})e_2,\qquad
 B=e_1^{\mathsf T}v,\\
 P_C e_1=\beta_1D_{\alpha_n}v,\qquad F_C=\alpha_n\beta_1 B .
 \end{gathered}
\end{equation}
By the product rule, increasing $N$ in terms of $D,k,M$ alone if necessary,
we obtain
\[
 \begin{aligned}
 \gamma_i&\ge H^{-N}\mu,\qquad
 \|\gamma_i\|_{C^1}
 \le C_D\|b_i\|_{C^1}\|\alpha_i^{-1}\|_{C^1}
               \|\beta_{i+1}^{-1}\|_{C^1}\le H^N\tau,\\
 \|f_i-t_i\|_{C^1}
 &\le \left\|\frac{\widehat A_i-A_i}{a_i}\right\|_{C^1}
       +\|\gamma_i^2 d_{i+1}\|_{C^1}
 \le H^N\tau^2=:\nu ,
 \end{aligned}
\]
with the second term omitted at $i=n$.

To pass from $t_i=t_j=0$ to $f_i=f_j=0$ in Theorem~\ref{acmain},
we vary $E$ by $O_{k,M}(\nu)$. The key is that the derivatives of the
two roots with respect to $E$ have opposite signs.

Put $Q=2+D+(2M+2)+2/k\ge10$. With $A=A(D)\ge1$ from
Theorem~\ref{acmain}, require
\[
 C_{\rm f}>5Q^A,\qquad
 C_{\rm f}\ge(2+A)N+2A\log_2 Q .
\]
Write $\varepsilon_{\rm f}=C_{\rm f}^{-1}<Q^{-A}/5<k/10$.
Since $C_{\rm f}-N\ge2A\log_2 Q$ and $H\ge2$, \eqref{tiny} gives
$\tau<Q^{-2A}$, and $H^{C_{\rm f}-1-N}\ge Q^{2A}/2\ge2Q^A$.
As $1/k+2M/k^2\le Q^3$, we have $(1/k+2M/k^2)\tau\le Q^{3-2A}\le Q^A$.

For $r=2M\nu/k$ we obtain
\[
 \begin{aligned}
 \frac{\nu+r}{k}+Q^A H^N\tau
 &=H^N\tau\big[(1/k+2M/k^2)\tau+Q^A\big]\\
 &\le 2Q^A H^N\tau\le H^{C_{\rm f}-1}\tau
 \le\varepsilon_{\rm f}/H .
 \end{aligned}
\]
In particular $r\le(\nu+r)/k<1/(2H)$. For $|E-E_0|\le r$ and $x\in\partial I_C$,
\[
 |f_i(E,x)-t_i(E_0,x)|\le r+\nu\le k\varepsilon_{\rm f}/H<k/H
 \le |t_i(E_0,x)|.
\]
Thus $f_i$ retains opposite endpoint signs.
For $\sigma_i=-\sgn\lambda_i'$,
\[
 \sigma_i(f_i)_x\in[k-\nu,M+\nu],\qquad (f_i)_E\in[1-\nu,1+\nu].
\]

The unique interior root $\widetilde z_i(E)$ therefore satisfies
\begin{gather*}
 k|\widetilde z_i(E)-z_i|
 \le|\lambda_i(\widetilde z_i(E))-E_0|\le\nu+|E-E_0|,\\
 -\sigma_i\widetilde z_i'
 =\frac{(f_i)_E}{\sigma_i(f_i)_x}(E,\widetilde z_i(E))\ge\frac1{2M}.
\end{gather*}
Hence $|\widetilde z_i(E)-z_i|<1/(2H)$. For $i,j$ as in \textup{(c)},
\[
 |(\widetilde z_i-\widetilde z_j)(E_0)|\le2\nu/k=r/M,\qquad
 -\sigma_i(\widetilde z_i-\widetilde z_j)'\ge1/M.
\]
Thus $-\sigma_i(\widetilde z_i-\widetilde z_j)$ is strictly increasing,
nonpositive at $E_0-r$ and nonnegative at $E_0+r$. Hence the two roots
coincide at a unique $E_1\in[E_0-r,E_0+r]$.

To apply Theorem~\ref{acmain} at $E_1$, we keep $D,\sigma_i$ and
replace $b_i,z_i$ by $\gamma_i,\widetilde z_i(E_1)$.
We take $\kappa=k/2$, $h_0=\rho=1/(2H)$ and use $2M+2$ and
$H^{-N}\mu$ in place of $M$ and $\mu$, respectively.
Since $r+h_0\le H^{-1}\le h$, the new rectangles lie in $\mathcal R_C$. There
\[
 |f_i|\le1+\nu,\qquad \gamma_i\le H^N\tau\le1/4,\qquad
 (f_i)_E,\ \sigma_i(f_i)_x\in[\kappa,2M+2].
\]
From $\nabla t_i=(1,-\lambda_i')$ and $\|f_i-t_i\|_{C^1}\le\nu$,
\begin{gather*}
 \tau'=\max_{\substack{C,\,1\le i<n_C\\1\le j\le n_C}}
 \gamma_i(E_1,\widetilde z_j(E_1))\le H^N\tau,\\
 \omega_{\nabla f}(t)\le\max_{C,i}\omega_{\lambda_i'}(t)+2\nu .
\end{gather*}
Combining $|E_1-E_0|\le r$ with the preceding estimates gives
\[
 \begin{gathered}
 |E_1-E_0|+Q^A\tau'\le r+Q^A H^N\tau
 \le H^{C_{\rm f}-1}\tau\le\varepsilon_{\rm f}/H,\\
 \begin{aligned}
 \omega_{\nabla f}(Q^A\tau')+\|\nabla\gamma\|_\infty
 &\le\max_{C,i}\omega_{\lambda_i'}(H^{C_{\rm f}}\tau)+2\nu+H^N\tau\\
 &\le4\varepsilon_{\rm f}<Q^{-A}.
 \end{aligned}
 \end{gathered}
\]
Since $H^{C_{\rm f}-1}\tau<\min\{H^{C_{\rm f}}\tau,h_0,\rho\}$,
Theorem~\ref{acmain} supplies a common $J$ with $\overline J$ in the stated range.
Its length, root separation and boundary distances are at least
$\delta_0=(H^{-N}\mu/Q)^A$.

Now $F_C=\alpha_n\beta_1 B$ by~\eqref{coord}, with
$\alpha_n\beta_1\ge H^{-2N}$. This proves (i) and
\[
 |F_C|\ge H^{-2N}\delta_0\min\{1,\dist(x,Z_C(E))\},\qquad
 |(F_C)_x(E,x_j)|\ge H^{-2N}\delta_0.
\]
Since $Q^{-A}\le|x_j'|\le Q^A$, the inverse $\lambda=x_j^{-1}$ is $C^1$
on $x_j(J)$ with $Q^{-A}\le|\lambda'|\le Q^A$.
Differentiating $F_C(\lambda(x),x)=0$ yields
$|(F_C)_E|=|(F_C)_x/\lambda'|\ge Q^{-A}H^{-2N}\delta_0$.
Since $Q^A>A$, $H\ge2$ and $\mu<1$, the lower bounds on $C_{\rm f}$ give
\[
 (\mu/H)^{C_{\rm f}}\le\mu^A H^{-(2+A)N}Q^{-2A}
 =Q^{-A}H^{-2N}\delta_0.
\]
This proves (ii) and the lower slope bound in (iv).

To sharpen the bound on $|\lambda'|$, we compare $\lambda'$ with a convex
combination of the $\lambda_i'$.
In the product for $v$ in~\eqref{coord}, let $q_i$ be the second coordinate just
before $H_{f_i}$ acts. Thus $q_1=1$. Put $W=\sum_i q_i^2\ge1$,
$p_i=q_i^2/W$ and $S_\xi=-\det(v,\partial_\xi v)$ for $\xi=E,x$.
By~\eqref{acang},
\[
 \frac{S_\xi}{W}=\sum_i p_i(f_i)_\xi
   -\frac2W\sum_{i<n}(\gamma_i)_\xi q_iq_{i+1},\qquad
 \frac2W\sum_{i<n}|q_iq_{i+1}|\le2.
\]
With $m=\sum_i p_i\lambda_i'$ and
$\Delta=\nu+2H^N\tau\le3H^N\tau\le3\varepsilon_{\rm f}<1/2$, we have
\[
 \begin{gathered}
 \max\left\{\left|\frac{S_E}W-1\right|,\left|\frac{S_x}W+m\right|\right\}
 \le\sum_i p_i\nu+2\max_{i<n}\|\nabla\gamma_i\|_\infty
 \le\Delta,\\
 \begin{aligned}
 \left|-\frac{S_x}{S_E}-m\right|
 &\le\frac{|S_x/W+m|+|m|\,|1-S_E/W|}{S_E/W}
 \le\frac{(1+|m|)\Delta}{1-\Delta}\\
 &\le6(1+M)H^N\tau\le\tfrac12H^{C_{\rm f}}\tau .
 \end{aligned}
 \end{gathered}
\]
The last inequality uses $H^{C_{\rm f}-N}\ge Q^{2A}\ge12(1+M)$.
At $F_C=0$, $v\parallel e_2$ by~\eqref{coord}, so varying
$\beta_1D_{\alpha_n}$ alone fixes the line.
Since $\|D_{\alpha_n}e_2\|^{-2}=\alpha_n^2$ and $S_E\ge(1-\Delta)W$,
\begin{gather*}
 d\Phi_C=-\alpha_n^2\,d\arg v,\qquad
 (\Phi_C)_E=\alpha_n^2S_E/\|v\|^2>0,\\
 \lambda'=-S_x/S_E,\qquad |\lambda'-m|\le\tfrac12H^{C_{\rm f}}\tau .
\end{gather*}

To estimate the variation of $m$ we differentiate only the weights.
Write $\dot q_i=(\partial_x+\lambda'\partial_E)q_i$ along the branch
and similarly for $p_i$. Since $\gamma_i\ge H^{-N}\mu$
and $|\lambda'|\le Q^A$,
\[
 \left|\frac{d}{dx}\frac1{\gamma_i}\right|
 \le(1+Q^A)\|\nabla\gamma_i\|_\infty(H^N/\mu)^2.
\]
The product defining each $q_i$ has fewer than $2D$ factors.
Using the preceding coefficient bounds and $|\lambda'|\le Q^A$ in
the product rule, we obtain $4M\|\dot q\|\le(H/\mu)^{C_{\rm f}}$
for $C_{\rm f}$ sufficiently large in terms of $D,k,M$, as $H/\mu\ge2$.
Since $W=\|q\|^2\ge1$, differentiation and Cauchy--Schwarz give
\begin{gather*}
 \dot p_i=\frac{2q_i\dot q_i}W-\frac{2p_i}W\sum_l q_l\dot q_l,\\
 M\sum_i|\dot p_i|\le\frac{4M}W\sum_i|q_i\dot q_i|
 \le\frac{4M\|\dot q\|}{\|q\|}\le(H/\mu)^{C_{\rm f}}.
\end{gather*}

For $x,y\in x_j(J)$ with $|x-y|\le t$, we integrate the bound on
$M\sum_i|\dot p_i|$ between $x$ and $y$ to obtain
\[
 \begin{aligned}
 |m(x)-m(y)|
 &\le\sum_i p_i(x)|\lambda_i'(x)-\lambda_i'(y)|
        + M\sum_i|p_i(x)-p_i(y)|\\
 &\le\max_i\omega_{\lambda_i'}(t)+(H/\mu)^{C_{\rm f}}t.
 \end{aligned}
\]
Passing from $m$ to $\lambda'$ adds at most $\tfrac12 H^{C_{\rm f}}\tau$
at each of $x$ and $y$. By convexity,
$|\lambda'|\le|m|+\tfrac12 H^{C_{\rm f}}\tau
\le\max_i\|\lambda_i'\|_\infty+\tfrac12 H^{C_{\rm f}}\tau$.
This proves~\eqref{slopes}. We take $\varepsilon_{\rm f}$ to be the
reciprocal of the final $C_{\rm f}$. Increasing $C_{\rm f}$ strengthens
the hypotheses in~\eqref{tiny} and relaxes the bounds in the conclusions
since $\mu\le\tau<1$ and $H\ge2$.

Finally, $\Delta\le3H^N\tau\le3\varepsilon_{\rm f}/H$ since $C_{\rm f}-N\ge1$.
By the bound on $|E_1-E_0|+Q^A\tau'$ above,
$|E-E_0|\le\varepsilon_{\rm f}/H$ on $J$.
For $E\in J$ and $x\in\partial I_C$, the matrix
$\mathsf J=\mathsf J(f,\gamma)$ satisfies
$\sum_{j\ne i}|\mathsf J_{ij}|\le2H^N\tau$ for each $i$, and
\[
 \begin{aligned}
 |f_i(E,x)-t_i(E_0,x)|+2H^N\tau
 &\le |E-E_0|+\Delta\\
 &\le4\varepsilon_{\rm f}/H<k/H\le|t_i(E_0,x)|.
 \end{aligned}
\]
By strict diagonal dominance, at $x\in\partial I_C$ we have
$n_+(\mathsf J(E,x))=\sum_i\mathbf1_{\{E_0>\lambda_i(x)\}}$.
At a zero, $\partial_x\Phi_C=-\alpha_n^2\partial_x\arg v\ne0$ by (ii).
For $I_C=[x_-,x_+]$ the index formula~\eqref{acindex} now reads
\[
 \sum_{x\in Z_C(E)}\sgn(\partial_x\Phi_C)
 =\sum_i\big(\mathbf1_{\{E_0>\lambda_i(x_+)\}}
            -\mathbf1_{\{E_0>\lambda_i(x_-)\}}\big)
 =-\sum_i\sgn\lambda_i' ,
\]
as each $\lambda_i$ crosses $E_0$ once. This proves (iii).
\end{proof}

\Needspace{5.6\baselineskip}
\section[Repeated returns and the number of critical points]{Repeated returns and the number of critical points}\label{angTower}

{\editcolor To study repeated visits near a group of critical points of one
sign, we model the returns by a two-sided sequence of matrices and count
crossings over one period in phase.}

{A nonzero solution decaying at both ends exists exactly when the {stable and unstable directions} coincide. {A shift by one period
in phase applies the same projective map to both directions.} The crossings therefore repeat in phase
even when the angle difference does not.}

\Needspace{5.6\baselineskip}
\subsection[Counting crossings of the stable and unstable directions]{{Counting crossings of the stable and unstable directions}}

{Suppose that shifting the sequence by $m$ places amounts to shifting the phase by
$\epsilon$. Under the hypotheses below, comparing lifts of the stable and unstable
directions gives a signed crossing count of absolute value $m$ over one period with
endpoints away from crossings. The phase derivative of the lifted angle difference has
the same sign at every crossing. By periodicity of the crossing set, each half-open
interval of length $\epsilon$ therefore contains exactly $m$ crossings.}

Fix a parameter interval $\mathcal E$, an integer $m\ge1$, a sign
$\sigma\in\{-1,1\}$ and a phase increment $\epsilon>0$. Put
$P=[-2\epsilon,3\epsilon]$. Fix $0<\mu\le1/2$ and $\Lambda\ge16/\mu$.
For $j\in\Z$ and $(E,y)\in\mathcal E\times\R$ suppose
\begin{gather*}
 L_j,g_j\in C^1(\mathcal E\times\R),\qquad
 L_j\ge\Lambda,\qquad |g_j|\le\pi/3,\\
 B_j=D_{L_j}R_{\pi/2-g_j},\qquad
 (L_{j+m},g_{j+m})(E,y)=(L_j,g_j)(E,y+\epsilon).
\end{gather*}
Fix integers $l\le0\le r$. On the left and right tails, respectively, assume
\begin{equation}\label{eqTails}
 \sigma\sin g_j\le-\mu\quad(j<l),\qquad
 \sigma\sin g_j\ge\mu\quad(j>r)
 \qquad\text{on }\mathcal E\times P .
\end{equation}
With the maximum norm for $\nabla=(\partial_E,\partial_y)$ and
$0<\kappa\le1\le M$, assume on $\mathcal E\times\R$ that
\begin{equation}\label{eqTor}
 \kappa\le\partial_E g_j\le M,\qquad
 0\le\sigma\partial_y g_j\le M,\qquad
 \eta:=\sup_{j,E,y}\frac{|\nabla\log L_j|}{L_j}\le\kappa/16 .
\end{equation}
On $\mathcal E\times P$ assume also $\sigma\partial_y g_j\ge\kappa$
for $l\le j\le r$. Let $S$ satisfy
\[
 \max\{\kappa^{-1},M,\sup_{j,E,y}|\nabla\log L_j|\}\le e^S,
 \qquad
 \sum_{j=l}^r\log L_j\le S\quad\text{on }\mathcal E\times P .
\]
Since the sum includes $j=0$ and all its terms are positive,
$S\ge\log\Lambda\ge\log(16/\mu)>1$.
Unless specified, $C$ is absolute and may increase.

Let $h_\ell$ be the lift of the projective action of $D_\ell$ fixing $0$, as in
Section~\ref{sec2}. Then $f_j(v)=h_{L_j}(\pi/2-g_j+v)$ lifts the projective action of
$B_j$.

For each end we seek a solution $(v_j^\pm)_{j\in\Z}$ of
$v_{j+1}^\pm=B_jv_j^\pm$ with $\|v_0^\pm\|=1$ and
$v_j^\pm\to0$ as $j\to\pm\infty$. {The lines $\R v_j^+$ and $\R v_j^-$ are the stable and unstable directions, respectively.}
For continuous lifts
$u=\arg v_0^-$, $s=\arg v_0^+$ put
$\Delta=s-u$ and $Z(E)=\{y\in\R:\Delta(E,y)\in\pi\Z\}$.
Set $v_j=v_j^-$ for $j<0$ and $v_j=v_j^+$ for $j\ge0$. Write
$n_j=\|v_j\|$, $W=\sum_{j\in\Z}n_j^2$, $X_j=(B_jv_j)_1(B_jv_j)_2$.

\begin{proposition}\label{propTower}
\begin{enumerate}[\upshape (i)]
\item The {stable and unstable directions} exist uniquely and are $C^1$ on
$\mathcal E\times\R$. On $\mathcal E\times P$,
\begin{gather*}
 d_\pi(\arg v_j^-)\le\mu/4\quad(j\le l),\qquad
 d_\pi(\arg v_j^+-g_j)\le\mu/4\quad(j>r),\\
 |\nabla\arg v_j^-|\le e^{CS}\quad(j\le l),\qquad
 |\nabla\arg v_j^+|\le e^{CS}\quad(j>r).
\end{gather*}
\item For each $E\in\mathcal E$, $\sin\Delta(E,\cdot)$ has exactly $m$ simple zeros
in every $[\theta,\theta+\epsilon)$, $\theta\in\R$. Any increasing enumeration
$(z_k)_{k\in\Z}$ of $Z(E)$ continues to $C^1$ branches on $\mathcal E$ with
\[
 z_{k+m}=z_k+\epsilon,\qquad
 \frac{\kappa}{4M}\le-\sigma z_k'\le\frac{4M}{\kappa},
 \qquad z_{k+1}-z_k\ge e^{-CS}.
\]
\item On $\mathcal E\times P$, $|\nabla n_j^2|\le e^{CS}$ for $l\le j\le r$ and
\begin{equation}\label{eqTMass}
 1\le W\le e^{CS},\qquad
 \sum_{j\notin[l,r]}n_j^2\le\frac{8W}{(\Lambda\mu)^2},
 \qquad |X_j|\le L_j^{-1}n_jn_{j+1}.
\end{equation}
\item For $w=E,y$ on $\mathcal E\times P$,
\begin{gather}\label{eqTact}
 \partial_w\Delta
 =\sum_{j\in\Z}\bigl((\partial_w g_j)n_j^2+
                           2(\partial_w\log L_j)X_j\bigr),\\
 \label{eqTder}
 \partial_E\Delta,\ \sigma\partial_y\Delta\in[(\kappa/2)W,\,2MW] .
\end{gather}

On $\mathcal E\times[-\epsilon,2\epsilon]$,
$d_\pi(\Delta(E,y))\ge(\kappa/2)\dist(y,Z(E))$.
\end{enumerate}
\end{proposition}

\begin{proof}
\emph{Contraction on both tails.}
On $\mathcal E\times P$ we propagate forward by $f_j$ on the left
tail and backward by $f_j^{-1}$ on the right. Modulo $\pi$ these maps are
\[
 T_j(v)=\begin{cases}
 \arctan(L_j^{-2}\cot(g_j-v)),&j<l,\quad |v|\le\mu/4,\\
 g_j-\arctan(L_j^{-2}\cot v),&j>r,\quad |v-g_{j+1}|\le\mu/4 .
 \end{cases}
\]
Take $t=g_j-v$ for $j<l$ and $t=v$ for $j>r$.
The input bounds and~\eqref{eqTails} give $|\sin t|\ge3\mu/4$,
using the condition at $j+1$ on the right.
With $D=\sin^2t+L_j^{-4}\cos^2t$,
\[
 |\arctan(L_j^{-2}\cot t)|\le 2/(\Lambda^2\mu)<\mu/4,\qquad
 \partial_vT_j=L_j^{-2}/D\le 4/(\Lambda\mu)^2\le1/2 .
\]
Thus each output lies in the next interval. At fixed $v$,
\[
 |\nabla\arctan(L_j^{-2}\cot t)|
 \le\tfrac12\bigl(|\nabla t|+2|\nabla\log L_j|\bigr).
\]
For $w=v,E,y$ we have
$\partial_w\partial_vT_j=-\partial_vT_j(2\partial_w\log L_j+\partial_w D/D)$.
Since $D\ge(3\mu/4)^2$, $\mu^{-1}\le e^S$ and
$|\partial_w D|\le2|\partial_wt|+4L_j^{-4}|\partial_w\log L_j|$,
we obtain on each input interval
\[
 |\nabla T_j|\le e^{CS},\qquad
 |\partial_v^2T_j|+|\nabla\partial_vT_j|\le e^{CS} .
\]
Here $\nabla$ acts at fixed $v$, and $\nabla T_j$ includes the term
$\nabla g_j$ for $j>r$.

For $N>\max\{-l,r\}$ iterate from $\vartheta_{-N}=0$ to $l$ by
$\vartheta_{j+1}=T_j(\vartheta_j)$, and from $\vartheta_N=g_N$ to $r+1$
by $\vartheta_j=T_j(\vartheta_{j+1})$. The chain rule sends a
derivative bound $b$ to $e^{CS}+b/2$, so
$|\nabla\vartheta_j|\le M+2e^{CS}\le e^{C'S}$.
Compare two iterations on the same tail from their first common index.
After $n$ common steps let $d_n=|v-v'|$ and $p_n=|\nabla v-\nabla v'|$
for the two angles $v,v'$. The preceding bounds give $d_0+p_0\le e^{CS}$
uniformly in the starting indices. For the next map $T_j$, the chain
rule and integration of $\partial_v^2T_j,\nabla\partial_vT_j$ between
$v$ and $v'$ give, since $|\nabla v'|\le e^{CS}$,
\[
 d_{n+1}\le d_n/2,\qquad
 p_{n+1}\le p_n/2+e^{CS}d_n.
\]
By induction,
\[
 d_n\le2^{-n}d_0,\qquad p_n\le2^{-n}(p_0+2n e^{CS}d_0).
\]
At a fixed tail index, $n\to\infty$ as both starting indices recede.
Thus the angles converge uniformly in $C^1$ on $\mathcal E\times P$,
preserving the recursions and derivative bounds.

Every middle product $A=B_k\cdots B_i$ with $l\le i\le k\le r$ has
$k-i+1\le S/\log\Lambda$ factors. Since
$\|\nabla B_j^{\pm1}\|\le Ce^SL_j$, the product rule yields
\[
 \|A^{\pm1}\|\le\prod_{j=i}^k L_j\le e^S,\qquad
 \|\nabla A^{\pm1}\|\le C(k-i+1)e^S\prod_{j=i}^k L_j\le e^{CS}.
\]
Propagate unit vectors on the limiting lines forward from $l$ and
backward from $r+1$ to form $w_j^-,w_j^+$. In the middle,
$\|w_j^\pm\|_{C^1}\le e^{CS}$ and $\|w_0^\pm\|\ge e^{-S}$.
Normalize $v_j^\pm=w_j^\pm/\|w_0^\pm\|$ and extend by invertibility.
Then $|\nabla n_j^2|\le2n_j|\nabla v_j^\pm|\le e^{CS}$ for $l\le j\le r$,
using $-$ for $j<0$ and $+$ for $j\ge0$. We have $\|B_jv_j\|=n_{j+1}$
even at $j=-1$, where $\|B_{-1}v_{-1}\|=\|v_0^-\|=\|v_0^+\|=1$.

For $j<l$, $n_{j+1}\ge|(B_jv_j)_1|
=L_jn_j|\sin(g_j-\arg v_j)|\ge(\Lambda\mu/2)n_j$.
For $j>r$, $(\mu/2)n_j\le|(v_j)_2|\le\Lambda^{-1}n_{j-1}$.
Thus on either tail the ratio of successive norms moving away from
$[l,r]$ is at most $2/(\Lambda\mu)\le1/8$, so the norms decay geometrically.
For fixed $(E,y)$, any two solutions of the recurrence have constant
determinant since $\det B_j=1$. If both decay at the same end, this
constant is zero. Thus the decaying line at each end is unique.
For $y\in P$, $n\in\Z$,
\[
 B_j(E,y+n\epsilon)=B_{j+nm}(E,y)
 \quad\Longrightarrow\quad
 \R v_j^\pm(E,y+n\epsilon)=\R v_{j+nm}^\pm(E,y).
\]
These extensions agree on overlaps and admit global $C^1$ lifts on
the simply connected strip $\mathcal E\times\R$.

\emph{Derivatives of the angle difference.}
For $w=E,y$ put $d_j^\pm=\det(v_j^\pm,\partial_wv_j^\pm)$.
On each step use the same solution at both ends, $v^-$ for $j<0$
and $v^+$ for $j\ge0$. With $q=R_{\pi/2-g_j}v_j$, $p=D_{L_j}q=B_jv_j$,
\[
 (\partial_w B_j)v_j
 =(\partial_w\log L_j)(p_1,-p_2)^{\mathsf T}
  -(\partial_wg_j)D_{L_j}R_{\pi/2}q .
\]
Since $\det B_j=1$ and $\det(p,D_{L_j}R_{\pi/2}q)=\|q\|^2=n_j^2$,
\[
 d_j^\pm-d_{j+1}^\pm=-\det(p,(\partial_w B_j)v_j)
   =(\partial_w g_j)n_j^2+2(\partial_w\log L_j)X_j .
\]
The geometric tail bounds and the middle estimates imply
$1=n_0^2\le W\le e^{CS}$. Even when $l=r$,
\[
 \sum_{j\notin[l,r]} n_j^2
 \le \frac4{(\Lambda\mu)^2}\Big(\sum_{j\le l}n_j^2+\sum_{j\ge r}n_j^2\Big)
 \le \frac{8W}{(\Lambda\mu)^2}.
\]
Also $|X_j|\le n_{j+1}|(B_jv_j)_2|\le L_j^{-1}n_jn_{j+1}$, proving
\eqref{eqTMass}. By Cauchy--Schwarz,
$\sum_j|\nabla\log L_j|\,|X_j|\le\eta\sum_j n_jn_{j+1}\le\eta W$.

The determinant differences are therefore absolutely summable.
Telescoping separately over $-N\le j<0$ and $0\le j<N$ and using
$\|v_0^\pm\|=1$, we obtain
\[
 d_{-N}^--d_0^-+d_0^+-d_N^+
 \longrightarrow d_0^+-d_0^-=\partial_w(s-u),
\]
since $|d_j^\pm|=n_j^2|\partial_w\arg v_j^\pm|\le e^{CS}n_j^2\to0$
at the respective ends. This proves~\eqref{eqTact}.
For $D_w=\partial_E$ or $\sigma\partial_y$, $D_wg_j\ge0$ everywhere
and $D_wg_j\ge\kappa$ for $l\le j\le r$ on $\mathcal E\times P$. Thus
\[
 \left[\kappa\left(1-\frac8{(\Lambda\mu)^2}\right)-2\eta\right]W
 \le D_w\Delta\le(M+2\eta)W .
\]
Here $\Lambda\mu\ge16$ and $\eta\le\kappa/16$, as required in~\eqref{eqTder}.

\emph{Number of crossings per period.}
Fix $E$ and let $\Phi_y=f_{m-1}\circ\cdots\circ f_0$ be the composition at phase $y$.
Since $B_j(y+\epsilon)=B_{j+m}(y)$, uniqueness implies for $v=u,s$
\[
 v(y+\epsilon)-\Phi_y(v(y))\in\pi\Z .
\]
By continuity the two differences are constant in $y$. To compute the change in
$\lfloor\Delta/\pi\rfloor$ over one period, we evaluate the difference for $u$ on the left tail
and that for $s$ on the right. Write
$y=y_0+n\epsilon$, $0\le y_0<\epsilon$, so $B_j(y)=B_{j+nm}(y_0)$.
If $(n+2)m\le l$, then $j+nm,j+(n+1)m\le l$ for $0\le j\le m$.
For these $j$ choose $\beta_j=\arg v_j^-(y)\bmod\pi$ in $[-\mu/4,\mu/4]$.
For $0\le j<m$,
$\sigma(g_j-\beta_j)\le-3\mu/4$ and $|g_j-\beta_j|\le\pi/3+\mu/4<\pi/2$.
Since $h_{L_j}$ fixes $0,\pi/2,\pi$ and is strictly increasing,
\[
 \pi/2-g_j+\beta_j\in
 \begin{cases}
 (\pi/2,\pi),&\sigma=1,\\
 (0,\pi/2),&\sigma=-1
 \end{cases}
 \quad\Longrightarrow\quad
 f_j(\beta_j)-\beta_{j+1}=\pi\,\mathbf1_{\{\sigma=1\}} .
\]

If $nm>r$, take $\beta_j=\arg v_j^+(y)\bmod\pi$ with
$|\beta_j-g_j|\le\mu/4$. Here
\[
 \pi/2-g_j+\beta_j\in[\pi/2-\mu/4,\pi/2+\mu/4]\subset(0,\pi),
 \qquad 0<\sigma\beta_{j+1}<\pi .
\]
Since $h_{L_j}$ maps $(0,\pi)$ onto itself, $0<f_j(\beta_j)<\pi$,
so $f_j(\beta_j)-\beta_{j+1}=\pi\,\mathbf1_{\{\sigma=-1\}}$.
For $y,y+\epsilon$ on the same tail, uniqueness of the representative implies
$\beta_m(y)=\beta_0(y+\epsilon)$, using $g_m(y)=g_0(y+\epsilon)$
on the right. By $\pi$-equivariance the shifts add,
\[
 \Phi_y(\beta_0(y))-\beta_0(y+\epsilon)
   =\sum_{j=0}^{m-1}\bigl(f_j(\beta_j)-\beta_{j+1}\bigr).
\]
On each tail $\beta_0$ varies continuously, since it is the unique
representative within $\mu/4<\pi/2$ of $0$ on the left and of $g_0$
on the right.
Hence $u-\beta_0$ on the left and $s-\beta_0$ on the right are constant
multiples of $\pi$. These cancel by equivariance, so for all $(E,y)$
\begin{gather*}
 u(y+\epsilon)=\Phi_y(u(y))-m\pi\,\mathbf1_{\{\sigma=1\}},\\
 s(y+\epsilon)=\Phi_y(s(y))-m\pi\,\mathbf1_{\{\sigma=-1\}}.
\end{gather*}

Write $\Delta(y)=k\pi+t$ with $k\in\Z$ and $0\le t<\pi$. Then
\[
 \Delta(y+\epsilon)=(k+\sigma m)\pi+
        \Phi_y(u(y)+t)-\Phi_y(u(y)).
\]
By strict increase and $\pi$-equivariance the last difference
lies in $[0,\pi)$ and vanishes exactly for $t=0$. Hence
\[
 Z(E)+\epsilon=Z(E),\qquad
 \left\lfloor\frac{\Delta(y+\epsilon)}{\pi}\right\rfloor
 -\left\lfloor\frac{\Delta(y)}{\pi}\right\rfloor=\sigma m .
\]

Choose $y\in[0,\epsilon)\setminus Z(E)$ by~\eqref{eqTder}.
Then $y+\epsilon\notin Z(E)$ and $\sigma\Delta_y>0$ on $[y,y+\epsilon]\subset P$.
Thus the absolute value of the preceding difference counts exactly
$m$ crossings in $[y,y+\epsilon)$.
Every half-open period contains one representative of each class,
even when an endpoint is a zero.

To transfer slopes beyond $P$, differentiate the two lift identities
in $(E,y)$ before evaluating at a crossing. Write $\Phi_y'$ for the
input derivative. Since $s-u\in\pi\Z$ at a crossing, $\pi$-equivariance
gives $\Phi_y'(s)=\Phi_y'(u)$. The partial derivatives of $\Phi_y$
in $(E,y)$ at fixed input also agree at $s$ and $u$, so they cancel
on subtraction. Each $f_j$ has positive input derivative since $h_{L_j}'>0$.
The chain rule now gives
\[
 \nabla\Delta(E,y+\epsilon)=\Phi_y'(u)\nabla\Delta(E,y),\qquad
 \Phi_y'(u)>0 .
\]
Thus translation by $\pm\epsilon$ preserves simplicity and $\Delta_E/\Delta_y$.

Translate $z_k,z_{k+1}$ together so $z_k\in[0,\epsilon)$. By periodicity,
$z_{k+1}\le z_k+\epsilon<2\epsilon$. Since the levels differ by $\pi$,
\eqref{eqTder} implies
\[
 -\sigma z_k'=\frac{\Delta_E}{\sigma\Delta_y}
 \in[\kappa/(4M),4M/\kappa],\qquad
 \epsilon\ge z_{k+1}-z_k\ge\pi/\|\Delta_y\|_{\infty,P}\ge e^{-CS}.
\]
The bound $|z_k(E)-z_k(E')|\le(4M/\kappa)|E-E'|$ ensures a limiting
root at each finite endpoint of continuation in $\mathcal E$.
Simplicity extends the branches and separation preserves order.
Thus $z_{k+m}=z_k+\epsilon$. For $-\epsilon\le y\le2\epsilon$ choose
$z_k\le y\le z_{k+1}$. Since $z_{k+1}-z_k\le\epsilon$, both roots
lie in $[y-\epsilon,y+\epsilon]\subset P$ and meet consecutive levels, so
\[
 d_\pi(\Delta(E,y))
 =\min_{i=k,k+1}|\Delta(E,y)-\Delta(E,z_i)|
 \ge(\kappa/2)\dist(y,Z(E)).\qedhere
\]
\end{proof}

\Needspace{5.6\baselineskip}
\subsection[Persistence of transverse intersections]{Persistence of transverse intersections}

{A perturbation can move a crossing across an endpoint.
Keeping {the endpoints of a phase interval of length $\epsilon$} away from all crossings
ensures that the count persists under small $C^1$ perturbations.}

\begin{lemma}\label{lemTfin}
Fix a lift of $\Delta$ and intervals $I=[\theta,\theta+\epsilon]\subset[-\epsilon,2\epsilon]$,
$J\subset\mathcal E$. For $\widetilde\Delta\in C^1(\mathcal E\times P)$,
$\delta\ge0$ and $d>0$, suppose $\|\widetilde\Delta-\Delta\|_{C^1}\le\delta$ and
\[
 \inf_{E\in J}\dist(\partial I,Z(E))\ge d,\qquad
 \delta\le(\kappa/8)\min\{1,d\}.
\]
For $E\in J$ let $z_1<\cdots<z_m$ enumerate $Z(E)\cap I$.
Then $\sin\widetilde\Delta(E,\cdot)$ has exactly $m$ simple zeros
$c_i(E)$ in $I$, with $c_i\in C^1(J)$ and
\[
 \theta<c_1<\cdots<c_m<\theta+\epsilon,\qquad
 |c_i-z_i|\le2\delta/\kappa,\quad
 \kappa/(8M)\le-\sigma c_i'\le8M/\kappa.
\]
\end{lemma}

\begin{proof}
For $t\in\partial I$, Proposition~\ref{propTower} implies
$d_\pi(\Delta(E,t))\ge\kappa d/2>\delta$. Thus
$\lfloor\widetilde\Delta(E,t)/\pi\rfloor=\lfloor\Delta(E,t)/\pi\rfloor$
on $J$. By~\eqref{eqTder}, $W\ge1$ and $\delta\le\kappa/8$,
\[
 \frac{3\kappa W}{8}\le\widetilde\Delta_E,\ \sigma\widetilde\Delta_y
 \le3MW\qquad\text{on }J\times I.
\]
Thus the lifts cross the same $m$ levels in the same order.
Uniqueness at each level joins the local branches throughout $J$.
Since $\widetilde\Delta(E,c_i)=\Delta(E,z_i)$,
\[
 \tfrac\kappa2|c_i-z_i|
 \le|\Delta(E,c_i)-\widetilde\Delta(E,c_i)|\le\delta,\qquad
 -\sigma c_i'=\frac{\widetilde\Delta_E}{\sigma\widetilde\Delta_y}
 \in[\kappa/(8M),8M/\kappa].\qedhere
\]
\end{proof}

To control the modulus of continuity of $(c_i^{-1})'$, we compare
this derivative with a weighted average of prescribed slopes.

\begin{corollary}\label{corTslope}
Under the assumptions of Lemma~\ref{lemTfin}, let
$M_0,d_0\ge0$ and $\lambda_j\in C^1(P)$ for $l\le j\le r$, with
$|\lambda_j'|\le M_0$, and assume on $\mathcal E\times P$ that
\begin{equation}\label{eqTslope}
 |(g_j)_y+\lambda_j'(g_j)_E|\le d_0,\qquad
 |\nabla (g_j)_E|\le e^S .
\end{equation}
Then for each inverse branch $\lambda=c_i^{-1}$
there are weights $p_j(y)\ge0$, $\sum_{j=l}^rp_j(y)=1$, such that
on $c_i(J)$,
\[
 \left|\lambda'(y)-\sum_{j=l}^r p_j(y)\lambda_j'(y)\right|
 \le \mathfrak d:=\frac{C(1+M_0)}{\kappa}
 \left(d_0+\frac{M}{(\Lambda\mu)^2}+\eta+\delta\right).
\]
Consequently, for $y,y'\in c_i(J)$,
\[
 |\lambda'(y)-\lambda'(y')|
 \le\max_{l\le j\le r}\omega_{\lambda_j'}(|y-y'|)+M_0e^{CS}|y-y'|+2\mathfrak d .
\]
\end{corollary}

\begin{proof}
In~\eqref{eqTact} we choose $D_\nu=\partial_y+\nu\partial_E$ to reduce
$\sum_{j=l}^r n_j^2D_\nu g_j$ to a weighted sum of the errors in~\eqref{eqTslope}.
Along $(\lambda(y),y)$ put
\[
 a_j(y)=(g_j)_E n_j^2,\qquad A(y)=\sum_{j=l}^r a_j(y),\qquad
 p_j(y)=\frac{a_j(y)}{A(y)},\qquad \nu(y)=\sum_{j=l}^r p_j(y)\lambda_j'(y).
\]
By~\eqref{eqTor} and~\eqref{eqTMass},
$A\ge\kappa(1-8/(\Lambda\mu)^2)W\ge\kappa W/2$. Hence $|\nu|\le M_0$.
By the choice of weights, $\sum_{j=l}^r a_j(\nu-\lambda_j')=0$, so
\[
 \left|\sum_{j=l}^rn_j^2D_\nu g_j\right|
 =\left|\sum_{j=l}^rn_j^2((g_j)_y+\lambda_j'(g_j)_E)\right|\le d_0W .
\]
On the tails $|D_\nu g_j|\le(1+M_0)M$, so by~\eqref{eqTMass},
$\sum_{j\notin[l,r]}n_j^2|D_\nu g_j|\le8(1+M_0)MW/(\Lambda\mu)^2$. Also
$\sum_j|(D_\nu\log L_j)X_j|\le(1+M_0)\eta W$. Combining~\eqref{eqTact}
with the $C^1$ bound on $\widetilde\Delta-\Delta$, we obtain
\[
 |D_\nu\widetilde\Delta|
 \le d_0W+(1+M_0)\left(\frac{8MW}{(\Lambda\mu)^2}+2\eta W+\delta\right).
\]
Along the level curve,
$D_\nu\widetilde\Delta=(\nu-\lambda')\widetilde\Delta_E$.
By~\eqref{eqTder},
\[
 \widetilde\Delta_E\ge\kappa W/2-\delta\ge3\kappa W/8,\qquad
 |\lambda'-\nu|=|D_\nu\widetilde\Delta|/\widetilde\Delta_E\le \mathfrak d.
\]

We compare the weights without differentiating $\lambda_j'$.
For $l\le j\le r$ and $\xi=E,y$, Proposition~\ref{propTower}\textup{(iii)},
\eqref{eqTor} and \eqref{eqTslope} give on $\mathcal E\times P$
\[
 \left|\partial_\xi\bigl((g_j)_E n_j^2\bigr)\right|
 \le e^S n_j^2+M|\partial_\xi n_j^2|\le e^{CS}.
\]
Vary first $E$ and then $y$. By Lemma~\ref{lemTfin},
\[
 |a_j(y)-a_j(y')|\le e^{CS}(|\lambda(y)-\lambda(y')|+|y-y'|)
 \le e^{CS}(1+8M/\kappa)|y-y'|.
\]
Since $A(y)(p_j(y)-p_j(y'))=a_j(y)-a_j(y')-p_j(y')(A(y)-A(y'))$,
$r-l+1\le S/\log\Lambda$ and $A\ge\kappa/2$,
\[
 \sum_{j=l}^r |p_j(y)-p_j(y')|
 \le\frac2{A(y)}\sum_{j=l}^r |a_j(y)-a_j(y')|\le e^{C'S}|y-y'|.
\]
Finally, for $y,y'\in c_i(J)$ put $t=|y-y'|$. Since $\sum_j p_j(y)=1$,
\[
 \begin{aligned}
 |\lambda'(y)-\lambda'(y')|
 &\le 2\mathfrak d+|\nu(y)-\nu(y')|\\
 &\le 2\mathfrak d+\sum_j p_j(y)|\lambda_j'(y)-\lambda_j'(y')|
       +M_0\sum_j|p_j(y)-p_j(y')|\\
 &\le 2\mathfrak d+\max_j\omega_{\lambda_j'}(t)+M_0e^{C'S}t .
 \end{aligned}\qedhere
\]
\end{proof}

\Needspace{5.6\baselineskip}
\section[Reduction of the number of critical points in the induction step]{Reduction of the number of critical points in the induction step}\label{transfers}

{Return times can jump. We therefore count crossings at fixed times and choose the new return set
so that, on a suitable energy interval, the crossings avoid all boundaries of the new return
partition. We compare the angles on the closure of each atom.}

{For isolated resonances, we first locate a zero of the corresponding angle
$g_i$ near each translated critical point. {For repeated returns}, we divide each
component into groups of one sign.
{For each group, Section~\ref{angTower} counts crossings of the
stable and unstable directions of a two-sided sequence. We approximate
these directions by those of finite products.}}

{When a component contains both signs, we vary the energy until
two branches of opposite slopes meet, as required by Theorem~\ref{finite}.
{For repeated returns with one sign per component,
Proposition~\ref{towerstep}\textup{(ii)} preserves the count.
Section~\ref{sliterate} uses the prescribed resonant pair to force a
decrease at the next change of the return set.}}

Appendix~\ref{app:transfer} proves Lemmas~\ref{lemRobinCharts},
\ref{lem:return-transfer} and~\ref{endcompare}.

\Needspace{5.6\baselineskip}
\subsection[Persistence of critical points and growth of return products]{Persistence of critical points and growth of return products}

{For either choice of the new return set $\widetilde K$,
Corollary~\ref{coro7tr} compares the angle at fixed times with $g_{\widetilde K}$. Lemma~\ref{lemRobinCharts} pairs the zeros
at fixed energy and compares the slopes of the inverse branches
$E=\lambda(x)$ at fixed phase. This avoids second derivatives in phase. With the growth bounds and the signed count, Lemma~\ref{lem:newstage}
then verifies Definition~\ref{def1} for $\widetilde K$.}

\begin{lemma}\label{lemRobinCharts}
Let $K$ be a {return set}, $M\ge2$ and $J=(E_\circ-h,E_\circ+h)$,
$h\ge M^{-1}$. Fix $C^1$ lifts of $g_0,g$ on each $\overline I\times J$,
$I\in\mathcal P_K$. For $f=g_0,g$ put
$Z_f(E)=\{x\in K:\sin f(x,E)=0\}$. Let $I_1,\ldots,I_m$, $m\in\N_0$,
be disjoint open intervals with closures in the interiors of atoms of $\mathcal P_K$.
Assume for every $E\in J$ that
\begin{enumerate}[\upshape (i)]
\item $Z_{g_0}(E)\cap I_i=\{c_{0,i}(E)\}$, with
$M^{-1}\le|(g_0)_x|\le M$ and $|(g_0)_E|\le M$ on $I_i\times J$.
\item $|\sin g_0(x,E)|\ge M^{-1}$ for $x\in K\setminus\bigcup_i I_i$.
\item For $x_i=c_{0,i}(E_\circ)$ the square
$Q_i=(x_i,E_\circ)+[-M^{-1},M^{-1}]^2$ lies in $I_i\times J$ and
\[
 |(g_0)_E(x_i,E_\circ)|\ge M^{-1},\qquad
 (g_0)_E\in C^1(Q_i),\quad
 \sup_{Q_i}\big(|(g_0)_{xE}|+|(g_0)_{EE}|\big)\le M .
\]
\end{enumerate}
For a sufficiently large absolute $C$, suppose
$\max_{I\in\mathcal P_K}\|g-g_0\|_{C^1(\overline I\times J)}\le\varepsilon\le M^{-C}$.
Then the following hold on a concentric open interval $J'\subset J$ with $|J'|\ge2M^{-C}$.
\begin{enumerate}[\upshape (a)]
\item\label{lemRobinChartsa} There are fixed intervals $V_i,W_i$ with $W_i$ compact
and $\overline{V_i}\subset\Int W_i\subset W_i\subset I_i$ such that for $E\in J'$,
\begin{gather*}
 Z_{g_0}(E)=\{c_{0,i}(E):1\le i\le m\},\quad
 Z_g(E)=\{c_{g,i}(E):1\le i\le m\},\\
 c_{0,i}(E),c_{g,i}(E)\in V_i\quad(1\le i\le m),\\
 \min\{|V_i|,\dist(V_i,\partial W_i),\dist(W_i,\partial I_i)\}\ge M^{-C},\\
 |\cos g|\ge1/2,\quad|\partial_x\sin g|\ge M^{-C}\quad(x\in W_i),
 \qquad |\sin g|\ge M^{-C}\quad(x\in K\setminus\cup_i\Int V_i).
\end{gather*}
\item\label{lemRobinChartsb} The inverses of $c_{0,i}|_{J'}$ and $c_{g,i}|_{J'}$
extend to a common interval $c_{0,i}(J')\cup c_{g,i}(J')\subset I_i'\subset I_i$.
The extensions $\lambda_0,\lambda:I_i'\to J$ satisfy
\[
 \sin g_0(x,\lambda_0(x))=\sin g(x,\lambda(x))=0,\qquad
 \|\lambda-\lambda_0\|_{C^1(I_i')}\le M^C\varepsilon .
\]
\item At $c=c_{g,i}(E)$ and $c_0=c_{0,i}(E)$, $E\in J'$, we have
\[
 \sgn g_x(c,E)=\sgn(g_0)_x(c_0,E),\quad |c-c_0|\le2M\varepsilon,\quad
 |g_E(c,E)-(g_0)_E(c_0,E)|\le(1+2M^2)\varepsilon .
\]
\end{enumerate}
\end{lemma}

\begin{corollary}\label{coro7a}
Let $K$ be a {return set}, $R\ge2$ and $J=(E_\circ-h,E_\circ+h)$,
$h\ge R^{-1}$. Suppose $g_0$ has a $C_x^1C_E^2$ lift on each $\overline I\times J$,
$I\in\mathcal P_K$, and $Z_{g_0}(E)$ consists of finitely many $C^1$
branches $x_i(E)$. For $z_i=x_i(E_\circ)$ assume
$\dist(z_i,\bigcup_{I\in\mathcal P_K}\partial I)\ge R^{-1}$ and
$d_\T(z_i,z_j)\ge R^{-1}$ for $i\ne j$. On each $\overline I\times J$ assume
\begin{gather*}
 |g_0|_{1,2,+}\le R,\qquad
 |\sin g_0(x,E)|\ge R^{-1}\min\{1,\dist(x,Z_{g_0}(E))\},\\
 |x_i'|\in[R^{-1},R],\qquad |(g_0)_x|,\ |(g_0)_E|\ge R^{-1}
       \quad\text{at roots}.
\end{gather*}
Then hypotheses \textup{(i)--(iii)} of Lemma~\ref{lemRobinCharts} hold for $M=R^{10}$
on a concentric interval $(E_\circ-h',E_\circ+h')\subset J$ with $h'\ge2M^{-1}$.
\end{corollary}

\begin{proof}
Put $\ell=R^{-6}$, $I_i=z_i+(-\ell,\ell)$ and
$h'=\ell/(4R)\ge2M^{-1}$. As $2\ell<R^{-1}$, the closures are
disjoint and interior to their atoms. For $|E-E_\circ|<h'$,
$|x_i(E)-z_i|\le Rh'=\ell/4$, hence $|\sin g_0|\ge3\ell/(4R)\ge M^{-1}$
off $\bigcup_i I_i$. Part~\textup{(iii)} follows from $2R\le M$.

To bound $|(g_0)_x|$ below, allow $|E-E_\circ|\le R\ell<h$.
Each $x_i$ is monotone, with
$\ell\le |x_i(E_\circ\pm R\ell)-z_i|\le R^2\ell<R^{-1}$.
For $x\in I_i$ choose $E_x$ in this interval with $x_i(E_x)=x$.
Integrating $(g_0)_{xE}$ at fixed $x$ gives, for $|E-E_\circ|<h'$,
\[
 |(g_0)_x(x,E)|\ge |(g_0)_x(x,E_x)|-R|E-E_x|
 \ge R^{-1}-2R^2\ell\ge(2R)^{-1}.\qedhere
\]
\end{proof}

Between {two selected times} the orbit may return to $K$ many times. We
need estimates for subproducts whose endpoints need not be return times.

Let $(K,J,\chi,a)$ be an induction stage with $\chi\ge\chi_*>0$
and shortest return $r$. For $0<\delta_0\le1$ put
$\bar a=a+\log(2/\delta_0)+1$. At $E\in J$ consider $B=M_n(x,E)$ with
$|\sin g_K(T^jx,E)|\ge\delta_0$ whenever $0<j<n$ and $T^jx\in K$.

\begin{lemma}\label{lem:return-transfer}
Fix a sufficiently large absolute $C_{\mathrm{cut}}$ and assume
$\ell_*=C_{\mathrm{cut}}\bar a/\chi_*<r/4$. For every subproduct $U$ of $B$
and every factorization $U=U_{k+1}\cdots U_1$ by $k$ cuts,
\[
 \log\|U\|\ge(\chi/2)|U|-C\bar a,\qquad
 \prod_{j=1}^{k+1}\|U_j\|\le e^{C(k+1)\bar a}\|U\|.
\]
For fixed endpoints in time we also have
\[
 \frac{\|\partial_x^i\partial_E^j U\|}{\|U\|}
 \le e^{C\bar a}(1+|U|)^{i+j},\qquad 0\le i\le1,\quad 0\le j\le2 .
\]
Here $C=C(\chi_*,\|A\|_{1,2})$.

If $U_+BU_-$ extends $B$ along the orbit with $|U_-|+|U_+|+\bar a\le C_1S_0$,
$C_1,S_0\ge1$, the same three bounds hold for subproducts of $U_+BU_-$
with $S_0$ in place of $\bar a$ and $C$ depending also on $C_1$.
\end{lemma}

For $B\in\SL$ denote its projective action by
$\mathbb P(B)(t)=\arg(Be(t))\bmod\pi$. Any lift $\varphi$ satisfies
$\varphi'(t)=\det B/\|Be(t)\|^2$. Thus for $u,v\in\R$,
\begin{equation}\label{projectiveint}
 \varphi(u)-\varphi(v)=(u-v)\int_0^1
       \frac{dt}{\|B e(v+t(u-v))\|^2}.
\end{equation}
Let $B,u,v$ depend on $(x,E)$ in a rectangle. If
$\|B\|_{1,1}+|u|_{1,1,+}+|v|_{1,1,+}\le K_1$, $K_1\ge2$, then
$q=\|Be((1-t)v+tu)\|^2\ge\|B^{-1}\|^{-2}\ge K_1^{-2}$.
By the chain rule, $\|q\|_{1,1}+\|q^{-1}\|_{1,1}\le K_1^C$
uniformly in $t$. By differentiation under the integral in
\eqref{projectiveint} and Section~\ref{sec1a},
$\|\varphi(u)-\varphi(v)\|_{1,1}\le K_1^C\|u-v\|_{1,1}$.

\begin{lemma}\label{endcompare}
Let $K_1\ge2$ and $\Lambda\ge K_1^{C_{\rm end}}$ for a sufficiently large
absolute constant $C_{\rm end}\ge2$.
On a rectangle $U$ in $(x,E)$ assume all matrices belong to
$C_x^1C_E^1(U,\SL)$. {\editcolor In this lemma and Corollary~\ref{coro7tr},
the lower bounds on matrix norms and the bounds on products of norms hold
pointwise.} The relative derivative bound for $Z$ is
\begin{equation}\label{reldervisits}
 \|(\partial_x^i\partial_E^j Z)(z)\|\le K_1\|Z(z)\|\qquad(z\in U,\ 0\le i,j\le1).
\end{equation}
The exponent $c_1$ is absolute. We take angle differences in $(-\pi/2,\pi/2)$.
\begin{enumerate}[\upshape (i)]
\item Suppose $B,D$ satisfy \eqref{reldervisits} and $\|B\|\ge\Lambda$. Then
\begin{gather*}
 \|D\|\|B\|\le K_1\|DB\|\quad\Longrightarrow\quad \|s(DB)-s(B)\|_{1,1}\le K_1^{c_1}\Lambda^{-2},\\
 \|B\|\|D\|\le K_1\|BD\|\quad\Longrightarrow\quad \|u(BD)-u(B)\|_{1,1}\le K_1^{c_1}\Lambda^{-2}.
\end{gather*}
\item Suppose $W$ satisfies \eqref{reldervisits}, $\|W\|\ge\Lambda$ and $\|C\|_{1,1}\le K_1$. Then
\begin{gather*}
 W=AC\quad\Longrightarrow\quad \|s(W)-\mathbb P(C^{-1})(s(A))\|_{1,1}\le K_1^{c_1}\Lambda^{-4},\\
 W=CA\quad\Longrightarrow\quad \|u(W)-\mathbb P(C)(u(A))\|_{1,1}\le K_1^{c_1}\Lambda^{-4}.
\end{gather*}
\end{enumerate}
\end{lemma}

To prove that $\partial_E g_{\widetilde K}>0$ at the new critical points,
we need a quantitative lower bound for $\partial_E\arg(P_C^{-1}e_2)$
at the zeros of $F_C$.

\begin{lemma}\label{lem7b}
Suppress $C$ in \eqref{eq:singular-product} and put
\[
 \bar g=\arg(P^{-1}e_2),\quad w_i=X_i^{-1}e_2,\quad
 \theta_i=\arg w_i,\quad v_1=e_1,\quad v_{i+1}=D_{1/b_i}X_iv_i\quad(i<n).
\]
Suppose $\|X_i\|_{C^1}\le H$ for $1\le i\le n$,
$\|b_i\|_{C^1}\le\tau$ for $1\le i<n$ and $2H\tau\le1$.
We allow $\tau=0$ when $n=1$. Put $Y=\max_i\|v_i\|$ and denote
the differential in $(E,x)$ by $d$ and $\partial_E$ by a dot.
At $F=0$ we have
\begin{gather*}
 d\bar g=\|Pe_1\|^2d\Phi,\qquad
 \dot{\bar g}=\sum_i\|v_i\|^2\dot\theta_i+O(nH^3\tau Y^2),\\
 \|v_i\|=Y\quad\Longrightarrow\quad |(X_i)_{11}|\le4H^2\tau .
\end{gather*}
The implicit constant in the derivative estimate is absolute.
\end{lemma}

\begin{proof}
For $w=P^{-1}e_2$, $P\,dw=-(dP)w$. At $F=0$ we have
$w\in\R e_1\setminus\{0\}$, so
\[
 d\bar g=-\frac{\det(Pw,(dP)w)}{\|w\|^2}
 =-\det(Pe_1,(dP)e_1)=\|Pe_1\|^2d\Phi .
\]
Iterate $\det(Bv,d(Bv))=\det(Bv,(dB)v)+\det(v,dv)$ for $B\in\SL$.
For $q=X_iv_i$ the diagonal term is
$-\det(D_{1/b_i}q,(dD_{1/b_i})q)=-2(q_1/b_i)q_2\,db_i$.
With $Q_i(v)=-\det(X_iv,\dot X_i v)$ this yields
\[
 \dot{\bar g}=\sum_i Q_i(v_i)
       -2\sum_{i<n}(v_{i+1})_1(X_iv_i)_2\,\dot b_i .
\]

For $i<n$, $(v_{i+1})_2=b_i(X_iv_i)_2$ and
$(X_iv_i)_1=b_i(v_{i+1})_1$. Since $(v_1)_2=(X_nv_n)_1=0$,
$|(v_i)_2|\le H\tau Y$ and $|(X_iv_i)_1|\le\tau Y$ for all $i$.
At $\|v_i\|=Y$, $|(v_i)_1|\ge Y/2$, whence
$|(X_i)_{11}|Y/2\le|(X_iv_i)_1|+H|(v_i)_2|\le(1+H^2)\tau Y$.

For the orthogonal projection $p_i$ of $v_i$ onto $\R w_i$,
\[
 \|v_i-p_i\|=\frac{|\det(v_i,w_i)|}{\|w_i\|}
 =\frac{|(X_iv_i)_1|}{\|w_i\|}\le H\tau Y .
\]
Since $X_iw_i=e_2$, $Q_i(w_i)=\det(w_i,\dot w_i)=\|w_i\|^2\dot\theta_i$.
Hence $|\dot\theta_i|\le H^2$, $Q_i(p_i)=\|p_i\|^2\dot\theta_i$ and
\[
 |Q_i(v_i)-\|v_i\|^2\dot\theta_i|
 \le 2H^2(\|v_i\|+\|p_i\|)\|v_i-p_i\|\le 4H^3\tau Y^2.
\]
The diagonal terms contribute at most $2nH\tau Y^2$.
\end{proof}

Both reductions truncate the return products and pull back the
{stable direction} through the intervening product.
\begin{corollary}\label{coro7tr}
For a {return set} $\widetilde K$ write $W_\pm=B_{\widetilde K}^\pm$.
On the product of each closed atom with a common energy interval, suppose
\[
 W_-=G_-D_-,\qquad W_+=BV,\qquad B=D_+G_+,
\]
where the factors are consecutive subproducts of fixed lengths as in
Remark~\ref{rem1}. Let $K_1\ge2$. Assume that all subproducts of $W_\pm$
satisfy \eqref{reldervisits} and that
\[
 \|G_-\|\|D_-\|\le K_1\|W_-\|,\qquad
 \|D_+\|\|G_+\|\le K_1\|B\|,\qquad \|V\|_{1,1}\le K_1 .
\]
If $\min\{\|G_-\|,\|G_+\|,\|W_+\|\}\ge\Lambda\ge K_1^{C_{\rm end}}$
with $C_{\rm end}$ as in Lemma~\ref{endcompare}, then for suitable lifts
and an absolute $C$,
\[
 \bar g=\mathbb P(V^{-1})(s(G_+))-u(G_-)\pmod\pi,\qquad
 \|g_{\widetilde K}-\bar g\|_{1,1}\le K_1^C\Lambda^{-2}.
\]
\end{corollary}
\begin{proof}
At the cuts of $W_-$ and $B$, Lemma~\ref{endcompare}\textup{(i)} yields
\[
 \|u(W_-)-u(G_-)\|_{1,1}+\|s(B)-s(G_+)\|_{1,1}
 \le2K_1^{c_1}\Lambda^{-2}.
\]
As $\|B\|\ge\|W_+\|/\|V\|\ge\Lambda/K_1$, Section~\ref{sec1a}
gives $|s(B)|_{1,1,+}+|s(G_+)|_{1,1,+}\le K_1^C$.
Applying Lemma~\ref{endcompare}\textup{(ii)} to $W_+=BV$, then
\eqref{projectiveint} with $\|V^{-1}\|_{1,1}\le K_1$, we obtain
\[
 \|s(W_+)-\mathbb P(V^{-1})(s(G_+))\|_{1,1}
 \le K_1^{c_1}\Lambda^{-4}+K_1^C\|s(B)-s(G_+)\|_{1,1}.
\]
The claim follows by subtraction since
$g_{\widetilde K}=s(W_+)-u(W_-)\bmod\pi$.
\end{proof}

\begin{lemma}\label{lem:newstage}
Let $\widetilde K$ be a {return set}, $W_\pm=B^\pm_{\widetilde K}$,
$\chi>0$ and $S_0\ge1$. Suppose Lemma~\ref{lemRobinCharts} applies
on $J\subset I_0$ with $(g_0,g)=(\bar g,g_{\widetilde K})$ and $M=M_*$.
On the resulting $\widetilde J=J'$ assume
\[
 \log(\widetilde R_{\max}+2)\le CS_0,\qquad
 \mathfrak s(\widetilde K)=0,\qquad M_*\le e^{CS_0}.
\]
On each closed atom over $\widetilde J$ assume the subproduct and cut
bounds of Definition~\ref{def1}\textup{(ii)} at rate $\chi/8$ with loss
$CS_0$, and $\|W_\pm\|\ge2$ with \eqref{reldervisits} for $K_1=e^{CS_0}$.
Then $(\widetilde K,\widetilde J,\chi/8,C'S_0)$ is an induction
stage for sufficiently large $C'=C'(C)$.
\end{lemma}
\begin{proof}
For $W=W_\pm$, the bound $\|W\|\ge2$ and \eqref{reldervisits}
allow us to apply Section~\ref{sec1a} to obtain
\[
 \|W/\|W\|\|_{1,1}+|s(W)|_{1,1,+}+|u(W)|_{1,1,+}
 +|\log\|W\||_{1,1,+}\le e^{C'S_0}.
\]
In local lifts put $(F_i,G_i)=(\sin g_{\widetilde K},\cos g_{\widetilde K})$.
Then $F_i^2+G_i^2=1$ and, increasing $C'$ if necessary,
$\|(F_i,G_i)\|_{1,1}\le e^{C'S_0}$.
Lemma~\ref{lemRobinCharts}\textup{(\ref{lemRobinChartsa})} supplies the intervals $V_i,W_i$,
with $|\partial_x F_i|\ge M_*^{-C}$ on $W_i$ and
$|\sin g_{\widetilde K}|\ge M_*^{-C}$ off $\bigcup_i\Int V_i$.
Since the half-width and margins are also at least $M_*^{-C}$,
enlarging $C'$ proves the claim.
\end{proof}

\Needspace{5.6\baselineskip}
\subsection{Isolated resonances between critical points}\label{graph}

{At a fixed energy we \hyperlink{edge-rule}{join two critical points}
if a shift by at most a prescribed number of iterates brings one
within a given distance of the other. In each connected component,
the shifts along a spanning tree bring the points into a common
phase interval. We locate zeros of the corresponding angles near
these translated points and vary the energy until two zeros of
opposite signs coincide, as required by Theorem~\ref{finite}\textup{(c)}.}

Let $(K,J_-,\chi,a)$ be an induction stage with $\chi\ge\chi_*>0$
and $2\le d\le D$, where $D\in\N$. We fix a bound on $\|A\|_{1,2}$,
constants $0<k\le1\le M$, $c_0>0$, $B_0\ge1$ and a modulus $\omega_0$ with
$\omega_0(0+)=0$. Let $C_{\rm f}$ be as in
Theorem~\ref{finite} for $(D,k',M')$, where $0<k'\le k/2$ and $M'\ge2M+1$.
For some $0\le\zeta\le1/(4C_{\rm f})$ assume at each critical point
$c_i(E)$ and on the corresponding inverse branch $\lambda_{g,i}=c_i^{-1}$ that
\begin{equation}\label{slprevious}
 \partial_Eg_K\ge c_0>0,\qquad
 k\le|\lambda_{g,i}'|\le M,\qquad
 \omega_{\lambda_{g,i}'}(t)\le\omega_0(t)+e^{B_0 a}t+\zeta .
\end{equation}
Along each zero $c_i'=1/\lambda_{g,i}'(c_i)=-(g_K)_E/(g_K)_x$.
By \eqref{slprevious} and Definition~\ref{def1},
\begin{gather*}
 M^{-1}\le |c_i'|\le k^{-1},\qquad
 \sgn c_i'=-\sigma_K(c_i),\qquad
 \dist(c_i,\partial W_i)\ge e^{-a},\\
 \sigma_K(c_i)\ne\sigma_K(c_j)
 \quad\Longrightarrow\quad |(c_i-c_j)'|\ge 2/M .
\end{gather*}
For the shortest return $r$, Definition~\ref{def1}\textup{(i)} gives
$a\ge\log(R_{\max}+2)\ge\log(r+2)$.
All $o(1)$ terms are uniform as $r\to\infty$ for fixed $D$, stage bounds
and scale parameters.
Fix $C_0\ge2$ with $e^{C_0}\ge2M+2/k$.
For $a/r\ll\sigma_0\ll1$ put $W=e^{-\sigma_0r}$ and choose
$\widehat E\in J_-$ with $\dist(\widehat E,\partial J_-)\ge e^{-C_0a}$.

\hypertarget{edge-rule}{For a time bound} $P\in\N$, $P\ge R_{\max}$, and tolerance $b>0$,
define a graph on $\{1,\ldots,d\}$ at $\widehat E$ by
\[
 i\xrightarrow{\,n\,}h
 \quad\Longleftrightarrow\quad
 i\ne h,\quad n\in\Z,\quad |n|\le P,\quad
 d_\T(c_i(\widehat E)+n\alpha,c_h(\widehat E))\le b .
\]
An \emph{exact resonance} means $T^nc_i(\widehat E)=c_h(\widehat E)$,
$i\ne h$, $n\in\Z$. Put $Q=P^2$. At tolerance $W$ we assume
\begin{equation}\label{graphisolation}
 \begin{gathered}
 \Delta_\alpha(2Q)>4DW,\\
 P<|n|\le Q\quad\Longrightarrow\quad
 d_\T(c_i(\widehat E)+n\alpha,c_h(\widehat E))>W
 \quad\text{for all }i,h.
 \end{gathered}
\end{equation}

Suppose the partitions into components agree at $\tilde b=W^{L_0^j}$
and $\rho=\tilde b^{L_0}$ for $L_0>1$ and some integer $0\le j\le D$.
In each component $C$ of size $m$, choose a spanning tree at tolerance
$\rho$. For each tree edge choose a direction and a label $n$, using
$-n$ in the reverse direction. This determines integers $t_i$ with
$\min_{i\in C}t_i=0$ and $t_h-t_i=n$ on each chosen edge
$i\xrightarrow{n}h$. Summing along the unique tree path from $i$ to $h$,
\[
 |t_h-t_i|\le(m-1)P,\qquad
 d_\T(c_h(\widehat E)-t_h\alpha,c_i(\widehat E)-t_i\alpha)\le(m-1)\rho .
\]
As $d_\T(c_i,c_h)\ge2e^{-a}>D\rho$ for $i\ne h$ by disjointness of
the $W_i$, the times are distinct. Relabel the vertices within each
$C$ so $0=t_1<\cdots<t_m$, suppressing $C$ in local indices. Set
\[
 h_c=e^{C_0a}D\rho,\qquad
 \bar b=e^{C_0a}h_c,\qquad G=e^{C_0a}\bar b.
\]

Starting with $D\rho$, each scale is larger than the preceding one by a factor $e^{C_0a}\ge(r+2)^{C_0}$.
Since $\rho\le W$ and $a/r\ll\sigma_0$,
$G e^{C_0a}\le D\exp(4C_0a-\sigma_0r)=o(1)$.
For $x_C=c_1(\widehat E)$, $I_C=x_C+[-\bar b,\bar b]$, lift
$z_i(E)=c_i(E)-t_i\alpha$ so $|z_i(\widehat E)-x_C|\le D\rho$.
As $2D\rho<1/2$, $|z_i-z_h|\le(m-1)\rho$ at $\widehat E$.
Since $|z_i'|\ge1/M$ and $G/(4M)>\bar b+D\rho$, each $z_i$
covers $I_C$ on $|E-\widehat E|<G/4$. Its inverse
$\lambda_i^0=\lambda_{g,i}\circ T^{t_i}$ inherits \eqref{slprevious}
for the slope and modulus, and
\begin{gather*}
 \bar b+D\rho<e^{-a},\quad T^{t_i}I_C\subset\Int W_i,\quad
 \sup_{I_C}|\lambda_i^0-\widehat E|\le M(\bar b+D\rho)<G/4,\\
 |E-\widehat E|\le h_c\quad\Longrightarrow\quad
 |z_i(E)-x_C|\le D\rho+h_c/k=o(\bar b).
\end{gather*}

The new {return set} will contain $B_\T(x_C,\bar b/4)$ for each $C$.
For $C_T\ge1$ assume some $T_*\in\N$ bounds the hitting times,
\[
 \T=\bigcup_{n=1}^{T_*}T^{-n}B_\T(x_C,\bar b/4)\quad(\forall C),
 \qquad\log(T_*+2)\le C_TP.
\]
We use $S$ to control the local angle estimates at the selected times $t_i$, and $S_0$
to control transport through $M_{t_m}$ and the new return products. Put
\[
 S=a+\log(P+2)+\log(1/\rho),\qquad
 S_0=P.
\]
Since $P\ge R_{\max}\ge r$ and $Q=P^2$, we have $S_0=o(Q)$.
For $a/r\le\chi_*/2$ and large $r$, Definition~\ref{def1}\textup{(ii)}
ensures $\|B_K^\pm\|\ge e^{\chi r-a}\ge e^{\chi_*r/2}\ge2$.
Thus $4|g_K|_{1,2,+}\le e^{C_{\rm der}a}$ on the old atoms, with
$C_{\rm der}\ge3$ from Section~\ref{sec1a}.

For a sufficiently small uniform $\delta_{\rm g}>0$, assume
\begin{equation}\label{graphsmall}
 P e^{(C_{\rm der}+2)a}(G+\bar b)\le\delta_{\rm g}\tilde b,\qquad
 S\le\delta_{\rm g} r .
\end{equation}
In bounds of the form $e^{-c\chi_*r+CS}$ below, $c,C$ depend only on
the fixed data, including $C_{\rm f}$. Since $\log(1/(D\rho))\le S$,
$\log(e^{-c\chi_*r+CS}/(D\rho))\le[-c\chi_*+(C+1)\delta_{\rm g}]r$.
Require $(C+1)\delta_{\rm g}<c\chi_*/2$ for each pair and take $\delta_{\rm g}$
small enough that $\ell_*<r/4$ in the application of Lemma~\ref{lem:return-transfer} below.
We choose $\Xi$, which controls the lengths of the two outer products, to
satisfy all the lower bounds below. We then require $r$ to be sufficiently
large in terms of $\Xi$.

\begin{proposition}\label{graphprop}
Suppose some component contains critical points of opposite signs.
For all sufficiently large $r$ there is an induction stage
$(\widetilde K,\widetilde J,\widetilde\chi,\widetilde a)$ with
$\overline{\widetilde J}\subset J_-$ and
\[
 \widetilde d\le d-2,\quad
 \widetilde r>Q,\quad \widetilde R_{\max}\le T_*,
 \quad\widetilde\chi\ge\chi/8,\quad \widetilde a\le CS_0 .
\]

For each new critical point $\widetilde c_i(E)$, $E\in\widetilde J$, and
its inverse branch $\widetilde\lambda=\widetilde c_i^{-1}$ we have
\begin{gather*}
 \partial_Eg_{\widetilde K}(\widetilde c_i(E),E)\ge c_0/8,\qquad
 (2C_{\rm f})^{-1}\le|\widetilde\lambda'|\le M+o(1),\\
 \omega_{\widetilde\lambda'}(h)\le\omega_0(h)+e^{CS_0}h+\zeta+o(1).
\end{gather*}
The constant in $\widetilde a\le CS_0$ and those in the exponents depend only on $D$, $C_T$ and
the other fixed bounds, uniformly in $\Xi$.
\end{proposition}

\begin{proof}[Proof of Proposition~\ref{graphprop}]
{Fix a component $C$. For $|n|\le Q$ we characterize the
selected times $t_i$ by the equivalence}
\[
 d_\T(T^nx_C,c_i(\widehat E))\le\tilde b
 \quad\Longleftrightarrow\quad (i,n)\in\{(h,t_h):h\in C\} .
\]
Indeed, \eqref{graphisolation} forces $|n|\le P$, so $i\in C$
by the common partition. Now $|n-t_i|\le(D+1)P\le2Q$ and
$\|(n-t_i)\alpha\|_\T\le\tilde b+D\rho<4DW$, so $n=t_i$.
Conversely, $i\in C$ implies $t_i\le DP\le Q$ and
$d_\T(T^{t_i}x_C,c_i(\widehat E))\le D\rho<\tilde b$, hence $t_i\le P$.

For $\Xi\gg1$ put $\ell_{\rm cut}=\lceil\Xi P\rceil$ and
$\mathcal U_C=I_C\times[\widehat E-G/2,\widehat E+G/2]$.
Return times may vary on $I_C$. Throughout $\mathcal U_C$ cut at
$\mathcal N=\{n:T^nx_C\in K\}\supset\{t_1,\ldots,t_m\}$.
For $n\in\mathcal N\setminus\{t_1,\ldots,t_m\}$, the point $T^nx$ need not
lie in $K$.
Consecutive cuts $p<q$ define a block $M_{q-p}(T^px,E)$,
$r\le q-p\le R_{\max}$.
Take $\mathcal B_i=M_{t_{i+1}-t_i}(T^{t_i}x,E)$ for $0\le i\le m$ with
\[
 t_0=\max(\mathcal N\cap(-\infty,-\ell_{\rm cut}]),\qquad
 t_{m+1}=\min(\mathcal N\cap[t_m+\ell_{\rm cut},\infty)).
\]
As $R_{\max}\le P$, $-t_0,t_{m+1}-t_m\in[\ell_{\rm cut},\ell_{\rm cut}+P]$.
For fixed $\Xi$, $\ell_{\rm cut}+2P=o(Q)$, so $[t_0,t_{m+1}]\subset[-Q,Q]$.

For a subproduct $U$ of one block expand about
$U_0=U(x_C,\widehat E)$, a subproduct of $B_K^+(T^px_C,\widehat E)$.
A term with $j$ one-step differences, each of norm $\le C(G+\bar b)$,
requires at most $2j$ cuts in $U_0$. The removed factors have norms
$\ge1$, so Definition~\ref{def1}\textup{(ii)} bounds the product of
the remaining norms by $e^{(2j+1)a}\|U_0\|$. By \eqref{graphsmall},
\[
 \frac{\|U-U_0\|}{\|U_0\|}
 \le\sum_{j=1}^{|U|}\binom{|U|}{j}e^{(2j+1)a}[C(G+\bar b)]^j
 \le CPe^{3a}(G+\bar b)\le C\delta_{\rm g}e^{-2a}\tilde b.
\]
Indeed, the sum is at most $e^a(\exp(CPe^{2a}(G+\bar b))-1)$,
where $Pe^{2a}(G+\bar b)=o(1)$ by \eqref{graphsmall}.

For $U=U_{k+1}\cdots U_1$ it follows that
\[
 \tfrac12\le\|U\|/\|U_0\|\le2,\qquad
 \frac{\prod_{j=1}^{k+1}\|U_j\|}{\|U\|}
 \le 2^{k+2}\frac{\prod_{j=1}^{k+1}\|U_j(x_C,\widehat E)\|}{\|U_0\|}
 \le 2^{k+2}e^{(k+1)a}.
\]
At most $2(u+v)$ cuts isolate the differentiated factors in each
term as in Section~\ref{sec1a}, so
\[
 \frac{\|\partial_x^u\partial_E^v U\|}{\|U\|}
 \le C(1+R_{\max})^{u+v}e^{Ca}\le e^{C'a}
 \quad(0\le u\le1,\ 0\le v\le2).
\]

For $0\le i\le m$ and $n\in\mathcal N\cap(t_i,t_{i+1})$ put $y=T^nx_C$.
{Since $n\ne t_j$ for all $j\in C$, this characterization gives}
$d_\T(y,c_h(\widehat E))>\tilde b$ for all $h$.
If $y\in W_h$, the estimate after Definition~\ref{def1} yields
\[
 |\sin g_K(y,\widehat E)|\ge e^{-2a}d_\T(y,c_h(\widehat E))\ge e^{-2a}\tilde b .
\]
For $y\in K\setminus\bigcup_h W_h$ we have $|\sin g_K(y,\widehat E)|\ge e^{-a}$.
For a whole block, $\|U\|\ge e^{\chi|U|-Ca}\ge e^{\chi r-Ca}\ge2$.
Put $\varepsilon=\|U-U_0\|/\|U_0\|$. Both Gram matrices, scaled by
$\|U_0\|^{-2}$, change by at most $(2+\varepsilon)\varepsilon$.
The old return product $U_0$ has norm at least $2$. For small
$\delta_{\rm g}$ the diagonal gap in each original eigenbasis is
at least $15/16-2(2+\varepsilon)\varepsilon>1/2$
and the off-diagonal entries are $O(\varepsilon)$. Decreasing
$\delta_{\rm g}$ if necessary, we obtain from \eqref{eq20} and Section~\ref{sec1a}
\begin{gather*}
 d_\pi(s(U)-s(U_0))+d_\pi(u(U)-u(U_0))\le e^{-2a}\tilde b/4,\\
 |s(U)|_{1,2,+}+|u(U)|_{1,2,+}+|\log\|U\||_{1,2,+}\le e^{Ca}.
\end{gather*}

For consecutive blocks $U,V$ meeting at $n$ inside $\mathcal B_i$,
$s(V_0)-u(U_0)=g_K(T^nx_C,\widehat E)\bmod\pi$ with
$V_0=V(x_C,\widehat E)$. Thus on $\mathcal U_C$,
\[
 |\sin(s(V)-u(U))|
 \ge|\sin g_K(T^nx_C,\widehat E)|-e^{-2a}\tilde b/2
 \ge\mu:=e^{-2a}\tilde b/2 .
\]
For the first and last blocks $U_{\rm first},U_{\rm last}$ of $\mathcal B_i$ we claim
\begin{equation}\label{gprod}
 \begin{gathered}
 \log\|\mathcal B_i\|\ge \chi(t_{i+1}-t_i)/2,\\
 \|s(\mathcal B_i)-s(U_{\rm first})\|_{1,2}
 +\|u(\mathcal B_i)-u(U_{\rm last})\|_{1,2}
 \le e^{-2\chi r+Ca}\mu^{-C}=:\epsilon_0 .
 \end{gathered}
\end{equation}

Apply Proposition~\ref{prop1}\textup{(i)} with $k_E=2$,
$\Lambda=e^{\chi r-Ca}$, $\delta=\mu$. By \eqref{graphsmall},
$H\le e^{Ca}\mu^{-C}\le e^{CS}$ and $H^5\Lambda^{-2}=o(1)$.
For a product $P_N$ of $N$ consecutive blocks in $\mathcal B_i$,
$L=|P_N|\ge Nr$. By \eqref{eq15},
$\log\|P_N\|\ge\chi L-N(Ca+\log(2/\mu))\ge\chi L/2$.
Each endpoint error in \eqref{eq16} is $\le CH^3\Lambda^{-2}$
uniformly in $N$. Thus at any cut $\mathcal B_i=VU$ between blocks,
\[
 \frac{\|VU\|}{\|V\|\|U\|}\ge|\sin(s(V)-u(U))|
 \ge\mu-2\epsilon_0\ge\mu/2 .
\]

For $1\le i<m$ and $\partial=\partial_E,\partial_x$, the product
rule expresses $\partial\mathcal B_i$ as a sum of at most $t_m\le P$
terms $V(\partial U)R$, one for each block $U$ in $\mathcal B_i=VUR$.
Two cuts bound $\|V\|\|\partial U\|\|R\|/\|\mathcal B_i\|$ by
$(2/\mu)^2\|\partial U\|/\|U\|$. Thus for
$b_i=\|\mathcal B_i\|^{-1}$ and $\nabla=(\partial_E,\partial_x)$,
\[
 e^{-CP}\le b_i\le e^{-\chi r/2},\qquad
 |\nabla\log b_i|\le\frac{|\nabla \mathcal B_i|}{\|\mathcal B_i\|}
 \le P(2/\mu)^2 e^{Ca}\le e^{CS}.
\]

\smallskip\noindent{\editcolor \emph{Intersection of two branches with
opposite slopes.}
For $1\le i\le m$, $T^{t_i}I_C$ lies in $\Int W_i$ and hence in a single
return atom. In the subdivision by $\mathcal N$, the last block of $\mathcal
B_{i-1}$ and the first block of $\mathcal B_i$ are therefore
$B_K^-(T^{t_i}x,E)$ and $B_K^+(T^{t_i}x,E)$, respectively, on $\mathcal
U_C$.}

Lift $g_i^0=g_K(T^{t_i}x,E)$ to vanish at $\lambda=\lambda_i^0(x)$
and take the lift of $g_i=s(\mathcal B_i)-u(\mathcal B_{i-1})$ nearest to $g_i^0$.
Since $|E-\lambda|\le G/2+G/4<G$, integrate $(g_i^0)_E,(g_i^0)_{EE}$
from $\lambda$ and use \eqref{gprod} and \eqref{slprevious} to obtain
\begin{gather*}
 \|g_i-g_i^0\|_{1,2}\le2\epsilon_0,\quad \|g_i\|_{1,2}\le e^{Ca},\\
 |g_i|\le e^{C_{\rm der}a}G+2\epsilon_0=o(1),\qquad
 (g_i)_E\ge c_0-e^{C_{\rm der}a}G-2\epsilon_0\ge c_0/2 .
\end{gather*}
Since $\epsilon_0=o(D\rho)$, $\lambda\pm4\epsilon_0/c_0$ lie in the
energy interval and bracket the unique zero $\lambda_i(x)$ by
$|g_i(x,\lambda)|\le2\epsilon_0$ and $(g_i)_E\ge c_0/2$. For $w=x,E$,
\[
 |(g_i)_w(x,\lambda_i(x))-(g_i^0)_w(x,\lambda)|
 \le2\epsilon_0+e^{Ca}|\lambda_i(x)-\lambda|.
\]
The denominators in $-(g_i)_x/(g_i)_E$ at $\lambda_i$ and
$-(g_i^0)_x/(g_i^0)_E$ at $\lambda$ are $\ge c_0/2$.
Subtracting these implicit derivatives, we obtain
\[
 \|\lambda_i-\lambda_i^0\|_{C^1}\le e^{C'a}\epsilon_0=o(D\rho),\qquad
 \sgn\lambda_i'=\sgn(\lambda_i^0)',\qquad k/2\le|\lambda_i'|\le2M .
\]
For $|E-\widehat E|\le h_c$,
$\dist(z_i(E),\partial I_C)\ge\bar b-D\rho-h_c/k>7\bar b/8$.
Thus $E\in\lambda_i^0(I_C)$ with margin
$>7k\bar b/8>\|\lambda_i-\lambda_i^0\|_\infty$, so $x_i(E)=\lambda_i^{-1}(E)$
exists and satisfies $|x_i-z_i|\le2\|\lambda_i-\lambda_i^0\|_\infty/k=o(D\rho)$
and $|x_i-x_C|\le o(D\rho)+D\rho+h_c/k=o(\bar b)<\bar b/8$.

Fix $i,j$ of opposite signs in one component. At $\widehat E$,
$|x_i-x_j|\le D\rho+o(D\rho)$, whereas $|(x_i-x_j)'|=|x_i'|+|x_j'|\ge1/M$
throughout $|E-\widehat E|\le h_c$. Thus there is a unique $E_*$ with
\[
 x_i(E_*)=x_j(E_*),\qquad
 |E_*-\widehat E|\le M|x_i(\widehat E)-x_j(\widehat E)|
 \le2MD\rho<h_c/4 .
\]

\smallskip\noindent\emph{Counting zeros in singular coordinates.}
In \eqref{eq:singular-product} take $n_C=m$ and $X_i(E,x)=R_{\pi/2-g_i(x,E)}$.
For $1\le i<m$ the singular coordinates satisfy
\[
 R_{-u(\mathcal B_i)}\mathcal B_i R_{u(\mathcal B_{i-1})}
 =\pm D_{1/b_i} X_i .
\]
In $V_C=M_{t_m}(x,E)=\mathcal B_{m-1}\cdots\mathcal B_1$
($\Id$ if $m=1$), adjacent rotations cancel. Using
$X_m R_{-u(\mathcal B_{m-1})}=\pm R_{\pi/2-s(\mathcal B_m)}$ yields
\begin{gather*}
 P_C=\pm R_{\pi/2-s(\mathcal B_m)}V_C R_{u(\mathcal B_0)},\\
 \bar g(x,E):=\arg(P_C^{-1}e_2)
 =\mathbb P(V_C^{-1})(s(\mathcal B_m))-u(\mathcal B_0)\pmod\pi .
\end{gather*}
For $w=V_C^{-1}e(s(\mathcal B_m))$ we have
$\|V_C^{\pm1}\|_{1,2}\le e^{CP}$, $\|w\|\ge e^{-CP}$ and
$\|w\|_{1,2}\le e^{CS_0}$ by $t_m\le P$, \eqref{gprod} and the product rule.
Differentiating $\arg w-u(\mathcal B_0)$ thus yields $|\bar g|_{1,2,+}\le e^{CS_0}$.

In Theorem~\ref{finite} take $E_0=E_*$, $h=h_c/2$, initial points
$x_i(E_*)$ and $\widehat X_i=X_i$ for all components, with $\sum_C n_C=d$.
For $x\in I_C$, $|E-E_*|\le h_c/2$, we have
$|E-\widehat E|\le3h_c/4$ and
$|\lambda_i(x)-\widehat E|\le G/4+4\epsilon_0/c_0<G/2$.
Thus the segment to $\lambda_i(x)$ lies in $\mathcal U_C$.
As $X_ie_1=(\sin g_i,\cos g_i)^{\mathsf T}$, we may choose
$H=e^{C'S}$, $\mu_{\rm f}=e^{-CP}$ and $\tau=e^{-\chi r/2+CS}$ with
\begin{gather*}
 H^{-1}\le\min\{7\bar b/8,h_c/2,c_0/4,1/2\},\qquad
 \|X_i\|_{1,2}\le H,\quad \mu_{\rm f}\le b_i,\quad\|b_i\|_{C^1}\le\tau,\\
 \cos g_i\ge1/2,\qquad \partial_E\sin g_i\ge c_0/4,\qquad
 |E-\lambda_i(x)|\le G<1 .
\end{gather*}
Here $k'\le k/2\le|\lambda_i'|\le2M<M'$ and {the two branches have
opposite slopes at their intersection. The component containing this pair}
has an internal coupling $b_1$, so $\mu_{\rm f}\le b_1\le\tau$.
Put $t_{\rm f}=H^{C_{\rm f}}\tau$. Since $C_{\rm f}\ge3$ and $a\le S$,
we may fix $C''$ along with the exponents of $H,\tau$ before choosing
$\delta_{\rm g}$ so that, by \eqref{graphsmall},
\[
 e^{B_0a}t_{\rm f}+H^3\tau\le e^{-\chi r/2+C''S}=o(D\rho).
\]
In particular $t_{\rm f}<C_{\rm f}^{-1}$ for large $r$.
By \eqref{slprevious}, $\omega_0(0+)=0$ and $\zeta\le1/(4C_{\rm f})$,
\[
 \omega_{\lambda_i'}(t_{\rm f})\le
 \omega_0(t_{\rm f})+e^{B_0a}t_{\rm f}+\zeta+2e^{Ca}\epsilon_0
 < C_{\rm f}^{-1}.
\]
Thus \eqref{tiny} holds. Theorem~\ref{finite} supplies a common open interval
$J_*$ with $\overline{J_*}\subset(E_*-h_c/2,E_*+h_c/2)$.

On $J_*$, the zeros in $Z_C(E)$ form $C^1$ branches, and we have
\[
 |J_*|\ge\delta_{\rm f}:=(\mu_{\rm f}/H)^{C_{\rm f}}\ge e^{-CS_0},
 \qquad \sum_C\# Z_C(E)\le d-2\quad(E\in J_*).
\]
Part~\textup{(ii)} ensures simple, $\delta_{\rm f}$-separated
roots in $I_C$. To locate $x\in Z_C(E)$ choose $i$ with $\|v_i\|=Y$
in Lemma~\ref{lem7b}. Since $2H\tau\le1$,
\[
 \frac{k c_0}8|x-x_i(E)|
 \le\frac{c_0}4|\lambda_i(x)-E|
 \le|\sin g_i(x,E)|=|(X_i)_{11}|\le4H^2\tau=o(\bar b).
\]
Thus $|x-x_C|\le|x-x_i(E)|+|x_i(E)-x_C|<\bar b/5$.
At each root we have $\theta_i=g_i\bmod\pi$ since $X_i=R_{\pi/2-g_i}$.
Using $(g_i)_E\ge c_0/2$ on the rectangle, $Y\ge\|v_1\|=1$ and
$H^3\tau=o(1)$ in Lemma~\ref{lem7b}, we obtain
\[
 \bar g_E\ge(c_0/2-CDH^3\tau)Y^2\ge c_0/4,\qquad
 \sgn\bar g_x=\sgn(\partial_x\Phi_C).
\]

For each branch $\bar c$ of $Z_C$ on $J_*$, let
$\bar\lambda=\bar c^{-1}$ on $\bar c(J_*)$.
On $E=\bar\lambda(x)$ we have $\bar g_x+\bar\lambda'\bar g_E=0$.
Using $\max_i\|\lambda_i'\|_\infty\le M+e^{Ca}\epsilon_0$
in \eqref{slopes} of Theorem~\ref{finite}\textup{(iv)}, we obtain for $t\ge0$
\begin{gather*}
 C_{\rm f}^{-1}\le|\bar\lambda'|\le M+o(1),\qquad
 |\bar g_x|=|\bar\lambda'|\bar g_E\ge c_0/(4C_{\rm f}),\\
 \omega_{\bar\lambda'}(t)\le
 \max_i\omega_{\lambda_i'}(t)+\delta_{\rm f}^{-1}t+t_{\rm f}
 \le\omega_0(t)+e^{CS_0}t+\zeta+o(1).
\end{gather*}
Since $(P_C^{-1})_{22}=F_C$ and $\|P_C^{-1}\|\le e^{CP}$, we have
on $I_C\times J_*$ by Theorem~\ref{finite}\textup{(ii)}
\[
 |\sin\bar g|=|F_C|/\|P_C^{-1}e_2\|
 \ge e^{-CP}\delta_{\rm f}\min\{1,\dist(x,Z_C(E))\}.
\]

We choose the endpoints so that all boundaries of the new return
partition stay away from the roots at the midpoint of $J_*$.
Let $E_\circ=\operatorname{mid} J_*$, $Z=\bigcup_C Z_C(E_\circ)$
and $d_*=\bar b/(32D(2T_*+1))$. Exclude the open balls
$B_\T(T^nz,d_*)$ for $z\in Z$ and $|n|\le T_*$.
Their total length is at most $2d_*D(2T_*+1)=\bar b/16<\bar b/4$.
We can therefore choose endpoints outside all these balls with
\[
 u_C^\pm\in x_C\pm[\bar b/4,\bar b/2],
 \qquad U_C=[u_C^-,u_C^+),\qquad\widetilde K=\bigcup_C U_C.
\]
Then $Z_C(E)\subset B_\T(x_C,\bar b/5)\subset\Int U_C$ on $J_*$.
For $|n|\le Q$, $T^n\overline U_C\cap\overline U_{C'}\ne\varnothing$
implies $d_\T(T^nx_C,x_{C'})\le\bar b<\tilde b$. {By the characterization of
the times $t_i$, $C=C'$ and $n=t_1=0$.} The covering hypothesis
at $x,T^{-T_*-1}x$ bounds both return times by $T_*$, so
$Q<\widetilde r\le\widetilde R_{\max}\le T_*$.

All atom boundaries are translates $T^nu_C^\pm$, $|n|\le T_*$,
at distance $\ge d_*$ from $Z$. Root separation at $E_\circ$ is
$\ge\min\{2d_*,\delta_{\rm f}\}\ge e^{-CS_0}$.
On $\overline U_C$, $\dist(x,\bigcup_{C'}Z_{C'}(E))\le\dist(x,Z_C(E))$.
Since $|\bar c'(E)|=1/|\bar\lambda'(\bar c(E))|\in[(M+o(1))^{-1},C_{\rm f}]$,
the sine and derivative estimates allow us to apply
Corollary~\ref{coro7a} with $R=e^{CS_0}$ for large fixed $C$.
Here we label the zero branches $\bar c_i$ of the full products
independently of the old critical points and use the same labels
for the corresponding intervals $I_i$.
Write $J_2$ for its interval and put $M_*=R^{10}$.

\smallskip\noindent{\emph{Comparison with the return products.}}
For $x\in U_C$, $E\in J_2$ put $W_\pm=B^\pm_{\widetilde K}(x,E)$,
$t=r^+_{\widetilde K}(x)$. If $P<n<t-P$, $i\in C'$ and
$d_\T(T^nx,c_i(E))\le\bar b/16$, then
$d_\T(T^{n-t_i}x,x_{C'})\le\bar b/16+|z_i(E)-x_{C'}|<\bar b/4$,
contradicting $T^{n-t_i}x\notin U_{C'}$ for $0<n-t_i<t$.
Removing $P$ steps at each end of $W_+$ leaves $M_{t-2P}(T^Px,E)$.
{At each interior return to $K$} in the middle product,
Definition~\ref{def1}\textup{(iii)} implies
\[
 |\sin g_K|\ge\delta_0:=e^{-2a}\bar b/16,\qquad
 \bar a=a+\log(2/\delta_0)+1=3a+\log(32/\bar b)+1\le C S .
\]
Take $C_{\rm cut}C\delta_{\rm g}<\chi_*/4$. Then
$C_{\rm cut}\bar a<\chi_*r/4$ and $2P+\bar a\le C'S_0$.
Lemma~\ref{lem:return-transfer} also applies to
$W_-=B^+_{\widetilde K}(T^{-|W_-|}x,E)$, of fixed length on each atom.
Since $(1+T_*)^2\le e^{2C_TS_0}$, for any subproduct $U=U_{k+1}\cdots U_1$
of $W_\pm$ and $0\le i,j\le1$ we have, up to the one-sided limits
of Remark~\ref{rem1},
\[
 \log\|U\|\ge(\chi/4)|U|-CS_0,\quad
 \prod_{\nu=1}^{k+1}\|U_\nu\|\le e^{C(k+1)S_0}\|U\|,\quad
 \|\partial_x^i\partial_E^j U\|\le e^{CS_0}\|U\|.
\]

Since $-t_0,t_{m+1}\le\ell_{\rm cut}+2P=o(Q)<\widetilde r$,
the end pieces for Corollary~\ref{coro7tr} are
\[
 G_-=\mathcal B_0,\quad G_+=\mathcal B_m,\quad V=V_C,\quad
 B=W_+V_C^{-1}=M_{t-t_m}(T^{t_m}x,E).
\]
Here $G_-$ ends $W_-$ and $G_+$ starts $B$. The subproduct bounds and
$\|V_C\|_{1,2}\le e^{CP}$ allow $K_1=e^{CS_0}$. By \eqref{gprod}
and $\log\|W_+\|\ge c\chi Q$,
$\min\{\|G_-\|,\|G_+\|,\|W_+\|\}\ge\Lambda=e^{\chi\ell_{\rm cut}/2}$.
Require $\chi_*\Xi/2\ge C C_{\rm end}$, so $\Lambda\ge K_1^{C_{\rm end}}$. Taking the
norm on $\overline I\times J_2$ for each atom $I$, we obtain
\[
 \eta_*:=\max_{I\in\mathcal P_{\widetilde K}}
 \|g_{\widetilde K,I}-\bar g\|_{1,1}\le e^{CS_0-c\chi\ell_{\rm cut}}.
\]

Fix $N>2$ exceeding the exponents in Lemma~\ref{lemRobinCharts}.
Since $M_*\le e^{CS_0}$ uniformly in $\Xi$, we have
\[
 M_*^N\eta_*\le e^{(C(N)-c\chi_*\Xi)S_0}
\]
with $C(N),c$ independent of $\Xi$. We also require $c\chi_*\Xi>C(N)$.
Then $M_*^N\eta_*=o(1)$ since $S_0=P\ge r$.
Lemma~\ref{lemRobinCharts} pairs the zeros $\bar c_i$ with the new critical points
$\widetilde c_i$ on a concentric $\widetilde J\subset J_2$ with $|\widetilde J|\ge M_*^{-C}$.
For each pair, let $\lambda_0,\widetilde\lambda:I_i'\to J_2$ extend
$(\bar c_i|_{\widetilde J})^{-1}$ and $\widetilde c_i^{-1}$, respectively, as in part~\textup{(\ref{lemRobinChartsb})}.

For $x\in I_i'$, $\sin\bar g(x,\lambda_0(x))=0$, so $x=\bar c_i(\lambda_0(x))$
by the uniqueness in hypothesis~\textup{(i)} of Lemma~\ref{lemRobinCharts}. Hence
\[
 \widetilde c_i(\widetilde J)\subset I_i'\subset\bar c_i(J_2),\quad
 \lambda_0=\bar\lambda\ \text{on }I_i',\quad
 \|\widetilde\lambda-\bar\lambda\|_{C^1(I_i')}\le M_*^C\eta_*=o(1).
\]
Combining parts~\textup{(\ref{lemRobinChartsb}),(c)} with the bounds on $\bar g_E$ and $\bar\lambda'$, we obtain for $E\in\widetilde J$ and $h\ge0$
\begin{gather*}
 \partial_Eg_{\widetilde K}(\widetilde c_i(E),E)\ge c_0/4-(1+2M_*^2)\eta_*\ge c_0/8,\\
 (2C_{\rm f})^{-1}\le C_{\rm f}^{-1}-M_*^C\eta_*
 \le|\widetilde\lambda'|\le M+o(1),\\
 \omega_{\widetilde\lambda'}(h)\le\omega_{\bar\lambda'}(h)+2M_*^C\eta_*
 \le\omega_0(h)+e^{CS_0}h+\zeta+o(1).
\end{gather*}

For $E\in\widetilde J$, Lemmas~\ref{lemRobinCharts}\textup{(c)}
and~\ref{lem7b} preserve signs. By Theorem~\ref{finite}\textup{(iii)},
\[
 \begin{aligned}
 \sum_{\substack{x\in U_C\\ \sin g_{\widetilde K}=0}}
        \sgn(\partial_x g_{\widetilde K})
 &=\sum_{x\in Z_C(E)}\sgn\bar g_x
 =\sum_{x\in Z_C(E)}\sgn(\partial_x\Phi_C)\\
 &=-\sum_{i\in C}\sgn\lambda_i'
 =\sum_{i\in C}\sgn(\partial_x g_K(c_i(E),E)).
 \end{aligned}
\]
Thus $\mathfrak s(\widetilde K)=\mathfrak s(K)=0$.
The subproduct bounds imply $\log\|W_\pm\|\ge\chi Q/4-CS_0\ge\log2$
and \eqref{reldervisits} with $K_1=e^{CS_0}$. As
$\log(\widetilde R_{\max}+2)\le\log(T_*+2)\le C_TS_0$ and $M_*\le e^{CS_0}$,
Lemma~\ref{lem:newstage} gives $\widetilde\chi=\chi/8$, $\widetilde a=CS_0$.
\end{proof}

\Needspace{5.6\baselineskip}
\subsection[Repeated returns near critical points]{Repeated returns near critical points}\label{join}

\begin{figure}[!htb]
\centering
\begin{tikzpicture}[x=1cm,y=1cm,font=\small,>=stealth]
\draw[->,black!60] (-.22,0)--(13.78,0) node[right] {$t$};
\foreach \a/\b/\lab in {0/2.85/{P_0^{\rm gap}},4.45/8.95/{P_1^{\rm gap}},10.55/13.4/{P_2^{\rm gap}}}{
 \draw[line width=1pt,black!60] (\a,0)--(\b,0)
     node[above=4pt,midway,text=black] {$\lab$};
}
\foreach \a/\b/\lab in {2.85/4.45/{U_1},8.95/10.55/{U_2}}{
 \filldraw[draw=slblue,fill=slblue!12] (\a,-.11) rectangle (\b,.11);
 \node[above=4pt,slblue] at ({(\a+\b)/2},0) {$\lab$};
 \node[below=4pt] at ({(\a+\b)/2},0) {$O(S)$};
}
\foreach \p in {0,2.85,4.45,8.95,10.55,13.4}
 \draw (\p,-.12)--(\p,.12);
\foreach \p in {1.425,11.975}
 \node[below=4pt] at (\p,0) {$\ell_{\rm cut}$};
\node[below=4pt] at (6.7,0) {$|P_1^{\rm gap}|\ge \ell_{\min}$};
\draw[|-|,slblue] (2.85,1.17)--(10.55,1.17)
    node[fill=white,midway,inner xsep=5pt,inner ysep=1pt] {$t_2^+-t_1^-=O(S_0)$};
\end{tikzpicture}

\caption[A component with two groups]{
A component with two groups, in orbit time $t$. The product $U_i$
runs from the first selected time $t_i^-$ to the last $t_i^+$ in group $i$.
The time scales for a group and a component are $S$ and $S_0$, respectively.
The intervening product $P_1^{\rm gap}$ has length at least $\ell_{\min}$
by~\eqref{long}. The two outer products each have length
$\ell_{\rm cut}=\lceil\Xi S_0\rceil$ (Section~\ref{joinbase}).}\label{fig:component}
\end{figure}
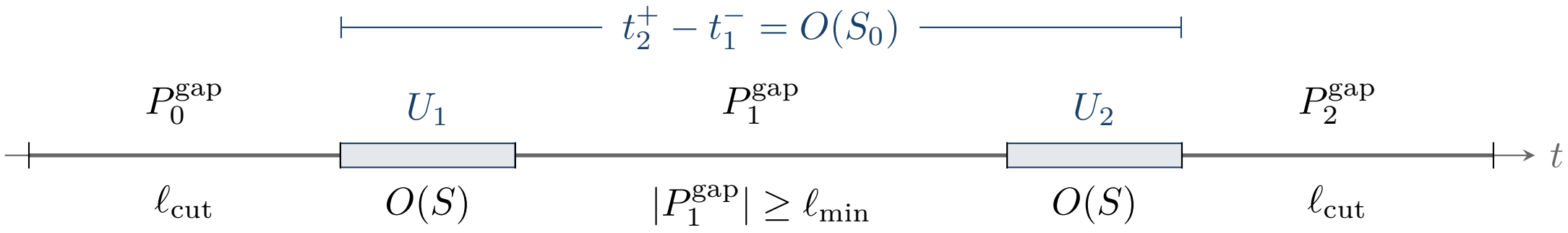

{Let $s<q$ be consecutive convergent denominators with $s\ge r$.
After $s$ steps the phase on $\R/(s^{-1}\Z)$ shifts by $\pm\|s\alpha\|_\T$.
We collect nearby projected critical points into components
{and divide each into groups of one sign. Section~\ref{angTower}
then lets us count the crossings in each group over a single period,
however many times the orbit returns.}
Figure~\ref{fig:component} illustrates {a component with two groups}.}

Retain the stage, \eqref{slprevious} and
$C_{\rm f},\zeta,C_0,\widehat E,W$ from
Section~\ref{graph}, with $4|g_K|_{1,2,+}\le e^{C_{\rm der}a}$ on the old atoms.
Here we do not assume~\eqref{graphisolation}.
The constants $C(D)$ may vary. The constants $c,C$ in the exponential
bounds are uniform in $\Xi,R_*\ge1$. The threshold for $r$ may depend
on both.

Reflection reverses signs, taking a pair $c_\pm$ of signs $\pm1$
with $c_--c_+=k_0\alpha\bmod1$, $k_0\in\Z$, to
$(-c_+)-(-c_-)=(-k_0)(-\alpha)\bmod1$.
Thus by Lemma~\ref{lemInitTower} we may assume
\[
 s\alpha=p+\epsilon,\qquad q\alpha=p'-\delta,\qquad
 p,p'\in\Z,\quad 0<\delta<\epsilon,\quad q\epsilon+s\delta=1.
\]
With $\pi_s:\T\to\R/(s^{-1}\Z)$ as in Lemma~\ref{lemInitTower},
choose $c_*\in\T$ so $\pi_s c_*$ bisects a longest gap between the
$\pi_s c_i(\widehat E)$. Thus
$\dist(c_i(\widehat E)-c_*,s^{-1}\Z)\ge(2ds)^{-1}$. For $j,t\in\Z$,
$y\in P:=[-2\epsilon,3\epsilon]$,
\begin{equation}\label{grid}
 \begin{gathered}
 T^{js+t}(c_*+y)=c_*+y+j\epsilon+t\alpha\pmod1,\quad 0\le t<s,\\
 \pi_s(T^{js+t}(c_*+y)-c_*)=y+(j+t/s)\epsilon\pmod{1/s}.
 \end{gathered}
\end{equation}

\smallskip\noindent\emph{Grouping critical points on the quotient circle.}
With $C_{\rm der}$ from Section~\ref{graph}, take
\[
 A_{\rm g}=(D+8)C_0,\qquad
 C_* > (D+1)(A_{\rm g}+C_0)+C_{\rm der} .
\]
For fixed $B_{\max}\ge1$, take $W^{B_{\max}}\le w_*\le W$ and assume
\begin{equation}\label{slwidth}
 e^{C_*a}s(w_*+\epsilon)\le1.
\end{equation}
To separate components by more than their diameters, put
\[
 w_j=10D e^{j(A_{\rm g}+C_0)a}(w_*+\epsilon)\qquad(0\le j\le D).
\]

At scale $w_j$ join $i,h\in\{1,\ldots,d\}$ if
$\dist(c_i(\widehat E)-c_h(\widehat E),s^{-1}\Z)\le w_j$.
The components can only merge, and their number drops by at most
$d-1<D$ in all. Fix $j<D$ for which the components at $w_j$ and
$w_{j+1}$ coincide, and put $\rho=e^{A_{\rm g}a}w_j$.
We compute component diameters and distances using the projected points
$\pi_s c_i(\widehat E)$. The cardinality $\#C$ counts the original indices,
even when some projections coincide.
Any two vertices of a component $C$ are joined at $w_j$ by a path
of at most $D-1$ edges, and no edge at $w_{j+1}$ leaves $C$. Thus
\[
 \diam C\le(D-1)w_j=o(\rho),\qquad
 \dist(C,C')>w_{j+1}=e^{C_0a}\rho\quad(C\ne C').
\]
Since $j\le D-1$, we have
$\rho\le10D e^{[D(A_{\rm g}+C_0)-C_0]a}(w_*+\epsilon)$.
By \eqref{slwidth} and the choice of $C_*$,
\[
 s e^{5C_0a}\rho+e^{(C_{\rm der}+3)a}\rho
 \le10D\big(e^{(3C_0-A_{\rm g}-C_{\rm der})a}
           +e^{(3-A_{\rm g}-2C_0)a}\big)=o(1).
\]
Traversing $\rho$ takes $\lceil\rho/\epsilon\rceil$ shifts of $s$ steps. Set
\[
 S_0=\lceil s(1+\rho/\epsilon)\rceil,\qquad
 h_\rho=\rho e^{-C_0a}.
\]
Since $1/2<q\epsilon<1$ and $\rho\ge10D e^{A_{\rm g}a}\epsilon$,
\[
 S_0/q\le C s(\epsilon+\rho)=o(1),\qquad
 e^{C_0a}\epsilon=o(h_\rho),\qquad h_\rho=o(e^{-C_0a}).
\]

For $|E-\widehat E|\le h_\rho$,
$\dist(c_i(E)-c_*,s^{-1}\Z)\ge1/(2ds)-h_\rho/k\ge1/(3Ds)$.
Lift $c_i(E)-c_*\bmod1/s$ to $y_i(E)\in[1/(3Ds),1/s-1/(3Ds)]$.
No edge at $w_j<2/(3Ds)$ crosses the cut, so for
$|E-\widehat E|,|E'-\widehat E|\le h_\rho$,
\[
 \begin{aligned}
 i,h\in C &\quad\Longrightarrow\quad
 |y_i(E)-y_h(E')|\le (D-1)w_j+2h_\rho/k=o(\rho),\\
 i\in C,\ h\in C',\ C\ne C' &\quad\Longrightarrow\quad
 |y_i(E)-y_h(E')|>e^{C_0a}\rho-2h_\rho/k .
 \end{aligned}
\]

For $0<b\le1$ put $A_b=1+a+\log(1/b)$. Take $H$ in Proposition~\ref{prop1}\textup{(i)}
with $k_E=2$ and separation bound $e^{-2a}b/4$. For the old products,
$\log H\le C_H A_b$ by Section~\ref{sec1a}
and $\chi r-a\ge\log2$. Choose $C_H\ge1$ large enough also to bound
the constant $C$ in the exponent of the relative derivative estimate for
subproducts of $B$ in Lemma~\ref{lem:return-transfer}. Fix
\[
 C_2\ge\max\{5C_H+3,C_{\rm der}+4,2C_{\rm cut}\}.
\]
Choose $\sigma_0$ and then the bound on $a/r$ sufficiently small
that for large $r$
\[
 C_2\left(\frac{1+a}{r}+B_{\max}\sigma_0\right)<\frac{\chi_*}{8}.
\]

\begin{proposition}\label{towerstep}
Under these assumptions, for $\Xi,R_*,r$ sufficiently large in this order,
there is an induction stage $(\widetilde K,\widetilde J,\widetilde\chi,\widetilde a)$ with
\[
 \overline{\widetilde J}\subset J_-,\quad
 R_* S_0\le\widetilde r\le\widetilde R_{\max}\le q+s,\quad
 \widetilde a\le CS_0,\quad\widetilde\chi\ge\chi/8 .
\]
The constant in the bound for $\widetilde a$ is independent of $\Xi$ and $R_*$.
For each new critical point $\widetilde c_i(E)$, $E\in\widetilde J$, and
its inverse branch $\widetilde\lambda=\widetilde c_i^{-1}$ we have
\begin{gather*}
 (2C_{\rm f})^{-1}\le|\widetilde\lambda'|\le M+o(1),
 \qquad
 \partial_E g_{\widetilde K}(\widetilde c_i(E),E)\ge\min\{1,kc_0\}/128 ,\\
 \omega_{\widetilde\lambda'}(t)\le\omega_0(t)+e^{CS_0}t+\zeta+o(1).
\end{gather*}
\begin{enumerate}[\upshape (i)]
\item If some component contains critical points of opposite signs, then $\widetilde d\le d-2$.
\item If the sign on each $C$ is constant, say $\sigma_C$, then
$\widetilde d=d$ and $\widetilde K=\bigsqcup_C\widetilde K_C$,
where each $\widetilde K_C$ is an interval of length $\epsilon$
containing, for every $E\in\widetilde J$, exactly $\#C$ critical points,
all of sign $\sigma_C$.
For any prescribed $c_\pm$ of signs $\pm1$ in $C_\pm$ satisfying
\[
 c_-(\widehat E)-c_+(\widehat E)=k_0\alpha\bmod1,\qquad
 k_0\in\Z,\qquad q\le|k_0|\le3q,
\]
the stage can be chosen with critical points $\widetilde c_\pm$
in $\widetilde K_{C_\pm}$, $E'\in\widetilde J$ and $\widetilde k\in\Z$ such that
\[
 \widetilde c_-(E')-\widetilde c_+(E')=\widetilde k\alpha\bmod1,\quad
 |\widetilde k-k_0|\le CS_0,\quad
 \dist(E',\partial\widetilde J)\ge e^{-CS_0}.
\]
\end{enumerate}
\end{proposition}

\Needspace{8.5\baselineskip}
\begin{proof}[Proof of Proposition~\ref{towerstep}]
Keep the components at $\widehat E$ fixed. {In this subsection
we divide each component into groups of one sign and model the returns
to each group by a two-sided sequence. In Section~\ref{joinbase} we
recover the crossing count for finite products and, in case~\textup{(i)},
vary the energy until two branches of opposite slopes meet.
In Section~\ref{countfinite} we count all zeros on a common energy
interval. There are at most $d-2$ in case~\textup{(i)} by~\eqref{eq7count}
and exactly $d$ in case~\textup{(ii)}. Section~\ref{sec:new-return}
transfers this count to {$g_{\widetilde K}$} and, in case~\textup{(ii)},
locates a resonance near the prescribed one.}

If every component has one sign, each forms a single group $G=C$ and we
take $\bar E=\widehat E$, $b=\rho$. Otherwise we first vary the energy to
separate the projections of old critical points of opposite signs. Put
\[
 u_\ell=e^{(3+\ell)C_0a}(w_*+\epsilon)\qquad(0\le \ell\le D).
\]
Since $\rho\ge10D e^{A_{\rm g}a}(w_*+\epsilon)$,
$u_D/h_\rho\le e^{-4C_0a}/(10D)=o(1)$.
On $[\widehat E-h_\rho/2,\widehat E+h_\rho/2]$ we have
$|y_i-y_{i'}|\le1/s-2/(3Ds)$. Since $u_D=o(1/s)$, a quotient distance
at most $u_D$ implies $|y_i-y_{i'}|\le u_D$.
For each pair of opposite signs, $|(y_i-y_{i'})'|\ge2/M$, so excluding
all such close pairs removes a total length of at most $MD^2u_D=o(h_\rho)$.

For any remaining $\bar E$, join $i,i'$ if
$\dist(y_i(\bar E)-y_{i'}(\bar E),s^{-1}\Z)\le u_\ell$.
As $\ell$ increases, the partition into connected components of this
graph changes at most $d-1<D$ times. Choose $0\le \ell<D$ for which
$u_\ell$ and $u_{\ell+1}$ give the same partition into groups $G$.
At $\bar E$, with $b=u_\ell$, we have
\[
 \diam G\le(D-1)b<u_{\ell+1}\le u_D,\qquad
 \dist(G,G')>e^{C_0a}b\quad(G\ne G').
\]
As $b=o(\rho)$, no edge crosses the cut or joins distinct components.
Each $G$ has one sign since opposite signs are more than $u_D$ apart.

In both cases put
\[
 \mathcal E=(\bar E-b e^{-C_0a},\bar E+b e^{-C_0a}).
\]
For $b=\rho$ this interval has center $\widehat E$ and radius $h_\rho$.
For $b=u_\ell$ we have $|\bar E-\widehat E|\le h_\rho/2$ and
$b e^{-C_0a}=o(h_\rho)$. Thus $\mathcal E\subset\{|E-\widehat E|\le h_\rho\}$.

At $\bar E$ the lifted groups have disjoint convex hulls since
$\diam G\le(D-1)b<e^{C_0a}b<\dist(G,G')$ for $G\ne G'$. Put
\[
 S=\lceil s(1+b/\epsilon)\rceil\le S_0.
\]
The scale $S$ controls a group, $S_0$ an entire component.
For the given stage and fixed $\widehat E,s,q,w_*$, the partitions
and both scales can be chosen independently of $\Xi,R_*$.
For $b=\rho$ we have $S=S_0$. For $b=u_\ell$, the bounds
$\epsilon\le b=o(\rho)$ imply $S/S_0\to0$.

In both cases $b\ge w_*\ge W^{B_{\max}}$.
By our choice of $\sigma_0$ and the bound on $a/r$,
\[
 C_2A_b\le C_2(1+a+B_{\max}\sigma_0r)<\frac{\chi_*r}{8}.
\]
Since $b\ge e^{3C_0a}\epsilon$ in both cases and $a\ge\log(r+2)$,
\[
 \frac{|\mathcal E|}{\epsilon}\ge2e^{2C_0a},\qquad
 \sup_{E\in\mathcal E}|y_i(E)-y_i(\bar E)|
 \le k^{-1}b e^{-C_0a}=o(b).
\]
In particular $e^{C_0a}\epsilon=o(|\mathcal E|)$ and $b/\epsilon\to\infty$.
Thus $sb/\epsilon\le S\le3sb/\epsilon$ for large $r$, and likewise
for $\rho,S_0$ in place of $b,S$.
Since $q+s+2\le4/\epsilon$, $\log(1/\epsilon)\le\log(1/b)+b/\epsilon$
and $r+b/\epsilon\le s(1+b/\epsilon)\le S$,
\begin{equation}\label{scaletwo}
 A_b+\log(q+s+2)+\log(1/\epsilon)\le CS .
\end{equation}

\smallskip\noindent\emph{{Selected times} for each group.}
Fix a group $G$ of size $m$. For $i\in G$, coprimality of $p,s$
and continuity on $\mathcal E$ determine a fixed residue
$0\le t_i<s$ by $c_i(E)=c_*+y_i(E)+t_ip/s\bmod1$.
Within a component, $t_i=t_j$ for $i\ne j$ would imply
$2e^{-a}\le d_\T(c_i,c_j)\le|y_i-y_j|=o(\rho)=o(e^{-a})$.
For $n\in\Z$ put $z=y+n\epsilon$, $z_i(E)=y_i(E)-t_i\epsilon/s$. By \eqref{grid},
\[
 T^{ns+t_i}(c_*+y)-c_i(E)\equiv z-z_i(E)\pmod1 .
\]

Choose times for the whole rectangle by setting
\[
 \mathcal N_G=\{n\in\Z:|y+n\epsilon-z_i(E)|\le2b
       \text{ for some }i\in G,\ (E,y)\in\mathcal E\times P\}.
\]
Since $\epsilon/2<b$, a nearest integer to $(z_i(E)-y)/\epsilon$
lies in $\mathcal N_G$. Write $N_{\min}=\min\mathcal N_G$ and
$N_{\max}=\max\mathcal N_G$. The selected times and their extremes are
\begin{gather*}
 ns+t_i,\quad i\in G,\quad N_{\min}-2\le n\le N_{\max}+2,\\
 a_G=(N_{\min}-2)s+\min_{i\in G}t_i,\qquad
 b_G=(N_{\max}+2)s+\max_{i\in G}t_i.
\end{gather*}

For $n\in\mathcal N_G$ some $i\in G$ satisfies
$|n\epsilon-z_i(\bar E)|\le2b+3\epsilon+o(b)$. Uniformly,
\[
 \sup_{\substack{i,i'\in G\\ E,E'\in\mathcal E}}
 |z_i(E)-z_{i'}(E')|\le(D-1)b+o(b)+\epsilon.
\]
Thus $(N_{\max}-N_{\min})\epsilon\le C(D)(b+\epsilon)$.
Within a component $|y_i(\bar E)-y_{i'}(\bar E)|=o(\rho)$, so the
same argument bounds the span of all its groups. Including the extra
blocks gives the following bounds, where both extrema in the second
estimate range over the groups of one fixed component.
\[
 \begin{gathered}
 b_G-a_G\le s(5+N_{\max}-N_{\min})\le CS,\qquad
 \max_{G\subseteq C} b_G-\min_{G\subseteq C}a_G\le CS_0 .
 \end{gathered}
\]

Order all groups from left to right by their lifted convex hulls at $\bar E$.
At each extreme
$n'\in\{N_{\min},N_{\max}\}$ the diameter bound extends the estimate
for one $i\in G$ to all $i\in G$. By convexity, allowing two extra
steps on each side, every selected $ns+t_i$, even with $n\notin\mathcal N_G$, satisfies
\[
 \begin{aligned}
 \left|\frac{\epsilon}{s}(ns+t_i)-y_i(\bar E)\right|
 &=|n\epsilon-z_i(\bar E)|\\
 &\le\max_{n'\in\{N_{\min},N_{\max}\}}|n'\epsilon-z_i(\bar E)|+2\epsilon
 \le C(D)(b+\epsilon).
 \end{aligned}
\]

If some component contains at least two groups, take the minimum over
all ordered pairs $(G,G')$ for which $G'$ immediately follows $G$ in
this order and both belong to the same component.
\begin{equation}\label{long}
 \ell_{\min}:=\min_{G,G'}(a_{G'}-b_G)
 \ge (s/\epsilon)\big(e^{C_0a}b-C(D)(b+\epsilon)\big)\ge c e^{C_0a}S .
\end{equation}
For the last group $G$ of one component and the first group $G'$ of the next,
their lifted convex hulls at $\bar E$ are at least
$e^{C_0a}\rho-2h_\rho/k$ apart.
Also $1/(3D)-C(D)s(b+\epsilon)\le t\epsilon\le1-1/(3D)+C(D)s(b+\epsilon)$
at every selected time $t$. Since $q\epsilon=1-s\delta=1-o(1)$,
\begin{gather*}
 a_{G'}-b_G\ge(s/\epsilon)(e^{C_0a}\rho-C(D)(\rho+\epsilon))
 \ge (ce^{C_0a}-C)S_0,\\
 q/(4D)\le a_H\le b_H\le q-q/(4D)\quad\text{for every group }H.
\end{gather*}

For fixed $\Xi,R_*$ and large $r$, gaps within components exceed
$2\Xi S+8s$. Since $q/S_0\to\infty$ and $s\le S_0$, the gaps
between components and at both ends exceed both $2\Xi S_0+8s$
and $R_*S_0$.

Every visit within $b/2$ of $c_i(E)$, $i\in G$, at $0\le ns+t<q$,
$0\le t<s$, $(E,y)\in\mathcal E\times P$, is selected. Put
$w=y+(n+t/s)\epsilon$. By \eqref{grid} and
$\dist(y_i,\{0,1/s\})\ge1/(3Ds)>3\epsilon+b$,
\begin{gather*}
 -2\epsilon\le w\le 1/s+3\epsilon,\quad
 \dist(w-y_i,s^{-1}\Z)\le b/2
  \qquad \Longrightarrow\quad |w-y_i|\le b/2,\\
 \|(t-t_i)p/s\|_\T\le b/2+|w-y_i|\le b<1/s
  \qquad \Longrightarrow\quad t=t_i\quad\text{since }\gcd(p,s)=1.
\end{gather*}
Thus $|y+n\epsilon-z_i(E)|=|w-y_i(E)|\le b/2$, so $n\in\mathcal N_G$.
For each group $G$, the enlarged list consists of all times $ns+t_i$ with $i\in G$ and
\[
 n_-:=\left\lfloor(a_G-\Xi S)/s\right\rfloor-2\le n
 \le\left\lfloor(b_G+\Xi S)/s\right\rfloor+2=:n_+ .
\]
Thus $n_-\le N_{\min}-4$ and $n_+\ge N_{\max}+4$.
The enlarged list stays in $[a_G-\Xi S-3s,b_G+\Xi S+3s]\subset[0,q)$
away from other groups. For fixed $\Xi$ the additional displacement
is at most $(\Xi S/s+3)\epsilon$, so
\[
 |z-z_i(E)|\le C(D)(1+\Xi)(b+\epsilon)
                 \le e^{2a}(b+\epsilon)=o(e^{-a}).
\]
{The phase at every listed time lies in $\Int W_i$. Only the original
times in the list count as selected times.}
No selected time lies strictly between consecutive entries in time order, so intermediate
returns $x\in K$ satisfy
$\min_h d_\T(x,c_h(E))>b/2$. Applying the estimate following
Definition~\ref{def1} on each $W_i$ and part~\textup{(iii)} of the
definition outside $\bigcup_i W_i$, we obtain for $\mu=e^{-2a}b/4$
\[
 |\sin g_K(x,E)|\ge e^{-2a}b/2=2\mu .
\]

\smallskip\noindent\emph{Growth between {consecutive times} in the enlarged list.}
On $\mathcal E\times P$ write $A_{[u,v)}=M_{v-u}(T^u(c_*+y),E)$ for integers $u\le v$.
Order the enlarged list $ns+t_i$, $i\in G$, $n_-\le n\le n_+$, as
$\nu_j$, $j_{\min}\le j\le j_{\max}$, with $\nu_0=a_G$, $\nu_{j_*}=b_G$.
For each $j$ in this enlarged list there are unique $i\in G$ and
$n\in[n_-,n_+]\cap\Z$ with $\nu_j=ns+t_i$. Put
$z=y+n\epsilon$. The corresponding phases lie in fixed old atoms.
Since $s e^{5C_0a}\rho=o(1)$,
\[
 M|z-z_i(E)|\le Me^{2a}(b+\epsilon)=o(e^{-C_0a})
 <e^{-C_0a}-h_\rho\le\dist(E,\partial J_-).
\]
Since $|c_i'|\ge1/M$, $\lambda_j(y)=c_i^{-1}(T^{\nu_j}(c_*+y))$
exists on $P$ with $|\lambda_j(y)-E|\le M|z-z_i(E)|$ and
$k\le-\sigma\lambda_j'\le M$, where $\sigma$ is the sign of $G$.

Lift the old angles on $J_-\times P$ by
\[
 g_j^0(E,y)=g_K(T^{\nu_j}(c_*+y),E)\pmod\pi,\qquad
 g_j^0(\lambda_j(y),y)=0
 \quad(j_{\min}\le j\le j_{\max}).
\]
The segment from $\lambda_j(y)$ to $E$ lies in $J_-$ but may
leave $\mathcal E$. Only $g_j^0$ will be integrated along it.
On $\mathcal E\times P$ define
\[
 B_j=A_{[\nu_j,\nu_{j+1})},\qquad
 L_j=\|B_j\|,\qquad \ell_j=\nu_{j+1}-\nu_j\in[r,s]
 \quad(j_{\min}\le j<j_{\max}).
\]
{At interior times in the list} both adjacent products exist. Put
\[
 g_j(E,y)=s(B_j)-u(B_{j-1})\pmod\pi
 \quad(j_{\min}<j<j_{\max}).
\]
For the lifts closest to $g_j^0$ and $\nabla=(\partial_E,\partial_y)$,
we claim on $\mathcal E\times P$ in the indicated index ranges
\begin{equation}\label{compare1}
 \log L_j\ge\chi\ell_j/2,\qquad
 \|g_j-g_j^0\|_{1,2}\le e^{-2\chi r+C_2A_b},\qquad
 |\nabla\log L_j|\le C(1+\ell_j)e^{C_2A_b}.
\end{equation}

Cut $P$ at preimages of old atom boundaries under intermediate
iterates. On each subinterval write $B_j=U_N\cdots U_1$ in first
returns to $K$. Since $\|U_h\|\ge e^{\chi r-a}$ for $1\le h\le N$
and the separation is at least $\mu$, we have $H\le e^{C_H A_b}$
uniformly in $N$ and $4H^5e^{-2(\chi r-a)}\le4e^{-2\chi r+C_2A_b}=o(1)$.
Applying Proposition~\ref{prop1}\textup{(i)} with $k_E=2$ and using
$\ell_j\ge Nr$ and $a+\log(2/\mu)\le4A_b\le\chi r/2$, we obtain
\begin{gather*}
 \log L_j\ge\chi\ell_j-N(a+\log(2/\mu))\ge\chi\ell_j/2,\\
 \|s(B_j)-s(U_1)\|_{1,2}+\|u(B_j)-u(U_N)\|_{1,2}
       \le C H^3 e^{-2\chi r+2a}\le e^{-2\chi r+C_2A_b}.
\end{gather*}

{At each interior time $\nu_j$}, the phase stays in a fixed old atom.
The first block of $B_j$ is $B_K^+$ and the last of $B_{j-1}$ is $B_K^-$.
Since $B_{j-1},B_j$ and {these two return products} have fixed time
endpoints, their one-sided derivatives agree across the auxiliary cuts of
$P$. The nearest lifts of $g_j$ agree there as well, since
$d_\pi(g_j-g_j^0)=o(1)$. Taking the six suprema in the $\|\cdot\|_{1,2}$
norm on $\mathcal E\times P$ gives
\[
 \|g_j-g_j^0\|_{1,2}\le C H^3e^{-2\chi r+2a}
 \le C e^{-2\chi r+(3C_H+2)A_b}\le e^{-2\chi r+C_2A_b}.
\]
Finally $\bar a=a+1+\log(2/\mu)\le4A_b$,
$C_{\rm cut}\bar a\le2C_2 A_b<\chi_*r/4$.
Apply Lemma~\ref{lem:return-transfer} to
$|\nabla\log L_j|\le\|\nabla B_j\|/\|B_j\|$ with
$C_H\bar a\le4C_H A_b\le C_2A_b$ to finish \eqref{compare1}.

Write $D_j=\partial_y+\lambda_j'(y)\partial_E$,
$M_g=e^{C_{\rm der}a}$ and $c'=\min\{1,kc_0\}/4$.
On $E=\lambda_j(y)$, differentiation of $g_j^0(\lambda_j(y),y)=0$
and \eqref{slprevious} imply
\[
 D_jg_j^0=0,\qquad
 (g_j^0)_E\ge c_0,\qquad
 \sigma(g_j^0)_y=-\sigma\lambda_j'(g_j^0)_E\ge kc_0 .
\]
At fixed $y$ we integrate along the segment from $\lambda_j(y)$ to
$E\in\mathcal E$. Since $4|g_j^0|_{1,2,+}\le M_g$ on $J_-$,
\[
 |g_j^0(E,y)|+|\nabla g_j^0(E,y)-\nabla g_j^0(\lambda_j(y),y)|
 \le C M_g M e^{2a}(b+\epsilon)\le e^{(C_{\rm der}+3)a}b=o(1).
\]
By \eqref{compare1}, on $\mathcal E\times P$ we then have
\begin{gather*}
 |g_j|=o(1),\qquad (g_j)_E,\ \sigma(g_j)_y\in[c',M_g],\qquad
 |\nabla(g_j)_E|\le M_g,\\
 |D_jg_j|
 \le\left|\int_{\lambda_j(y)}^E D_j(g_j^0)_E(t,y)\,dt\right|
       +C e^{-2\chi r+C_2A_b}
 \le e^{(C_{\rm der}+3)a}b+C e^{-2\chi r+C_2A_b}=:d_0=o(1).
\end{gather*}

For any interior $\nu_j=ns+t_i$ put $z=y+n\epsilon$.
On the same segment $(g_j^0)_E\ge c_0-M_g M|z-z_i(E)|\ge c_0/2$.
Since $c_i(\lambda_j(y))-c_i(E)=z-z_i(E)$ in local coordinates
and $\sgn c_i'=-\sigma$, Definition~\ref{def1}\textup{(iii)} yields
\[
 \begin{aligned}
 \sgn\sin g_j^0&=\sgn(E-\lambda_j(y))
                  =\sigma\sgn(z-z_i(E)),\\
 |z-z_i(E)|>2b &\quad\Longrightarrow\quad
 |\sin g_j^0|\ge e^{-2a}|z-z_i(E)|>8\mu .
 \end{aligned}
\]
As $e^{-2\chi r+C_2A_b}/\mu\le 4e^{-2\chi r+(C_2+2)A_b}=o(1)$,
\eqref{compare1} implies
\[
 |z-z_i(E)|>2b\quad\Longrightarrow\quad
 \sigma\sgn(z-z_i(E))\sin g_j(E,y)\ge\mu .
\]

\smallskip\noindent\emph{Extension to a two-sided sequence.}
The shift $y\mapsto y+\epsilon$ {advances time by $s$ and the index $j$ by $m$}.
To preserve this relation we extend in $z=y+n\epsilon$.
For $\nu_j=ns+t_i$, $n_-<n<n_+$, the cyclic order of residues fixes
$\ell_{j-1},\ell_j$ independently of $n$. Thus for
$x(z)=c_*+z+t_i\alpha=T^{\nu_j}(c_*+y)$,
\[
 B_{j-1}=M_{\ell_{j-1}}(T^{-\ell_{j-1}}x(z),E),\qquad
 B_j=M_{\ell_j}(x(z),E).
\]
Since $|g_j|=o(1)$ fixes the lift, $f_i(E,z)=(g_j(E,y),\log L_j(E,y))$
and its derivatives agree on overlaps. The phase domain is
\[
 \bigcup_{n_-<n<n_+}(P+n\epsilon)=J_z+[-\epsilon,\epsilon],\qquad
 J_z=[n_-\epsilon,(n_++1)\epsilon].
\]

Extend the indexing to all $j\in\Z$ by $\nu_{j+m}=\nu_j+s$,
retaining the representation $\nu_j=ns+t_i$ and
$\ell_j=\nu_{j+1}-\nu_j$. Let $\psi\in C^1(\R)$ be specified by
\[
 \psi|_{J_z}=\Id,\qquad
 \psi'(z)=\max\{0,1-\dist(z,J_z)/\epsilon\}.
\]
Outside $J_z$ we have $0\le\psi'<1$, with $\psi'=0$ at distance
at least $\epsilon$ from $J_z$. Hence $\psi(\R)\subset J_z+(-\epsilon,\epsilon)$.
On $\mathcal E\times\R$ define
\[
 (\widehat g_j,\log\widehat L_j)(E,y)=f_i(E,\psi(y+n\epsilon)),
 \qquad \widehat B_j=D_{\widehat L_j}R_{\pi/2-\widehat g_j}.
\]
For either $w_\pm=z_i(E)\pm2b$, take $n=\lfloor w_\pm/\epsilon\rfloor$.
Since $w_\pm-n\epsilon\in[0,\epsilon)$, we have $n\in\mathcal N_G$.
Thus $[w_-,w_+]\subset[N_{\min}\epsilon,(N_{\max}+1)\epsilon]\subset\Int J_z$.

For $y\in P$ and $n\in\Z\setminus[N_{\min},N_{\max}]$, the definition of
$\mathcal N_G$ gives $|y+n\epsilon-z_i(E)|>2b$. Since $\mathcal N_G$
contains a nearest integer to $(z_i(E)-y)/\epsilon$, the displacement is
negative on the left and positive on the right.
Since $\psi$ is nondecreasing and fixes a neighborhood of $[w_-,w_+]$,
\[
 \begin{aligned}
 j<0 &\ \Longrightarrow\ n<N_{\min}\ \Longrightarrow\
 y+n\epsilon<w_-\ \Longrightarrow\ \psi(y+n\epsilon)<w_-,\\
 j>j_* &\ \Longrightarrow\ n>N_{\max}\ \Longrightarrow\
 y+n\epsilon>w_+\ \Longrightarrow\ \psi(y+n\epsilon)>w_+ .
 \end{aligned}
\]
The displacement estimate applies on any $P+n'\epsilon$ containing
$\psi(y+n\epsilon)$ with $n_-<n'<n_+$. Hence
\[
 \sigma\sin\widehat g_j\le-\mu\quad(j<0),\qquad
 \sigma\sin\widehat g_j\ge\mu\quad(j>j_*)\qquad(y\in P).
\]
Since $\psi$ is independent of $E$ and $0\le\psi'\le1$, we have
on $\mathcal E\times\R$
\begin{gather*}
 (\widehat g_{j+m},\widehat L_{j+m})(E,y)
    =(\widehat g_j,\widehat L_j)(E,y+\epsilon),\\
 |\widehat g_j|=o(1),\qquad c'\le(\widehat g_j)_E\le M_g,\qquad
 0\le\sigma(\widehat g_j)_y\le M_g .
\end{gather*}

Although $\psi'$ may vanish on the tails, for $0\le j\le j_*$
we have $n_-+2\le n\le n_+-2$, so $P+n\epsilon\subset J_z$ and
$\psi'=1$ throughout this interval. Thus on $\mathcal E\times P$
\[
 \widehat g_j=g_j,\quad \widehat L_j=L_j,\quad
 \sigma(\widehat g_j)_y\ge c',\quad |D_j\widehat g_j|\le d_0,
 \qquad |\nabla(\widehat g_j)_E|\le M_g.
\]
By the inclusion for $\psi(\R)$ and~\eqref{compare1},
$\widehat L_j\ge e^{\chi\ell_j/2}\ge\Lambda_{\rm blk}:=e^{\chi r/2}$ for all $j$.

For $\eta$ in~\eqref{eqTor},
\begin{gather*}
 \eta\le C e^{C_2A_b}\sup_{t\ge r}(1+t)e^{-\chi t/2}
          \le e^{-\chi r/3+C_2A_b}=o(1),\\
 \frac{M_g}{(\Lambda_{\rm blk}\mu)^2}=16e^{-\chi r+(C_{\rm der}+4)a}b^{-2}
 \le e^{-\chi r+C_2A_b}=o(1),\\
 \sup_{j,E,y}|\nabla\log\widehat L_j|\le C(1+s)e^{C_2A_b}\le e^{CS},\\
 \sum_{j=0}^{j_*}\log\widehat L_j
 \le \sup\log\|A\|\sum_{j=0}^{j_*}\ell_j
 \le \sup\log\|A\|(b_G-a_G+s)\le CS.
\end{gather*}
The bound on the sum of logarithms is needed only on $\mathcal E\times P$.
By \eqref{scaletwo}, $\max\{M_g,(c')^{-1}\}\le e^{CS}$.
For large $r$, $\Lambda_{\rm blk}\mu\ge16$, $\eta\le c'/16$, so
we apply Proposition~\ref{propTower} to $\widehat B_j$ with central
index interval $[0,j_*]$, using $\Lambda_{\rm blk},c',M_g,CS$ in place
of $\Lambda,\kappa,M,S$, respectively.

\Needspace{5.6\baselineskip}
\subsection[Finite-time approximations to the stable and unstable directions]{Finite-time approximations to the stable and unstable directions}\label{joinbase}

{To recover the crossing count for each group, we approximate the
{stable and unstable directions} in $C^1$ and choose a phase interval of length
$\epsilon$ whose endpoints stay away from the crossings.
The approximation is possible because the norms of the products on
either side of a group grow exponentially with their lengths.}
{\editcolor In case~\textup{(i)}, the separation in \S\ref{join} concerns
the projections of old critical points of opposite signs modulo $1/s$. Fix
two groups of opposite signs in the same component. They correspond to
disjoint time intervals along the orbit of $c_*+y$. We choose the energy so
that two model zeros, one from each group, agree modulo $\epsilon$ in the
initial phase coordinate $y$. We then fix a common phase interval and adjust
the energy until the corresponding zero branches of the finite
approximations meet.}

Write $C=\bigsqcup_{i=1}^{n_C}\mathcal G_i$, indexing the groups
in increasing order of $a_{\mathcal G_i}$.
{For $h\in\mathcal G_i$, $t_h$ denotes the residue associated with the critical point $c_h$.} Put $n=n_C$,
$t_i^-=a_{\mathcal G_i}$ and $t_i^+=b_{\mathcal G_i}$.
Extend $[t_1^-,t_n^+]$ by $\ell_{\rm cut}=\lceil\Xi S_0\rceil$
steps at each end (Figure~\ref{fig:component}). Set
\begin{gather*}
 t_0^+=t_1^--\ell_{\rm cut},\qquad t_{n+1}^-=t_n^++\ell_{\rm cut},\\
 U_i=A_{[t_i^-,t_i^+)}\quad(1\le i\le n),\qquad
 P_i^{\rm gap}=A_{[t_i^+,t_{i+1}^-)}\quad(0\le i\le n).
\end{gather*}
For the sequence $\widehat B_j$ of $\mathcal G_i$ let
$\Delta_i=\arg v_0^+-\arg v_0^-$ as in Proposition~\ref{propTower},
with index $0$ at $t_i^-$. As shown below, both products adjacent to
$U_i$ have norm at least two. We define
\[
 \Delta_i^f=\mathbb P(U_i^{-1})(s(P_i^{\rm gap}))-u(P_{i-1}^{\rm gap})\pmod\pi .
\]
Although $\Delta_i^f$ uses both adjacent products in full, we follow
{the stable and unstable directions} for at most $\Xi S$ steps on each side.
{The longer outer segments allow comparison across the whole component.}

{In Figure~\ref{fig:component}, the intervening product $P_1^{\rm gap}$
contributes $D_{\|P_1^{\rm gap}\|}$ in singular coordinates, up to an overall sign.}

The gaps between components exceed $2\Xi S_0+8s$, as do the gaps
at $0,q$. Thus every interior return $x\in K$ in $P_i^{\rm gap}$ is unselected,
so $\min_h d_\T(x,c_h(E))>b/2$ and $|\sin g_K|\ge\mu$.
Since the same $\mu$ gives $C_{\rm cut}\bar a<\chi_*r/4$,
Lemma~\ref{lem:return-transfer} applies to every subproduct
$V=V_{p+1}\cdots V_1$ of $P_i^{\rm gap}$. In particular,
\begin{equation}\label{eq7gap}
 \begin{gathered}
 \log\|V\|\ge(\chi/2)|V|-CA_b,\qquad
 \prod_{\nu=1}^{p+1}\|V_\nu\|\le e^{C(p+1)A_b}\|V\|,\\
 \|\partial_y^j\partial_E^h V\|/\|V\|\le
 e^{CA_b}(1+q)^3\le e^{CS}\qquad (0\le j\le1,\ 0\le h\le2).
 \end{gathered}
\end{equation}
{At most three derivatives fall on a product of length at most
$q$, so the product rule costs at most a factor $(1+q)^3$.
By~\eqref{scaletwo} the constant $C$ in $e^{CS}$ is independent of
$\Xi,R_*$. {For the interior products, the separation of consecutive
groups ensures that norm growth absorbs this loss. For the two outer
products we choose $\Xi$ large enough for the same purpose.}} By~\eqref{long} and $S_0\ge S$,
\[
 \log\|P_i^{\rm gap}\|\ge
 \begin{cases}
 (c\chi_*e^{C_0a}/2-C')S,&0<i<n,\\
 (\chi_*\Xi/2-C')S_0,&i=0,n.
 \end{cases}
\]
For $\Xi>2(C'+1)/\chi_*$, Section~\ref{sec1a} therefore applies and
\[
 \|P_i^{\rm gap}\|\ge2,\qquad
 |s(P_i^{\rm gap})|_{1,2,+}+|u(P_i^{\rm gap})|_{1,2,+}+|\log\|P_i^{\rm gap}\||_{1,2,+}\le e^{CS}.
\]
For $1\le i<n$ put $l=|P_i^{\rm gap}|$ and $b_i=\|P_i^{\rm gap}\|^{-1}$.
Since $\chi l/2-CA_b\le\log\|P_i^{\rm gap}\|\le l\sup\log\|A\|$ and
$\nabla b_i=-b_i\nabla\log\|P_i^{\rm gap}\|$, we obtain
\begin{equation}\label{long2}
 e^{-Cl}\le b_i,\qquad \|b_i\|_{C^1}\le e^{-c\chi l+CS}.
\end{equation}

\smallskip\noindent\emph{Approximation on the scale of a group.}
For $1\le i\le n$ we claim that suitable lifts on $\mathcal E\times P$ satisfy
\begin{equation}\label{agree}
 \|\Delta_i^f-\Delta_i\|_{C^1}\le e^{CS-c\chi\Xi S}=:\eta_f .
\end{equation}
Since $|U_i|\le CS$, the product rule gives
$\|U_i^{\pm1}\|_{1,2}\le e^{CS}$.
To prove~\eqref{agree}, propagate the direction decaying at $-\infty$
to $t_i^-$ and the one decaying at $+\infty$ back to $t_i^+$.
In each case factor $Q=BW_0$ with $B$
adjacent to $\mathcal G_i$. In the indexing of this group choose
$j_-<0$, $j_+>j_*$ separately to maximize $|B|\le\Xi S$ in
\[
 B=B_{-1}\cdots B_{j_-}\quad(Q=P_{i-1}^{\rm gap}),\qquad
 B=B_{j_*}^{-1}\cdots B_{j_+-1}^{-1}\quad(Q=(P_i^{\rm gap})^{-1}).
\]
For both choices $|Q|\ge\Xi S$ and $\ell_j\le s\le S$. We take $\Xi\ge2$.
By maximality and the definitions of $n_-,n_+$, for $n'\in\Z$,
\begin{gather*}
 \Xi S/2\le\Xi S-s\le|B|\le\Xi S,\\
 t_i^--\Xi S\le n's+t_h\le t_i^++\Xi S,\quad h\in\mathcal G_i
 \ \Longrightarrow\ n_-+2\le n'\le n_+-2
 \ \Longrightarrow\ P+n'\epsilon\subset J_z .
\end{gather*}
Hence $g_j=\widehat g_j$, $L_j=\widehat L_j$ on $\mathcal E\times P$
for $j_-\le j<j_+$. Put $\vartheta_j=u(B_{j-1})$ for $j_-\le j\le j_+$.

We need $B_{j_--1}$ from the enlarged list only to define $\vartheta_{j_-}$.
As $R_{-\vartheta_{j+1}}B_j R_{\vartheta_j}
=\pm D_{L_j}R_{\pi/2-g_j}=\pm\widehat B_j$, adjacent rotations cancel,
\[
 R_{-\vartheta_{b'}}A_{[\nu_{a'},\nu_{b'})}R_{\vartheta_{a'}}
   =\pm\widehat B_{b'-1}\cdots\widehat B_{a'}
   \qquad(j_-\le a'<b'\le j_+).
\]

Let $v_{j+1}^\pm=\widehat B_jv_j^\pm$ be the two decaying
solutions and $\beta_j^\pm=\arg v_j^\pm$. At the input end of $B$
take the unit vector
\[
 v=\begin{cases}
 e(\vartheta_{j_-}+\beta_{j_-}^-),& Q=P_{i-1}^{\rm gap},\\
 e(\vartheta_{j_+}+\beta_{j_+}^+),& Q=(P_i^{\rm gap})^{-1}.
 \end{cases}
\]
Growth along $v$ and the derivative estimates below let us compare
$\arg(Bv)$ with $u(B)$. For $Q=BW_0$, Lemma~\ref{endcompare}\textup{(i)}
then compares $u(B)$ with $u(Q)$.
For $j\in\{j_--1,j_+-1\}$ we have $|B_j|\le s$ and $\|B_j\|\ge2$.
Hence $|\nabla\vartheta_{j+1}|\le e^{Cs}$ by Section~\ref{sec1a}
and the product rule. With Proposition~\ref{propTower}\textup{(i)} we obtain
\begin{gather*}
 \|\nabla v\|\le|\nabla\vartheta_{j_\pm}|+|\nabla\beta_{j_\pm}^\pm|\le e^{CS},\\
 d_\pi(\beta_j^-)\le\mu/4\quad(j<0),\qquad
 d_\pi(\beta_{j+1}^+-\widehat g_{j+1})\le\mu/4\quad(j\ge j_*).
\end{gather*}
By the tail conditions \eqref{eqTails}, along the two segments
\begin{gather*}
 \|\widehat B_je(\beta_j^-)\|
 \ge L_j|\sin(\widehat g_j-\beta_j^-)|\ge L_j\mu/2
        \quad(j_-\le j<0),\\
 \|\widehat B_j^{-1}e(\beta_{j+1}^+)\|
 \ge L_j|\sin\beta_{j+1}^+|\ge L_j\mu/2
        \quad(j_*\le j<j_+),\\
 \log\|Bv\|\ge\sum_{j\ \mathrm{in}\ B}\log(L_j\mu/2)
       \ge\chi|B|/4 .
\end{gather*}
The inverse estimate at $j_*$ uses the tail at $j_*+1$.
In both sums $\log(2/\mu)\le4A_b\le\chi\ell_j/4$ and $\sum\ell_j=|B|$.

Either $B$ or $B^{-1}$ is a subproduct of an adjacent product.
The identity $B^{-1}=R_{\pi/2}B^{\mathsf T}R_{-\pi/2}$ preserves
all derivative norms under inversion. Thus \eqref{eq7gap} and
Section~\ref{sec1a} imply, uniformly in $\Xi$,
\[
 \frac{\|\nabla B\|}{\|B\|}\le e^{CS},\qquad
 |\nabla s(B)|+\big|\nabla\log\|B\|\big|\le e^{CS},\qquad
 \|\nabla(Bv)\|\le e^{CS}\|B\| .
\]
Choose continuous lifts with $Be(s(B)-\pi/2)=\|B\|e(u(B))$ and
$e(\arg(Bv))=Bv/\|Bv\|$. Put $\gamma=\arg(Bv)-u(B)$. Since $\det B=1$,
\[
 \sin\gamma=\frac{\det(e(s(B)-\pi/2),v)}{\|B\|\|Bv\|}.
\]
The numerator has modulus at most $1$ and gradient bounded by $e^{CS}$.
The logarithmic gradient of the denominator is bounded by
$e^{CS}(1+\|B\|/\|Bv\|)$. Since $\|B\|\ge\|Bv\|\ge e^{\chi\Xi S/8}$,
\[
 |\sin\gamma|+|\nabla\sin\gamma|
 \le\frac{e^{CS}}{\|B\|\|Bv\|}
       \left(1+\frac{\|B\|}{\|Bv\|}\right)
 \le 2e^{CS-\chi\Xi S/4}.
\]
For large $\Xi$, $d_\pi(\gamma)<\pi/4$. By connectedness we can shift
$s(B)$ and $u(B)$ by the same multiple of $\pi$ so that $|\gamma|<\pi/4$
throughout. Thus $|\cos\gamma|>1/2$ and
$|\gamma|+|\nabla\gamma|\le4e^{CS-\chi\Xi S/4}$.

For $Q=BW_0$, \eqref{eq7gap} yields $\|B\|\|W_0\|\le K_1\|Q\|$
and \eqref{reldervisits} for both factors, including the mixed derivative,
with $K_1=e^{CS}$. Choose $\Xi$ so that $\chi_*\Xi/8\ge C C_{\rm end}$.
Then $\|B\|\ge e^{\chi\Xi S/8}\ge K_1^{C_{\rm end}}$, so
Lemma~\ref{endcompare}\textup{(i)} applies even if $W_0=\Id$, and
\[
 \|u(Q)-u(B)\|_{C^1}\le K_1^{c_1}e^{-\chi\Xi S/4}\le e^{CS-c\chi\Xi S}.
\]

Let $\ell_\pm$ denote the angles of $Bv$ at $t_i^\pm$. By the
rotation identities on $[j_-,0)$ and $[j_*,j_+)$,
\[
 \ell_-\equiv\vartheta_0+\beta_0^-,
 \qquad \ell_+\equiv\vartheta_{j_*}+\beta_{j_*}^+\pmod\pi .
\]
On $[0,j_*)$ the same identity for $U_i$ implies
$\mathbb P(U_i^{-1})(\ell_+)\equiv\vartheta_0+\beta_0^+\pmod\pi$.
Subtracting cancels $\vartheta_0$. Since $u((P_i^{\rm gap})^{-1})=s(P_i^{\rm gap})$,
\begin{gather*}
 \Delta_i=\mathbb P(U_i^{-1})(\ell_+)-\ell_-\pmod\pi,\\
 \|\ell_--u(P_{i-1}^{\rm gap})\|_{C^1}+\|\ell_+-s(P_i^{\rm gap})\|_{C^1}
 \le e^{CS-c\chi\Xi S}.
\end{gather*}
Only the error in $\ell_+$ passes through $\mathbb P(U_i^{-1})$.
Since $\|U_i^{\pm1}\|_{C^1}+|\nabla\ell_+|+|\nabla s(P_i^{\rm gap})|\le e^{CS}$,
differentiating \eqref{projectiveint} once in either variable bounds
the $C^1$ error in this term by $e^{C'S}\|\ell_+-s(P_i^{\rm gap})\|_{C^1}$.
This proves \eqref{agree}.

\smallskip\noindent{\emph{Slopes of the branches of zeros of $\Delta_i^f$ and $\Delta_i$.}}
For a group $\mathcal G_i$ of size $m$ and sign $\sigma$, the mass bound
$1\le\sum_j n_j^2\le e^{CS}$ for the decaying solutions in~\eqref{eqTMass},
together with~\eqref{eqTder}, \eqref{agree} and $M_g\le e^{CS}$, gives on
$\mathcal E\times P$
\[
 \partial_E\Delta_i^f,\ \sigma\partial_y\Delta_i^f
 \in[c'/2-\eta_f,e^{CS}]\subseteq[c'/4,e^{CS}].
\]
For $I=[\theta,\theta+\epsilon]\subset[-\epsilon,2\epsilon]$ put
\[
 Z_{C,i}(E)=\{y\in\R:\Delta_i(E,y)\in\pi\Z\},\qquad
 Z_{C,i}^f(E)=\{y\in I:\Delta_i^f(E,y)\in\pi\Z\}.
\]
Suppress $C$. On any interval in $\mathcal E$ where
$\dist(\partial I,Z_i(E))\ge8\eta_f/c'$, Lemma~\ref{lemTfin}
pairs $Z_i(E)\cap I$ with $Z_i^f(E)$ in order,
$\bar y_\nu\leftrightarrow y_\nu^f$, $1\le\nu\le m$.
{Between consecutive zeros of $\Delta_i^f$, the angle} changes by $\sigma\pi$.
Thus by the pairing and $|\partial_y\Delta_i^f|\le e^{CS}$,
\[
 |\bar y_\nu-y_\nu^f|\le2\eta_f/c',\qquad
 y_{\nu+1}^f-y_\nu^f\ge\pi e^{-CS}\quad(\nu<m).
\]

For $0\le j\le j_*$ the bounds $|D_j\widehat g_j|\le d_0$ and
$|\nabla(\widehat g_j)_E|\le M_g\le e^{CS}$ verify \eqref{eqTslope}.
Apply Corollary~\ref{corTslope} with $\widehat L_j\ge\Lambda_{\rm blk}$
for each block, $M_0=M$ and perturbation error at most $\eta_f$.
For the inverse branch $\lambda_\nu^f=(y_\nu^f)^{-1}$ the error bound is
\[
 \mathfrak d\le C\bigl(d_0+M_g(\Lambda_{\rm blk}\mu)^{-2}+\eta+\eta_f\bigr)=o(1).
\]
The convex combination and the modulus estimate in that corollary,
together with $k\le-\sigma\lambda_j'\le M$ and \eqref{slprevious} on $P$, give
\begin{equation}\label{localslope}
 \begin{gathered}
 k-o(1)\le-\sigma(\lambda_\nu^f)'\le M+o(1),\\
 \omega_{(\lambda_\nu^f)'}(t)\le\omega_0(t)+e^{CS}t+\zeta+o(1).
 \end{gathered}
\end{equation}

For the model zeros, fix $E_1\in\mathcal E$ and a branch
$\xi(E)\in Z_i(E)$ from Proposition~\ref{propTower}\textup{(ii)}.
Choose $\theta\in[0,\epsilon)\setminus Z_i(E_1)$ and translate $\xi$
by a fixed multiple of $\epsilon$ so that $\xi(E_1)\in\Int I$.
Modulo $\epsilon$ there are only $m$ continuous branches, so
$\dist(\partial I,Z_i(E))$ stays bounded below by a positive constant
on a sufficiently small interval about $E_1$ in $\mathcal E$.
On this interval $\xi(E)\in\Int I$, and
Corollary~\ref{corTslope} applies to $\lambda=\xi^{-1}$ with
$\widetilde\Delta=\Delta_i$ and zero perturbation error.
The error bound in the corollary is independent of $I$ and $E_1$, so
\[
 k-o(1)\le-\sigma\lambda'(\xi(E_1))\le M+o(1)
 \quad\Longrightarrow\quad
 \frac1{M+1}\le-\sigma\xi'(E_1)=\frac1{-\sigma\lambda'(\xi(E_1))}\le\frac2k .
\]

\smallskip\noindent\emph{Choice of a common return interval.}

For $0\le\theta<\epsilon$, the first return to $c_*+[\theta,\theta+\epsilon)$
is $y\mapsto y-\delta\bmod\epsilon$ by Lemma~\ref{lemInitTower}.
The endpoints of $I$ and cuts of the map and its inverse form
$D_\theta=\{\theta,\theta+\epsilon,\theta+\delta,\theta+\epsilon-\delta\}$.
For now let $E_c$ be any point in the middle half of $\mathcal E$. Put
$d_*=\epsilon/(16D)$ and $h_*=kd_*/4$.
Modulo $\epsilon$ the sets $Z_{C,i}(E_c)$ give $d\le D$ zeros
counted with their group labels. Since $D_\theta\bmod\epsilon=\{\theta,\theta\pm\delta\}$,
for each such zero $z$ exclude
the closed arcs of radius $2d_*$ about $z,z+\delta,z-\delta$ modulo
$\epsilon$. Their total length is at most $12Dd_*=3\epsilon/4$.

Choose $\theta\in[0,\epsilon)$ outside these arcs.
By~\eqref{scaletwo}, $\log(1/h_*)\le CS$
uniformly in $\Xi,R_*$. Also $h_*<|\mathcal E|/4$ since
$|\mathcal E|/\epsilon\to\infty$.
For sufficiently large $\Xi$, \eqref{agree} therefore gives
\[
 \frac{(M+1)\eta_f}{c'h_*}\le e^{(C'-c\chi_*\Xi)S}=o(1),
\]
where $C'$ is independent of $\Xi,R_*$.
For $|E-E_c|\le h_*$, the bound $|\xi'|\le2/k$ and the choice of $\theta$ give
\[
 \dist(Z_{C,i}(E),D_\theta)\ge 2d_*-2h_*/k=3d_*/2
\]
for every $(C,i)$. Since $\partial I\subset D_\theta$ and
$8\eta_f/c'=o(d_*)$, the ordered pairing applies for $|E-E_c|\le h_*$.
Its displacement bound gives
\[
 \dist(Z_{C,i}^f(E),D_\theta)\ge3d_*/2-2\eta_f/c'\ge d_* .
\]

By Proposition~\ref{propTower}\textup{(iv)} and \eqref{agree},
\[
 \inf_{\partial I}d_\pi(\Delta_i^f)\ge
 (c'/2)\dist(\partial I,Z_i(E))-\eta_f\ge c'd_*/4.
\]
If $p\pi\notin\Delta_i^f(E,I)$, monotonicity gives
$|\Delta_i^f(E,y)-p\pi|\ge\inf_{\partial I}d_\pi(\Delta_i^f)$.
If $\Delta_i^f(E,z)=p\pi$ for $z\in I$, then
$|\Delta_i^f(E,y)-p\pi|\ge(c'/4)|y-z|$ since $\sigma\partial_y\Delta_i^f\ge c'/4$.
Minimizing over $p\in\Z$ gives, for $|E-E_c|\le h_*$,
\begin{equation}\label{eq7lev}
 d_\pi(\Delta_i^f(E,y))\ge(c'/4)\min\{d_*,\dist(y,Z_i^f(E))\}
 \qquad(y\in I).
\end{equation}

\smallskip\noindent\emph{Intersection of two branches with opposite slopes.}
Suppose $C$ contains groups $\mathcal G_{i_\pm}$ of signs $\pm1$.
Choose branches $y_\pm(E)\in Z_{C,i_\pm}(E)$ on $\mathcal E$
and put $f=y_--y_+$.
Since $f'\ge2/(M+1)\ge2e^{-C_0a}$, the image of the middle half of
$\mathcal E$ has length at least $e^{-C_0a}|\mathcal E|>\epsilon$.
Thus $f(E_c)\in\epsilon\Z$ for some $E_c$ in this middle half.
Choose $\theta$ at $E_c$. Fixed shifts in $\epsilon\Z$ make
$y_-(E_c)=y_+(E_c)$ and keep $y_\pm(E)\in\Int I$ for $|E-E_c|\le h_*$.
Let $y_\pm^f$ be the zero branches of the finite approximations paired with $y_\pm$ in
$I$, and put $f_0=y_-^f-y_+^f$. The displacement bound and~\eqref{localslope} give
\[
 |f_0(E_c)|\le4\eta_f/c',\qquad
 f_0'(E)\ge2/(M+1)\quad(|E-E_c|\le h_*).
\]
Since $4\eta_f/c'<h_*/(2(M+1))$, we have
$f_0(E_c-h_*/4)<0<f_0(E_c+h_*/4)$. At the unique zero $E_0$ of $f_0$
we have $y_-^f(E_0)=y_+^f(E_0)$ and $|E_0-E_c|<h_*/4$.
Consequently $\dist(Z_{C,i}^f(E),D_\theta)\ge d_*$ for every $(C,i)$
on $|E-E_0|\le h_*/2$.
Here it suffices that $(M+1)\eta_f=o(c'h_*)$, with no comparison between
$\eta_f$ and $e^{-CS_0}$ even when $S_0/S\to\infty$.

\smallskip\noindent\emph{Preserving the orbit relation for a prescribed pair.}
Suppose every component has one sign, hence forms one group.
If no pair is prescribed, choose $\theta$ at $E_c=\widehat E$.
Otherwise let $t_\pm,z_\pm$ denote the residues and shifted coordinates
of $c_\pm$ in Proposition~\ref{towerstep}\textup{(ii)}.
Choose any branches
$\xi_\pm(E)\in Z_{C_\pm,1}(E)$ and translate each by a multiple of
$\epsilon$ so that $|\xi_\pm(\widehat E)-z_\pm(\widehat E)|\le\epsilon/2$.

The prescribed points lie in different components. We vary $E$ to match the displacements
$\xi_\pm(E)-z_\pm(\widehat E)$ of the two model zeros.
The function $\Psi(E)=\xi_-(E)-\xi_+(E)-z_-(\widehat E)+z_+(\widehat E)$
satisfies $|\Psi(\widehat E)|\le\epsilon$ and $\Psi'\ge2e^{-C_0a}$.
Since $e^{C_0a}\epsilon=o(h_\rho)$, $\Psi$ has opposite signs at
$\widehat E\pm h_\rho/2$. Its unique zero $E_c$ lies in the middle half
of $\mathcal E$, so $|E_c-\widehat E|<h_\rho/2=o(\rho)$.
Choose $\theta$ at $E_c$. No root lies at an endpoint of $I$,
so the integers $m_\pm$ below are unique. Since
$|\xi_\pm'|\le2/k$ and $|z_\pm'|\le1/k$,
\begin{gather*}
 y_\pm=\xi_\pm(E_c)-m_\pm\epsilon\in I,\qquad
 \widehat t_\pm=t_\pm+m_\pm s,\\
 |y_\pm+m_\pm\epsilon-z_\pm(E_c)|
 \le\epsilon/2+(3/k)|E_c-\widehat E|=o(\rho)<2b .
\end{gather*}
Hence $m_\pm\in\mathcal N_{C_\pm}$. Writing
$k_\pm=a_{C_\pm}$ and $x_t^\pm=T^t(c_*+y_\pm)$,
we obtain by~\eqref{grid}
\begin{gather*}
 0\le \widehat t_\pm-k_\pm\le b_{C_\pm}-a_{C_\pm}\le CS_0,\\
 x_{\widehat t_\pm}^\pm-c_\pm(\widehat E)
 \equiv \xi_\pm(E_c)-z_\pm(\widehat E)\pmod1 .
\end{gather*}
The displacements cancel by $\Psi(E_c)=0$. Returning to the first selected
times $k_\pm$ changes the shift by the difference of the two delays,
\[
 \begin{aligned}
 x_{\widehat t_-}^- -x_{\widehat t_+}^+&\equiv k_0\alpha+\Psi(E_c)=k_0\alpha\pmod1,\\
 x_{k_-}^- -x_{k_+}^+&\equiv
 \big(k_0+(\widehat t_+-k_+)-(\widehat t_--k_-)\big)\alpha
 =:\widetilde k\alpha\pmod1,\\
 |\widetilde k-k_0|&\le CS_0 .
 \end{aligned}
\]

\Needspace{5.6\baselineskip}
\subsection[The number of critical points of finite products]{The number of critical points of finite products}\label{countfinite}

{Suppose some component contains both signs. A group may contribute
several zeros, so we collect nearby zeros in each component into
classes, retaining their group labels. Each class contains at most
one zero from each group. In the reduced product for that class
we thus have one reference branch per factor, and $d$ branches in
all classes combined. Theorem~\ref{finite} gives a common energy interval
with at most $d-2$ zeros in total. We transfer this bound to the full
products.}

{If each component has only one sign, it consists of a single group.
The count from Section~\ref{joinbase} then gives $d$ zeros in total.}

For the $n$ groups in $C$, take $b_i$ as in \eqref{long2} for $1\le i<n$.
In singular coordinates at the ends of $U_i$,
\[
 \begin{gathered}
 X_i=R_{\pi/2-s(P_i^{\rm gap})}U_iR_{u(P_{i-1}^{\rm gap})}
     =\begin{pmatrix}A_i&B_i\\C_i&\ast\end{pmatrix},
 \qquad \|X_i\|_{1,2}\le e^{CS},\\
 R_{-u(P_i^{\rm gap})}P_i^{\rm gap}R_{s(P_i^{\rm gap})-\pi/2}
       =\pm D_{1/b_i}\qquad(1\le i<n).
 \end{gathered}
\]
Take $P_C,F_C$ as in \eqref{eq:singular-product} with $n_C=n$, and let
$V=A_{[t_1^-,t_n^+)}$ and $\bar g=\arg(P_C^{-1}e_2)\bmod\pi$.
The interior rotations cancel. For $n=1$ we have $P_C=X_1$ and $V=U_1$.
In differentiating $\bar g$ we use $\|P_C^{-1}e_2\|\ge\|P_C\|^{-1}$.
Since $|V|\le CS_0$, the product rule and the bounds on the outer rotations give
\begin{gather*}
 P_C=\pm R_{\pi/2-s(P_n^{\rm gap})} V R_{u(P_0^{\rm gap})},\qquad
 \|P_C^{\pm1}\|_{1,2}+|\bar g|_{1,2,+}\le e^{CS_0},\qquad
 |\sin\bar g|=|F_C|/\|P_C^{-1}e_2\|,\\
 w_i=X_i^{-1}e_2=(-B_i,A_i)^{\mathsf T},\qquad
 \arg w_i=\Delta_i^f\bmod\pi,\qquad
 |A_i|=\|w_i\||\sin\Delta_i^f| .
\end{gather*}
Thus $Z_i^f(E)=\{y\in I:A_i(E,y)=0\}$. Write
$Z_C(E)=\{y\in I:F_C(E,y)=0\}$. At $A_i=0$ we have $-B_i C_i=1$ and
\[
 \partial_E\Delta_i^f=\det(w_i,\partial_E w_i)/\|w_i\|^2
   =C_i\partial_E A_i\ge c'/4 .
\]
Choose the sign of $X_i$ locally so $C_i>0$ at the zero.
The product $C_i\partial_E A_i$ is unchanged and each factor is at
most $e^{CS}$, so $\min(C_i,\partial_E A_i)\ge(c'/4)e^{-CS}$.

\smallskip\noindent\emph{Grouping nearby zeros of the entries $A_i$.}
Suppose first that some component has both signs. {Use the energy $E_0$ of the intersection found in} Section~\ref{joinbase} for \emph{every} component.
For $z\in Z_i^f(E_0)$ fix the local sign at $(E_0,z)$.
Take a common $C$ in the bounds above and in
$\|\nabla C_i\|+\|\nabla\partial_E A_i\|\le2e^{CS}$.
By \eqref{scaletwo} we may also assume
$\log(1/d_*),\log(1/h_*)\le CS$. Choose $N_2>2C+1$ independently
of $\Xi,R_*$ and put $\varrho=e^{-N_2S}$. For large $r$,
\[
 100D(M+2)\varrho<\min\{h_*,\pi e^{-CS}\},\qquad
 2D(M+2)\varrho e^{CS}\le(c'/8)e^{-CS}.
\]

For each $C$, order all pairs $(i,z)$ with $z\in Z_i^f(E_0)$ by $z$,
retaining ties. Their number is $\sum_i\#Z_i^f(E_0)=\sum_i\#\mathcal G_i=\#C\le D$.
Join consecutive pairs at distance at most $\varrho$ in $z$.
Each connected class $B$ has diameter at most $(D-1)\varrho<\pi e^{-CS}$,
less than the spacing within a group. Thus
$B=\{(i,z_i^B):i\in\mathcal I_B\}$ with distinct indices $i$.
A group occurs at most once in a class, but the sets $\mathcal I_B$
for different classes may overlap. Set
\[
 I_B=\big[\min_i z_i^B-\varrho/4,\max_i z_i^B+\varrho/4\big],\quad
 |I_B|\le D\varrho,\qquad \dist(I_B,I_{B'})>\varrho/2
 \quad(B\ne B'\text{ in the same }C).
\]
As $D\varrho<d_*$, $I_B\subset\Int I$.
For a fixed class $B$ and $i\in\mathcal I_B$, write $y_i^f$ for the
zero branch of $A_i$ with $y_i^f(E_0)=z_i^B$ and $\lambda_i^f$
for its inverse.

Put $h_1=k\varrho/64$, $J_1=[E_0-h_1,E_0+h_1]$.
By \eqref{localslope} on $|E-E_0|\le h_*/2$,
\begin{gather*}
 (M+1)^{-1}\le |(y_i^f)'|\le 2/k,\qquad
 \sup_{E\in J_1}|y_i^f(E)-z_i^B|\le (2/k)h_1<\varrho/8,\\
 |y_i^f(E_0\pm h_*/2)-z_i^B|\ge h_*/(2(M+1))>D\varrho\ge |I_B|.
\end{gather*}
The endpoint values straddle $I_B$. Since $|E_0-E_c|<h_*/4$,
\[
 I_B\subset y_i^f([E_0-h_*/2,E_0+h_*/2])
 \subset y_i^f([E_c-h_*,E_c+h_*]).
\]
Thus \eqref{localslope} holds on $I_B$ and
$\sup_{I_B}|\lambda_i^f-E_0|\le(M+1)D\varrho<h_*/4$.

For $(E,y)\in J_1\times I_B$ and $E'$ between $E$ and $\lambda_i^f(y)$,
\[
 |E-\lambda_i^f(y)|\le h_1+(M+1)D\varrho<1,\qquad
 |E'-E_0|+|y-z_i^B|\le(M+2)D\varrho.
\]
With the sign fixed at $(E_0,z_i^B)$, the gradient bound gives
$\min(C_i,\partial_E A_i)\ge(c'/4)e^{-CS}-2D(M+2)\varrho e^{CS}
\ge(c'/8)e^{-CS}$ along the entire segment.

For each $i$ and $E\in J_1$, every zero of $A_i(E,\cdot)$ in $I$ stays at least
$\varrho/8$ from the boundary of its interval $I_B$.
By $\|w_i\|\ge\|X_i\|^{-1}\ge e^{-CS}$ and \eqref{eq7lev},
\[
 |A_i|\ge(2/\pi)e^{-CS} d_\pi(\Delta_i^f)
 \ge (c'/2\pi)e^{-CS}\min\{d_*,\dist(y,Z_i^f(E))\}.
\]
Thus $|A_i|\ge c e^{-CS}\varrho$
on $I\setminus\bigcup_{B:\ i\in\mathcal I_B} I_B$.

\smallskip\noindent\emph{Factorization of the intervening products.}
We first exclude zeros of $F_C$ outside the intervals $I_B$. On each $I_B$
we then reduce the matching equation to one with a single corrected factor
for each index in $\mathcal I_B$.
At least one component contains two groups, so $\ell_{\min}$ in
\eqref{long} is defined and $\ell_{\min}/S\to\infty$. By \eqref{long2},
$\|b_i\|_{C^1}\le\tau_0:=e^{-c\chi \ell_{\min}+CS}$ and
$e^{LS}\tau_0=o(1)$ for every fixed $L>0$. Expand
\[
 b_iD_{1/b_i}=P_0+b_i^2 e_2e_2^{\mathsf T},\qquad
 P_0=e_1e_1^{\mathsf T},\qquad P_0X_iP_0=A_iP_0 .
\]
Taking $P_0$ throughout gives the term $\prod_{i=1}^n A_i$
in $\bigl(\prod_{i=1}^{n-1} b_i\bigr)F_C$.
Each other term contains at least one $b_i^2$. Since
$\|b_i^2\|_{C^1}\le C\tau_0^2$ and $n\le D$, the total $C^1$ error
is at most $e^{CS}\tau_0^2$, also for any consecutive subproduct.
For $E\in J_1$ and $y\in I\setminus\bigcup_B I_B$,
$\prod_i|A_i|\ge(ce^{-CS}\varrho)^n\ge e^{-O(S)}$ since
$\varrho=e^{-N_2S}$ and $n\le D$. Hence
$e^{CS}\tau_0^2/\prod_i|A_i|=o(1)$ and
\[
 \left|\Big(\prod_{i=1}^{n-1} b_i\Big)F_C\right|
 \ge\prod_i|A_i|-e^{CS}\tau_0^2\ge\tfrac12\prod_i|A_i|\ge e^{-CS}.
\]

For each $(C,B)$, work on $J_1\times I_B$ and list the
$t=\#\mathcal I_B$ retained indices
in \emph{time order} $i_1<\cdots<i_t$, which may differ from phase order.
With the local signs of $X_{i_j}$ we have $P_C^{\rm loc}=\pm P_C$
with constant sign. Write $F_C^{\rm loc}=(P_C^{\rm loc})_{11}$ and
collect the remaining factors in $V_0,\ldots,V_t$, with empty products
equal to $\Id$ or $1$. Then
\begin{gather*}
 P_C^{\rm loc}=V_t X_{i_t}V_{t-1}\cdots V_1 X_{i_1}V_0,\qquad
 p_j=\prod_{D_{1/b_i}\,\mathrm{in}\,V_j}b_i,\qquad
 r_j=\prod_{X_i\,\mathrm{in}\,V_j}A_i,\\
 \widehat Y_j=p_jV_j/r_j,\qquad
 \|r_j\|_{C^1}+\|r_j^{-1}\|_{C^1}\le e^{CS}.
\end{gather*}

For $X_i$ in $V_j$ we have $i\notin\mathcal I_B$, so disjointness
gives $|A_i|\ge c e^{-CS}\varrho$ on $I_B$. Since $\varrho^{-1}=e^{N_2S}$,
the product rule and differentiation of $1/r_j$ give the stated
bounds on $r_j^{\pm1}$. For $0<j<t$ both outer factors of $V_j$
are diagonal, so the leading term of $p_jV_j$ is $r_jP_0$.
At the ends the leading terms of $p_0V_0e_1$ and
$p_te_1^{\mathsf T}V_t$ are $r_0e_1$ and $r_te_1^{\mathsf T}$,
even for empty products. After division by $r_j$,
\[
 \|\widehat Y_j-P_0\|_{C^1}\le e^{CS}\tau_0^2\quad(0<j<t),\qquad
 \|\widehat Y_0e_1-e_1\|_{C^1}+\|\widehat Y_t^{\mathsf T}e_1-e_1\|_{C^1}
 \le e^{CS}\tau_0^2 .
\]

For $0\le j\le t$ we have
$(\widehat Y_j)_{11}=1+O_{C^1}(e^{CS}\tau_0^2)\ge1/2$, so
$\gamma_j:=(V_j)_{11}=r_j(\widehat Y_j)_{11}/p_j\ne0$.
For the matrices $H_\upsilon$ of Section~\ref{secfinite} put
\[
 \xi_j=(V_j)_{21}/\gamma_j\quad(0\le j<t),\qquad
 \upsilon_j=(V_j)_{12}/\gamma_j\quad(1\le j\le t).
\]
The scalar $p_j/r_j$ cancels in both quotients, so
$\|\xi_{j-1}\|_{C^1}+\|\upsilon_j\|_{C^1}\le e^{CS}\tau_0^2$ for $1\le j\le t$.
For $0<j<t$, the identity $\det V_j=1$ fixes the remaining entry
$(V_j)_{22}=\gamma_j^{-1}+\gamma_j\xi_j\upsilon_j$. Hence
\begin{gather*}
 V_0e_1=\gamma_0H_{\xi_0}^{\mathsf T}e_1,\qquad
 e_1^{\mathsf T}V_t=\gamma_t e_1^{\mathsf T}H_{\upsilon_t},\\
 V_j=(\sgn \gamma_j)H_{\xi_j}^{\mathsf T}D_{1/\beta_j}H_{\upsilon_j},\qquad
 \beta_j=|\gamma_j|^{-1}=\frac{p_j}{|r_j|(\widehat Y_j)_{11}}\quad(0<j<t).
\end{gather*}

For $0<j<t$, $p_j$ contains between $1$ and $D$ factors $b_i$. Thus
$\|p_j\|_{C^1}\le C(D)\tau_0$ and
$\|\beta_j\|_{C^1}\le C\|p_j\|_{C^1}\|r_j^{-1}\|_{C^1}\le e^{CS}\tau_0$.
This upper bound uses $\ell_{\min}$. For the lower bound on $\beta_j$
with $0<j<t$, the only gap-length estimate we need is
$\sum_{i=1}^{n-1}|P_i^{\rm gap}|\le t_n^+-t_1^-\le CS_0$, excluding
both outer gaps. Since $p_j\le1$ and $|r_j|\ge e^{-CS}$, for $0\le j\le t$
\[
 e^{-CS}\le|\gamma_j|\le\|V_j\|
 \le\prod_{i=1}^{n-1}b_i^{-1}\prod_{i=1}^n\|X_i\|
 \le\exp\Big(C\sum_{i=1}^{n-1}|P_i^{\rm gap}|+CDS\Big)\le e^{CS_0}.
\]
Put $\widehat X_j=H_{\upsilon_j}X_{i_j}H_{\xi_{j-1}}^{\mathsf T}$ for
$1\le j\le t$. Use $F_B,\Phi_B$ from \eqref{eq:singular-product} for the product of
$\widehat X_j$ with couplings $\beta_j$, larger indices acting last.
Substitution and the bounds on $\xi_{j-1},\upsilon_j$ yield
\begin{gather*}
 \|\widehat X_j-X_{i_j}\|_{C^1}\le e^{CS}\tau_0^2,\\
 F_C^{\rm loc}=\gamma_t\gamma_0\Big(\prod_{0<j<t}\sgn\gamma_j\Big)F_B .
\end{gather*}

\smallskip\noindent\emph{Fewer zeros on a common parameter interval.}
For $1\le j<t$ the upper bound on $|\gamma_j|$ gives
$\beta_j=|\gamma_j|^{-1}\ge e^{-CS_0}$. Also
$\log(1/h_1)=N_2S+\log(64/k)$.

In Theorem~\ref{finite} we index the products by $(C,B)$.
The reference matrices are $X_{i_j}$, the actual factors are
$\widehat X_j$ for $1\le j\le t$, and the couplings are $\beta_j$
for $1\le j<t$. Choose $N_4\ge1$ uniformly in $(C,B)$
and independently of $\Xi,R_*$. Take it larger than the coefficient
of $S_0$ in the lower bound for $\beta_j$ and the coefficients of $S$ in the bounds for
$\|\widehat X_j-X_{i_j}\|_{C^1}$ and $\|\beta_j\|_{C^1}$, and put
\[
 H=e^{N_4S},\qquad \tau=H\tau_0,\qquad \mu_{\rm f}=e^{-N_4S_0}.
\]
Then $\|\widehat X_j-X_{i_j}\|_{C^1}\le\tau^2$.
For $1\le j<t$ we have $\beta_j\ge\mu_{\rm f}$ and
$\|\beta_j\|_{C^1}\le\tau$ (there are no couplings for $t=1$).
By the segment estimates we can take the same $N_4$ large enough that
on the union of the segments from $(E,y)\in J_1\times I_B$
to $(\lambda_{i_j}^f(y),y)$ we have
\[
 H^{-1}\le\min\{h_1,C_{i_j},\partial_E A_{i_j}\},\qquad
 \|X_{i_j}\|_{1,2}\le H .
\]
We have $\dist(z_{i_j}^B,\partial I_B)\ge\varrho/4>h_1\ge H^{-1}$,
$\lambda_{i_j}^f(z_{i_j}^B)=E_0$. For $y\in I_B$ we have $A_{i_j}(\lambda_{i_j}^f(y),y)=0$ and
$k/2\le|(\lambda_{i_j}^f)'(y)|\le M+1$. For $E\in J_1$ and $y\in I_B$ we also have
$|E-\lambda_{i_j}^f(y)|<1$.

The reduced product for $B$ has one factor $\widehat X_j$
for each labeled zero $(i,z)\in B$. Hence
\[
 \sum_C\sum_B\#\mathcal I_B
 =\sum_C\sum_{i=1}^{n_C}\#Z_{C,i}^f(E_0)=d.
\]
In the component chosen in \S\ref{joinbase}, put $z=y_-^f(E_0)=y_+^f(E_0)$. The labels
$(i_-,z)$ and $(i_+,z)$ lie in one class $B$. By~\eqref{localslope} the corresponding
inverse branches have opposite slopes at $z$, as required by
Theorem~\ref{finite}\textup{(c)}. Since $i_-\ne i_+$, this class has an internal
coupling and $\mu_{\rm f}\le\beta_1\le\tau$.

To check \eqref{tiny}, put $t_0=H^{C_{\rm f}}\tau$. We have
\begin{gather*}
 e^{CS}t_0=e^{[C+(C_{\rm f}+1)N_4]S}\tau_0=o(1),\\
 \max_{C,B,\,i\in\mathcal I_B}\omega_{(\lambda_i^f)'}(t_0)
 \le\omega_0(t_0)+e^{CS}t_0+\zeta+o(1)<C_{\rm f}^{-1}.
\end{gather*}
The first estimate uses $e^{LS}\tau_0=o(1)$ for every fixed $L>0$
and gives $t_0<C_{\rm f}^{-1}$ for large $r$. The second follows from
\eqref{localslope}, $\omega_0(0+)=0$ and $\zeta\le1/(4C_{\rm f})$.
Applying Theorem~\ref{finite} to all $(C,B)$ at once, we obtain a
common open interval $J$ with
\begin{gather*}
 \overline J\subset(E_0-h_1,E_0+h_1),\\
 |J|\ge\delta_{\rm f}:=(\mu_{\rm f}/H)^{C_{\rm f}}
 =e^{-C_{\rm f}N_4(S_0+S)}\ge e^{-2C_{\rm f}N_4S_0}.
\end{gather*}
Since $F_C/F_B$ extends to a nonvanishing function on $I_B$ and
$F_C\ne0$ off $\bigcup_B I_B$,
$Z_C(E)=\bigsqcup_B\{y\in I_B:F_B(E,y)=0\}$.

Part~\textup{(i)} bounds the total count and part~\textup{(iv)}
controls each inverse $E=\bar\lambda(y)$. Substituting
\eqref{localslope} into \eqref{slopes}, for $E\in J$ and $u\ge0$ we obtain
\begin{equation}\label{eq7count}
 \begin{gathered}
 \sum_C\#Z_C(E)\le d-2,\qquad
 C_{\rm f}^{-1}\le|\bar\lambda'|\le M+o(1),\\
 \begin{aligned}
 \omega_{\bar\lambda'}(u)
 &\le\max_{C,B,\,i\in\mathcal I_B}\omega_{(\lambda_i^f)'}(u)
      +\delta_{\rm f}^{-1}u+t_0\\
 &\le\omega_0(u)+e^{CS_0}u+\zeta+o(1).
 \end{aligned}
 \end{gathered}
\end{equation}

Part~\textup{(ii)} separates roots in one $I_B$ by $\delta_{\rm f}$.
Distinct intervals in $C$ are more than $\varrho/2$ apart, and
$\dist(I_B,D_\theta)\ge d_*-D\varrho\ge d_*/2$.
On $I_B$, $\dist(y,Z_C(E))\le\dist(y,\{F_B=0\})$ for the local zero set.
Since $|\gamma_0|,|\gamma_t|\ge e^{-CS}$ and $\|P_C^{-1}\|\le e^{CS_0}$,
\[
 |\sin\bar g|
 =\frac{|\gamma_t\gamma_0|\,|F_B|}{\|P_C^{-1}e_2\|}
 \ge e^{-CS_0}\min\{1,\dist(y,Z_C(E))\}.
\]
Off $\bigcup_B I_B$, the expansion with $0<b_i\le1$ implies
$|\sin\bar g|\ge e^{-CS_0}|(\prod_{i=1}^{n-1}b_i)F_C|\ge e^{-C'S_0}$.

Suppose now that every component has one sign. Each consists of
a single group. On $J=(E_c-h_*/2,E_c+h_*/2)$ the pairing in
Section~\ref{joinbase}, \eqref{eq7lev} and
$|\sin\bar g|\ge(2/\pi)d_\pi(\bar g)$ imply
\begin{gather*}
 \bar g=\Delta_1^f\bmod\pi,\quad Z_C(E)=Z_{C,1}^f(E),\quad
 \dist(Z_C(E),D_\theta)\ge d_*,\\
 |\sin\bar g|\ge(c'/2\pi)\min\{d_*,\dist(y,Z_C(E))\} .
\end{gather*}
Each inverse branch $\bar\lambda$ is one of the $\lambda_\nu^f$ in~\eqref{localslope}.

\smallskip\noindent\emph{Preservation of the signed crossing count.}
In either case we first check that $\bar g_E>0$ at every zero.
For $n\ge2$ apply Lemma~\ref{lem7b} to the full $P_C$ at $F_C=0$,
with $\theta_i=\Delta_i^f$, $H=e^{CS}$ and $\tau=\tau_0$.
Since $2H\tau=o(1)$, $Y\ge\|v_1\|=1$ and $\partial_E\theta_i\ge c'/4$
by \eqref{agree} and \eqref{eqTder},
\[
 \bar g_E=\sum_i\|v_i\|^2\partial_E\Delta_i^f
        +O(e^{CS}\tau_0Y^2)
 \ge(c'/4-o(1))Y^2\ge c'/8 .
\]
For $n=1$ this follows directly from $\bar g_E=\partial_E\Delta_1^f\ge c'/4$.

If some component has both signs, the factor multiplying $F_B$ in
$F_C^{\rm loc}$ may be negative. We therefore compare the angles along
their common zero branch $E=\bar\lambda(y)$. For $\Phi_B$ as in
\eqref{eq:singular-product}, differentiation yields $\bar g_y=-\bar\lambda'\bar g_E$
and $(\Phi_B)_y=-\bar\lambda'(\Phi_B)_E$.
Since $(\Phi_B)_E>0$ by Theorem~\ref{finite}\textup{(iii)},
\[
 \sgn\bar g_y=-\sgn\bar\lambda'=\sgn(\partial_y\Phi_B).
\]
Sum the identity in Theorem~\ref{finite}\textup{(iii)} over the classes $B$ in $C$.
Each $\mathcal G_i$ contributes $\#\mathcal G_i$ terms
$-\sgn((\lambda_i^f)')$, all equal to its original sign by \eqref{localslope}. Thus
\[
 \sum_{y\in Z_C(E)}\sgn\bar g_y
 =\sum_B\sum_{F_B=0}\sgn(\partial_y\Phi_B)
 =-\sum_B\sum_{i\in\mathcal I_B}\sgn\big((\lambda_i^f)'\big)
 =\sum_{h\in C}\sigma_K(c_h).
\]
If every component has one sign, then on each component of sign
$\sigma$ we have $\sigma\bar g_y=\sigma\partial_y\Delta_1^f\ge c'/4$
and $\#Z_C(E)=\#C$. In either case
$\sum_C\sum_{y\in Z_C(E)}\sgn\bar g_y=\mathfrak s(K)=0$.

\Needspace{5.6\baselineskip}
\subsection[Choice of the next return set]{Choice of the next return set}\label{sec:new-return}

{The error $\eta_f$ in~\eqref{agree} sufficed to locate the crossings
at the group scale $S$. Comparing the angle of the full product with
$g_{\widetilde K}$ requires the error bound $\eta_*$ in~\eqref{finalcompare} at the
component scale $S_0$. We choose $\widetilde K$ so that no return time
jumps near a zero.}

If some component has both signs, then on $J$ we have
$|E-E_c|\le |E-E_0|+|E_0-E_c|<h_1+h_*/4<h_*$.
Otherwise $|E-E_c|<h_*/2$.
Thus the ordered pairing of $Z_{C,i}(E)\cap I$ with $Z_{C,i}^f(E)$
from Section~\ref{joinbase} holds for every $(C,i)$ throughout $J$.
For the entries $F_C=(P_C)_{11}$, the total number of zeros is at most $d-2$
by~\eqref{eq7count} in the first case, and each component contributes $\#C$
zeros in the second. {We transfer these counts to $g_{\widetilde K}$ on a
smaller energy interval.}

We now index the components $C^{(1)},\ldots,C^{(v)}$ by their first selected
times $0<k_1<\cdots<k_v<q$, where $k_i=\min_{G\subseteq C^{(i)}}a_G$.
Put $I^0=[\theta,\theta+\epsilon)$. For $y\in I=\overline{I^0}$
write $x_t=T^t(c_*+y)$ and
\[
 \tau_i(y)=x_{k_i},\qquad \widetilde K_{C^{(i)}}=\tau_i(I^0),\qquad
 \widetilde K=\bigsqcup_{i=1}^v\widetilde K_{C^{(i)}} .
\]
For large $r$ we have $\epsilon<1/q\le1/4$ and $v\epsilon\le D\epsilon<1$.
The $\tau_i(I^0)$ are disjoint by Lemma~\ref{lemInitTower}.
If two closures met, then $\|(k_i-k_j)\alpha\|_\T=\epsilon$,
hence $|k_i-k_j|=s$ by irrationality, contrary to
$|k_i-k_j|>2\Xi S_0+8s$.

For $y\in I^0$ put $R(y)=r^+_{c_*+I^0}(c_*+y)$ and write
$x_{R(y)}=c_*+y'$. By Lemma~\ref{lemInitTower},
\[
 R(y)=q+s\mathbf1_{\{y<\theta+\delta\}},\qquad
 y'=y-\delta+\epsilon\,\mathbf1_{\{y<\theta+\delta\}} .
\]
For $0\le t<R(y)+k_1$ we have $-q<-k_i\le t-k_i<R(y)$.
The same lemma gives
\[
 x_t\in\tau_i(I^0)\iff x_{t-k_i}\in c_*+I^0\iff t=k_i .
\]
Thus $x_{R(y)+k_1}=\tau_1(y')$ is the next visit after $x_{k_v}$.
Since $y<\theta+\delta\iff y'\ge\theta+\epsilon-\delta$,
\[
 r^+_{\widetilde K}(x_{k_i})=
 \begin{cases} k_{i+1}-k_i,&i<v,\\ R(y)+k_1-k_v,&i=v,\end{cases}
 \qquad
 r^-_{\widetilde K}(x_{k_i})=
 \begin{cases}
 k_i-k_{i-1},&i>1,\\
 q+k_1-k_v+s\mathbf1_{\{y\ge\theta+\epsilon-\delta\}},&i=1.
 \end{cases}
\]
Thus every atom boundary has $y$ coordinate in $D_\theta$, even for $v=1$.

To estimate growth between components, we first locate the visits
near the old critical points.
For $E\in J$ and $0\le t<q$, all visits within $b/2$ of $c_h(E)$,
$h\in G$, lie in $[a_G,b_G]$ by Section~\ref{join}. For later times,
by \eqref{grid},
\begin{gather*}
 q\le t<R(y)\Longrightarrow
 \pi_s(x_t-c_*)=y-\delta+(t-q)\epsilon/s\in[-\epsilon,3\epsilon]
    \pmod{1/s},\\
 R(y)\le t<R(y)+k_1\Longrightarrow
 x_t=T^{t-R(y)}(c_*+y'),\qquad 0\le t-R(y)<k_1 .
\end{gather*}
For $q\le t<R(y)$ we get $d_\T(x_t,c_h(E))\ge1/(3Ds)-3\epsilon>b/2$.
For $R(y)\le t<R(y)+k_1$, $y'\in I^0$ and $t-R(y)<k_1\le a_G$ for all $G$.
For $C^{(i)}$ with $n$ groups put
\[
 t_1^-=k_i,\quad W_\pm=B^\pm_{\widetilde K}(x_{k_i},E),\quad
 V=A_{[k_i,t_n^+)},\quad B=A_{[t_n^+,k_i+|W_+|)},\quad W_+=BV .
\]
Thus $B$ runs from $t_n^+$ to $k_{i+1}$ if $i<v$, or to $R(y)+k_1$ if $i=v$.
At each interior return $x_t\in K$ in $B$ we have
$\min_h d_\T(x_t,c_h(E))>b/2$. By the gap bounds and Definition~\ref{def1}\textup{(iii)},
\begin{gather*}
 |V|\le CS_0,\qquad
 |B|\ge\min\{q/(4D),(ce^{C_0a}-C)S_0\}\ge R_*S_0,\\
 |\sin g_K|\ge\mu\quad\text{at every {interior return} to }K\text{ in }B .
\end{gather*}
Thus $R_*S_0\le\widetilde r\le\widetilde R_{\max}\le q+s$.
The separation bound uses $b$ through $\mu=e^{-2a}b/4$, while the bound
$|V|\le CS_0$ uses $\rho$ through $S_0$. Even for $b=o(\rho)$
we have $\bar a\le4A_b$, so by \eqref{scaletwo}
\[
 |V|+\bar a+\log(q+s+2)\le |V|+CS\le C'S_0
\]
uniformly in $\Xi,R_*$. Since $C_{\rm cut}\bar a<\chi_*r/4$,
Lemma~\ref{lem:return-transfer} applies to $W_+$ with $U_-=V$, $U_+=\Id$,
and to $W_-=B^+_{\widetilde K}(T^{-|W_-|}x_{k_i},E)$.
Lengths are fixed on each atom.

For every subproduct $U=U_{p+1}\cdots U_1$ of $W_\pm$,
\begin{gather*}
 \log\|U\|\ge(\chi/2)|U|-CS_0,\qquad
 \prod_{j=1}^{p+1}\|U_j\|\le e^{C(p+1)S_0}\|U\|,\\
 \|\partial_y^u\partial_E^j U\|\le e^{CS_0}(1+q+s)^2\|U\|
        \le e^{C'S_0}\|U\|\quad(0\le u,j\le1).
\end{gather*}
For each $I'\in\mathcal P_{\widetilde K}$, keep both return times
fixed as in Remark~\ref{rem1}. The bounds for the products and their
derivatives extend to $\overline{I'}\times J$, with separate one-sided
extensions at each shared endpoint.

\smallskip\noindent\emph{Comparison on the scale of a component.}
For $R_*>\Xi+1$ we have
$|P_0^{\rm gap}|=|P_n^{\rm gap}|=\ell_{\rm cut}\le R_* S_0\le\min\{|W_-|,|B|\}$.
Thus $W_-=P_0^{\rm gap}D_-$ and $B=D_+P_n^{\rm gap}$ for the remaining
subproducts $D_\pm$. Choosing first $\Xi$ and then $R_*$ large enough to absorb $CS_0$, we get
\[
 \min\{\log\|P_0^{\rm gap}\|,\log\|P_n^{\rm gap}\|\}\ge c\chi\Xi S_0,\qquad
 \log\|W_+\|\ge c\chi R_* S_0,\qquad \|V\|_{1,1}\le e^{CS_0},
\]
where the last bound follows from $|V|\le CS_0$. The cut and
derivative bounds allow $K_1=e^{CS_0}$ in Corollary~\ref{coro7tr}.
Take $(G_-,G_+)=(P_0^{\rm gap},P_n^{\rm gap})$ and
$\Lambda=e^{c\chi\Xi S_0}\ge K_1^{C_{\rm end}}$ for $c\chi_*\Xi\ge C C_{\rm end}$.
For each atom $I'\subseteq\tau_i(I^0)$ take the norm in $(y,E)$ on
$\tau_i^{-1}(\overline{I'})\times J$. Since
$\bar g(E,y)=\mathbb P(V^{-1})(s(P_n^{\rm gap}))-u(P_0^{\rm gap})\bmod\pi$,
Corollary~\ref{coro7tr} gives, for suitable lifts,
\begin{equation}\label{finalcompare}
\|g_{\widetilde K,I'}(\tau_i(y),E)-\bar g(E,y)\|_{1,1}
 \le e^{CS_0-c\chi\Xi S_0}=:\eta_* .
\end{equation}

\smallskip\noindent{\emph{Transfer of the zero count to {$g_{\widetilde K}$}.}}
Put $Z(E)=\bigcup_i\tau_i(Z_{C^{(i)}}(E))$.
In $\tau_i(I^0)$ each root lies at distance at least $d_*/2$ from
$\tau_i(D_\theta)$, and distinct roots are at least $e^{-CS_0}$ apart.
Every atom boundary lies in $\bigcup_i\tau_i(D_\theta)$, and any arc
joining distinct component intervals crosses their endpoints. Hence
\[
 \dist\bigl(Z(E),{\textstyle\bigcup_{I'\in\mathcal P_{\widetilde K}}\partial I'}\bigr)\ge d_*/2,\qquad
 d_\T(x,x')\ge e^{-CS_0}\quad(x\ne x'\text{ in } Z(E)).
\]
Since $\tau_i$ is a translation and $\tau_i(Z_{C^{(i)}}(E))\subset Z(E)$,
$\dist(\tau_i(y),Z(E))\le\dist(y,Z_{C^{(i)}}(E))$ even if $Z_{C^{(i)}}(E)=\varnothing$.
Hence $|\sin\bar g(E,y)|\ge e^{-CS_0}\min\{1,\dist(\tau_i(y),Z(E))\}$
on $I^0$ and by one-sided continuity on each closed atom, without
endpoint zeros. For $C=C^{(i)}$,
enumerate $Z_C(E)=\{y_{C,j}(E):1\le j\le\#Z_C(E)\}$ in increasing order.
Along each branch $x(E)=\tau_i(y_{C,j}(E))$ with $\bar\lambda=y_{C,j}^{-1}$,
both cases give $|\bar\lambda'|\ge C_{\rm f}^{-1}$ since $C_{\rm f}^{-1}\le k'\le k/2$. Thus
\[
 \bar g_E\ge c'/8,\qquad |\bar g_y|=|\bar\lambda'|\bar g_E\ge c'/(8C_{\rm f}),
 \qquad
 (M+1)^{-1}\le |x'(E)|=|\bar\lambda'|^{-1}\le C_{\rm f}.
\]
Since $|\bar g|_{1,2,+}\le e^{CS_0}$ and $|J|\ge e^{-CS_0}$,
Corollary~\ref{coro7a} applies to $g_0(\tau_i(y),E)=\bar g(E,y)$
with $R=e^{CS_0}$ for large fixed $C$. On its concentric $J_2\subset J$,
the hypotheses of Lemma~\ref{lemRobinCharts}\textup{(i)--(iii)}
hold for $M_*=R^{10}=e^{C''S_0}$.

To pair the points of $Z(E)$ with the new critical points, we use
$\eta_*$ from~\eqref{finalcompare} as the perturbation bound in
Lemma~\ref{lemRobinCharts}. We also record the bound on $\eta_f$
for the prescribed pair in case~\textup{(ii)}, where $S=S_0$.
Choose $N>3$ so that $N-1$ exceeds all the exponents in
Lemma~\ref{lemRobinCharts}, including the one in the lower bound
for the half-width. With common $C,c$ in \eqref{finalcompare}
and \eqref{agree}, we have
\[
 M_*^N\eta_*\le e^{(NC''+C-c\chi_*\Xi)S_0},\qquad
 \eta_f\le e^{(C-c\chi_*\Xi)S}.
\]
The constants $C,C'',c,N$ are independent of $\Xi,R_*$.
Choose $c\chi_*\Xi>NC''+C$, then $R_*>\Xi+1$ large enough for growth
and finally $r$ large. Thus $M_*^N\eta_*=o(1)$.

On the concentric interval $\widetilde J\subset J_2$ of half-width
$h'\ge M_*^{1-N}$, Lemma~\ref{lemRobinCharts} pairs each point of
$\tau_i(Z_C(E))$, $C=C^{(i)}$, with a critical point on $\widetilde K$,
\[
 x(E)=\tau_i(y_{C,j}(E))\longleftrightarrow x^a(E)=\tau_i(y^a(E)).
\]
For this pair, part~\textup{(\ref{lemRobinChartsb})} extends $(x|_{\widetilde J})^{-1}$
and $(x^a|_{\widetilde J})^{-1}$ to $\lambda_0,\widetilde\lambda:I_{\rm inv}\to J_2$,
respectively. For $\xi\in I_{\rm inv}$ we have $\sin g_0(\xi,\lambda_0(\xi))=0$.
By the uniqueness in hypothesis~\textup{(i)} of Lemma~\ref{lemRobinCharts},
\[
 \tau_i^{-1}(\xi)=y_{C,j}(\lambda_0(\xi))\in y_{C,j}(J_2),\qquad
 \lambda_0(\xi)=\bar\lambda(\tau_i^{-1}(\xi)).
\]
Since $\tau_i$ is a translation, parts~\textup{(\ref{lemRobinChartsb}),(c)} in $y$ coordinates read
\begin{gather*}
 |y^a-y_{C,j}|\le 2M_*\eta_*,\qquad
 \|\widetilde\lambda\circ\tau_i-\bar\lambda\|_{C^1(\tau_i^{-1}(I_{\rm inv}))}\le M_*^C\eta_*,\\
 (g_{\widetilde K})_E(x^a,E)\ge c'/8-(1+2M_*^2)\eta_*
                  \ge c'/32,\qquad
  |\widetilde\lambda'|\ge 1/(2C_{\rm f}),\\
 \omega_{\widetilde\lambda'}(t)\le
       \omega_{\bar\lambda'}(t)+2M_*^C\eta_* .
\end{gather*}
Bounding $\omega_{\bar\lambda'}$ on the full branch over $J$ by
\eqref{eq7count} or \eqref{localslope}, we obtain
$|\widetilde\lambda'|\le M+o(1)$ and
$\omega_{\widetilde\lambda'}(t)\le\omega_0(t)+e^{CS_0}t+\zeta+o(1)$.
Lemma~\ref{lemRobinCharts}\textup{(c)} preserves the signs, so $\mathfrak s(\widetilde K)=0$.
If some $C$ has both signs, \eqref{eq7count} and the pairing imply
$\widetilde d=\sum_C\#Z_C(E)\le d-2$.
Otherwise each $\widetilde K_C$ contains $\#C$ critical points of sign $\sigma_C$.

\smallskip\noindent\emph{The prescribed pair on the new return set.}
In the latter case suppose $c_\pm\in C_\pm$ are prescribed.
Each component is a single group, so $b=\rho$, $S=S_0$ and
$\operatorname{mid}\widetilde J=\operatorname{mid}J=E_c$. In particular,
$M_*^N\eta_f\le\exp((NC''+C-c\chi_*\Xi)S)=o(1)$.
Recall from \S\ref{joinbase} that $k_\pm=a_{C_\pm}$ are the first selected times and
$y_\pm\in I$ are the model zeros chosen at $E_c$ for the prescribed pair. They satisfy
$T^{k_-}(c_*+y_-)-T^{k_+}(c_*+y_+)=\widetilde k\alpha\bmod1$.
At $E_c$ let $y_\pm^f\in Z_{C_\pm,1}^f(E_c)$ be paired with $y_\pm$,
and let $y_\pm^a$ be the coordinates of the corresponding critical points
$\widetilde c_\pm(E_c)$. Then
\[
 |y_\pm^f-y_\pm|\le2\eta_f/c',\qquad
 |y_\pm^a-y_\pm^f|\le2M_*\eta_*,\qquad
 \widetilde c_\pm(E_c)=T^{k_\pm}(c_*+y_\pm^a).
\]
For the lift of $f=\widetilde c_--\widetilde c_+-\widetilde k\alpha$
near zero at $E_c$,
$|f(E_c)|=|(y_-^a-y_-)-(y_+^a-y_+)|\le4\eta_f/c'+4M_*\eta_*$.
Since $h'\ge M_*^{1-N}$,
\[
 \frac{|f(E_c)|}{h'}
 \le \frac{4}{c'}M_*^{N-1}\eta_f+4M_*^N\eta_*=o(1).
\]
Write $\widetilde\lambda_\pm=\widetilde c_\pm^{-1}$.
By the crossing signs and positivity of $(g_{\widetilde K})_E$,
\[
 \widetilde c_\pm'=-\frac{(g_{\widetilde K})_E}{(g_{\widetilde K})_x}
          (\widetilde c_\pm(E),E),\qquad
 \mp\widetilde c_\pm'=|\widetilde\lambda_\pm'|^{-1}\ge1/(M+1).
\]
Thus $f'\ge 2/(M+1)$. Since $|f(E_c)|=o(h')$, $f$ has opposite signs
at $E_c\pm h'/2$. The unique zero $E'$ between them realizes the same shift
$\widetilde k$ as in Section~\ref{joinbase}, with
$\dist(E',\partial\widetilde J)\ge h'/2\ge e^{-CS_0}$.

In both cases $\log(\widetilde R_{\max}+2)\le\log(q+s+2)\le CS_0$.
The subproduct bounds give $\log\|W_\pm\|\ge(\chi_* R_*/2-C)S_0\ge\log 2$
for our choice of $R_*$.
Lemma~\ref{lem:newstage} now allows $\widetilde\chi=\chi/8$ and
$\widetilde a=CS_0$ uniformly in $\Xi,R_*$. Undoing reflection
exchanges signs and negates $\widetilde k,k_0$, preserving $|\widetilde k-k_0|$.
\end{proof}

\Needspace{8\baselineskip}
\section{Positive Lyapunov exponents and uniform hyperbolicity}\label{sec:elimination}

\subsection{Elimination of critical points}\label{sliterate}

{Critical points $c_\pm$ of signs $\sigma_K(c_\pm)=\pm1$ move in
opposite directions. We choose the energy so that
$c_--c_+=k_0\alpha\bmod1$ for some $k_0\in\Z$.
If the convergent denominator used to choose $k_0$ is too large
for the estimates below, we first change the {return set}. This either
{reduces the number $d$ of critical points} or yields a new pair in exact resonance that forces a drop
of at least two at the next change. {If the count is unchanged, we keep the
same denominator. After a decrease, we choose a new pair and denominator
provided any critical points remain.}}

\begin{proof}[Proof of Theorem~\ref{last}]\leavevmode\phantomsection\label{pf:last}
We impose $\eta_0\le\chi_0/4$ and $r_*\ge2\log8/\chi_0$.
For $d=0$ the two bounds in Corollary~\ref{coro2} have product
$e^{\chi r-2a}\ge e^{\chi_0r/2}\ge8$, so $J\subset\UH$,
$m=0$ and $|J|\ge2e^{-a}$. This covers $D=0$ with $\zeta_*=1$.
Assume $d>0$, hence $D\ge d\ge2$ {since the two signs occur equally often}.

\smallskip\noindent\emph{Uniform bounds for the induction.}
At stage $j\ge0$ write $(K,J,\chi,a,r,d)=(K_j,J_j,\widehat\chi_j,a_j,r_j,d_j)$.
Here $\widehat\chi_j$ is the rate at stage $j$, with
$\widehat\chi_0\ge\chi_0$.
For up to $D$ changes put
\[
 \chi_*=8^{-D}\chi_0,\quad M^+=M+1,\quad
 \underline k_0=\min(k,1),\quad\underline c_0=\min(c_0,1).
\]
Given $\underline k_j,\underline c_j$ with $0\le j<D$, let $\mathfrak C_j$
be the constant $C_{\rm f}$ in Theorem~\ref{finite} for
$(D,\underline k_j/2,2M^++1)$ and set
\[
 \underline k_{j+1}=1/(2\mathfrak C_j)\le\underline k_j/4,\qquad
 \underline c_{j+1}=\underline k_j\underline c_j/128.
\]
Here $\underline k_j$ bounds $|\lambda'|$ from below on the inverse branches,
and $\underline c_j$ bounds $\partial_Eg_K$ from below at critical points.

In Propositions~\ref{graphprop} and~\ref{towerstep} take
$k'=\underline k_j/2$ and $M'=2M^++1$, so that $C_{\rm f}=\mathfrak C_j$.
For $|\lambda'|\le M^+$ this ensures
\[
 |\widetilde\lambda'|\ge\underline k_{j+1},\qquad
 \partial_Eg_{\widetilde K}\ge\underline c_{j+1}
 \quad\text{at new critical points}.
\]
With $\zeta_*=\underline k_D/4$ and
$\theta=\zeta_*/D$, use in~\eqref{slprevious}
\[
 (k,c_0,M,\zeta)_j=(\underline k_j,\underline c_j,M+j\theta,\zeta_*+j\theta).
\]
Suppose the errors in the slope and modulus bounds are at most
$\theta$ at each step. Since $D\theta=\zeta_*\le1/4$, we then
have at each stage $0\le j\le D$
\begin{gather*}
 \widehat\chi_j\ge8^{-j}\chi_0\ge\chi_*,\qquad
 |\lambda'|\le M+j\theta<M^+,\\
 \zeta_*+j\theta\le2\zeta_*=\underline k_D/2 .
\end{gather*}
For $j<D$ we have $\underline k_D/2\le\underline k_{j+1}/2
=1/(4\mathfrak C_j)$, so this choice of $\zeta$ is admissible in both propositions.

Fix $C_{\rm der}\ge3$ as in Section~\ref{graph}, uniformly for $j<D$.
Choose
\[
 C_0\ge2,\qquad e^{C_0}\ge2M^++2/\underline k_D,
\]
and take $C_*$ as in Section~\ref{join}. Then fix
\[
 L_0=2,\qquad C_T=B_{\max}=L_0^D+1.
\]
Write $C(D)$ for varying bounds. For the prescribed data at $0\le j<D$,
take $\delta_{\rm g}$ to be the minimum of $1$ and the thresholds
in~\eqref{graphsmall}, and $C_2$ the maximum of the corresponding
constants in Section~\ref{join}.

Choose $\sigma_0>0$ small and then $\eta_0>0$ sufficiently small
that $\eta_0\le\eta$ and, for all sufficiently large $r_*$,
\begin{gather*}
 C_2\left(\frac{1}{r_*}+\eta_0+B_{\max}\sigma_0\right)
 <\frac{\chi_*}{8},\\
 \eta_0[B_{\max}(C_*+C_0+1)+C_*]<\sigma_0/8,\qquad
 \eta_0+B_{\max}\sigma_0<\delta_{\rm g}/2 .
\end{gather*}
These choices are uniform for the given bound on $\|A\|_{1,2}$.
Since $\delta_{\rm g}\le1$ and $C_2\ge1$, we have $\sigma_0<1$ and $\eta_0<\chi_*/4$.
Put $W=e^{-\sigma_0r}$ and maintain $a/r\le\eta_0$.

We need a bound on $\widetilde a/S_0$ independent of $\Xi,R_*$.
In Proposition~\ref{graphprop} we have $S_0=P$, with $C_T$ fixed above.
In Proposition~\ref{towerstep} we have $S_0=\lceil s(1+\rho/\epsilon)\rceil$.
For a prescribed pair let $E'$ be as in
Proposition~\ref{towerstep}\textup{(ii)}. By
Propositions~\ref{graphprop} and~\ref{towerstep} choose a single
$C_{\rm loss}\ge1$ for all $j<D$, independently of $\Xi$ and $R_*$,
so that $a_{j+1}=C_{\rm loss}S_0$ satisfies the following bounds
when the slope and modulus errors are at most $\theta$.
\begin{gather*}
 \widetilde a\le a_{j+1}\quad\text{in both constructions},\\
 \widetilde d=d\ \Longrightarrow\
 e^{-a_{j+1}}\le\dist(E',\partial\widetilde J)
       \quad\text{for a prescribed pair},\\
 \omega_{\widetilde\lambda'}(t)
 \le\omega_0(t)+e^{CS_0}t+\zeta_*+(j+1)\theta
 \le\omega_0(t)+e^{B_0 a_{j+1}}t+\zeta_*+(j+1)\theta .
\end{gather*}
Larger losses weaken Definition~\ref{def1}, so we may take
$B_0 C_{\rm loss}\ge C$ in the last inequality.

Only Proposition~\ref{towerstep}\textup{(ii)} can preserve $d$.
With $C_{\rm loss}$ fixed, choose $\Xi$ for both
constructions, then $R_*$ as in Section~\ref{join} with
\[
 R_*>\max\{\Xi+1,C_{\rm loss}/\eta_0\}.
\]
Finally choose $r_*$ large enough for both propositions to hold at
every stage $j<D$, with errors at most $\theta$ in the slope and modulus
bounds uniformly over all branches and $t\ge0$. We also require
\[
 r_*\ge\max\{2\log8/\chi_*,R_*\}.
\]
With these constants fixed, all limits as $r\to\infty$ are uniform
over the stages.

\smallskip\noindent\emph{Exact resonance between two critical points.}
Since $\mathfrak s(K)=0$ and $d\ge2$, choose $c_\pm$ with
$\sigma_K(c_\pm)=\pm1$. Set $q_0=q=q_\alpha(e^{C_0a})$
and lift $f=c_--c_+$ on the middle half $J'$ of $J$.
By~\eqref{slprevious}, $c_-'\ge1/M^+$ and $c_+'\le-1/M^+$, so
\[
 f'\ge2/M^+,\qquad |f(J')|\ge2|J'|/M^+\ge e^{-a}/M^+>6/q
\]
for large $r$, since $a\ge\log(r+2)$ and $C_0\ge2$.
By the grid estimate in Section~\ref{sec:initproof} with initial phase $x=q\alpha$,
we can choose $q\le k_0<2q$ so that a representative of $k_0\alpha\bmod1$
lies within $3/q$ of $\operatorname{mid}f(J')$. This representative lies
in $f(J')$, so at the corresponding $\widehat E\in J'$ we have
\[
 c_-(\widehat E)-c_+(\widehat E)=k_0\alpha\bmod1,\qquad
 \dist(\widehat E,\partial J)\ge |J|/4\ge e^{-a}/2 .
\]

Suppose first $q>e^{(C_*+C_0+1)a}$. Its predecessor $s<e^{C_0a}$ satisfies
\[
 e^{C_*a}s(W+\|s\alpha\|_{\T})
 \le e^{(C_*+C_0)a-\sigma_0r}+e^{-a}=o(1).
\]
Since $\|s\alpha\|_\T<1/q=o(e^{-a})$ and $\dist(c_i,\partial W_i)\ge e^{-a}$,
$T^sc_i(\widehat E)\in W_i$, hence $s\ge r$. Thus \eqref{slwidth} holds
for $w_*=W$. Here $sw_0=o(1)$ by the preceding estimate and the definition of
$w_0$ in \S\ref{join}. Since $k_0\ge q$ and $q\|s\alpha\|_{\T}>1/2$, the upper bound
$|k_0|\|s\alpha\|_{\T}/s$ for $\dist(k_0\alpha,s^{-1}\Z)$ exceeds $1/(2s)>w_0$ and
thus does not guarantee an edge. If a component contains both signs, $\widetilde d\le d-2$
by Proposition~\ref{towerstep}\textup{(i)}. If $\widetilde d=0$, we stop.
If $0<\widetilde d<d$, we advance to stage $j+1$ and repeat the
construction starting with the choice of $c_\pm$ and $q_0$.
If each component has one sign, prescribe $c_\pm$ in~\textup{(ii)} since $q\le k_0<2q$.
Then $\widetilde d=d$ and the signs persist with new shift $\widetilde k$,
\[
 \widetilde c_-(E')-\widetilde c_+(E')=\widetilde k\alpha\bmod1,\qquad
 |\widetilde k-k_0|\le CS_0=o(q),
\]
since $S_0/q=o(1)$ by Section~\ref{join}. Before {changing the return set},
we have $q_0=q$, $\epsilon=\|s\alpha\|_\T<1/q$ and $\rho\ge w_*=W$.
Since $\sigma_0<1$ and $r\le s$,
\[
 \log q_0<\log(1/\epsilon)=\log(1/\rho)+\log(\rho/\epsilon)
 \le r+\rho/\epsilon\le S_0\le a_{j+1}.
\]

For $q_0\le e^{(C_*+C_0+1)a}$ skip the preliminary change.
If the change occurs and preserves $d$, retain $q_0$ and write
$c_\pm$ for the new critical branches $\widetilde c_\pm$. In this case advance
to $j+1$ with $(k,c_0,M,\zeta)_{j+1}$ in~\eqref{slprevious} and set
\begin{gather*}
 (K,J,\chi,a,r,R_{\max})\longleftarrow
 (\widetilde K,\widetilde J,\widetilde\chi,C_{\rm loss}S_0,
            \widetilde r,\widetilde R_{\max}),\\
 (k_0,\widehat E,W)\longleftarrow(\widetilde k,E',e^{-\sigma_0\widetilde r}).
\end{gather*}
After this change $\dist(E',\partial J)\ge e^{-a}\ge e^{-C_0a}$.
Set $N=2q_0$. The original shift lies in $[q_0,2q_0)$, and the preliminary
change, if made, alters it by $o(q_0)$. Thus $|k_0|\le4q_0$.
Without a preliminary change, $R_{\max}\le e^a\le q_0$ and
$\log q_0\le(C_*+C_0+1)a$. After a change preserving $d$,
Proposition~\ref{towerstep} gives $R_{\max}\le q_0+s<2q_0$,
and the retained denominator satisfies $\log q_0\le a$ for the new loss $a$.
In either case $\log(1/W)=\sigma_0r<r\le R_{\max}\le N$.
Since $\log N=\log q_0+\log2$, we obtain
\[
 \begin{aligned}
 B_{\max}\log N+C_*a
 &\le[B_{\max}(C_*+C_0+1)+C_*]a+B_{\max}\log2\\
 &\le\sigma_0r/8+B_{\max}\log2<\sigma_0r/4
 \end{aligned}
\]
for sufficiently large $r$. Thus $N^{B_{\max}} e^{C_*a}W^{1/4}\le1$.

\smallskip\noindent\emph{Reduction at isolated resonances.}
Put $q_*=q_\alpha(W^{-(B_{\max}-1)})$ using the current $W$.
The time bound $N=2q_0$ uses the denominator retained for the pair.
Suppose $\log q_*\le C_T N$ and
$\Delta_\alpha(N^{B_{\max}})>4DW$.
At tolerance $W$, consider the graph of Section~\ref{graph} with time bounds
\[
 T_0=N,\quad T_{l+1}=(DT_l)^2\quad(0\le l<D),\qquad
 T_D=O_D(N^{2^D}).
\]
At most $d-1<D$ of the coarsenings are strict. Choose $0\le l<D$
with the same partition at $T_l,T_{l+1}$ and set $P=DT_l$, $Q=P^2$.
Since $B_{\max}>2^D$, for large $N$ we have
\[
 P\ge DN,\qquad Q=T_{l+1},\qquad
  2Q\le N^{B_{\max}},\qquad \Delta_\alpha(2Q)>4DW .
\]

For the second condition in \eqref{graphisolation}, suppose
\[
 P<|n|\le Q,\qquad
 d_\T(c_i(\widehat E)+n\alpha,c_h(\widehat E))\le W .
\]
If $i\ne h$, the edge at $T_{l+1}$ puts $i$ and $h$ in the same component.
Since the partitions agree, take a simple path at $T_l$ (empty if $i=h$).
The shifts sum to $m$ with error $\le(D-1)W$, impossible since
\begin{gather*}
 |m|\le(D-1)T_l<|n|,\qquad 0<|n-m|\le2Q,\\
  4DW<\Delta_\alpha(2Q)\le\|(n-m)\alpha\|_\T\le DW.
\end{gather*}
This proves \eqref{graphisolation}. At fixed $P$, lowering the tolerance
from $W$ to $W^{L_0^D}$ in $D$ steps gives at most $d-1<D$ strict
refinements. Hence for some $0\le u<D$ the tolerances
$\tilde b=W^{L_0^u}$ and $\rho=\tilde b^{L_0}$ give the same partition.

The exact resonance $c_-(\widehat E)-c_+(\widehat E)=k_0\alpha\bmod1$
gives an edge at both tolerances since $|k_0|\le4q_0=2N\le DN\le P$.
For $S,\bar b,G,x_C$ as in Section~\ref{graph},
$2P^2\le N^{B_{\max}}$ implies
\[
 \log P\le B_{\max}\log N\le\sigma_0r/4,\qquad
 S\le a+\log(P+2)+L_0^D\sigma_0r .
\]
Hence $S\le\delta_{\rm g}r$ by the choice of $\sigma_0,\eta_0$.
For the other bound in~\eqref{graphsmall}, the definitions of $G,\bar b$
and $\rho=\tilde b^{L_0}$ give
\[
 G+\bar b\le C(D)e^{3C_0a}\tilde b^{L_0}.
\]
The choice of $C_*$ in Section~\ref{join} implies
$C_*>C_{\rm der}+2+3C_0$. Since $\tilde b\le W$,
\[
 \frac{P e^{(C_{\rm der}+2)a}(G+\bar b)}{\tilde b}
 \le C(D)N^{B_{\max}} e^{C_*a} W^{1/4} W^{3/4}=o(1).
\]

For $T_*=q_*$, since $P\ge DN\ge2N$, we have
\begin{gather*}
 \log(T_*+2)\le C_T N+\log3\le 2C_T N\le C_T P,\\
  3/T_*\le3W^{B_{\max}-1}\le3\rho<\bar b/4 .
\end{gather*}
From any phase $x$ the next $T_*$ iterates meet every $B_\T(x_C,\bar b/4)$
by the grid estimate at $Tx$. Since $c_+,c_-$ belong to one component,
Proposition~\ref{graphprop} implies
\[
 \widetilde d\le d-2,\qquad \widetilde r>P^2 .
\]

\smallskip\noindent\emph{Reduction in the presence of self-resonance.}
In both cases below take $w_*=W^{B_{\max}}$ and put
$\epsilon=\|s\alpha\|_\T$ for the consecutive convergent denominators
$s<q$ chosen in each case.

Suppose $\log q_*\le C_T N$ and $\Delta_\alpha(N^{B_{\max}})\le4DW$.
For consecutive convergent denominators
$s\le N^{B_{\max}}<q$ we have
\begin{gather*}
  \epsilon=\|s\alpha\|_\T=\Delta_\alpha(N^{B_{\max}})\le4DW,\\
  e^{C_*a}s(w_*+\epsilon)\le(1+4D)N^{B_{\max}} e^{C_*a}W
  \le(1+4D)W^{3/4}=o(1).
\end{gather*}
If $\log q_*>C_T N$, take $q=q_*$ and its predecessor $s$.
Since $C_*a\le\log(1/W)/4$ and $C_T=B_{\max}$,
\begin{gather*}
  s<W^{-(B_{\max}-1)},\qquad\epsilon<e^{-C_T N},\qquad \log(1/W)\le N,\\
  e^{C_*a}s(w_*+\epsilon)\le W^{3/4}+e^{-3N/4}=o(1).
\end{gather*}
In both cases $q>N=2q_0$. Since $q_0$ is a convergent denominator,
the predecessor $s$ of $q$ satisfies $s\ge q_0$. Also
\[
 \epsilon\le s^{-1}e^{-C_*a}=o(e^{-a})
 \ \Longrightarrow\ T^s c_i(\widehat E)\in W_i
 \ \Longrightarrow\ s\ge r .
\]
Put $w_0=10D(w_*+\epsilon)$ as in Section~\ref{join}.
For the convergent $p/s$, $k_0p/s\in s^{-1}\Z$ and $|k_0|\le4q_0\le4s$, so
\[
 \dist(k_0\alpha,s^{-1}\Z)\le |k_0||\alpha-p/s|
 = |k_0|\epsilon/s\le4\epsilon<w_0 .
\]
Thus the edge $(c_+,c_-)$ modulo $1/s$ persists from $w_0$ onward,
so $\widetilde d\le d-2$ by Proposition~\ref{towerstep}\textup{(i)}.

\smallskip\noindent\emph{Termination and the length of the final interval.}
For isolated resonances, $S_0=P$ and
$\widetilde r/S_0>P\ge r\ge r_*\ge R_*$.
For {repeated returns} $\widetilde r\ge R_*S_0\ge R_*s\ge R_*r$.
If $\widetilde d=d$, the change is preliminary and the retained pair
lies in one component at the next change.
By Definition~\ref{def1}\textup{(iii)}, $d_j\in2\N_0$ at every stage.
For $j\ge0$ the bounds below apply when stage $j+1$ exists, with the
last inequality requiring stage $j+2$.
\begin{gather*}
 \overline{J_{j+1}}\subset J_j,\qquad
 \widehat\chi_{j+1}\ge\widehat\chi_j/8,\qquad
 r_{j+1}\ge R_*S_0\ge2r_j,\\
 a_{j+1}/r_{j+1}\le C_{\rm loss}/R_*<\eta_0\le\eta,\qquad
 d_j-d_{j+1}\in2\N_0,\qquad d_{j+2}\le d_j-2 .
\end{gather*}
We can therefore continue while $j<d_0$ and $d_j>0$.
If the construction reaches stage $2l$, then $d_{2l}\le d_0-2l$.
Since $d_0$ is even, $m=\min\{j:d_j=0\}\le d_0\le D$. By Corollary~\ref{coro2},
\[
 \widehat\chi_m r_m-2a_m\ge(\chi_*-2\eta_0)r_m
      \ge\chi_*r_m/2\ge\log8,\qquad J_m\subset\UH .
\]

{It remains to prove the uniform lower bound on $|J_m|$ in
Theorem~\ref{last}\textup{(iii)}.} Since $m\le D$ and $|J_m|\ge 2e^{-a_m}$, it suffices to
bound each new loss in terms of the preceding one. Suppose $a_j\le H$. By
Definition~\ref{def1}\textup{(i)},
$r\le R_{\max}\le e^{a_j}\le e^H$. Put $B_H=\exp(e^H)$.
For isolated resonances, \eqref{graphsmall} gives
$\log P\le S\le\delta_{\rm g}r\le e^H$, so $S_0=P\le B_H$.
For every step with {repeated returns}, including a preliminary change,
\eqref{slwidth}, $w_*\ge W^{B_{\max}}$ and $B_{\max}\sigma_0\le1$ give
\[
 s\le w_*^{-1}\le e^{B_{\max}\sigma_0r}\le B_H,\qquad
 \epsilon=\|s\alpha\|_\T\ge\Delta_\alpha(B_H)>0.
\]
The last inequality uses irrationality of the fixed rotation.
For {repeated returns}, Proposition~\ref{towerstep} and $R_*>2$ give
\[
 S_0\le(q+s)/R_*<q<1/\epsilon\le\Delta_\alpha(B_H)^{-1}.
\]
By the convergent estimate in Section~\ref{sec:initproof},
$\Delta_\alpha(B_H)<1/B_H$. Thus $S_0\le1/\Delta_\alpha(B_H)$ in both cases.

For $a_0\le a_{\max}$ put $H_0=a_{\max}$ and
$H_{j+1}=C_{\rm loss}/\Delta_\alpha(B_{H_j})$ for $0\le j<D$.
The sequence is increasing since $C_{\rm loss}\ge1$ and $B_H>H$.
Whenever the next stage exists, $a_j\le H_j$ implies $a_{j+1}\le H_{j+1}$.
{Since $m\le D$, induction and Definition~\ref{def1}(i) give, uniformly
in the initial midpoint for fixed $\alpha$ and data,}
\[
 a_m\le H_m\le H_D,\qquad |J_m|\ge2e^{-a_m}\ge2e^{-H_D}=:c(a_{\max}).\qedhere
\]
\end{proof}

\Needspace{5.6\baselineskip}
\subsection[From almost-everywhere to pointwise vanishing]{From almost-everywhere to pointwise vanishing}\label{allparameters}

{{To pass from almost-everywhere to pointwise vanishing, we bound
$L(E_0)$ by a weighted integral of $L$ over a short interval centered at $E_0$,} up to
an error tending to zero. The weights come from harmonic measure in
a half-disk. {The argument uses only derivatives with respect to the parameter.}}

\begin{lemma}\label{ae}
Suppose that $A\colon\T\times I_0\to\SL$ and its parameter derivatives
$\partial_E A,\partial_E^2 A$ are continuous and that each $E_0\in I_0$ has a
neighborhood on which \eqref{blockpos} holds for some $p\in\N$ and $\gamma>0$.
If $O\subset I_0$ is open and $L=0$ almost everywhere on $O$,
then $L=0$ throughout $O$.
\end{lemma}

\begin{proof}
Fix $E_0\in O$ and a compact interval $J\subset O$ with $E_0\in\Int J$
on which~\eqref{blockpos} holds for $p,\gamma$.
We average over $[E_0-\delta,E_0+\delta]$ from $E_0+i\delta^2$.
The key estimate bounds $\bar\partial$ of a normalized logarithm
uniformly in the product length.

\smallskip\noindent\emph{Monotonicity in the imaginary direction.}
At $(x,E)\in\T\times J$ put $B=M_p$,
$Z=B^{-1}\partial_E B$, $\mathcal J=R_{\pi/2}$ and $W=\mathcal J Z$.
Since $\tr Z=\partial_E\log\det B=0$, $W$ is symmetric.
For $v\in\R^2$ we have
\[
 v^{\mathsf T}Wv=-\det(v,Zv)=-\det(Bv,(\partial_E B)v)\ge\gamma\|v\|^2 .
\]
For $d=\sqrt{\det W}\ge\gamma$ and $H=\sqrt d\,W^{-1/2}$,
\[
 \det H=1,\qquad H^{\mathsf T}\mathcal J H=\mathcal J,\qquad
 H^{-1}ZH=-\mathcal J H^{\mathsf T}WH=-d\mathcal J,\qquad
 d+\|H^{\pm1}\|+\|B^{\pm1}\|\le C.
\]

For $z=E+iy$, $E\in J$, $0\le y<1/\sup d$, set
$F(x,z)=B+iy\,\partial_E B=B(\Id+iyZ)$, cf.~\cite[\S2]{AKMon}.
In the unitary coordinates $v=(u_1+iu_2,u_1-iu_2)/\sqrt2$ of $u\in\C^2$,
$\mathcal J=\diag(i,-i)$ and matrices in $\SL$ take the form
$U=\left(\begin{smallmatrix}a&b\\\bar b&\bar a\end{smallmatrix}\right)$
with $|a|^2-|b|^2=1$. For $Q(v)=|v_1|^2-|v_2|^2$,
\begin{gather*}
 Q(Uv)=Q(U^{\mathsf T}v)=Q(v),\qquad
 F=(BH)\diag(1+dy,1-dy)H^{-1},\\
 Q(\diag(1+dy,1-dy)v)
 =(1+d^2y^2)Q(v)+2dy\|v\|^2 .
\end{gather*}
In these coordinates both $F$ and $F^{\mathsf T}$ preserve $Q>0$.
For $n\ge1$ put $F_j=F(T^{jp}x,z)$ for $0\le j<n$. Then
\[
 P_n(x,z)=(F_{n-1}\cdots F_0)_{11}=r_jF_jc_j,\qquad
 r_j=e_1^{\mathsf T}F_{n-1}\cdots F_{j+1},\quad c_j=F_{j-1}\cdots F_0e_1 .
\]

Fix $j$ and allow independent heights in $[0,y]$ at the other factors.
Evaluate $B,H,d$ at $(T^{jp}x,E)$. Starting with $Q(e_1)=1$
at both ends, we get $Q((r_jBH)^{\mathsf T}),Q(H^{-1}c_j)>0$.
Hence $a_i=(r_jBH)_i(H^{-1}c_j)_i$ satisfy $|a_1|>|a_2|$.
Vary only the $j$th height $t\in[0,y]$. Then
\begin{gather*}
 P_{n,j}(t)=r_jF(T^{jp}x,E+it)c_j=a_1(1+dt)+a_2(1-dt),\\
 \frac{d}{dt}|P_{n,j}(t)|^2
 =2d(|a_1|^2-|a_2|^2)+2d^2t|a_1-a_2|^2>0 .
\end{gather*}

Raise the heights successively from $0$ to $y$.
At $y=0$ the product has rows $(a,b)$ and $(\bar b,\bar a)$
with $|a|^2-|b|^2=1$, so its singular values are $|a|\pm|b|$. Hence
\[
 |P_n(x,E+iy)|\ge |P_n(x,E)|
 =\tfrac12(\|M_{np}\|+\|M_{np}\|^{-1})\ge1 .
\]
By submultiplicativity $v_n=(np)^{-1}\log|P_n|$ satisfies
$0\le v_n(x,E)\le v_n(x,E+iy)\le C$.
For $y>0$, using $\|v\|\le\sqrt2|v_1|$ on $Q>0$,
\[
 |P_n|\ge (1+dy)|a_1|-(1-dy)|a_2|\ge2dy|a_1|
 \ge dy\|r_jBH\|\|H^{-1}c_j\|\ge C^{-1}y\|r_j\|\|c_j\| .
\]

\smallskip\noindent\emph{An estimate in a half-disk.}
Choose $0<\delta<1$ with $[E_0-\delta,E_0+\delta]\subset J$,
$\delta\sup d<1$ and put $D=\{z:|z-E_0|<\delta,\ \Im z>0\}$.
For fixed $x$, $P_n\in C^1(\overline D)$ never vanishes. Contractibility
allows a $C^1$ branch $f_n=(np)^{-1}\log P_n$ with $\Re f_n=v_n$.
Put $\partial_{\bar z}=(\partial_E+i\partial_y)/2$. The factor $y$
in $2\partial_{\bar z}F=iy\partial_E^2 B$ cancels the loss from $1/P_n$,
\[
 |\partial_{\bar z}f_n|
 \le\frac1{np}\sum_{j=0}^{n-1}
 \frac{y\|\partial_E^2B\|_\infty\|r_j\|\|c_j\|}
      {2|P_n|}\le C/p
 \qquad(z\in D).
\]
For $z\in\overline D$ put
\[
 h_n(z)=\frac1\pi\iint_D\frac{\partial_{\bar w}f_n(w)}{z-w}\,d\mes_2(w).
\]
By Cauchy--Pompeiu with positive orientation,
\[
 f_n(z)-h_n(z)=\frac1{2\pi i}\int_{\partial D}\frac{f_n(w)}{w-z}\,dw
 \qquad(z\in D).
\]
Thus $f_n-h_n$ is holomorphic in $D$.
Write $B(z,s)$ for the open disk of radius $s$ about $z$.
For $z\in\overline D$, integrating $|z-w|^{-1}$ over the disk
$B(z,2\delta)\supset D$ gives $\|h_n\|_\infty\le C\delta$ uniformly in $x,n,\delta$.
If $s>0$, $z'\in\overline D$ and $|z'-z|<s/2$, then
$B(z,s)\subset B(z',3s/2)$. By radial integration both $|z-w|^{-1}$
and $|z'-w|^{-1}$ have integral $O(s)$ over $D\cap B(z,s)$.
On $D\setminus B(z,s)$, $(z'-w)^{-1}\to(z-w)^{-1}$ uniformly as $z'\to z$.
Letting first $z'\to z$ and then $s\downarrow0$ proves continuity of
$h_n$ on $\overline D$.

We take $y=\delta^2$ so that {the semicircle has harmonic measure} $O(\delta)$ at
$z_y=E_0+iy$. Let $\omega_y$ denote harmonic measure on $\partial D$ at
this point. With the principal argument and
$\Phi(z)=(\delta+z-E_0)/(\delta-z+E_0)$, we have
\[
 \Phi(D)=\{w:0<\arg w<\pi/2\},\qquad
 \Phi(z_y)^2=e^{4i\arctan\delta}.
\]
The map $z\mapsto\Phi(z)^2$ takes the open diameter diffeomorphically
onto $(0,\infty)$ and {the open semicircle onto} $(-\infty,0)$. By the Poisson
kernel in the upper half-plane, $\omega_y$ is absolutely continuous
with respect to length on the diameter, gives zero mass to the endpoints
and satisfies $\omega_y(\partial D\setminus\R)=\arg(\Phi(z_y)^2)/\pi=4\arctan(\delta)/\pi$.

Apply the mean-value formula to $\Re(f_n-h_n)$, harmonic in $D$ and
continuous on $\overline D$. {The correction and the integral over the semicircle contribute at most}
$2\|h_n\|_\infty+C\omega_y(\partial D\setminus\R)\le C\delta$
uniformly in $x,n,\delta$. By monotonicity in $y$,
\[
 v_n(x,E_0)\le v_n(x,z_y)
 \le \int_{E_0-\delta}^{E_0+\delta}v_n(x,s)\,d\omega_y(s)+C\delta .
\]
On the diameter,
\[
 0\le (np)^{-1}\log\|M_{np}(x,s)\|-v_n(x,s)\le\frac{\log2}{np},
 \qquad \int_\T v_n(x,s)\,dx\longrightarrow L(s).
\]

Integrate in $x$ and let $n\to\infty$ at fixed $\delta$.
The bound $0\le v_n\le C$ on $\T\times\partial D$ permits Fubini
and dominated convergence in $s$ for the phase averages, giving
\[
 0\le L(E_0)\le\int_{E_0-\delta}^{E_0+\delta}L(s)\,d\omega_y(s)+C\delta .
\]
Since $\omega_y|_\R\ll ds$ and $L=0$ a.e.\ on $O$, we have
$L(E_0)\le C\delta\to0$.
\end{proof}

\begin{proof}[Proof of Theorem~\ref{thm:monotone-family}]
Fix compact intervals $J_E\subset\Int J_E^+$ with $J_E^+\subset I_0$.
Assume first that~\eqref{positive} holds on $J_E^+$.
With $c_0,M,C_0$ from Proposition~\ref{init}, choose $r_*,\eta_0,\zeta_*$
in Theorem~\ref{last} for each $(D,\chi,k)$ with
$(\eta,\omega_0,\chi_0,B_0)=(1,C_0\omega,\chi,1)$.
Apply Proposition~\ref{init} with the resulting function $\eta_0(D,\chi,k)$.
For a.e.\ $E_0\in J_E\setminus\UH$ with $L(E_0)>0$, the stages
$(K_n,J_n,\chi,a_n)$ have a common triple $(D,\chi,k)$ and satisfy
$a_n/r_n\le\eta_0(D,\chi,k)$. Since $J_n$ is centered at $E_0$,
$|J_n|\to0$ and $r_n\to\infty$, eventually $J_n\subset J_E^+$, $r_n\ge r_*$
and the error in~\eqref{mod} is at most $\zeta_*$ uniformly in the branch
and in $s\ge0$. Thus $J_n\cap\UH\ne\varnothing$ by Theorem~\ref{last},
so $E_0\in\overline{\UH}^{\,I_0}$.

In general take $p$ from~\eqref{blockpos} on $J_E^+$.
For fixed $E$ a homotopy from $A_0=A(\cdot,E)$ to $A_1\equiv B$
induces $A_t(T^{p-1}x)\cdots A_t(x)$, $0\le t\le1$, from $M_p(\cdot,E)$
to $B^p$. The product rule preserves mixed regularity, $p\alpha\notin\Q$
and~\eqref{blockpos} implies~\eqref{positive} for $(T^p,M_p)$. Thus the
preceding argument applies. Along lengths $np$,
\[
 L(T^p,M_p)=\lim_{n\to\infty}\frac1n\int_\T\log\|M_{np}(x,E)\|\,dx=pL(E),
 \qquad \UH(T,A)\subset\UH(T^p,M_p).
\]
Conversely, fix $E\in I_0$ and suppose $\inf_{x\in\T}\|M_{np}(x,E)\|\ge ce^{\gamma'n}$
for $n\ge1$ with $c,\gamma'>0$. Take $c\le1$ to include $n=0$.
The inverses $M_j(x,E)^{-1}$ are uniformly bounded in $x$ and
$0\le j<p$. Since $M_{np+j}(x,E)=M_j(T^{np}x,E)M_{np}(x,E)$,
we have $\|M_{np+j}(x,E)\|\ge c_E e^{(\gamma'/p)(np+j)}$
for some $c_E>0$ independent of $n,j,x$.
Thus $\UH(T^p,M_p)=\UH(T,A)$.

Exhaust $I_0$ by countably many $J_E$, each with its own $J_E^+,p$.
For $O=I_0\setminus\overline{\UH}^{\,I_0}$ we get $\mes\{E\in O:L(E)>0\}=0$,
so $L|_O=0$ by Lemma~\ref{ae}.
\end{proof}

\begin{remark}
Theorem~\ref{thm:monotone-family} can fail without the homotopy hypothesis. For $A(x,E)=D_\ell R_{2\pi x-E}$,
$\ell>1$, we have $Q_E=\|v\|^2$. For a continuous invariant line
$u:\T\to\R/\pi\Z$, the homotopy $D_{\ell^t}$, $0\le t\le1$, would
force the impossible degree identity
\[
 \deg u=\deg(u\circ T)=\deg(A(\cdot,E)u)
 =\deg\bigl(x\mapsto u(x)+2\pi x-E\bigr)=\deg u+2 .
\]
Such a line would exist under uniform hyperbolicity
\cite[Corollary~1]{ZhangUH}. Hence $\UH=\varnothing$.
In the coordinates $(u_1+iu_2,u_1-iu_2)/\sqrt2$ used above, put
$a=(\ell+\ell^{-1})/2$, $b=(\ell-\ell^{-1})/2$ and
$\theta_j=2\pi(x+j\alpha)-E$. Then
\[
 e^{-i\theta_j}A(T^jx,E)=
 \begin{pmatrix}a&be^{-2i\theta_j}\\ b&ae^{-2i\theta_j}\end{pmatrix},
 \qquad e^{-2i\theta_j}=e^{2iE-4\pi ij\alpha}e^{-4\pi ix}.
\]
Thus $P_n(z)=e^{-i\sum_{0\le j<n}\theta_j}(M_n)_{11}$ is polynomial
in $z=e^{-4\pi ix}$. At $z=0$ each factor is
$\left(\begin{smallmatrix}a&0\\ b&0\end{smallmatrix}\right)$, so
$P_n(0)=a^n$. By the submean inequality,
\[
 \int_\T\log\|M_n\|\,dx\ge\int_\T\log|P_n(e^{-4\pi ix})|\,dx
 \ge n\log a,\qquad L(E)\ge\log a>0 .
\]
\end{remark}

\Needspace{5.6\baselineskip}
\section{Riemann-integrable weak derivatives}\label{secRI}

Fix $\alpha\in\R\setminus\Q$, $V\in X_{\mathrm{RI}}$ and a Riemann-integrable representative
$v_{\mathrm{RI}}$ of $V'$. {To apply Theorem~\ref{last} to smooth
approximations of $V$, we need uniform control of the slopes
in~\eqref{c1eq1}. The derivatives of the approximations need not
converge uniformly. We control the total weight of sites where
$v_{\mathrm{RI}}$ oscillates appreciably, uniformly in phase outside
a small set of energies.}

For $0<\delta<1/2$ take $0\le\varphi_\delta\in C^\infty(\T)$
with $\int_\T\varphi_\delta=1$ and $\supp\varphi_\delta\subset[-\delta,\delta]$.
For $V_\delta=V*\varphi_\delta$, using $\|v_{\mathrm{RI}}\|_{L^\infty}\le\Lip(V)$,
\[
 \|V_\delta-V\|_\infty\le\Lip(V)\delta,\quad
 \|V_\delta\|_\infty\le\|V\|_\infty,\quad
 V_\delta'=v_{\mathrm{RI}}*\varphi_\delta,\quad
 \|V_\delta'\|_\infty\le\Lip(V).
\]

\Needspace{5.6\baselineskip}
\subsection{Approximate eigenvectors at sites of large oscillation}

{We partition the phase circle into short half-open arcs and keep
those meeting the set where $v_{\mathrm{RI}}$ has large essential
oscillation. If the orbit points are farther apart than the arc length,
each arc contains at most one of them. Summing one resolvent estimate
per retained arc bounds the mass of an approximate eigenvector at
the corresponding sites.}

For $\varepsilon,h>0$ put
\[
 \mathcal B_\varepsilon(h)
 =\{x\in\T:\operatorname{ess\,osc}_{B_\T(x,h)}v_{\mathrm{RI}}>\varepsilon\},
\]
where the essential oscillation is the difference between the essential
supremum and infimum. If $x\in\mathcal B_\varepsilon(h)$, then
$x\in\mathcal B_\varepsilon(h')$ for some $0<h'<h$, since the open balls
$B_\T(x,h')$ increase to $B_\T(x,h)$ as $h'\uparrow h$.
Thus $B_\T(x,h-h')\subset\mathcal B_\varepsilon(h)$, so the set is open.
Since $v_{\mathrm{RI}}$ is continuous a.e.\ by Riemann integrability,
$\mathbf1_{\mathcal B_\varepsilon(h)}\to0$ a.e.\ and
$\mes\mathcal B_\varepsilon(h)\to0$ as $h\downarrow0$.

At the critical points $(x,E)$ considered below, $E$ is close to a fixed
$E_0$. {The coincident stable and unstable directions determine a solution} for $V_\delta$
at $E$ up to scale. Its normalized truncation is an approximate
eigenvector of $\mathsf H_{V,x}$ at $E_0$, and its squared entries
dominate the weights in~\eqref{c1eq1} on the truncation interval.

\begin{lemma}\label{lem:RI-weight}
Fix $\varepsilon>0$, $C_*\ge2(1+\Lip(V))$ and $0<l<1/40$. There is a Borel set
$\mathcal E(l,\varepsilon)\subset\R$ with
$\mes\mathcal E(l,\varepsilon)\le(4\pi C_*/\varepsilon)\mes\mathcal B_\varepsilon(21l)$
such that for every $E\in\R\setminus\mathcal E(l,\varepsilon)$ the following holds.
If $F\subset\Z$ is finite and $\|(j-k)\alpha\|_\T>l$ for distinct $j,k\in F$,
then for all $x\in\T$ and $f\in\ell^2(\Z)$ with $\|f\|_2=1$,
\[
 \|(\mathsf H_{V,x}-E)f\|\le C_*l/2
 \quad\Longrightarrow\quad
 \sum_{\substack{j\in F\\x+j\alpha\in\mathcal B_\varepsilon(20l)}}|f(j)|^2
 \le\varepsilon .
\]
\end{lemma}

\begin{proof}
Partition $\T$ into $\lceil1/l\rceil$ equal half-open arcs $I$, so
$l/2\le|I|\le l$. If $x\in I\cap\mathcal B_\varepsilon(20l)$, then
$B_\T(x,20l)\subset B_\T(y,21l)$ for all $y\in I$. Thus
\[
 Z=\{\operatorname{mid}I:I\cap\mathcal B_\varepsilon(20l)\ne\varnothing\}
 \quad\text{satisfies}\quad (l/2)\#Z\le\mes\mathcal B_\varepsilon(21l).
\]
Put $\rho=C_*l$. For $z\in Z$ and $E\in\R$ write
$R_z(E)=(\mathsf H_{V,z}-E-i\rho)^{-1}$ and set
\[
 \mathcal E(l,\varepsilon)=
 \left\{E:2\rho^2\sum_{z\in Z}\|R_z(E)^*e_0\|^2>\varepsilon\right\}.
\]
This set is open. For the spectral measure $\mu_z$ of $\mathsf H_{V,z}$
at $e_0$, the spectral theorem and Tonelli's theorem give
\[
 \int_\R\rho\|R_z(E)^*e_0\|^2\,dE
 =\int_\R\!\int_\R\frac{\rho\,dE}{(t-E)^2+\rho^2}\,d\mu_z(t)=\pi .
\]
Thus $\varepsilon\mes\mathcal E(l,\varepsilon)\le2\pi\rho\,\#Z
\le4\pi C_*\mes\mathcal B_\varepsilon(21l)$.

Write $u_j(n)=u(n+j)$. For each $j\in F$ with
$x+j\alpha\in\mathcal B_\varepsilon(20l)$, let $z\in Z$ be the midpoint
of the arc containing $x+j\alpha$. Then
\[
 (\mathsf H_{V,x+j\alpha}-E)f_j=((\mathsf H_{V,x}-E)f)_j,\qquad
 \|\mathsf H_{V,z}-\mathsf H_{V,x+j\alpha}\|\le\Lip(V)l .
\]
With $R_z=R_z(E)$, self-adjointness gives
\[
 \|R_z^{-1}f_j\|^2=\|(\mathsf H_{V,z}-E)f_j\|^2+\rho^2
 \le(\|(\mathsf H_{V,x}-E)f\|+\Lip(V)l)^2+\rho^2\le2\rho^2 .
\]
By Cauchy--Schwarz,
\[
 |f(j)|^2=|\langle R_z^*e_0,R_z^{-1}f_j\rangle|^2
 \le2\rho^2\|R_z^*e_0\|^2.
\]
Separation makes $j\mapsto z$ injective, so off $\mathcal E(l,\varepsilon)$
the sum is at most $2\rho^2\sum_{z\in Z}\|R_z^*e_0\|^2\le\varepsilon$.
\end{proof}

\Needspace{5.6\baselineskip}
\subsection{A common initial scale for the mollified potentials}\label{commoninit}

{For the mollifications $V_\delta=V*\varphi_\delta$ we choose the
same initial return set, energy interval and loss in log norm for all
sufficiently small $\delta>0$. The final interval $J_m$ of uniform
hyperbolicity may vary with $\delta$. Theorem~\ref{last}\textup{(iii)}
gives a positive lower bound on its length independent of $\delta$.}

\begin{lemma}\label{lem:RI-init}
Fix $\eta:2\N\times(0,\infty)^2\to(0,\infty)$. For almost every
$E_0\in\Sigma_{\alpha,V}$ with $L_{\alpha,V}(E_0)>0$, there exist
$D\in2\N$ and $\chi_0,\kappa_0>0$ with the following property.

Given $\xi,R>0$, we can choose a {return set} $K$, $h,a_0,\delta_0>0$ and
$J=(E_0-h,E_0+h)$ with $r_0=\min_K r_K^+\ge R$ and $a_0/r_0\le\eta(D,\chi_0,\kappa_0)$
so that for every $0<\delta<\delta_0$ both assertions hold.
\begin{enumerate}[\upshape (i)]
\item $(K,J,\chi_0,a_0)$ is an induction stage for $V_\delta$ with
$d\le D$ and $\partial_Eg_K\ge1/2$ at all critical points.
\item On each inverse branch $E=\lambda(x)$,
\[
 \kappa_0\le|\lambda'|\le M_V=2(1+\Lip(V)),\qquad
 \omega_{\lambda'}(s)\le e^{a_0}s+\xi\quad(s\ge0).
\]
\end{enumerate}
\end{lemma}

\begin{proof}
With $J_E\subset\Int J_E^+$ and $K_0$ as in Section~\ref{averages}, fix a rational
$0<\ell\le1$ and put $\varepsilon=\ell/128$, $\chi=\ell-20\varepsilon$.
The homotopy $s\mapsto A_{E,sV}$ starts at a constant.
For the Lipschitz family $A_{E,V}$, \eqref{eq:schr-two} implies~\eqref{positive}
with $p=2$. By Johnson's theorem, $J_E\cap\Sigma_{\alpha,V}=J_E\setminus\UH$.

For each $t\in\N$ choose the constants of Lemma~\ref{lemInitBC}
with $M=M_V$ and the given function $\eta$.
The auxiliary $R$ in that lemma is independent of the prescribed
lower bound $R$ for $r_0$ here.
Recall from \S\ref{sec:return-choice} that $\mathcal N_t$ is the finite set of
candidate triples $(J,1,l)$ and $(J,2,i)$. Quantities such as $B_\nu$ also carry an
implicit index $t$, even when the same triple occurs for different $t$. The constants
for all $t$ are fixed before the choice of the subsequence and of $E_0,\xi,R,\delta$.
For $\nu\in\mathcal N_t$ and $n=q_j$ with $j\in\mathcal J_\alpha$, the scales from
Section~\ref{sec:initproof} satisfy
\[
 S=S_{n,\nu}\ge n,\quad m=m_{n,\nu},\quad
 \ell_S=e^{-4B_\nu S},\quad H_S=(M_V+1)\ell_S,\quad
 \delta_S=e^{-\chi m+\bar C_\nu S}\le e^{-S}\ell_S .
\]
Here $\delta_S$ bounds the angular error in Lemma~\ref{lemInitApprox}.
At each sufficiently large scale retained below we will choose
$0<\delta_0(S)\le\ell_S$ so that both approximation bounds in that
lemma hold for every $0<\delta<\delta_0(S)$.

For $k\in\N$ take the oscillation threshold $2^{-k}$ and the fixed constant
$C_*=4(M_V+1)=4H_S/\ell_S$ in Lemma~\ref{lem:RI-weight}.
Since the index $t$ in Lemma~\ref{lemInitBC}\textup{(i)} may depend on the
subsequence and on $E_0$, we include all $t\le k$ in the union below.
For sufficiently large $j\in\mathcal J_\alpha$, put
\[
 U_{k,j}=\bigcup_{1\le t\le k}\ \bigcup_{\nu\in\mathcal N_t}
    \mathcal E\bigl(e^{-4B_\nu S_{q_j,\nu}},2^{-k}\bigr).
\]
For fixed $k$ the union is finite. Since $S_{q_j,\nu}\ge q_j$, all
radii tend to zero as $j\to\infty$ in $\mathcal J_\alpha$ and are
eventually less than $1/40$. By Lemma~\ref{lem:RI-weight} and
$\mes\mathcal B_{2^{-k}}(h)\to0$ as $h\downarrow0$, each set in
the union has measure tending to zero. Hence $\mes U_{k,j}\to0$
without a prescribed rate.

Choose $\mathcal J'=\{j_1<j_2<\cdots\}\subset\mathcal J_\alpha$ with
$\mes U_{k,j_k}\le2^{-k}$. {Then $\mes(\limsup_k U_{k,j_k})=0$ by Borel--Cantelli.}

Apply Lemma~\ref{lemInitBC} to $\mathcal J'$ and fix
$E_0\in J_E\cap\Sigma_{\alpha,V}$ with $L_{\alpha,V}(E_0)\ge\ell$
outside both null sets. Take $t,a_*$ from Lemma~\ref{lemInitBC}\textup{(i)}.
Since $\mathcal N_t$ is finite, we can fix one
$\nu\in\mathcal N_t$ for which part~\textup{(ii)}
of that lemma holds at infinitely many $n=q_{j_k}$.

Retain these indices $k$ with their original numbering and put
$S=S_{q_{j_k},\nu}$. For all sufficiently large retained $k$ we have
$k\ge t$, hence $\mathcal E(\ell_S,2^{-k})\subset U_{k,j_k}$, and
$E_0\notin U_{k,j_k}$. With the crossing measure $\mu_m$ of
Section~\ref{averages} we have $\mathcal M\mu_m(E_0)\le\Theta_\nu S$
and $\Delta_\alpha(2m)>\ell_S$. Put
\[
 D=D_\nu,\qquad \chi_0=\chi,\qquad
 \kappa_0=\kappa_\nu,\qquad \bar C=\bar C_\nu .
\]
In particular $D,\chi_0,\kappa_0$ are fixed along this subsequence
and independent of $\xi,R,\delta$.

\smallskip\noindent\emph{Keeping the return set fixed.}
At each retained scale take $K$ for $V$ from
Lemma~\ref{lemInitCharts}\textup{(\ref{lemInitCharts-i})}, undoing any reflection.
The two return maps are inverse, so $r_0=\min_K r_K^+=\min_K r_K^-$.
For each $I\in\mathcal P_K$, consider the subproducts $W$ and directions $\theta$ of
Lemma~\ref{lemInitApprox} on $\mathcal R_I(H_S)=\overline I\times[E_0-H_S,E_0+H_S]$.
At fixed $S$ all lengths are bounded up to one-sided limits.
For nonempty $W$, telescoping and unimodularity give
\[
 |\log\|W_{V_\delta}\|-\log\|W_V\||
 \le\|W_{V_\delta}-W_V\|\le |W|C^{|W|-1}\Lip(V)\delta ,
\]
where $C$ bounds one-step norms. The empty product is unchanged.

Write $P,P_\delta$ for the products
at $V,V_\delta$, respectively, with
\[
 P\in\{B_K^\pm(x,E),M_m(y,E),M_m(T^{-m}y,E)\},\qquad
 y=T^{j'}x,\quad j'\in\Z,\quad |j'|\le S .
\]
Since $H_S<h_S=e^{-B_\nu S}$, $r_0>m$ and $\chi m>\bar C S$,
Lemma~\ref{lemInitCharts}\textup{(\ref{lemInitUniform})} gives
$\|P\|\ge e^{\chi m-\bar C S}>1$ uniformly over these products.
For fixed $S$, the same telescoping estimate gives
$\sup_P\|P_\delta-P\|\to0$, and both $P^{\mathsf T}P$ and $PP^{\mathsf T}$
have eigenvalue gaps bounded below by $\inf_P(\|P\|^2-\|P\|^{-2})>0$.
Their counterparts for $P_\delta$ converge uniformly to them, including
the one-sided limits. In a positively oriented orthonormal eigenbasis
of each original matrix, with the larger eigenvalue first, the diagonal difference of
the perturbed matrix stays uniformly positive and its off-diagonal
entry tends uniformly to zero. Thus \eqref{eq20} gives uniform
convergence of the principal lines and hence of their orthogonal
complements.

Choose $0<\delta_0(S)\le\ell_S$ so that for $0<\delta<\delta_0(S)$,
\[
 \sup_W\big|\log\|W_{V_\delta}\|-\log\|W_V\|\big|\le\tfrac12,\quad
 \sup_\theta d_\pi(\theta_{V_\delta}-\theta_V)\le\delta_S .
\]
Thus Lemma~\ref{lemInitApprox}\textup{(i)} applies with $\widetilde V=V_\delta$.
Since $\chi r_0\ge\bar C S$, in Lemma~\ref{c1weights} we have
\[
 C R_{\max}K_1^3(1+M_V)^2\le e^{\bar C S},
 \qquad \epsilon_1\le e^{-2\chi r_0+\bar C S}\le e^{-\chi r_0}.
\]

\smallskip\noindent\emph{Controlling the slopes.}
For the potential $V_\delta$ and $|E-E_0|\le H_S$, Lemma~\ref{lemInitApprox}\textup{(i)}
gives $\sin g_{K,I}(x,E)\ne0$ for every $I\in\mathcal P_K$ and $x\in\partial I$.
At a critical point $x$ take $n_\pm=r_K^\pm(x)$ in~\eqref{moving}.
Since $\max\{|e_x|,|e_E|\}\le\epsilon_1\le1/4$, Lemma~\ref{lem13}\textup{(\ref{lem13b})}
gives $\partial_Eg_K\ge1/2$ and $|\lambda'|\le M_V$ on the local branch
$E=\lambda(x)$.
Choose a real solution $\psi_j=\psi(j)$ of $\mathsf H_{V_\delta,x}\psi=E\psi$ with
$z_0=(\psi_0,\psi_{-1})^{\mathsf T}$, $\|z_0\|=1$ and
$\R z_0=s(B_K^+)=u(B_K^-)$ at $(x,E)$.
Since $m+1\le A_\nu S+2<r_0$ by Lemma~\ref{lemInitBC},
the truncation $\psi^{[m]}=\psi\mathbf1_{[-m,m]}$ satisfies
\begin{gather*}
 1=|\psi_0|^2+|\psi_{-1}|^2\le\|\psi^{[m]}\|_2^2
 \le H_E=\sum_{j=-n_-}^{n_+-1}|\psi_j|^2,\\
 (\mathsf H_{V_\delta,x}-E)\psi^{[m]}
 =\sum_{\sigma=\pm1}\big(\psi_{\sigma m}e_{\sigma(m+1)}
 -\psi_{\sigma(m+1)}e_{\sigma m}\big).
\end{gather*}
By~\eqref{decayinit} and Lemma~\ref{lemInitApprox}\textup{(i)},
$|\psi_{\pm j}|\le\delta_S e^{-\chi(j-m)}$ for $m\le j\le n_\pm$.
Since $2\delta_S+\Lip(V)\delta\le(2+\Lip(V))\ell_S\le H_S$,
the normalized truncation $f=\psi^{[m]}/\|\psi^{[m]}\|_2$ satisfies
\begin{gather*}
 \|(\mathsf H_{V_\delta,x}-E)f\|^2
 \le\sum_{\sigma=\pm1}(|\psi_{\sigma m}|^2+|\psi_{\sigma(m+1)}|^2)
 \le4\delta_S^2 ,\\
 \|(\mathsf H_{V,x}-E_0)f\|\le2\delta_S+\Lip(V)\delta+H_S
 \le2H_S=C_*\ell_S/2 .
\end{gather*}
The weights $p_j(x)=|\psi_j|^2/H_E$ of~\eqref{c1eq1}, extended by zero
outside $[-n_-,n_+-1]$, satisfy
\[
 p_j\le|f(j)|^2\quad(|j|\le m),\qquad
 \sum_{|j|>m}p_j\le2\delta_S^2\sum_{h\ge1}e^{-2\chi h}
 =\frac{2\delta_S^2}{e^{2\chi}-1}.
\]
The residual estimate at $(V,E_0)$ is uniform in $x,E,\delta$. For all
sufficiently large retained $k$, we have
$E_0\notin\mathcal E(\ell_S,2^{-k})$ and $\Delta_\alpha(2m)>\ell_S$, so
Lemma~\ref{lem:RI-weight} applies with $F=[-m,m]\cap\Z$, $l=\ell_S$
and oscillation threshold $2^{-k}$. For $\mathcal B=\mathcal B_{2^{-k}}(20\ell_S)$,
\[
 \sum_j p_j(x)\mathbf1_{\mathcal B}(T^jx)
 \le\sum_{\substack{|j|\le m\\T^jx\in\mathcal B}}|f(j)|^2
       +\sum_{|j|>m}p_j(x)
 \le 2^{-k}+\frac{2\delta_S^2}{e^{2\chi}-1}.
\]

No zero meets an atom endpoint for $|E-E_0|\le H_S$, so each continuous branch $E=\lambda(x)$ in
this band stays in one atom. Thus $n_\pm$ are constant along the branch, and
$\partial_E g_K\ge1/2$ gives $\lambda\in C^1$ by the implicit function theorem.
For $x,y$ on this branch with $|x-y|\le10\ell_S$ we have
$|x-y|+\delta<11\ell_S$. Both $V_\delta'(T^jx)$ and $V_\delta'(T^jy)$
are averages of $v_{\mathrm{RI}}$ with nonnegative kernels of integral
one supported in $B_\T(T^jx,20\ell_S)$. The absolute value of their
difference is at most the essential oscillation on this ball. Hence
\[
 |V_\delta'(T^jx)-V_\delta'(T^jy)|
 \le2^{-k}+2\Lip(V)\mathbf1_{\mathcal B}(T^jx).
\]
Using the weights at $x$ in~\eqref{c1eq1}, with $\sum_jp_j(x)=1$,
\[
 \begin{aligned}
 |\lambda'(x)-\lambda'(y)|
 &\le2^{-k}+2\Lip(V)\sum_jp_j(x)\mathbf1_{\mathcal B}(T^jx)
       +CR_{\max}K_1^3M_V^2|x-y|+2M_V\epsilon_1\\
 &\le(1+2\Lip(V))2^{-k}+e^{\bar C S}|x-y|
       +\frac{4\Lip(V)}{e^{2\chi}-1}\delta_S^2+2M_Ve^{-\chi r_0}.
 \end{aligned}
\]
Along the retained subsequence the last upper bound, with $|x-y|$
replaced by $10\ell_S$, tends to zero since $S\to\infty$,
$B_\nu>5\bar C$, $\delta_S\le e^{-S}\ell_S$ and $r_0>(A_\nu+3)S$.

Given $\xi,R>0$, fix a sufficiently large retained $k$ so that
$r_0\ge R$ and $\omega_{\lambda'}(10\ell_S)<\min\{\xi,\kappa_0\}$
on every such branch, uniformly for $0<\delta<\delta_0(S)$.
Let $J=J_\nu$ be the interval defined in Lemma~\ref{lemInitBC}\textup{(iii)}
with $M=M_V$ and $\kappa_\nu=\kappa_0$, and put $h=|J|/2<\kappa_0\ell_S$.
By Lemma~\ref{lemInitApprox}\textup{(ii)} with $\kappa=\kappa_0$,
parts~\textup{(\ref{lemInitCharts-ii})--(\ref{lemInitCharts-iii})} of
Lemma~\ref{lemInitCharts} hold on $J$. In particular,
\[
 d\le8\Theta_\nu M_V\le D,\qquad
 |\lambda'|\ge2\kappa_0 .
\]

For each $V_\delta$, choose a lift of $g_K$ on each $W_i\times J$
and set $(F_i,G_i)=(\sin g_K,\cos g_K)$ there.
Lemma~\ref{lemInitBC}\textup{(iii)} gives a stage of rate $\chi_0$ with
\[
 a_0=C_\nu S\le\eta(D,\chi_0,\kappa_0)r_0 .
\]
Thus $K,J,h,a_0$ are common to all $0<\delta<\delta_0:=\delta_0(S)$,
though the critical points and their neighborhoods may vary.
For $0\le s\le10\ell_S$ we have $\omega_{\lambda'}(s)<\xi$.
Since $e^{a_0}\ge2M_V/(10\ell_S)$ by Lemma~\ref{lemInitBC}\textup{(ii)},
$\omega_{\lambda'}(s)\le2M_V\le e^{a_0}s$ for $s>10\ell_S$.

Exhaust $\R$ by countably many intervals $J_E$. Every positive Lyapunov
exponent exceeds some rational $\ell\in(0,1]$, and the exceptional sets
over all these intervals and thresholds have null union.
\end{proof}

\begin{proof}[Proof of Theorem~\ref{thmA}]
Fix a nonempty open interval $I\subset\Sigma_{\alpha,V}$. Suppose that
$\mes\{E\in I:L_{\alpha,V}(E)>0\}>0$. Fix a bounded open interval
$U\supset\Sigma_{\alpha,V}$. For each $(D,\chi_0,\kappa_0)$ take
$\eta_0(D,\chi_0,\kappa_0)$ from Theorem~\ref{last} on $\T\times U$
with the uniform data
\[
 \sup_{0<\delta<1/2}\|A_{E,V_\delta}\|_{1,2}<\infty,
 \qquad (c_0,M,B_0,\eta,\omega_0,k)=(1/2,M_V,1,1,0,\kappa_0).
\]

Apply Lemma~\ref{lem:RI-init} with this $\eta_0$, choosing $E_0\in I$
outside its null set with $L_{\alpha,V}(E_0)>0$.
For the resulting triple, use the corresponding $r_*,\zeta_*$ from the same choice of thresholds in Theorem~\ref{last}.
Use $\xi=\zeta_*$ in the lemma and choose $R\ge r_*$ so large that
$(R+2)^{-1}<\dist(E_0,\partial I)$.
The lemma supplies $K,J,h,a_0,r_0,\delta_0$ with $h\ge e^{-a_0}$.
Keeping $K,r_0,\chi_0,a_0,\delta_0$ fixed, we restrict $J$ to
$(E_0-e^{-a_0},E_0+e^{-a_0})$ and continue to denote it by $J$.
This preserves Definition~\ref{def1} and the bounds on the inverse branches.
Moreover, $\overline J\subset I$ since
\[
 e^{-a_0}\le(r_0+2)^{-1}\le(R+2)^{-1}<\dist(E_0,\partial I).
\]

For $0<\delta<\delta_0$, Theorem~\ref{last}\textup{(iii)}
with $a_{\max}=a_0$ gives $|J_{m(\delta)}|\ge c(a_0)$ for the final interval
of $V_\delta$. By Johnson's theorem,
$J_{m(\delta)}\subset J\setminus\Sigma_{\alpha,V_\delta}$.
The midpoint $E_\delta=\operatorname{mid}J_{m(\delta)}$ belongs to
$I\subset\Sigma_{\alpha,V}$. Thus for every $x$,
\[
 \begin{aligned}
 0<\tfrac12 c(a_0)
 &\le\tfrac12|J_{m(\delta)}|\le\dist(E_\delta,\Sigma_{\alpha,V_\delta})\\
 &\le\|\mathsf H_{V,x}-\mathsf H_{V_\delta,x}\|
 \le\Lip(V)\delta\longrightarrow0 ,
 \end{aligned}
\]
a contradiction. Indeed, put $H=\mathsf H_{V,x}$ and $H_\delta=\mathsf H_{V_\delta,x}$.
If the distance exceeded $\|H-H_\delta\|$, self-adjointness would give
\[
 \|(H-E_\delta)(H_\delta-E_\delta)^{-1}-\Id\|
 \le\frac{\|H-H_\delta\|}{\dist(E_\delta,\Sigma_{\alpha,V_\delta})}<1 .
\]
The product would be invertible by the Neumann series, and so would $H-E_\delta$.

Thus $L_{\alpha,V}=0$ a.e.\ on $I$. For $V$ itself, \eqref{eq:schr-two}
implies~\eqref{blockpos} with $p=2$ on each compact interval $J\subset I$.
Since $A_{E,V}$ is continuous and affine in $E$, Lemma~\ref{ae}
implies $L_{\alpha,V}=0$ throughout $I$.
\end{proof}

\Needspace{8\baselineskip}
\section{Weyl functions and Cantor spectra}

\subsection{Weyl functions on reflectionless intervals}\label{sec:reflectionless}

{{Let $\alpha$ be irrational and $V\in X_{\mathrm{RI}}$.
If $\Sigma_{\alpha,V}$ contains an open interval,} Theorem~\ref{thmA}
and Kotani's identities give reflectionlessness there for almost
every phase. Closedness extends it to every phase. {We deduce that
the right Weyl function extends holomorphically through the interval.}}

Put $\Z_\pm=\{n\in\Z:\pm n\ge1\}$. For $\alpha\in\R$, $V\in C(\T,\R)$,
$y\in\T$, let $H_{y,\pm}$ be the Dirichlet restrictions of
$\mathsf H_{V,y}$ to $\ell^2(\Z_\pm)$ at $0$. For $z\notin\R$ set
\[
 R_{y,\pm}(z)=(H_{y,\pm}-z)^{-1},\qquad
 m_{y,\pm}(z)=\langle e_{\pm1},R_{y,\pm}(z)e_{\pm1}\rangle .
\]
In the normalization of~\cite[(3.2)]{RemlingAC} and~\cite[\S3]{HMRMarchenko},
the right and left Weyl functions are $m_{y,+}(z)$ and
$z-V(y)+m_{y,-}(z)$, respectively.
For $\Im z>0$ we have $\Im m_{y,\pm}(z)=(\Im z)\|R_{y,\pm}(z)e_{\pm1}\|^2>0$.

For each fixed $y$, the limits
$m_{y,\pm}(E+i0)=\lim_{t\downarrow0}m_{y,\pm}(E+it)$
exist and are finite for a.e.\ $E\in\R$
by~\cite[Theorem~B.8(ii)]{TeschlJacobi}.
Reflectionlessness on a nonempty open interval $I$ means
\[
 m_{y,+}(E+i0)=V(y)-E-\overline{m_{y,-}(E+i0)}
 \qquad\text{for a.e.\ }E\in I .
\]

For $\Omega_I=\C\setminus(\R\setminus I)$ let $\mathcal O(\Omega_I)$
denote the holomorphic functions on $\Omega_I$. For $z\notin\R$ define
\begin{equation}\label{eq:weyl-continuation}
 M_y(z)=
 \begin{cases}
  m_{y,+}(z),&\Im z>0,\\
  V(y)-z-m_{y,-}(z),&\Im z<0.
 \end{cases}
\end{equation}
Since $m_{y,-}(\bar z)=\overline{m_{y,-}(z)}$, reflectionlessness means
$M_y(E+i0)=M_y(E-i0)$ a.e.\ on $I$, or equivalently
$M_y\in\mathcal O(\Omega_I)$~\cite[Lemma~1.1 and (3.1)]{HMRMarchenko}.

We recall the argument to see why $\Im M_y$ remains positive across $I$.
For $z\notin\R$, $\Im M_y(z)>0$, so $|F|<1$ for $F=(M_y-i)/(M_y+i)$.
Each point of $I$ lies in a rectangle $Q=(a,b)+i(-c,c)$ with $c>0$
and $\overline Q\subset\Omega_I$. For $z\in Q\setminus\R$ and
$0<t<|\Im z|/2$, integrate
$F(w)/(w-z)$ around $Q\cap\{|\Im w|>t\}$. The inner edges contribute
\[
 \int_a^b\left(\frac{F(E+it)}{E+it-z}
              -\frac{F(E-it)}{E-it-z}\right)dE\longrightarrow0
\]
by dominated convergence with majorant $4/|\Im z|$ under reflectionlessness.
The omitted portions of $\partial Q$ contribute $o(1)$ since their total
length is $4t$ and $|w-z|\ge|\Im z|/2$ there.
Thus $(2\pi i)^{-1}\int_{\partial Q}F(w)/(w-z)\,dw$ extends $F$ to $Q$.
These extensions agree on overlaps and satisfy $|F|<1$ by the maximum
principle. Hence $M_y=i(1+F)/(1-F)$ extends with $\Im M_y>0$.
The converse follows by continuity.

Separating the endpoint site of either half-line in the resolvent,
\[
 \frac1{m_{y,+}}=V(y+\alpha)-z-m_{y+\alpha,+},\qquad
 \frac1{m_{y+\alpha,-}}=V(y)-z-m_{y,-}.
\]
For $\Im z<0$ the second identity gives $m_{y+\alpha,-}=1/M_y$.
Thus for $z\notin\R$,
\[
 M_{y+\alpha}=V(y+\alpha)-z-1/M_y.
\]
If $M_y\in\mathcal O(\Omega_I)$, then $\Im M_y>0$ there, so the recursion
gives $M_{y+\alpha}\in\mathcal O(\Omega_I)$.

\begin{proposition}\label{prop:interior-reflectionless}
Let $\alpha\in\R\setminus\Q$ and $V\in X_{\mathrm{RI}}$. On any nonempty
open interval $I\subset\Sigma_{\alpha,V}$ the operator $\mathsf H_{V,y}$
is reflectionless for every $y\in\T$. If no such common reflectionless
interval exists, $\Sigma_{\alpha,V}$ is a Cantor set.
\end{proposition}

\begin{proof}
By Theorem~\ref{thmA}, $L_{\alpha,V}|_I=0$.
In the notation of~\cite[(5.2)]{TeschlJacobi}, put
$\omega_y(j)=(1,V(T^jy))$ and $(S\omega)(j)=\omega(j-1)$.
The identity $\omega_{Ty}=S^{-1}\omega_y$ makes the pushforward of
Lebesgue measure by $y\mapsto\omega_y$ ergodic for $S^{\pm1}$.
With $P=\left(\begin{smallmatrix}0&1\\1&0\end{smallmatrix}\right)$,
the transfer matrix of~\cite[(1.29)--(1.30)]{TeschlJacobi} is
$\Phi_{\omega_y}(E,n)=P M_{n,V}(Ty,E)P$ for $n\ge1$.
Since $P^{\mathsf T}P=\Id$ and $T$ preserves Lebesgue measure,
\[
 \frac1n\int_\T\log\|\Phi_{\omega_y}(E,n)\|\,dy
 =\frac1n\int_\T\log\|M_{n,V}(y,E)\|\,dy\longrightarrow L_{\alpha,V}(E).
\]
Thus the exponent in~\cite[(5.26)]{TeschlJacobi} vanishes on $I$.

By Kotani's identities~\cite[Lemma~5.18]{TeschlJacobi}, for a.e.\
$(y,E)\in\T\times I$,
\[
 \Im m_{y,+}(E+i0)=\Im m_{y,-}(E+i0),\qquad
 \lim_{t\downarrow0}\Re\frac{1}{\langle e_0,
  (\mathsf H_{V,y}-E-it)^{-1}e_0\rangle}=0 .
\]
For $u=(\mathsf H_{V,y}-z)^{-1}e_0$, restriction to the half-lines
and the equation at site zero imply
\[
 u(\pm1)=-m_{y,\pm}(z)u(0),\qquad
 1/u(0)=V(y)-z-m_{y,+}(z)-m_{y,-}(z).
\]
Taking boundary values with $m_\pm=m_{y,\pm}(E+i0)$,
\[
 m_++\overline{m_-}=\Re(m_++m_-)+i(\Im m_+-\Im m_-)=V(y)-E .
\]

For each $n\ge1$, the resolvent identity and norm continuity of
$y\mapsto H_{y,\pm}$ give joint continuity of
$(y,E)\mapsto m_{y,\pm}(E+i/n)$.
Thus $\lim_{n\to\infty}m_{y,\pm}(E+i/n)$, set to zero where it fails to
exist, is jointly measurable and equals $m_\pm$ a.e.\ in $E$ for each $y$.
By Fubini, reflectionlessness holds for $y\in Y$ with $\mes Y=1$.
For any $y$ take $Y\ni y_j\to y$. Since
$\|\mathsf H_{V,y_j}-\mathsf H_{V,y}\|\le\omega_V(d_\T(y_j,y))\to0$,
reflectionlessness persists at $y$ by~\cite[Proposition~4.1(d)]{RemlingAC}.
Without such an interval the compact perfect spectrum has empty interior.
\end{proof}

We apply the next lemma to families of scalar functions holomorphic on
$\Omega_I$. On the nonreal part of each disk compactly contained in
$\Omega_I$, resolvent estimates give bounds polynomial in $|\Im z|^{-1}$
and uniform over the family. The lemma gives local bounds across $I$ and
promotes pointwise convergence on either half-plane to locally uniform
convergence on $\Omega_I$.

\begin{lemma}\label{lem:weyl-normal-family}
Let $I$ be a nonempty open interval.
\begin{enumerate}[\upshape (i)]
\item Let $\mathcal F\subset\mathcal O(\Omega_I)$. Suppose each open disk
$B$, $\overline B\subset\Omega_I$, admits $C,p>0$ with
\[
 \sup_{F\in\mathcal F}|F(z)|\le C(1+|\Im z|^{-1})^p
 \qquad(z\in B\setminus\R).
\]
Then $\mathcal F$ is locally bounded on $\Omega_I$.
\item A locally bounded sequence in $\mathcal O(\Omega_I)$ that converges
pointwise on either half-plane converges locally uniformly on $\Omega_I$.
\end{enumerate}
\end{lemma}

\begin{proof}
For $E\in I$ take $C,p$ for $B(E,2r)$ with $\overline{B(E,2r)}\subset\Omega_I$.
For $\beta=1/(2p)$, $F\in\mathcal F$ and $|w-E|<r$, by subharmonicity,
\[
 \begin{aligned}
 |F(w)|^\beta&\le\frac1{\pi r^2}\iint_{B(w,r)}|F|^\beta\,d\mes_2\\
 &\le\frac{C^\beta}{\pi r^2}\iint_{B(E,2r)}(1+|\Im z|^{-1/2})\,d\mes_2(z)<\infty .
 \end{aligned}
\]
At nonreal points local boundedness follows directly from the hypothesis.
This proves \textup{(i)}.
For \textup{(ii)}, Montel's theorem ensures that every subsequence has
a locally uniformly convergent subsequence. Any two limits $F,G$ agree
on one half-plane, so $F=G$ on the connected domain $\Omega_I$.
\end{proof}

\Needspace{5.6\baselineskip}
\subsection{Phase derivatives of the Weyl functions}\label{app:weyl-phase}

{Suppose there is an open spectral interval. {If $V^{(k)}$ is differentiable at $x+n\alpha$ for every $n\ge1$,
we show that it is differentiable at $x$ as well.
The implication also holds for either one-sided derivative.}
We continue the difference quotients of the $k$th phase derivative
of the Weyl function across the interval.}

{
\begin{theorem}\label{thm:orbit-criterion}
Let $\alpha\in\R\setminus\Q$, $k\in\N_0$ and $V\in C^{k,1}(\T,\R)$.
When $k=0$ we assume in addition that $V\in X_{\mathrm{RI}}$.
For a fixed choice of derivative (two-sided, right or left), let $D$
consist of the points where this derivative of $V^{(k)}$ fails to exist.
Suppose there are $x\in D$ and $\epsilon\in\{-1,1\}$ such that
\[
 \{x+\epsilon n\alpha:n\ge1\}\cap D=\varnothing.
\]
Then $\Sigma_{\alpha,\lambda V}$ is a Cantor set for every real
$\lambda\ne0$.
\end{theorem}\par}

For $\Im z>0$ only $n\ge1$ enter $M_y(z)$, whereas
$M_y(-iY)-iY=V(y)+O(Y^{-1})$ as $Y\to\infty$.
To recover the prescribed derivative of $V^{(k)}$ at $y$, we show that the
phase difference quotients of $\partial_y^k m_{y,-}(-iY)$ tend to
zero as $Y\to\infty$, uniformly in the increment.

For $0\ne h\in\R$ put $\Delta_h f(y)=(f(y+h)-f(y))/h$.
For either sign and $z\notin\R$ write $H=H_{y,\pm}$, $R=R_{y,\pm}(z)$
and $R_h=R_{y+h,\pm}(z)$, so $\Delta_hR=-R_h(\Delta_hH)R$.
For $V\in C^{k,1}(\T,\R)$ the map $y\mapsto H$ is $C^k$ in norm since
\[
 \|\Delta_h V^{(j)}-V^{(j+1)}\|_\infty
 \le\omega_{V^{(j+1)}}(|h|)\longrightarrow0
 \quad(0\le j<k).
\]
Differentiating $(H-z)R=\Id$ recursively, for $1\le q,\ell\le k$,
\begin{gather*}
 H^{(q)}=\partial_y^q H=\diag(V^{(q)}(y+n\alpha))_{\pm n\ge1},\\
 \partial_y^\ell R=-R\sum_{q=1}^\ell\binom{\ell}{q}H^{(q)}\partial_y^{\ell-q}R .
\end{gather*}
Thus $\partial_y^\ell R$ is $-RH^{(\ell)}R$ plus a finite linear
combination of products $RH^{(q_1)}R\cdots H^{(q_s)}R$ with $s\ge2$,
$q_i\ge1$ and $\sum_i q_i=\ell$. The coefficients depend only on the indices.

\begin{lemma}\label{lem:weyl-phase-regularity}
Let $k\in\N_0$, $V\in C^{k,1}(\T,\R)$. If every $M_y$ in
\eqref{eq:weyl-continuation} extends holomorphically to $\Omega_I$,
then for each $y\in\T$ the phase derivatives exist there and satisfy
\[
 \partial_y^\ell M_y\in\mathcal O(\Omega_I)\qquad(0\le\ell\le k).
\]
The family
$\{\Delta_h\partial_y^k M_y:y\in\T,\ 0<|h|\le1\}$
is locally bounded on $\Omega_I$.
On the left half-line, for $C=C(k,\|V\|_{C^{k,1}})$,
\[
 \sup_{y\in\T,\ 0<|h|\le1}|\Delta_h\partial_y^k m_{y,-}(-iY)|\le CY^{-2}
 \qquad(Y\ge1).
\]
\end{lemma}

\begin{proof}
Apply $\Delta_h(AB)=A(y+h)\Delta_hB+(\Delta_hA)B(y)$ with
\[
 \|\Delta_h\partial_y^qH\|\le\Lip(V^{(q)})\quad(0\le q\le k),
 \qquad \|\Delta_hR\|\le |\Im z|^{-2}\Lip(V) .
\]
In a product with $s$ factors $H^{(q_i)}$, differencing one of them
leaves $s+1$ resolvents ($s\ge1$). Differencing a resolvent gives
$s+2$ resolvents by the resolvent identity, including when $\ell=s=0$.
Since $s\le\ell\le k$, for $\eta=|\Im z|>0$ we obtain
\begin{gather*}
 \max_{0\le\ell\le k}\|\Delta_h\partial_y^\ell R\|
 \le C\sum_{j=2}^{k+2}\eta^{-j},\qquad
 |\Delta_h\partial_y^k m_{y,-}(-iY)|\le C'Y^{-2}\quad(Y\ge1),\\
 |\Delta_h\partial_y^\ell M_y(z)|
 \le\mathbf1_{\{\Im z<0\}}\Lip(V^{(\ell)})
       +C\sum_{j=2}^{k+2}\eta^{-j}
 \le C'(1+\eta^{-1})^{k+2}.
\end{gather*}
The first term in the last bound comes from site $0$
in~\eqref{eq:weyl-continuation}.

Assume $\partial_y^\ell M_y\in\mathcal O(\Omega_I)$ for all $y$,
starting at $\ell=0$. By Lemma~\ref{lem:weyl-normal-family}\textup{(i)},
the family $\{\Delta_h\partial_y^\ell M_y:y\in\T,\ 0<|h|\le1\}$
is locally bounded on $\Omega_I$.
This suffices at $\ell=k$, including $k=0$.
For $\ell<k$ and fixed $y$, norm differentiation gives
\[
 \Delta_h\partial_y^\ell M_y(z)\longrightarrow
 \langle e_1,(\partial_y^{\ell+1}R_{y,+}(z))e_1\rangle\qquad(\Im z>0).
\]
By part~\textup{(ii)} convergence is locally uniform on $\Omega_I$
along every sequence $h\to0$, with the same limit. Therefore
$\partial_y^{\ell+1}M_y\in\mathcal O(\Omega_I)$.
\end{proof}

\begin{proof}[Proof of Theorem~\ref{thm:orbit-criterion}]
Fix $x\in D$ and $\epsilon$ as in the theorem, and let $\lambda\ne0$.
Indicate the frequency by a superscript. The unitary map
$u\mapsto (u(\epsilon n))_{n\in\Z}$ on $\ell^2(\Z)$ conjugates
$\mathsf H_{\lambda V,y}^{(\alpha)}$ to $\mathsf H_{\lambda V,y}^{(\epsilon\alpha)}$.
Absorb $\lambda$ into $V$, leaving $D$ unchanged. By the unitary equivalence
above we may replace $\alpha$ by $\epsilon\alpha$. For $k=0$, $V\in X_{\mathrm{RI}}$
by hypothesis. For $k\ge1$, $V\in C^1\subset X_{\mathrm{RI}}$.

Suppose $\varnothing\ne I\subset\Sigma_{\alpha,V}$ is an open interval.
By Proposition~\ref{prop:interior-reflectionless} and
Lemma~\ref{lem:weyl-phase-regularity},
$F_y=\partial_y^kM_y\in\mathcal O(\Omega_I)$ for every $y\in\T$,
and $\{\Delta_h F_x:0<|h|\le1\}$ is locally bounded on $\Omega_I$.

Put $g=V^{(k)}$ and take $h,h'\to0$ in the prescribed sense.
Since $x+n\alpha\notin D$ for $n\ge1$, we may set
\[
 D_h=\diag(\Delta_hg(x+n\alpha))_{n\ge1},\qquad
 D_0=\diag\left(\lim_{h\to0}\Delta_hg(x+n\alpha)\right)_{n\ge1}.
\]
Both operators have norm at most $\Lip(g)$. For each $v\in\ell^2(\Z_+)$,
dominated convergence with majorant $4\Lip(g)^2|v(n)|^2$ for the
squared moduli of the entries of $(D_h-D_0)v$ gives $D_hv\to D_0v$.

For $\eta=\Im z>0$ write $H=H_{x,+}$, $H_h=H_{x+h,+}$ with resolvents
$R,R_h$ and phase derivatives $H^{(q)},H_h^{(q)}$.
For $v\in\ell^2(\Z_+)$,
\begin{gather*}
 \|R_h-R\|\le\eta^{-2}\|H_h-H\|\le\eta^{-2}\Lip(V)|h|,\\
 \|(R_hD_hR-RD_0R)v\|
 \le\|R_h-R\|\Lip(g)\|Rv\|+\eta^{-1}\|(D_h-D_0)Rv\|\to0 .
\end{gather*}
For $k=0$ this proves $\Delta_hR=-R_hD_hR\xrightarrow{\rm strong}-RD_0R$.
For $k\ge1$ only $-RH^{(k)}R$ in $\partial_x^kR$ involves $H^{(k)}$, with
\[
 \Delta_h(-RH^{(k)}R)
 =-R_hH_h^{(k)}(\Delta_hR)-R_hD_hR-(\Delta_hR)H^{(k)}R .
\]
All other products in $\partial_x^k R$ have
$\max_i q_i\le k-s+1\le k-1$. By the $C^k$ regularity of $H$ and $R$
in operator norm proved above, the difference quotients of these
products converge in norm. So do both terms containing $\Delta_hR$,
since $H_h^{(k)}\to H^{(k)}$ in norm.
The term $-R_hD_hR$ converges strongly. Thus $\Delta_h\partial_x^k R$
converges strongly for every $\Im z>0$. Taking the matrix element at $e_1$
gives pointwise convergence of $\Delta_hF_x(z)$ there.

By Lemma~\ref{lem:weyl-normal-family}\textup{(ii)} and uniqueness,
$\Delta_hF_x$ has a locally uniform limit on $\Omega_I$.
For fixed $Y\ge1$, by~\eqref{eq:weyl-continuation},
\[
 \Delta_h F_x(-iY)=\Delta_hg(x)-\Delta_h\partial_x^km_{x,-}(-iY).
\]
The left side converges, so by Lemma~\ref{lem:weyl-phase-regularity},
\[
 \limsup_{h,h'\to0}|\Delta_hg(x)-\Delta_{h'}g(x)|\le 2CY^{-2}.
\]
Letting $Y\to\infty$, we obtain the Cauchy criterion for
$\Delta_hg(x)$ as $h\to0$, contrary to $x\in D$.
\end{proof}

{
\begin{proof}[{ Proof of Theorem~\ref{thmC}}]
Let $D$ be the finite nonempty set where $V^{(k)}$ is not differentiable.
For irrational $\alpha$ and $x\in D$, the orbit $(x+n\alpha)_{n\ge0}$
has distinct points and hence visits $D$ only finitely often.
Theorem~\ref{thm:orbit-criterion} applies at its last visit to $D$.

If all one-sided derivatives agreed at every knot, the Taylor polynomials
of adjacent pieces there would coincide. The spline would then be a single
periodic polynomial, hence a constant. For a nonconstant
spline let $r=\min\{j\ge1: V^{(j)}(x-)\ne V^{(j)}(x+)\text{ at some knot }x\}$.
Then $V\in C^{r-1,1}$ and for $k=r-1$ the exceptional points are the
jumps of $V^{(r)}$. For $r=1$ the piecewise derivative is Riemann integrable.
\end{proof}\par}

\smallskip\noindent\emph{Perturbations by periodic Bernoulli polynomials.}

An orbit may visit a countable exceptional set infinitely often.
We perturb the potential to create a new exceptional point so that,
for each irrational frequency, at least one half-orbit from it
avoids the original set.

With $\{x\}=x-\lfloor x\rfloor$ we define the Bernoulli polynomials $B_m$
and the periodic functions $b_r$, $r\in\N_0$, by
\[
 B_0=1,\qquad B_m'=mB_{m-1},\quad \int_0^1 B_m(t)\,dt=0\quad(m\ge1),
 \qquad b_r(x)=B_{r+2}(\{x\}).
\]
We write $\partial_+,\partial_-$ for right and left derivatives, respectively.

\begin{corollary}\label{coro1b}
Let $r\in\N_0$ and $V_0\in C^{r,1}(\T,\R)$, with $V_0\in X_{\mathrm{RI}}$ if $r=0$.
Let $D$ be the set of points where $V_0^{(r)}$ is not differentiable.
If $D$ is at most countable, there is an at most countable $S=S(D)\subset\T$ such that
\[
 V_{\varepsilon,\tau}:=V_0+\varepsilon b_r(\,\cdot-\tau)\in\mathcal T
 \qquad(\tau\in\T\setminus S,\ \varepsilon\in\R\setminus\{0\}).
\]
\end{corollary}

\begin{proof}
We take
\[
 S=D\cup\bigcup_{\substack{d_1,d_2\in D\\m,n\in\Z\setminus\{0\},\ m\ne n}}
 \{\tau\in\T:(m-n)\tau=md_1-nd_2\}.
\]
Each equation has $|m-n|$ solutions, so $S$ is at most countable.
Since $m(\tau+n\alpha)-n(\tau+m\alpha)=(m-n)\tau$,
\[
 \tau\notin S,\quad\alpha\notin\Q
 \quad\Longrightarrow\quad
 \#\{n\in\Z\setminus\{0\}:\tau+n\alpha\in D\cup\{\tau\}\}\le1 .
\]
Thus $(\tau+\sigma\N\alpha)\cap(D\cup\{\tau\})=\varnothing$ for some $\sigma=\pm1$.
For $0\le j\le r$ put $m=r+2-j\ge2$. Then
\[
 B_{r+2}^{(j)}=\frac{(r+2)!}{m!}B_m,\qquad
 B_m(1)-B_m(0)=m\int_0^1 B_{m-1}(t)\,dt=0 .
\]
Hence $b_r\in C^{r,1}$ and $b_r^{(r)}=(r+2)!B_2(\{\cdot\})/2$.
Since $\tau\notin D$ and $B_1(t)=t-1/2$,
\[
 (\partial_+-\partial_-)V_{\varepsilon,\tau}^{(r)}(\tau)
 =(r+2)!\varepsilon\big(B_1(0)-B_1(1)\big)=-(r+2)!\varepsilon .
\]
For $r=0$, $V_0'+2\varepsilon B_1(\{\cdot-\tau\})$ has a
Riemann-integrable representative. Since
\[
 \tau\in\{y:V_{\varepsilon,\tau}^{(r)}\text{ is not differentiable at }y\}
 \subset D\cup\{\tau\},
\]
Theorem~\ref{thm:orbit-criterion} applies for every irrational $\alpha$.
\end{proof}

\begin{remark*}
For $r\in\N_0$, distinct $\tau_j\in\Q/\Z$ and $0\ne a\in\ell^1(\N,\R)$, let
$V_a=\sum_j a_j b_r(\cdot-\tau_j)\in C^{r,1}$.
Dominated convergence permits both one-sided limits even at
accumulation points, since
\[
 |a_j\Delta_h b_r^{(r)}(y-\tau_j)|\le |a_j|\Lip(b_r^{(r)}),\qquad
 \sum_j|a_j|\Lip(b_r^{(r)})<\infty .
\]
Thus
\[
 (\partial_+-\partial_-)V_a^{(r)}(y)=-(r+2)!\sum_j a_j\mathbf1_{\{\tau_j\}}(y).
\]
For $r=0$, $V_a'=2\sum_j a_j B_1(\{\cdot-\tau_j\})$ a.e., a uniformly
convergent sum of Riemann-integrable functions.
For $V_0\in C^{r+1}$ choose $j$ with $a_j\ne0$. The jump persists
at $\tau_j$ and $(V_0+V_a)^{(r)}$ is differentiable off $\Q/\Z$.
Since $(\tau_j+\N\alpha)\cap(\Q/\Z)=\varnothing$ for $\alpha\notin\Q$,
Theorem~\ref{thm:orbit-criterion} implies $V_0+V_a\in\mathcal T$.
\end{remark*}

\Needspace{5.6\baselineskip}
\subsection{Trigonometric perturbations and reflectionless intervals}\label{secDensity}

{\editcolor To prove Theorem~\ref{thmB}, we must treat all irrational
frequencies and nonzero couplings simultaneously. For a given interval, we
choose three real Fourier modes at each triple $(V,\alpha,\lambda)$ for
which the operators are reflectionless on that interval at every phase. With
the remaining coefficients fixed, this condition determines the three
selected coefficients locally as a Lipschitz function on a subset of the
$(\alpha,\lambda)$-plane. Its image has three-dimensional measure zero.}

\begin{proposition}\label{prop:exclude-reflectionless}
Let $\mathcal X$ be $X$ or a space in Theorem~\ref{thmB}.
There is a prevalent dense $G_\delta$ set $\mathcal G\subset\mathcal X$
such that $\mathsf H_{\lambda V,y}$ has no nonempty open reflectionless
interval for any $V\in\mathcal G$, $\alpha\notin\Q$, $0\ne\lambda\in\R$, $y\in\T$.
\end{proposition}

Fix a nonempty bounded open interval $I$. Suppose that $V\in X$,
$\alpha\notin\Q$, $\lambda\ne0$, and $\mathsf H_{\lambda V,y}$
is reflectionless on $I$ for every $y\in\T$.
{We choose three Fourier modes so that no nonzero linear combination
gives a first variation of the Weyl function that extends through $I$
at every phase. If the local Lipschitz bound failed, we could find
pairs for which the change in $(\alpha,\lambda)$ is negligible compared
with the change in the three coefficients. Normalizing the differences
of the Weyl functions would then give precisely such a variation.}

We work modulo $1$, writing $\alpha\notin\Q$ for $\alpha\in\T\setminus(\Q/\Z)$.
For $V\in C(\T,\R)$ and $p=(\alpha,\lambda),p'=(\alpha',\lambda')\in\T\times\R$,
set $b=(V,p)$ and $|p-p'|=d_\T(\alpha,\alpha')+|\lambda-\lambda'|$.
Write $H_{b,y,\pm}$, $R_{b,y,\pm}$ and $M_{b,y}$ for the operators,
resolvents and function~\eqref{eq:weyl-continuation} at $(\alpha,\lambda V)$.
For $z\notin\R$ and $W\in C(\T,\R)$ put
$\eta=|\Im z|$, $D_{\alpha,W,y,\pm}=\diag(W(y+n\alpha))_{\pm n\ge1}$ and
\[
 Q_{b,\pm}(W;y,z)=
 \langle e_{\pm1},R_{b,y,\pm}(z)D_{\alpha,W,y,\pm}R_{b,y,\pm}(z)e_{\pm1}\rangle.
\]
For $u\in\R$ write $R=R_{b,y,\pm}(z)$, $R_u=R_{(V+uW,p),y,\pm}(z)$
and $D=D_{\alpha,W,y,\pm}$. Since $\|D\|\le\|W\|_\infty$ and
$\|R_u\|,\|R\|\le\eta^{-1}$, the resolvent identity
$R_u-R=-u\lambda R_uDR$ gives $R_u\to R$ and
$(R_u-R)/u\to-\lambda RDR$ in operator norm as $u\to0$.
Taking the endpoint matrix elements in~\eqref{eq:weyl-continuation},
\[
 G_{b,W,y}(z)=\left.\frac{d}{du}M_{(V+uW,p),y}(z)\right|_{u=0}=
 \begin{cases}
  -\lambda Q_{b,+}(W;y,z),&\operatorname{Im}z>0,\\
  \lambda W(y)+\lambda Q_{b,-}(W;y,z),&\operatorname{Im}z<0 .
 \end{cases}
\]
Thus $|G_{b,W,y}(z)|\le|\lambda|\|W\|_\infty(1+\eta^{-2})$.
We identify functions with their holomorphic extensions when these exist and set
\begin{gather*}
 \mathcal B_I=\{b\in X\times(\T\times\R):M_{b,y}\in\mathcal O(\Omega_I)\ \forall y\in\T\},\\
 K_b=\{W\in C(\T,\R):G_{b,W,y}\in\mathcal O(\Omega_I)\ \forall y\in\T\}.
\end{gather*}
For this fixed $I$, $K_b$ is defined for every
$b=(V,p)\in C(\T,\R)\times(\T\times\R)$, whether or not $b\in\mathcal B_I$.

\begin{lemma}\label{lem:lin-codim}
\begin{enumerate}[\upshape (a)]
\item\label{lincodima} The set $\mathcal B_I$ is closed in $X\times(\T\times\R)$.
If $b_j\to b$ in this space, $W_j\in K_{b_j}$ and $\|W_j-W\|_\infty\to0$,
then $W\in K_b$.
\item\label{lincodimb} For $b=(V,(\alpha,\lambda))$ with $V\in C(\T,\R)$,
$\alpha\notin\Q$ and $\lambda\ne0$, the real subspace $K_b$ has infinite codimension
in $C(\T,\R)$.
Some $\phi_1,\phi_2,\phi_3\in\{1\}\cup\{\cos(2\pi ny),\sin(2\pi ny):n\ge1\}$
span a space $F$ with $\dim F=3$ and $F\cap K_b=\{0\}$.
\end{enumerate}
\end{lemma}

\begin{proof}
For \textup{(\ref{lincodima})} fix $y$, a sign and $z\notin\R$.
For $b_j=(V_j,(\alpha_j,\lambda_j))\to b=(V,(\alpha,\lambda))$ and
$W_j\to W$ uniformly, put $D_j=D_{\alpha_j,W_j,y,\pm}$,
$D=D_{\alpha,W,y,\pm}$ and use analogous subscripts for $H,R$.
For $v\in\ell^2(\Z_\pm)$,
\[
 \|(D_j-D)v\|^2=\sum_{\pm n\ge1}
 |W_j(y+n\alpha_j)-W(y+n\alpha)|^2|v(n)|^2\to0
\]
by dominated convergence with majorant $4(\sup_j\|W_j\|_\infty)^2|v(n)|^2$.
Replacing $W_j$ by $\lambda_jV_j$ proves $H_j\to H$ strongly. Hence
\begin{gather*}
 \|(R_j-R)v\|\le\eta^{-1}\|(H_j-H)Rv\|\to0,\\
 R_jD_jR_j-RDR=R_jD_j(R_j-R)+R_j(D_j-D)R+(R_j-R)DR
 \xrightarrow{\rm strong}0
\end{gather*}
since $\|R_j\|\le\eta^{-1}$ and $\sup_j\|D_j\|<\infty$. Taking endpoint matrix elements,
\[
 (M_{b_j,y}(z),G_{b_j,W_j,y}(z))\to(M_{b,y}(z),G_{b,W,y}(z)).
\]
For each disk $\overline B\subset\Omega_I$ and $z\in B\setminus\R$,
$|M_{b_j,y}(z)|+|G_{b_j,W_j,y}(z)|\le C_B(1+\eta^{-2})$.
For each $y$, Lemma~\ref{lem:weyl-normal-family} gives
$M_{b,y}\in\mathcal O(\Omega_I)$ if $b_j\in\mathcal B_I$ and
$G_{b,W,y}\in\mathcal O(\Omega_I)$ if $W_j\in K_{b_j}$.

For~\textup{(\ref{lincodimb})} observe that only the lower half-plane
formula for $G_{b,W,y}$ contains the term $\lambda W(y)$.
Fix $m\in\N$, distinct $\tau_1,\dots,\tau_m\in\Q/\Z$ and put
$P_{s,N}(y)=\cos^{2N}(\pi(y-\tau_s))$ for $1\le s\le m$ and $N\in\N$.
Suppose these polynomials are dependent modulo $K_b$ for infinitely
many $N$. Dividing by a largest coefficient in modulus, pass to
a subsequence with its index $r$ fixed, so
\[
 W_N=\sum_{s=1}^m c_{s,N}P_{s,N}\in K_b,\qquad
 c_{r,N}=\max_s|c_{s,N}|=1 .
\]
Since $\tau_r+n\alpha\notin\Q/\Z$ for $n\ne0$,
\begin{gather*}
 P_{s,N}(\tau_r+n\alpha)\to\mathbf1_{\{r\}}(s)\mathbf1_{\{0\}}(n),
 \qquad W_N(\tau_r+n\alpha)\to\mathbf1_{\{0\}}(n),\\
 \|W_N\|_\infty\le m,\qquad
 \|D_{\alpha,W_N,\tau_r,\pm}v\|^2
 =\sum_{\pm n\ge1}|W_N(\tau_r+n\alpha)|^2|v(n)|^2\to0
\end{gather*}
for every $v\in\ell^2(\Z_\pm)$ by dominated convergence.
Thus only site zero survives. For $z\notin\R$,
\[
 \begin{gathered}
 Q_{b,\pm}(W_N;\tau_r,z)\to0,\qquad
 |G_{b,W_N,\tau_r}(z)|\le|\lambda|m(1+\eta^{-2}),\\
 G_{b,W_N,\tau_r}(z)\to
 \begin{cases}0,&\Im z>0,\\ \lambda,&\Im z<0.\end{cases}
 \end{gathered}
\]
Since $W_N\in K_b$, Lemma~\ref{lem:weyl-normal-family} forces
the limit to vanish throughout $\Omega_I$, contrary to $\lambda\ne0$.

Thus for each $m$ the classes of $P_{1,N},\ldots,P_{m,N}$ modulo
$K_b$ are independent for all sufficiently large $N$, so $K_b$ has
infinite codimension. Take $m=3$ and fix such an $N$.
Each $P_{s,N}$ is a real trigonometric polynomial of degree
$N$, so the three independent classes modulo $K_b$ lie in the real span
of the classes of $1$, $\cos(2\pi n y)$ and $\sin(2\pi n y)$,
$1\le n\le N$. Three of these generators therefore have independent classes.
\end{proof}

\begin{lemma}\label{lem:slice-lipschitz}
Let $F$ have a basis $(\phi_i)_{i=1}^3$ of real trigonometric
polynomials. For $V_0\in X$ and $t\in\R^3$ put
\[
 V_t=V_0+\sum_{i=1}^3(t)_i\phi_i,\qquad
 \mathcal A=\{(t,p)\in\R^3\times(\T\times\R):(V_t,p)\in\mathcal B_I\}.
\]
Fix $(t_*,p_*)\in\mathcal A$ and set $b_*=(V_{t_*},p_*)$.
If $F\cap K_{b_*}=\{0\}$, there exist $\delta,C>0$ such that in local coordinates
\[
 (t,p),(t',p')\in\mathcal A\cap B((t_*,p_*),\delta)
 \quad\Longrightarrow\quad |t-t'|\le C|p-p'|.
\]
\end{lemma}

\begin{proof}
Otherwise take $(t_j,p_j),(t'_j,p'_j)\in\mathcal A\cap B((t_*,p_*),1/j)$
with $s_j=|t_j-t'_j|>j|p_j-p'_j|$. Passing to a subsequence, we have
$(t_j-t'_j)/s_j\to u$ with $|u|=1$. Thus
\[
 W_j=(V_{t_j}-V_{t'_j})/s_j\longrightarrow W=\sum_i (u)_i\phi_i\ne0
 \quad\text{uniformly}.
\]
It remains to show that $W\in K_{b_*}$, contradicting
$F\cap K_{b_*}=\{0\}$.
Write $p_j=(\alpha_j,\lambda_j)$, $b_j=(V_{t_j},p_j)$ and similarly for
$p'_j,b'_j$. For $y\in\T$, $n\in\Z$, put $x_{j,n}=y+n\alpha_j$ and
$x'_{j,n}=y+n\alpha'_j$. Separating the potential and parameter changes,
\begin{gather*}
 \lambda_j V_{t_j}(x_{j,n})-\lambda'_j V_{t'_j}(x'_{j,n})
 =s_j\lambda_jW_j(x_{j,n})+d_{j,n},\\
 d_{j,n}=(\lambda_j-\lambda'_j)V_{t'_j}(x_{j,n})
   +\lambda'_j\big(V_{t'_j}(x_{j,n})-V_{t'_j}(x'_{j,n})\big).
\end{gather*}
Since $\|V_{t'_j}\|_X+|\lambda'_j|\le C$,
\[
 |d_{j,n}|\le C\big(|\lambda_j-\lambda'_j|
           +|n|d_\T(\alpha_j,\alpha'_j)\big)
 \le C(1+|n|)|p_j-p'_j|.
\]

To control the factor $|n|$, fix a sign and $z\notin\R$ and write
$H_j,H'_j,R_j,R'_j$ accordingly. By the resolvent identity we need
$\diag(d_{j,n}/s_j)$ only on $v=R'_je_{\pm1}$.
Set $X_N=\diag(a_n)$ on $\ell^2(\Z_\pm)$, with $a_n=\min(|n|,N)$,
$N\ge1$. Write $[A,B]=AB-BA$. Since $X_N$ commutes with the potential,
for $f\in\ell^2(\Z_\pm)$ extended by $f(0)=0$ we have
\[
 ([X_N,H'_j]f)(n)
 =\sum_{\sigma=\pm1}(a_n-a_{n+\sigma})f(n+\sigma),\qquad
 \|[X_N,H'_j]\|\le2 .
\]
Using $X_Ne_{\pm1}=e_{\pm1}$ and $(H'_j-z)v=e_{\pm1}$,
\begin{gather*}
 (H'_j-z)X_Nv=e_{\pm1}-[X_N,H'_j]v,\qquad
 X_Nv=v-R'_j[X_N,H'_j]v,\\
 \|(|n|v(n))_{\pm n\ge1}\|_2
 =\lim_{N\to\infty}\|X_Nv\|\le\eta^{-1}+2\eta^{-2}
\end{gather*}
by monotone convergence. Since $1+|n|\le2|n|$ on $\Z_\pm$, for every $z\notin\R$ we have
\[
 \begin{aligned}
 s_j^{-1}\|R_j\diag(d_{j,n})v\|
 &\le C\eta^{-1}\frac{|p_j-p'_j|}{s_j}
       \|(|n|v(n))_{\pm n\ge1}\|_2\\
 &\le \frac{C'}{j}(\eta^{-2}+\eta^{-3})
 \end{aligned}
\]
since $|p_j-p'_j|/s_j<1/j$. This bound tends to zero for each fixed $z\notin\R$.

Let $\lambda_*$ be the second coordinate of $p_*$. Write
$D_j=D_{\alpha_j,W_j,y,\pm}$ and use a subscript $*$ for the operators
at $b_*,W$. By the resolvent identity,
\[
 \frac{(R_j-R'_j)e_{\pm1}}{s_j}
 =-\lambda_j R_jD_jR'_je_{\pm1}+o_{\ell^2}(1)
 \longrightarrow -\lambda_*R_*D_*R_*e_{\pm1}.
\]
Indeed, for fixed $y$ and $z\notin\R$, the uniformly bounded diagonal
operators $D_j-D_*$, $H_j-H_*$ and $H'_j-H_*$ converge entrywise to zero,
hence strongly by dominated convergence. The resolvent identity gives
$R_j,R'_j\to R_*$ strongly. Since both resolvents have norm at most
$\eta^{-1}$ and $\sup_j\|D_j\|<\infty$, replacing the factors from right
to left gives $R_jD_jR'_j\to R_*D_*R_*$ strongly.
For $\Im z<0$ the resolvent enters~\eqref{eq:weyl-continuation}
with a minus sign, and site zero contributes
\[
 \frac{\lambda_jV_{t_j}(y)-\lambda'_jV_{t'_j}(y)}{s_j}
 =\lambda_jW_j(y)+d_{j,0}/s_j\longrightarrow\lambda_*W(y).
\]
For either sign the main term $-\lambda_jR_jD_jR'_je_{\pm1}$ has norm
at most $|\lambda_j|\|W_j\|_\infty\eta^{-2}$, and $|d_{j,0}|/s_j\le C/j$.
Combining these bounds with the remainder estimate and using
$\eta^{-2}\le1+\eta^{-3}$, we obtain
\[
 \frac{M_{b_j,y}-M_{b'_j,y}}{s_j}\to G_{b_*,W,y}\quad(z\notin\R),\qquad
 \frac{|M_{b_j,y}-M_{b'_j,y}|}{s_j}\le C(1+\eta^{-3}).
\]
Since $b_j,b'_j\in\mathcal B_I$, we have
$(M_{b_j,y}-M_{b'_j,y})/s_j\in\mathcal O(\Omega_I)$.
Lemma~\ref{lem:weyl-normal-family} gives $G_{b_*,W,y}\in\mathcal O(\Omega_I)$
for every $y\in\T$. Thus $0\ne W\in F\cap K_{b_*}=\{0\}$, a contradiction.
\end{proof}

\begin{proof}[Proof of Proposition~\ref{prop:exclude-reflectionless}]
Each $\mathcal X$ embeds continuously in $X$, using Cauchy's estimate
$\Lip(V)\le\|V'\|_\infty\le2\|V\|_h/h$ for $V\in A_h$.
For $X_{\mathrm{RI}}\ni V_j\to V$ in $X$, pass to a subsequence with
$\Lip(V_{j+1}-V_j)\le2^{-j}$. For Riemann-integrable representatives
$v_j$ of $V_j'$ the truncations $g_j=\max(-2^{-j},\min(2^{-j},v_{j+1}-v_j))$
are Riemann integrable and satisfy $|g_j|\le2^{-j}$ everywhere.
Thus $v_1+\sum_jg_j$ converges uniformly to a Riemann-integrable
function. Since $g_j=v_{j+1}-v_j$ a.e., we have
$v_1+\sum_{j<N}g_j=V_N'$ in $L^\infty$. As
$\|V_N'-V'\|_{L^\infty}\le\Lip(V_N-V)\to0$, the sum represents $V'$.
Hence $X_{\mathrm{RI}}$ is closed in $X$
and every $\mathcal X$ is Baire.

For $\alpha\notin\Q$ and $\lambda\ne0$, the recursion for $M_y$
following~\eqref{eq:weyl-continuation}, applied to $\lambda V$,
propagates reflectionlessness on $I$ from $y$ to the forward orbit
$y+\N\alpha$. This orbit is dense in $\T$, so reflectionlessness
extends to all phases by closedness~\cite[Proposition~4.1(d)]{RemlingAC}.

Include rational frequencies to keep the parameter sets compact.
For rational endpoints of $I$, $N\in\N$ and $F$ spanned by three
distinct modes $\phi_i$ from Lemma~\ref{lem:lin-codim}, put
\begin{gather*}
 P_N=\T\times([-N,-1/N]\cup[1/N,N]),\qquad Y=\mathcal X\times P_N,\\
 U=\{b\in Y:F\cap K_b=\{0\}\},\qquad S=S(I,N,F)=\mathcal B_I\cap U .
\end{gather*}
Let $b_j\in Y\setminus U$ tend to $b\in Y$. Choose $W_j\in F\cap K_{b_j}$,
$\|W_j\|_\infty=1$. By compactness of the unit sphere in $F$ and
Lemma~\ref{lem:lin-codim}\textup{(\ref{lincodima})}, along a subsequence
\[
 \|W_j-W\|_\infty\to0,\qquad \|W\|_\infty=1,\qquad W\in F\cap K_b .
\]
Thus $b\notin U$ and $U$ is open.

Every open set in the metrizable space $Y$ is a countable union
of closed sets. Since $\mathcal B_I\cap Y$ is closed by
Lemma~\ref{lem:lin-codim}\textup{(\ref{lincodima})}, we can write
$S=\bigcup_{j\ge1}S_j$ with each $S_j$ closed in $Y$.
For $\pi(V,p)=V$, compactness of $P_N$ makes each $\pi S_j$ closed
in $\mathcal X$. Hence $\pi S=\bigcup_j\pi S_j$ is Borel.

For $V_0\in\mathcal X$ set $V_t=V_0+\sum_i (t)_i\phi_i$ and
$A_S=\{(t,p)\in\R^3\times P_N:(V_t,p)\in S\}$.
Let $\mathcal A$ be as in Lemma~\ref{lem:slice-lipschitz} for this
$V_0$ and the same basis of $F$. Since $S=\mathcal B_I\cap U$,
we have $A_S\subset\mathcal A$ and $F\cap K_{(V_t,p)}=\{0\}$
at every $(t,p)\in A_S$. Near each such point the lemma bounds
$|t-t'|$ by a constant times $|p-p'|$, so equal parameters $p=p'$
give $t=t'$. Thus near each point of $A_S$, in local coordinates,
$t$ is a Lipschitz function of $p$ on a subset of $\R^2$.
Its image in $\R^3$ has Hausdorff dimension at most two
by~\cite[Corollary~2.4(a)]{Falconer}.
Since $\R^3\times P_N$ is second countable, countably many such
neighborhoods cover $A_S$. Hence
\[
 \mes_3\{t:V_t\in\pi S\}
 =\mes_3\{t:\exists p\in P_N,\ (t,p)\in A_S\}=0 .
\]

If $V_0\in\Int(\pi S)$, continuity of $t\mapsto V_t$ would make
this null set contain a neighborhood of $0$.
Thus $\Int(\pi S)=\varnothing$ and each closed $\pi S_j$ is nowhere
dense. The choices of $I,N,F$ are countable, so by Baire's theorem
\[
 \mathcal G=\mathcal X\setminus\bigcup_{I,N,F}\pi S(I,N,F)
 =\bigcap_{I,N,F,j}(\mathcal X\setminus\pi S_j)
\]
is a dense $G_\delta$.
For $\alpha\notin\Q$ and $\lambda\ne0$, reflectionlessness at one phase
would give $b=(V,(\alpha,\lambda))\in\mathcal B_I$ for some interval $I$
with rational endpoints. Choose $F$ with $F\cap K_b=\{0\}$ by
Lemma~\ref{lem:lin-codim}\textup{(\ref{lincodimb})} and take
$N\in\N$ with $N\ge\max\{|\lambda|,|\lambda|^{-1}\}$.
Then $b\in S(I,N,F)$, so $V\notin\mathcal G$.

For one probability measure valid for all $F$, take
$\xi_0,\xi_n,\eta_n$ ($n\ge1$) independent uniform on $[-1,1]$ and set
\[
 W(x)=\xi_0+\sum_{n=1}^{\infty}e^{-n^2}
 \bigl(\xi_n\cos(2\pi n x)+\eta_n\sin(2\pi n x)\bigr).
\]
For a Fourier mode $\phi$ of frequency $n\ge1$,
\[
 \|\phi\|_h\le e^{2\pi nh},\qquad
 \|\phi^{(r)}\|_\infty\le(2\pi n)^r,\qquad
 \sum_{n\ge1}e^{-n^2}\big(e^{2\pi nh}+(2\pi n)^r\big)<\infty .
\]
Uniform convergence in each defining seminorm makes the map
$(\xi_0,(\xi_n,\eta_n)_{n\ge1})\mapsto W$ continuous on $[-1,1]^\N$
with compact image. Fix $V_0\in\mathcal X$ and $S=S(I,N,F)$.
Condition on all coefficients of $W$ except those of the three modes $\phi_i$ spanning $F$.
The three remaining coefficients are independent and uniform on
nondegenerate intervals. Adding the sum of the fixed terms to $V_0$
gives a base point in $\mathcal X$, so the corresponding section of
the Borel event $V_0+W\in\pi S$ has Lebesgue measure zero in $\R^3$
by the preceding argument. By Fubini, $\Pr(V_0+W\in\pi S)=0$, and hence
\[
 \Pr(V_0+W\notin\mathcal G)
 \le\sum_{I,N,F}\Pr(V_0+W\in\pi S(I,N,F))=0 .\qedhere
\]
\end{proof}

\begin{proof}[Proof of Theorem~\ref{thmB}]
For each $\mathcal X$ in Theorem~\ref{thmB}, take $\mathcal G$ from
Proposition~\ref{prop:exclude-reflectionless}. If $V\in\mathcal G$,
$\alpha\notin\Q$ and $\lambda\ne0$, then $\lambda V\in X_{\mathrm{RI}}$.
There is no nonempty open interval on which all the operators
$\mathsf H_{\lambda V,y}$, $y\in\T$, are reflectionless. By
Proposition~\ref{prop:interior-reflectionless}, $\Sigma_{\alpha,\lambda V}$
is Cantor. Hence $\mathcal G\subset\mathcal T\cap\mathcal X$.
\end{proof}

For $\mathcal X=X$, take $\mathcal G$ from
Proposition~\ref{prop:exclude-reflectionless}. If $V\in\mathcal G$,
$\alpha\notin\Q$ and $\lambda\ne0$, then every nonempty open interval $I$
satisfies
\[
 \mes\{E\in I:L_{\alpha,\lambda V}(E)>0\}>0 .
\]
Otherwise $L_{\alpha,\lambda V}=0$ a.e.\ on $I$. Applied to $\lambda V$,
Kotani's identities~\cite[Lemma~5.18]{TeschlJacobi} and the equation at site zero
give $m_{y,+}(E+i0)+\overline{m_{y,-}(E+i0)}=\lambda V(y)-E$
for a.e.\ $(y,E)\in\T\times I$. By Fubini, $\mathsf H_{\lambda V,y}$
is then reflectionless on $I$ for a.e.\ $y$, contradicting
Proposition~\ref{prop:exclude-reflectionless}.

\appendix

\Needspace{5.6\baselineskip}
\section{Proofs of the estimates for matrix products}\label{app1}

\begin{proof}[Proof of Proposition~\ref{prop1}]
{In singular coordinates, normalization by the $(1,1)$ entry keeps
every partial product close to $\diag(1,0)$ uniformly in its length.}

Choose local lifts $u_i=u(B_i)$ and $v_i=s(B_i)-\pi/2$ with
$B_i=R_{u_i}D_{\ell_i}R_{-v_i}$. Put $t_i=\ell_i^{-2}$ and, for $1\le i<N$,
\[
 R_{u_i-v_{i+1}}=\begin{pmatrix}a_i&-b_i\\b_i&a_i\end{pmatrix},
 \qquad |a_i|=|\sin(s(B_{i+1})-u_i)|\ge\delta.
\]
In part~\textup{(i)} write $\|\cdot\|_*=\|\cdot\|_{1,k_E}$.
For $H=C(1+M)^{12}\delta^{-8}$ with $C$ sufficiently large,
\[
 \max\{\|a_i^{-1}\|_*,\|a_i\|_*,\|b_i\|_*\}\le H/2,\qquad
 \Lambda_i^2\|t_i\|_*\le H/2
\]
for all relevant indices. For either value of $k_E$, the chain rule for
$\partial_x^r\partial_E^s$ with $0\le r\le1$ and $0\le s\le k_E$
uses derivatives of order at most $1+k_E\le3$.
Derivatives through order three of $1/t$ at $a_i$ are bounded by
$6\delta^{-4}$ and those of $e^{-2t}$ at $\log\ell_i$ by $8\ell_i^{-2}$.
Thus $\|a_i\|_*,\|b_i\|_*,\Lambda_i^2\|t_i\|_*\le C(1+M)^3$
and $\|a_i^{-1}\|_*\le C\delta^{-4}(1+M)^9$.

For $P_n=R_{-u_n}B_n\cdots B_1R_{v_1}$, $1\le n\le N$, put
$G_n=P_n/(P_n)_{11}$ when defined. With
$z_n=(G_n)_{12}$, $w_n=(G_n)_{21}$ and $d_n=\det G_n$,
\[
 G_n=\begin{pmatrix}1&z_n\\w_n&w_nz_n+d_n\end{pmatrix},\qquad
 (w_1,z_1,d_1)=(0,0,t_1).
\]
For $2\le n\le N$ and $(a,b)=(a_{n-1},b_{n-1})$,
\[
 \frac{P_n}{\ell_n(P_{n-1})_{11}}=
 \begin{pmatrix}a&-b\\t_nb&t_na\end{pmatrix}G_{n-1}.
\]
Set $h_n=a-bw_{n-1}$. The first row on the right is
$(h_n,h_n z_{n-1}-bd_{n-1})$, and the determinant is $t_nd_{n-1}$.
Thus $(P_n)_{11}=\ell_n(P_{n-1})_{11}h_n$ and, if $h_n\ne0$,
\begin{equation}\label{eq18}
 w_n=t_n\frac{b+aw_{n-1}}{h_n},\quad
 z_n=z_{n-1}-\frac{bd_{n-1}}{h_n},\quad
 d_n=\frac{t_n d_{n-1}}{h_n^2}.
\end{equation}
For $h_2\cdots h_n\ne0$,
\[
 B_n\cdots B_1=\Bigl(\prod_{i=1}^n\ell_i\Bigr)
 \Bigl(\prod_{j=2}^nh_j\Bigr)R_{u_n}G_n R_{-v_1}.
\]

Starting at $w_1=0$, suppose $\|w\|_*\le H^3\Lambda^{-2}$ for $w=w_{n-1}$.
Since $H\ge2$ and $4H^5\Lambda^{-2}\le10^{-3}$,
$\|a^{-1}bw\|_*\le H^5\Lambda^{-2}/4<1/2$.
Hence $|h_n|=|a|\,|1-a^{-1}bw|\ge\delta/2$ and $G_n$ is defined.
The geometric series gives $\|(1-a^{-1}bw)^{-1}\|_*\le2$, so
$\|h_n^{-1}\|_*\le H$. By~\eqref{eq18},
\[
 \|w_n\|_*\le\tfrac14 H^3(1+H^3\Lambda^{-2})\Lambda_n^{-2}
 \le H^3\Lambda_n^{-2},
\]
closing the induction. The other recursions yield
\[
 \|d_n\|_*\le H(H^3)^{n-1}\prod_{i=1}^n\Lambda_i^{-2},\qquad
 \|z_n\|_*\le\tfrac12 H^2\sum_{i=1}^{n-1}\|d_i\|_* .
\]

Retain $\Lambda_j^{-2}$ in $d_n$, bounding the rest by $\Lambda^{-2}$.
For $z_n$ take $j=1$ and sum with ratio $H^3\Lambda^{-2}<1/2$. Thus
\begin{equation}\label{eq19}
\begin{gathered}
 \|w_n\|_*\le H^3\Lambda_n^{-2},\qquad
 \|z_n\|_*\le H^3\Lambda_1^{-2},\\
 \|d_n\|_*\le H\Lambda_j^{-2}(H^3\Lambda^{-2})^{n-1}
 \qquad(1\le j\le n).
\end{gathered}
\end{equation}
Since $\|G_ne_1\|\ge1$ and $|h_j|\ge\delta/2$, the factorization
proves~\eqref{eq15} for $B_n\cdots B_1$, $1\le n\le N$. Put $P_0=\diag(1,0)$.
We have $\|G_n-P_0\|_*\le4H^3\Lambda^{-2}\le10^{-3}$.

For $Q=G_n^{\mathsf T}G_n$ or $G_nG_n^{\mathsf T}$, submultiplicativity gives
\[
 \|Q-P_0\|_*\le2\|G_n-P_0\|_*+\|G_n-P_0\|_*^2
 <1/8 .
\]
In~\eqref{eq19} take $j=1$ for $G_n^{\mathsf T}G_n$ and $j=n$ for
$G_nG_n^{\mathsf T}$. Then
\begin{gather*}
 \|(G_n^{\mathsf T}G_n)_{12}\|_*=\|z_n(1+w_n^2)+w_nd_n\|_*
 \le CH^3\Lambda_1^{-2},\\
 \|(G_nG_n^{\mathsf T})_{12}\|_*=\|w_n(1+z_n^2)+z_nd_n\|_*
 \le CH^3\Lambda_n^{-2}.
\end{gather*}
Since $\|(Q_{11}-Q_{22})-1\|_*\le2\|Q-P_0\|_*<1/4$, we have
$\|(Q_{11}-Q_{22})^{-1}\|_*\le2$ by the geometric series.
For $y=2Q_{12}/(Q_{11}-Q_{22})$ the chain rule yields
$\|\arctan y\|_*\le C\|y\|_*(1+\|y\|_*)^{k_E}\le C'\|Q_{12}\|_*$.
The first axes have angles $v_1,u_N$. Passing to perpendiculars
preserves the input angle increment, so~\eqref{eq20} reads
\[
 s(P)-s(B_1)=\vartheta(G_N^{\mathsf T}G_N),\qquad
 u(P)-u(B_N)=\vartheta(G_NG_N^{\mathsf T})\pmod\pi .
\]
The angles in $(-\pi/4,\pi/4)$ agree on overlaps, proving~\eqref{eq16}.
For fixed matrices $|a_i^{-1}|\le\delta^{-1}$ and
$|a_i|,|b_i|,\Lambda_i^2t_i\le1$. The same argument with absolute
values and $H=C\delta^{-2}$ has $4H^5\Lambda^{-2}=4C^5\Lambda^{-2}\delta^{-10}$
and angle error $O(\Lambda^{-2}\delta^{-6})$.
\end{proof}

For $X,Y\in\SL$ with $\|X\|,\|Y\|>1$ we have
\begin{equation}\label{eqA3}
 |\sin(s(Y)-u(X))|
 \le\frac{\|YX\|}{\|Y\|\|X\|}
 \le|\sin(s(Y)-u(X))|+\|X\|^{-2}+\|Y\|^{-2}.
\end{equation}

\begin{proof}[Proof of~\eqref{eqA3}]
Test $YX$ on $e(s(X)-\pi/2)$, which $X$ maps to the line $u(X)$
with expansion $\|X\|$. For the upper bound, decompose a unit vector
along this input direction and $e(s(X))$. Since $\|Xe(s(X))\|=\|X\|^{-1}$,
\[
 \frac{\|Ye(u(X))\|}{\|Y\|}
 \le \frac{\|YX\|}{\|Y\|\|X\|}
 \le \frac{\|Ye(u(X))\|}{\|Y\|}+\|X\|^{-2}.
\]
The formula for $\|Be(\theta)\|^2$ in Section~\ref{sec2}, with $B=Y$ and $\theta=u(X)$,
bounds $\|Ye(u(X))\|/\|Y\|$ between $|\sin(s(Y)-u(X))|$
and $|\sin(s(Y)-u(X))|+\|Y\|^{-2}$.
\end{proof}

\begin{proof}[Proof of Lemma~\ref{lem18}]
Take $C=4\max\{K_0,\gamma_0\}$ and put
$\Lambda_n=e^{(\gamma_0-4\varepsilon)n}$ and
$\vartheta_n=\tfrac12e^{-10\varepsilon n}$. For $1\le i<q$ the
assumptions on the blocks and their adjacent products, together
with~\eqref{eqA3}, give
\[
 e^{-10\varepsilon n}
 \le\frac{\|B_{i+1}B_i\|}{\|B_i\|\|B_{i+1}\|}
 \le|\sin(s(B_{i+1})-u(B_i))|+2\Lambda_n^{-2}.
\]
For $64\varepsilon\le\gamma_0$ and large $n$,
\begin{gather*}
 |\sin(s(B_{i+1})-u(B_i))|\ge2\vartheta_n-2\Lambda_n^{-2}\ge\vartheta_n,\\
 \Lambda_n^{-2}\vartheta_n^{-10}
 =2^{10}e^{(-2\gamma_0+108\varepsilon)n}\le2^{10}e^{-\gamma_0n/4}.
\end{gather*}
For $P=B_{i+b-1}\cdots B_i$ $(1\le i\le i+b-1\le q)$ and $n\varepsilon\ge\log 4$,
Proposition~\ref{prop1}\textup{(ii)} with $\delta=\vartheta_n$ yields
\[
 \begin{aligned}
 \log\|P\|&\ge b\log\Lambda_n+(b-1)\log(\vartheta_n/2)\\
 &\ge b(\gamma_0-4\varepsilon)n-(b-1)11\varepsilon n
 \ge(\gamma_0-15\varepsilon)bn .
 \end{aligned}
\]
The last bound also holds for $b=0$, including $q=0$, with $P=\Id$.
For a subproduct $W$ let $P$ be the product of its $b$ complete blocks.
The end pieces $F_\pm$ contain only parts of $E_\pm$ and at most two
incomplete blocks in total, so
\[
 \begin{gathered}
 W=F_+PF_-,\qquad h_W=|F_-|+|F_+|=|W|-bn\le h+2n,\\
 \|P\|\le\|F_+^{-1}\|\|W\|\|F_-^{-1}\|\le e^{K_0h_W}\|W\|,\\
 \begin{aligned}
 \log\|W\|&\ge(\gamma_0-15\varepsilon)bn-K_0h_W\\
 &=(\gamma_0-15\varepsilon)|W|-(K_0+\gamma_0-15\varepsilon)h_W\\
 &\ge(\gamma_0-20\varepsilon)|W|-C(h+n)
 \end{aligned}
 \end{gathered}
\]
since $C\ge2(K_0+\gamma_0)$.

For $1\le i\le j<l\le q$ put $U_-=B_j\cdots B_i$, $U_+=B_l\cdots B_{j+1}$.
Both products have norm greater than one. By
Proposition~\ref{prop1}\textup{(ii)},
\[
 d_\pi\bigl(s(U_+)-u(U_-)-s(B_{j+1})+u(B_j)\bigr)
 =O(\Lambda_n^{-2}\vartheta_n^{-6})=o(\vartheta_n).
\]
Hence the lower bound in~\eqref{eqA3} yields
\[
 \frac{\|U_+U_-\|}{\|U_+\|\|U_-\|}
 \ge|\sin(s(U_+)-u(U_-))|\ge\vartheta_n/2 .
\]

For $W=W_{k+1}\cdots W_1$ let $P_j$ be the part of $W_j$ in $P$,
possibly $\Id$. Counting the $h_W$ omitted one-step factors once gives
\[
 P=P_{k+1}\cdots P_1,\qquad
 \prod_{j=1}^{k+1}\|W_j\|\le e^{K_0h_W}\prod_{j=1}^{k+1}\|P_j\|.
\]
If $b=0$, then $P_j=\Id$ for every $j$, so
$\prod_j\|W_j\|\le e^{K_0h_W}\le e^{C(h+n)}\|W\|$.
For $b>0$ shift each interior cut to the start of its block in time
order, leaving block boundaries fixed.
Moving the earliest cut first preserves order, allowing ties.
Each move $X\mid DY\mapsto XD\mid Y$ has $|D|\le n$, so
\[
 \|X\|\|DY\|\le\|D^{-1}\|\|D\|\,\|XD\|\|Y\|
 \le e^{2K_0n}\|XD\|\|Y\|.
\]

Discard empty pieces, leaving $P=\widehat P_{k'+1}\cdots\widehat P_1$,
$k'\le k$. For $1\le j\le k'$, $\widehat P_{j+1}$ and $\widehat P_j\cdots\widehat P_1$
are adjacent products of complete blocks. Applying the $\vartheta_n/2$
bound at each join,
\[
 \begin{aligned}
 \prod_{i=1}^{k+1}\|W_i\|
 &\le e^{K_0h_W+2K_0kn}\prod_{i=1}^{k'+1}\|\widehat P_i\|
 \le e^{K_0h_W+2K_0kn}(2/\vartheta_n)^{k'}\|P\|\\
 &\le \exp\big(2K_0(h+2n)+k(2K_0n+\log4+10\varepsilon n)\big)\|W\|\\
 &\le \exp\big(2K_0(h+2n)+kn(2K_0+11\varepsilon)\big)\|W\|\\
 &\le e^{C(h+n)+Ckn}\|W\|,
 \end{aligned}
\]
where we used $n\varepsilon\ge\log4$ and $64\varepsilon\le\gamma_0$.
This proves~\eqref{eq66}. Taking $W=M$ gives the asserted lower bound
when $2C(h+n)\le(\gamma_0-20\varepsilon)r$.
For $0<\ell\le\gamma_0\le K_0$ and $0<\varepsilon\le\ell/64$ we have
$C=4K_0$ and $e^{-\gamma_0n/4}\le e^{-\ell n/4}$, so $n_*$ depends
only on $(\ell,\varepsilon,K_0)$. The condition with $\ell$ in place
of $\gamma_0$ suffices since $\gamma_0\ge\ell$.
\end{proof}

\Needspace{5.6\baselineskip}
\section[Stability of zeros and growth of subproducts]{Stability of {zeros} and growth of subproducts}\label{app:transfer}

\begin{proof}[Proof of Lemma~\ref{lemRobinCharts}]
On $(K\setminus\bigcup_i I_i)\times J$,
$|\sin g|\ge M^{-1}-\varepsilon\ge(2M)^{-1}$.
If $m=0$, take $J'=\{|E-E_\circ|<h/2\}$, of length $h\ge M^{-1}$.

For $1\le i\le m$, uniqueness and the implicit function theorem yield
$c_0=c_{0,i}\in C^1(J)$. Subtract the constant $g_0(c_0(E),E)\in\pi\Z$
from both lifts. Ordering the endpoints $a,b$ by increasing $g_0$,
we have $-\pi<g_0(a,E)<0<g_0(b,E)<\pi$ by uniqueness modulo $\pi$.
The endpoint values lie at distance $\ge\arcsin(M^{-1})$ from $\pi\Z$,
so these inequalities persist for $g$. Since $\sgn g_x=\sgn(g_0)_x$
and $(2M)^{-1}\le|g_x|\le2M$, the unique zero $c(E)=c_{g,i}(E)$ in
$I_i$ satisfies $|c(E)-c_0(E)|\le2M\varepsilon$.

Put $x_i=c_0(E_\circ)$ and $p=1/(128M^4)$. Take the absolute exponent
$C$ large enough that $2M\varepsilon\le p/8$. On the rectangle
\[
 [x_i-p,x_i+p]\times[E_\circ-4M^2p,E_\circ+4M^2p]\subset Q_i
\]
the derivative bounds in \textup{(iii)} and $|g_E-(g_0)_E|\le\varepsilon$ give
\[
 |(g_0)_E|\ge M^{-1}-M(p+4M^2p)\ge(2M)^{-1},\qquad
 |g_E|\ge(4M)^{-1}.
\]
For $|x-x_i|\le p$ we have $|g_0(x,E_\circ)|\le Mp$. Moving from
$E_\circ$ to the two energy endpoints changes $g_0$ by at least
$2Mp$ in opposite directions. Its endpoint values therefore have
opposite signs and modulus at least $Mp>\varepsilon$. These signs
persist for $g$. By strict monotonicity in $E$, the two functions
have unique zeros $\lambda_0(x),\lambda(x)$ in this interval, with
\[
 |\lambda(x)-\lambda_0(x)|\le4M|g(x,\lambda_0(x))|\le4M\varepsilon .
\]

For $\xi=x,E$ the bound on $(g_0)_{\xi E}$ implies
\[
 |g_\xi(x,\lambda)-(g_0)_\xi(x,\lambda_0)|
 \le\varepsilon+M|\lambda-\lambda_0|\le(1+4M^2)\varepsilon .
\]
For $\xi=x$, \textup{(iii)} permits differentiation of
$g_0(x,E_2)-g_0(x,E_1)=\int_{E_1}^{E_2}(g_0)_E(x,t)\,dt$
in $x$ at fixed endpoints. Subtracting the implicit derivatives
$-g_x/g_E$ and $-(g_0)_x/(g_0)_E$ at the respective zeros yields
\[
 |\lambda'-\lambda_0'|\le(4M+8M^3)(1+4M^2)\varepsilon .
\]

Set $I_i'=W_i=x_i+[-p,p]$, $V_i=x_i+(-p/2,p/2)$ and
$J'=\{|E-E_\circ|<p/(8M^2)\}$. Since
$|c_0'|=|(g_0)_E/(g_0)_x|\le M^2$, for $E\in J'$ we have
\begin{gather*}
 |c_0(E)-x_i|\le M^2|E-E_\circ|<p/8,\quad
 |c(E)-x_i|\le p/8+2M\varepsilon\le p/4,\\
 c_0(E),c(E)\in V_i,\qquad\lambda_0(c_0(E))=\lambda(c(E))=E .
\end{gather*}
Combining the bounds for the inverse functions and their derivatives gives
$\|\lambda-\lambda_0\|_{C^1(I_i')}\le M^C\varepsilon$.
On $W_i\times J'$,
\[
 |g|\le2M|x-c(E)|\le5Mp/2,\quad
 |\cos g|\ge1/2,\quad |\partial_x\sin g|\ge(4M)^{-1}.
\]
For $x\in I_i\setminus V_i$, $|x-c(E)|\ge p/4$ and monotonicity
bounds $|g|$ above by its modulus at the corresponding endpoint. Thus
\begin{gather*}
 |g(x,E)|\ge |x-c(E)|/(2M),\qquad
 \pi-|g(x,E)|\ge\arcsin(M^{-1})-\varepsilon\ge(2M)^{-1},\\
 |\sin g|\ge(2/\pi)\dist(g,\pi\Z)
 \ge\frac{\min\{|x-c(E)|,1\}}{\pi M}\ge\frac{p}{4\pi M}.
\end{gather*}
Here $\dist(V_i,\partial W_i)=p/2$ and
$\dist(W_i,\partial I_i)\ge M^{-1}-p$. Since $M\ge2$, a single
absolute exponent $C$ suffices for these bounds, the half-width
$|J'|/2=p/(8M^2)$ and $2M\varepsilon\le p/8$.
For $E\in J'$ the segment between the phase zeros lies in $Q_i$,
where $|(g_0)_{xE}|\le M$. Hence
\[
 |g_E(c(E),E)-(g_0)_E(c_0(E),E)|
 \le \varepsilon+M|c(E)-c_0(E)|\le(1+2M^2)\varepsilon .\qedhere
\]
\end{proof}

\begin{proof}[Proof of Lemma~\ref{lem:return-transfer}]
Fix $E\in J$ and suppress it in the products and angles.
Take $C_{\rm cut}\ge8$ sufficiently large and set $K_0=1+\sup_{\T\times J}\log\|A\|$.
Recall that $\bar a=a+\log(2/\delta_0)+1$ and $\ell_*=C_{\rm cut}\bar a/\chi_*<r/4$.
At a shortest return $\chi r-a\le K_0r$. Since
$a/r\le\bar a/r<\chi_* /(4C_{\rm cut})\le\chi/32$, we have $\chi\le2K_0$.
For a return product $B_0=PQ$, let $v=e(s(B_0)-\pi/2)$.
If $\|P\|>1$, then $\|P^{\mathsf T}e(u(P)+\pi/2)\|=\|P\|^{-1}$.
By Definition~\ref{def1}\textup{(ii)},
\[
 |\sin(u(B_0)-u(P))|
 =\frac{|\langle B_0v,e(u(P)+\pi/2)\rangle|}{\|B_0\|}
 \le\frac{\|Q\|}{\|P\|\|B_0\|}\le e^{2a}\|P\|^{-2}.
\]
If $\|Q\|>1$, the same argument for $B_0^{-1}=Q^{-1}P^{-1}$ gives
$|\sin(s(B_0)-s(Q))|\le\frac{\|P\|}{\|Q\|\|B_0\|}\le e^{2a}\|Q\|^{-2}$.
For every subproduct $F$ of a return product with $|F|\ge\ell_*$,
\[
 \begin{gathered}
 \|F\|\ge\Lambda:=e^{\chi\ell_*-a}\ge e^{C_{\rm cut}\bar a-a},\qquad
 \min(\delta_0,e^{-2a})\ge e^{-2\bar a},\\
 \begin{aligned}
 e^{2a}\delta_0^{-10}\Lambda^{-2}
 &\le\exp\big(4a+10\log(1/\delta_0)-2C_{\rm cut}\bar a\big)\\
 &\le e^{-(2C_{\rm cut}-10)\bar a}\ll\min(\delta_0,e^{-2a}).
 \end{aligned}
 \end{gathered}
\]

If $U$ lies in one return, use Definition~\ref{def1}\textup{(ii)}.
Otherwise split $U$ at visits to $K$. Since $r>4\ell_*$, only the
ends can be short. Write $U=V_+F_N\cdots F_1 V_-$ with
$|F_i|\ge\ell_*$ and $V_\pm$ the end pieces of length $<\ell_*$
(or $\Id$ if absent). At the visit $y_i$ between $F_i$ and $F_{i+1}$,
write $B_K^-(y_i)=F_iQ$, $B_K^+(y_i)=PF_{i+1}$. Then
\begin{gather*}
 d_\pi(u(F_i)-u(B_K^-(y_i)))+
 d_\pi(s(F_{i+1})-s(B_K^+(y_i)))\le\pi e^{2a}\Lambda^{-2},\\
 |\sin(s(F_{i+1})-u(F_i))|
 \ge|\sin g_K(y_i)|-\pi e^{2a}\Lambda^{-2}\ge\delta_0/2 .
\end{gather*}
Put $l=\sum_{i=1}^N|F_i|$. Since $l\ge N\ell_*$ and $\chi\ge\chi_*$,
\[
 N(a+\log(4/\delta_0))\le2N\bar a\le2\chi l/C_{\rm cut}\le\chi l/2 .
\]
By Proposition~\ref{prop1}\textup{(ii)} with $\delta=\delta_0/2$,
$\|V_\pm^{-1}\|\le e^{K_0\ell_*}$ and $|U|-l\le2\ell_*$,
\begin{gather*}
 \log\|F_N\cdots F_1\|\ge\chi l-Na-N\log(4/\delta_0)\ge\chi l/2,\\
 \log\|U\|\ge\chi l/2-2K_0\ell_*\ge(\chi/2)|U|-C\bar a ,
\end{gather*}
including $N=0$ with empty product $\Id$.

For a cut $U=YX$ write $\mathcal D(Y,X)=\|Y\|\|X\|/\|YX\|$.
Since $\|D^{-1}\|=\|D\|\le e^{K_0|D|}$ for each product $D$,
\begin{gather*}
 \mathcal D(Y,X)\le\min(\|X\|^2,\|Y\|^2)\le e^{2K_0\min(|X|,|Y|)},\\
 \frac{\mathcal D(Y,DX)}{\mathcal D(YD,X)}
 =\frac{\|Y\|\|DX\|}{\|YD\|\|X\|}\in[e^{-2K_0|D|},e^{2K_0|D|}].
\end{gather*}
For cuts in $V_\pm$ use the first bound. Otherwise, removing either end
$V_\pm$ changes the logarithms of the norms of the whole product and of the
affected side by at most $K_0|V_\pm|$ each. Hence $\log\mathcal D$ changes
by at most $2K_0|V_\pm|$.
Move the cut to the nearest piece boundary (possibly an outer end)
if within $\ell_*$. For the resulting cut $Y'X'$,
\[
 |\log\mathcal D(Y,X)-\log\mathcal D(Y',X')|
 \le2K_0(|V_-|+|V_+|+\ell_*)\le6K_0\ell_* .
\]
At either outer end $\mathcal D(Y',X')=1$.

At an interior cut let $F_-,F_+$ be the adjacent pieces, splitting
one $F_i$ into two if the cut lies inside it. Thus $F_-$ ends $X'$
and $F_+$ begins $Y'$ in time order. Both lengths are $\ge\ell_*$.
At a visit to $K$ we have $|\sin(s(F_+)-u(F_-))|\ge\delta_0/2$.
Otherwise $F_+F_-$ lies in one return. By
Definition~\ref{def1}\textup{(ii)} and~\eqref{eqA3},
\[
 e^{-2a}\le\frac{\|F_+F_-\|}{\|F_+\|\|F_-\|}
 \le|\sin(s(F_+)-u(F_-))|+2\Lambda^{-2}.
\]
Thus $|\sin(s(F_+)-u(F_-))|\ge e^{-2a}-2\Lambda^{-2}\ge e^{-2a}/2$.
{Within $X'$ and $Y'$ we still concatenate pieces of length
$\ge\ell_*$ at visits to $K$.} At each such join, comparison with $B_K^\pm$ gives a lower bound of $\delta_0/2$ for the
absolute value of the sine. Applying Proposition~\ref{prop1}\textup{(ii)}
on each side as above, we obtain $\|X'\|,\|Y'\|>1$ and
\[
 d_\pi(s(Y')-s(F_+))+d_\pi(u(X')-u(F_-))
 \le C\delta_0^{-6}\Lambda^{-2}\ll\min(\delta_0,e^{-2a}).
\]
The lower bound in~\eqref{eqA3} now gives
\[
 \mathcal D(Y',X')^{-1}\ge|\sin(s(Y')-u(X'))|
 \ge\tfrac14\min(\delta_0,e^{-2a}).
\]
Restoring the ends and the cut,
$\mathcal D(Y,X)\le 4e^{6K_0\ell_*}/\min(\delta_0,e^{-2a})\le e^{C\bar a}$.

For $U=U_{k+1}\cdots U_1$, each $P_j=U_j\cdots U_1$ inherits
the angle condition at interior visits. Multiplying the bounds for
$P_{j+1}=U_{j+1}P_j$, we obtain
\[
 \frac{\prod_{j=1}^{k+1}\|U_j\|}{\|U\|}
 =\prod_{j=1}^k\frac{\|U_{j+1}\|\|P_j\|}{\|P_{j+1}\|}
 \le e^{Ck\bar a}.
\]

For a subproduct $U$ of $U_+BU_-$, restrict $U,U_j$ to the segment of $B$,
writing $U^0,U_j^0$ for the resulting subproducts and $\Id$ for an empty one. Then
$U^0=U_{k+1}^0\cdots U_1^0$ and
$b=|U|-|U^0|=\sum_j(|U_j|-|U_j^0|)\le C_1S_0-\bar a$.
Since each deleted step and its inverse have norm $\le e^{K_0}$,
\begin{gather*}
 \log\|U\|\ge(\chi/2)(|U|-b)-C\bar a-K_0 b\ge(\chi/2)|U|-CS_0,\\
 \prod_j\|U_j\|\le e^{K_0 b}\prod_j\|U_j^0\|
 \le e^{2K_0 b+Ck\bar a}\|U\|.
\end{gather*}

At fixed times the product rule gives at most $(1+|U|)^{i+j}$ terms
with multiplicity. At most $2(i+j)$ cuts isolate the differentiated
factors, each bounded by $C\|A\|$ since $\|A\|\ge1$.
Applying the respective cut bounds gives the derivative estimate
on each segment.
\end{proof}

\begin{proof}[Proof of Lemma~\ref{endcompare}]
The operator norm need not be differentiable at rotations. For $Z$
satisfying~\eqref{reldervisits} normalize by the Hilbert--Schmidt norm
$N_Z=\sqrt{T_Z}$, $T_Z=\tr(Z^{\mathsf T}Z)=\|Z\|^2+\|Z\|^{-2}$.
Write $c$ for a varying absolute exponent. By the product rule
$|\partial_x^i\partial_E^j T_Z|\le K_1^cT_Z$ for $0\le i,j\le1$.
For $f=\log N_Z$,
\[
 2f_{xE}=(T_Z)_{xE}/T_Z-(T_Z)_x(T_Z)_E/T_Z^2,\qquad
 (e^{-f})_{xE}=e^{-f}(f_xf_E-f_{xE}).
\]
Hence $\|Z/N_Z\|_{1,1}\le K_1^c$ even at $\|Z\|=1$.
For $\|Z\|\ge2$, Section~\ref{sec1a} applies with $H=K_1$.
Using the same exponential identity with $f=m\log\|Z\|$, for $m=2,4$,
\[
 |s(Z)|_{1,1,+}+|u(Z)|_{1,1,+}+|\log\|Z\||_{1,1,+}\le K_1^c,\qquad
 |\partial_x^i\partial_E^j\|Z\|^{-m}|\le K_1^c\|Z\|^{-m}.
\]

For the first assertion in \textup{(i)} assume
$\|D\|\|B\|\le K_1\|DB\|$. In particular $\|DB\|\ge\|B\|/K_1\ge\Lambda/K_1\ge2$.
Put $\ell=\|B\|$, $\psi=s(B)-\pi/2$ and
$G=R_{u(B)}^{\mathsf T}(D/N_D)^{\mathsf T}(D/N_D)R_{u(B)}$.
With compatible lifts $B=R_{u(B)}D_\ell R_{-\psi}$, so
\[
 Q:=\frac{R_{-\psi}(DB)^{\mathsf T}DBR_\psi}{\ell^2N_D^2}
 =\begin{pmatrix}G_{11}&\ell^{-2}G_{12}\\
                  \ell^{-2}G_{12}&\ell^{-4}G_{22}\end{pmatrix},\qquad
 \tr Q\ge\frac{\|DB\|^2}{\ell^2N_D^2}\ge\frac1{2K_1^2}.
\]
By the preceding estimates,
\begin{gather*}
 \|G\|_{1,1}\le K_1^c,\quad 0\le G_{22}\le1,\quad
 Q_{11}-Q_{22}=\tr Q-2\ell^{-4}G_{22}\ge(2K_1^2)^{-1}-2\Lambda^{-4}\ge(4K_1^2)^{-1},\\
 \|(Q_{11}-Q_{22})^{-1}\|_{1,1}\le K_1^c,\qquad
 \|Q_{12}\|_{1,1}=\|\ell^{-2}G_{12}\|_{1,1}\le K_1^c\Lambda^{-2}
\end{gather*}
using~\eqref{eq5} for the reciprocal.
The most expanding directions of $B$ and $DB$ have angles $\psi$
and $\psi+\vartheta(Q)$, respectively. Their perpendiculars are $s(B)$
and $s(DB)$, so by~\eqref{eq20}
\[
 \|s(DB)-s(B)\|_{1,1}
 =\left\|\tfrac12\arctan\frac{2Q_{12}}{Q_{11}-Q_{22}}\right\|_{1,1}
 \le K_1^c\Lambda^{-2}.
\]

For \textup{(ii)} first take $W=AC$. Then $\|A\|\ge\|W\|/\|C\|\ge\Lambda/K_1\ge2$.
The vectors $v=e(s(W))$, $v^\perp=R_{\pi/2}v$ diagonalize
$W^{-1}(W^{-1})^{\mathsf T}=(W^{\mathsf T}W)^{-1}$ with eigenvalues
$\|W\|^2,\|W\|^{-2}$, respectively. Since $W=AC$ and $A^{-1}=CW^{-1}$,
\[
 \frac{A^{-1}(A^{-1})^{\mathsf T}}{\|W\|^2}
   =(Cv)(Cv)^{\mathsf T}
      +\|W\|^{-4}(Cv^\perp)(Cv^\perp)^{\mathsf T}.
\]

Put $v_0=Cv/\|Cv\|$, $O=(v_0,R_{\pi/2}v_0)$ and $P_0=\diag(1,0)$.
Since $\|C^{-1}\|_{1,1}=\|C\|_{1,1}\le K_1$,
\begin{gather*}
 \|Cv\|\ge K_1^{-1},\qquad \|O\|_{1,1}\le K_1^c,\qquad
 w=O^{\mathsf T}Cv^\perp,\qquad\|w\|_{1,1}\le K_1^c,\\
 \frac{O^{\mathsf T}A^{-1}(A^{-1})^{\mathsf T}O}{\|W\|^2}
 =\|Cv\|^2P_0+\mathcal E,\qquad \mathcal E=\|W\|^{-4}ww^{\mathsf T},\\
 \|\mathcal E/\|Cv\|^2\|_{1,1}\le K_1^c\Lambda^{-4}<1/8 .
\end{gather*}
Here we used~\eqref{eq5} for $\|Cv\|^{-2}$. The last inequality holds
for $C_{\rm end}$ sufficiently large.
Let $\varphi=\arg v_0=\mathbb P(C)(s(W))$. The principal eigenline of
$A^{-1}(A^{-1})^{\mathsf T}$ has angle $\theta=u(A^{-1})=s(A)$ in the
original coordinates and $\theta-\varphi$ in the frame $O$. By the estimate
following~\eqref{eq20},
\[
 \|\theta-\varphi\|_{1,1}
 =\|\vartheta(P_0+\mathcal E/\|Cv\|^2)\|_{1,1}
 \le K_1^c\Lambda^{-4}.
\]
By $\partial_\xi\varphi=\det(v_0,\partial_\xi v_0)$ and the last bound,
$|\varphi|_{1,1,+}+|\theta|_{1,1,+}\le K_1^c$. Apply the estimate
after~\eqref{projectiveint} to the lift of $\mathbb P(C^{-1})$
sending $\varphi$ to $s(W)$. Then
\[
 \|\mathbb P(C^{-1})(\theta)-s(W)\|_{1,1}
 \le K_1^c\Lambda^{-4}.
\]

The exponents above are independent of $C_{\rm end}$. Choose a common
absolute exponent $c_1$ for the two bounds, then take $C_{\rm end}$
large enough for the preceding estimates and for both errors to be
$<\pi/2$. For the output estimates apply the same bounds to
$(BD)^{-1}=D^{-1}B^{-1}$ and, when $W=CA$, to $W^{-1}=A^{-1}C^{-1}$.
Indeed $s(Z^{-1})=u(Z)$ and inversion on $\SL$ extends to a linear
norm isometry, preserving all derivative bounds.
\end{proof}

\section*{Declaration of AI assistance}
The authors developed the original mathematical ideas and the overall
proof strategy. Large language models assisted with stress-testing
the proofs, the review of
estimates and references, and the preparation of the text and figures.
The authors are responsible
for the mathematics, the references and the final text.


\begin{thebibliography}{99}
\addtolength{\baselineskip}{-0.25pt}
\bibitem{AvilaDensityQP}
A.~Avila,
\emph{Density of positive Lyapunov exponents for quasiperiodic $\mathrm{SL}(2,\R)$-cocycles in arbitrary dimension},
J. Mod. Dyn. \textbf{3} (2009), no.~4, 631--636.

\bibitem{AvilaDensity}
A.~Avila,
\emph{Density of positive Lyapunov exponents for $\mathrm{SL}(2,\R)$ cocycles},
J. Amer. Math. Soc. \textbf{24} (2011), no.~4, 999--1014.

\bibitem{ABDGeneric}
A.~Avila, J.~Bochi, and D.~Damanik,
\emph{Cantor spectrum for Schr\"odinger operators with potentials arising from generalized skew-shifts},
Duke Math. J. \textbf{146} (2009), no.~2, 253--280.

\bibitem{ABD}
A.~Avila, J.~Bochi, and D.~Damanik,
\emph{Opening gaps in the spectrum of strictly ergodic Schr\"odinger operators},
J. Eur. Math. Soc. \textbf{14} (2012), no.~1, 61--106.

\bibitem{AD}
A.~Avila and D.~Damanik,
\emph{Dense phenomena for ergodic Schr\"odinger operators: I. Spectrum, integrated density of states, and Lyapunov exponent},
preprint (2025), [arXiv:2506.14259v2].

\bibitem{AJ}
A.~Avila and S.~Jitomirskaya,
\emph{The Ten Martini Problem},
Ann. of Math. (2) \textbf{170} (2009), no.~1, 303--342.

\bibitem{AK}
A.~Avila and R.~Krikorian,
\emph{Reducibility or nonuniform hyperbolicity for quasiperiodic Schr\"odinger cocycles},
Ann. of Math. (2) \textbf{164} (2006), no.~3, 911--940.

\bibitem{AKMon}
A.~Avila and R.~Krikorian,
\emph{Monotonic cocycles},
Invent. Math. \textbf{202} (2015), no.~1, 271--331.

\bibitem{AvMS}
J.~Avron, P.~H.~M.~van Mouche, and B.~Simon,
\emph{On the measure of the spectrum for the almost Mathieu operator},
Comm. Math. Phys. \textbf{132} (1990), no.~1, 103--118. Erratum, Comm. Math. Phys. \textbf{139} (1991), 215.

\bibitem{BS}
J.~Bellissard and B.~Simon,
\emph{Cantor spectrum for the almost Mathieu equation},
J. Funct. Anal. \textbf{48} (1982), no.~3, 408--419.

\bibitem{BourgainPos}
J.~Bourgain,
\emph{Positivity and continuity of the Lyapounov exponent for shifts on $\T^d$ with arbitrary frequency vector and real analytic potential},
J. Anal. Math. \textbf{96} (2005), 313--355.

\bibitem{BourgainJito}
J.~Bourgain and S.~Jitomirskaya,
\emph{Continuity of the Lyapunov exponent for quasiperiodic operators with analytic potential},
J. Statist. Phys. \textbf{108} (2002), nos.~5--6, 1203--1218.

\bibitem{CaiGe}
A.~Cai and L.~Ge,
\emph{Reducibility of finitely differentiable quasi-periodic cocycles and its spectral applications},
J. Dynam. Differential Equations \textbf{34} (2022), no.~3, 2079--2104.

\bibitem{CEY}
M.-D.~Choi, G.~A.~Elliott, and N.~Yui,
\emph{Gauss polynomials and the rotation algebra},
Invent. Math. \textbf{99} (1990), no.~1, 225--246.

\bibitem{DFLabels}
D.~Damanik and J.~Fillman,
\emph{Gap labelling for discrete one-dimensional ergodic Schr\"odinger operators},
in \emph{From Complex Analysis to Operator Theory: A Panorama}, Oper. Theory Adv. Appl. \textbf{291}, Birkh\"auser, 2023, 341--404.

\bibitem{DamanikFillmanI}
D.~Damanik and J.~Fillman,
\emph{One-Dimensional Ergodic Schr\"odinger Operators. I. General Theory},
Graduate Studies in Mathematics, vol.~221,
American Mathematical Society, Providence, RI, 2022.

\bibitem{DamanikLi}
D.~Damanik and L.~Li,
\emph{Opening gaps in the spectrum of strictly ergodic Jacobi and CMV matrices},
J. Funct. Anal. \textbf{289} (2025), no.~12, 111182.

\bibitem{Falconer}
K.~Falconer,
\emph{Fractal Geometry: Mathematical Foundations and Applications},
2nd ed., John Wiley \& Sons, Chichester, 2003.

\bibitem{FV}
Y.~Forman and T.~VandenBoom,
\emph{Localization and Cantor spectrum for quasiperiodic discrete Schr\"odinger operators with asymmetric, smooth, cosine-like sampling functions},
Mem. Amer. Math. Soc. \textbf{312} (2025), no.~1583.

\bibitem{FSW}
J.~Fr\"ohlich, T.~Spencer, and P.~Wittwer,
\emph{Localization for a class of one-dimensional quasi-periodic Schr\"odinger operators},
Comm. Math. Phys. \textbf{132} (1990), no.~1, 5--25.

\bibitem{GJY}
L.~Ge, S.~Jitomirskaya, and J.~You,
\emph{The Robust Ten Martini Problem},
preprint (2026), [arXiv:2609.15812v1].

\bibitem{GJYSupercritical}
{\raggedright
L.~Ge, S.~Jitomirskaya, and J.~You,
\emph{The Supercritical Ten Martini Problem},
preprint (2026), [arXiv:2611.13068v1].\par}

\bibitem{GWX}
L.~Ge, Y.~Wang, and J.~Xu,
\emph{The Dry Ten Martini Problem for $C^2$ cosine-type quasiperiodic Schr\"odinger operators},
preprint (2025), [arXiv:2503.06918v1].

\bibitem{GWYZ}
L.~Ge, Y.~Wang, J.~You, and X.~Zhao,
\emph{Transition space for the continuity of the Lyapunov exponent of quasiperiodic Schr\"odinger cocycles},
to appear in Amer. J. Math., [arXiv:2102.05175].

\bibitem{GSC}
M.~Goldstein and W.~Schlag,
\emph{On resonances and the formation of gaps in the spectrum of quasi-periodic Schr\"odinger equations},
Ann. of Math. (2) \textbf{173} (2011), no.~1, 337--475.

\bibitem{GSV}
M.~Goldstein, W.~Schlag, and M.~Voda,
\emph{On the spectrum of multi-frequency quasiperiodic Schr\"odinger operators with large coupling},
Invent. Math. \textbf{217} (2019), no.~2, 603--701.

\bibitem{HSYang}
R.~Han, W.~Schlag, and F.~Yang,
\emph{Cantor spectrum at a fixed Diophantine frequency},
preprint (2026), [arXiv:2611.31904v1].

\bibitem{HS}
B.~Helffer and J.~Sj\"ostrand,
\emph{Semi-classical analysis for Harper's equation. III. Cantor structure of the spectrum},
M\'em. Soc. Math. France (N.S.), no.~39 (1989), 1--124.

\bibitem{HuntSauerYorke}
B.~R.~Hunt, T.~Sauer, and J.~A.~Yorke,
\emph{Prevalence: a translation-invariant ``almost every'' on infinite-dimensional spaces},
Bull. Amer. Math. Soc. (N.S.) \textbf{27} (1992), no.~2, 217--238.

\bibitem{HMRMarchenko}
I.~Hur, M.~McBride, and C.~Remling,
\emph{The Marchenko representation of reflectionless Jacobi and
Schr\"odinger operators},
Trans. Amer. Math. Soc. \textbf{368} (2016), 1251--1270.

\bibitem{Jit99}
S.~Ya.~Jitomirskaya,
\emph{Metal-insulator transition for the almost Mathieu operator},
Ann. of Math. (2) \textbf{150} (1999), no.~3, 1159--1175.

\bibitem{JStoiber}
S.~Jitomirskaya and T.~Stoiber,
\emph{Large gaps and the ten martini problem for monotone quasiperiodic Schr\"odinger operators},
preprint (2026), [arXiv:2611.21544v1].

\bibitem{Johnson86}
R.~A.~Johnson,
\emph{Exponential dichotomy, rotation number, and linear differential operators with bounded coefficients},
J. Differential Equations \textbf{61} (1986), no.~1, 54--78.

\bibitem{Last}
Y.~Last,
\emph{Zero measure spectrum for the almost Mathieu operator},
Comm. Math. Phys. \textbf{164} (1994), no.~2, 421--432.

{
\bibitem{LWWZ}
X.~Li, D.~Wang, Z.~Wang, and Q.~Zhou,
\emph{Acceleration and Gap Collapse: Effective Dispersion in Quasiperiodic Schr\"odinger Operators},
preprint (2026), [arXiv:2611.35528].\par}

\bibitem{LTY}
J.~Liang, K.~Tao, and J.~You,
\emph{Discontinuity of Lyapunov exponent in spaces of quasiperiodic cocycles: Smoothness vs Arithmetic},
preprint (2025), [arXiv:2510.24041].

\bibitem{Puig}
J.~Puig,
\emph{Cantor spectrum for the almost Mathieu operator},
Comm. Math. Phys. \textbf{244} (2004), no.~2, 297--309.

\bibitem{PuigGeneric}
J.~Puig,
\emph{A nonperturbative Eliasson's reducibility theorem},
Nonlinearity \textbf{19} (2006), no.~2, 355--376.

\bibitem{RemlingAC}
C.~Remling, \emph{The absolutely continuous spectrum of Jacobi matrices},
Ann. of Math. (2) \textbf{174} (2011), no.~1, 125--171.

\bibitem{SimonKotani}
B.~Simon,
\emph{Kotani theory for one dimensional stochastic Jacobi matrices},
Comm. Math. Phys. \textbf{89} (1983), no.~2, 227--234.

\bibitem{Sinai}
Ya.~G.~Sinai,
\emph{Anderson localization for one-dimensional difference Schr\"odinger operator with quasiperiodic potential},
J. Stat. Phys. \textbf{46} (1987), nos.~5--6, 861--909.

\bibitem{SoretsSpencer}
E.~Sorets and T.~Spencer,
\emph{Positive Lyapunov exponents for Schr\"odinger operators with quasi-periodic potentials},
Comm. Math. Phys. \textbf{142} (1991), no.~3, 543--566.

\bibitem{TeschlJacobi}
G.~Teschl, \emph{Jacobi Operators and Completely Integrable Nonlinear
Lattices}, Mathematical Surveys and Monographs, vol.~72, American
Mathematical Society, Providence, RI, 2000.

\bibitem{WangYou}
Y.~Wang and J.~You,
\emph{Examples of discontinuity of Lyapunov exponent in smooth quasiperiodic cocycles},
Duke Math. J. \textbf{162} (2013), no.~13, 2363--2412.

\bibitem{WZL}
Y.~Wang and Z.~Zhang,
\emph{Uniform positivity and continuity of Lyapunov exponents for a class of $C^2$ quasiperiodic Schr\"odinger cocycles},
J. Funct. Anal. \textbf{268} (2015), no.~9, 2525--2585.

\bibitem{WZC}
Y.~Wang and Z.~Zhang,
\emph{Cantor spectrum for a class of $C^2$ quasiperiodic Schr\"odinger operators},
Int. Math. Res. Not. IMRN \textbf{2017} (2017), no.~8, 2300--2336.

\bibitem{XZEnergy}
J.~Xu and S.~Zhang,
\emph{Energy discontinuity of the Lyapunov exponent for quasiperiodic Schr\"odinger operators with Gevrey potentials},
preprint (2026), [arXiv:2610.32623v1].

\bibitem{Young}
L.-S.~Young,
\emph{Lyapunov exponents for some quasi-periodic cocycles},
Ergodic Theory Dynam. Systems \textbf{17} (1997), no.~2, 483--504.

\bibitem{ZhangUH}
Z.~Zhang,
\emph{Uniform hyperbolicity and its relation with spectral analysis of 1D discrete Schr\"odinger operators},
J. Spectr. Theory \textbf{10} (2020), no.~4, 1471--1517.
We cite the numbering of arXiv:1305.4226v4.
\end{thebibliography}
\end{document}